\documentclass[11pt,reqno]{amsart}
\usepackage[T1]{fontenc}
\usepackage{lmodern}
\usepackage[a4paper,margin=29mm]{geometry}
\usepackage{amsmath,amssymb,mathtools,bm,cancel}
\usepackage{booktabs,array, tikz,enumitem,float}
\usetikzlibrary{arrows.meta}

\usepackage[hidelinks]{hyperref}
\usepackage[notref,notcite,final]{showkeys}
\usepackage[normalem]{ulem}

\newtheorem{theorem}{Theorem}[section]
\newtheorem{proposition}[theorem]{Proposition}
\newtheorem{lemma}[theorem]{Lemma}
\newtheorem{corollary}[theorem]{Corollary}

\theoremstyle{definition}
\newtheorem{definition}[theorem]{Definition}

\theoremstyle{remark}
\newtheorem{remark}[theorem]{Remark}
\newtheorem{example}[theorem]{Example}

\usepackage{longtable,pdflscape,xcolor}

\newcommand{\exYes}{%
  \textcolor{green!45!black}{\ensuremath{\checkmark}}}
\newcommand{\exNo}{%
  \textcolor{red!75!black}{\ensuremath{\times}}}
\newcommand{\exNoSupport}{%
  \exNo\ensuremath{^{\dagger}}}

\newcommand{\exRegime}[2]{%
  \begin{tabular}{@{}c@{}}
    \exYes\\[-2pt]
    {\scriptsize \(#1\)}\\[2pt]
    \exNo\\[-2pt]
    {\scriptsize \(#2\)}
  \end{tabular}}

\theoremstyle{definition}
\newtheorem{namedassumption}{Assumption}

% ...
\newenvironment{assumption}[2][]{%
  \renewcommand{\thenamedassumption}{(#2)}%
  \begin{namedassumption}[#1]%
}{%
  \end{namedassumption}%
}

\newcommand{\assref}[1]{\textup{\ref{#1}}}

\numberwithin{equation}{section}

\newcommand{\E}{\mathbb E}
\renewcommand{\P}{\mathbb P}
\newcommand{\Q}{\mathbb Q}
\newcommand{\dd}{\mathrm{d}}
\newcommand{\R}{\mathbb R}
\newcommand{\N}{\mathbb N}
\newcommand{\Z}{\mathbb Z}
\newcommand{\f}{\frac}

\newcommand{\Var}{\operatorname{Var}}
\newcommand{\Cov}{\operatorname{Cov}}
\newcommand{\Law}{\operatorname{Law}}
\newcommand{\supp}{\operatorname{supp}}
\newcommand{\Unif}{\operatorname{Unif}}

\newcommand{\qedex}{\hfill \(\triangle\)}

\newcommand{\one}{\mathbf 1}
\newcommand{\eps}{\varepsilon}

\newcommand{\wt}{\widetilde}

\newcommand{\floor}[1]{\lfloor #1\rfloor}
\newcommand{\ceil}[1]{\lceil #1\rceil}
\newcommand{\abs}[1]{\lvert #1\rvert}

\title[KPZ and EW fluctuation bounds]{KPZ and Edwards-Wilkinson scale fluctuation bounds for a generalized class of lattice growth models}

\thanks{This research was funded in part by National Science Centre, Poland, 2023/51/B/ST1/01535. This work was started while E.S. was at Columbia University, where he was partially supported by Ivan Corwin's Simons Investigator Grant \#929852. X.Z. acknowledges the support of the Institut de recherche en mathématiques, interactions \& applications: IRMIA++.
\\ For the purpose of Open Access, the authors have applied a CC-BY public copyright licence to any Author Accepted Manuscript (AAM) version arising from this submission.}

\author{Bartosz Ko{\l}odziejek}
\author{Evan Sorensen}
\author{Xiaolin Zeng}

\address{Bartosz Ko{\l}odziejek \\ Warsaw University of Technology \\ Faculty of Mathematics and Information Sciences \\ Koszykowa 75, 00-662,  Warsaw, Poland}
\email{bartosz.kolodziejek@pw.edu.pl}

\address{Evan Sorensen \\ Indiana University \\ Department of Mathematics \\ Room 311 Rawles Hall, 831 E 3rd St, Bloomington, IN 47405, USA}
\email{elsorens@iu.edu}
\urladdr{https://sites.google.com/view/evan-sorensen}

\address{Xiaolin Zeng \\ Université de Strasbourg \\ Institut de recherche mathématique avancée \\ 7 rue René Descartes, 67084 Strasbourg, France}
\email{xiaolin.zeng@unistra.fr}

\begin{document}

\begin{abstract}
We introduce a general class of lattice recursions on \(\Z_{+}^2 \) with prescribed product invariant measures: given any two probability distributions for i.i.d. increments on the bottom and left boundaries, we construct a recursion for which this boundary law is stationary under lattice shifts. This construction recovers classical models such as last-passage percolation and exactly solvable directed polymers, while also yielding a much broader family that includes new models with potentially rich integrable structure and many others not expected to be exactly solvable. For some choices of initial laws we obtain \(O(N^{1/4}) \) fluctuations consistent with the Edwards-Wilkinson universality class, whereas for models with a nonaffine averaged local update, under appropriate assumptions, we generalize the Cator-Groeneboom coupling technique and the Rains-EJS identity to establish \(O(N^{1/3}) \) fluctuation bounds consistent with the KPZ class. To this end, we introduce a generalized notion of a quenched polymer path, leading to robust methods that work uniformly at positive and zero temperature as well as in settings lacking a natural notion of temperature.
\end{abstract}
\maketitle
\tableofcontents

\section{Introduction}

\subsection{The KPZ universality class}
In 1986, physicists Kardar, Parisi, and Zhang introduced what we now call the KPZ equation as a model for interface growth in one time and one space dimension \cite{KPZ86}. This work also identified conjectural scaling exponents of \(\chi = 1/3\) and \(\xi = 2/3\) (used in different terminology there) for the fluctuations of the growing interface (often called the height function) and the correlation length or transverse scale, respectively. Since then, many conjectures appeared that suggested a large class of models for interface growth exhibit the same fluctuation exponents with universal asymptotic statistics. We now call this the KPZ universality class. Many of the models either conjectured or shown to lie in this class appeared even before \cite{KPZ86}. Examples include ballistic deposition \cite{Vold1959}, the Eden model \cite{Eden1961}, first-passage percolation (FPP) \cite{HammersleyWelsh1965}, Poisson last-passage percolation (LPP) \cite{Hammersley1972}, and lattice LPP (also known as the corner growth model) \cite{Muth1979,Rost1981}.   

The first mathematically rigorous results on the level of fluctuations came around the turn of the century in the breakthrough works of Baik, Deift, and Johansson \cite{Baik-Deift-Johansson-1999} and Johansson \cite{Johansson00}, which rigorously proved that in Poisson, exponential, and geometric LPP, the height fluctuations after time \(N\) are of order \(N^{1/3}\) and that the rescaled fluctuations converge in distribution to the Tracy-Widom distribution from random matrix theory. Johansson's subsequent work \cite{Johansson-2000b} rigorously showed the \(N^{2/3}\) wandering exponent of maximal paths in Poisson LPP. These proofs used a remarkable connection to the Robinson-Schensted-Knuth (RSK) correspondence, which leads to exact contour integral formulas that can be analyzed via steepest-descent analysis together with other tools. It is strongly conjectured that LPP with a much broader class of weight distributions also exhibits these same scaling exponents and Tracy-Widom limiting statistics. While the RSK correspondence is a purely combinatorial bijection, its push-forward measure is tractable for special choices such as Poisson LPP and lattice LPP with geometric and exponential weights (although a positive-temperature version of RSK gives a tractable push-forward measure for the log-gamma directed polymer \cite{NY-04,COSZ-2014}). For this reason, we call these models \textbf{exactly solvable} or \textbf{integrable}. See also Section \ref{sec:integrability} below for more discussion on integrability. 

Since these results, the field has seen remarkable progress, including the construction of the Airy line ensemble \cite{Prahofer-Spohn-2002,Corwin-Hammond-2014}, which later led to the construction of the full space-time limiting objects of the KPZ universality class, known as the KPZ fixed point \cite{Matetski-Quastel-Remenik-2021} and directed landscape \cite{Dauvergne-Ortmann-Virag-2022}. In December 2026, Armstrong \cite{ArmstrongFPP2026} and Bou-Rabee, Yang, and Zhang \cite{BRYZ26FPP,BRYZ26LPP} posted preliminary, AI-produced preprints reporting convergence to the directed landscape for planar first- and last-passage percolation under model-specific assumptions on the weights.

\subsection{Invariant measures, Burke properties, and the coupling technique}\label{subsec:invariant-coupling} The two exponents \(\chi\) and \(\xi\) can be inferred from each other. Indeed, while it is not even proved that these exponents should exist for general models, it has been shown via geometric arguments in the works \cite{Newman-Piza-1995, Chatterjee-2013,Auffinger-Damron-2014} that the relation \(\chi = 2\xi - 1\) holds in arbitrary dimensions, up to some technical assumptions on the existence of the exponents. Another conjectured relation, specific to the \(1+1\) dimensional case, is \(\xi = 2\chi\), which would completely identify the two exponents. A heuristic for this conjecture, due to Newman, Alexander, and others, is described in \cite[Appendix B]{Alevy-Krishnan-2022}. The key to this heuristic is to first show that as \(n\to \infty\), the recentered height functions \(k\mapsto H(n+k,n)-H(n,n)\) and \(k\mapsto H(n,n+k) - H(n,n)\) converge in law to processes in \(k\) whose fluctuations are of order \(k^{1/2}\). Here, we have recentered at \((n,n)\) for simplicity of notation, but we could alternatively recenter at \((m,n)\) with \(\f{m}{n}\) bounded away from \(0\) and \(\infty\); in fact, we obtain different limiting distributions depending on this slope. In essentially all of the exactly solvable lattice models, something stronger is known: as \(n\to \infty \), the pair \(\bigl( H(n+k,n) -H(n,n),\, H(n,n+k)-H(n,n) \bigr)_{k\in \N} \) converges in distribution to a pair of independent random walks with specific i.i.d. increments. Their laws are invariant measures for the model: if we initialize the bottom and left boundaries of the quadrant with these independent random walks, then the law of \(\bigl( H(n+k,n) -H(n,n),\, H(n,n+k)-H(n,n) \bigr)_{k\in \N} \) does not depend on \(n \). A version of this heuristic is used in the last-passage percolation preprint of Bou-Rabee, Yang, and Zhang \cite{BRYZ26LPP}, where the Busemann increments have a Brownian scaling limit. 

The invariance of these measures in the exactly solvable settings is proved by local updates, starting from an appropriate version of Burke's theorem \cite{Burke1956}. By a perturbative analysis on the family of invariant measures, Cator and Groeneboom \cite{Cator-Groeneboom-2006} exploited this property to great success by demonstrating that the standard deviation of the height function for Poisson LPP in a certain characteristic direction, when started from the stationary initial condition, is of order \(N^{1/3}\). Although the limiting law for stationary initial conditions in the characteristic direction is expected (and known in the case of the exactly solvable models) to be the Baik-Rains distribution \cite{BaikRains00} rather than Tracy-Widom, the fluctuations remain on the \(N^{1/3}\) scale; the probabilistic method of \cite{Cator-Groeneboom-2006} does not access this limiting law, but it yields the \(N^{1/3}\) scale without relying on exact formulas from representation theory.  Additionally, by using variational formulas that relate the model with stationary boundary to the boundary-free model, \cite{Cator-Groeneboom-2006} shows that the fluctuations of the height function are tight on the \(O(N^{1/3})\) scale. Specifically, \cite{Cator-Groeneboom-2006} use an explicit formula relating the variance of the height function to the expected  exit point  of the maximal path (the geodesic) from the boundary, and control this exit point on the \(N^{2/3}\) scale by proving a \(Ca^{-3}\) upper bound on the probability that it exceeds \(aN^{2/3}\). 

Shortly after \cite{Cator-Groeneboom-2006}, Bal\'azs, Cator, and Sepp\"al\"ainen \cite{BCS06} proved a similar variance and exit point result for lattice LPP with exponential weights by deriving an analogous cube-root fluctuation result for the height function. This method has since been referred to as the \textit{coupling technique}. Sepp\"al\"ainen later introduced the exactly solvable log-gamma polymer \cite{Sepp12} by proving a positive-temperature Burke theorem for directed polymers with inverse-gamma weights. He then applied the coupling technique to demonstrate the variance is of order \(N^{2/3}\).  This method was also used in \cite{Balazs-Quastel-Seppalainen} to obtain \(O(N^{2/3})\) bounds for the variance of the solution of the KPZ equation from stationary initial data and in \cite{Seppalainen-Valko-2010} to do the same for the free energy of the O'Connell-Yor polymer (originally introduced in \cite{OConnell-Yor-2001}).

Another major breakthrough in the use of the coupling technique came in the more recent work of Emrah, Janjigian, and Sepp\"al\"ainen \cite{EJS23}. By exploiting a moment generating function identity from the work of Rains \cite{Rains00}, they upgraded the \(Ca^{-3}\) probability upper bound for the upper tail of the exit point in the moderate deviation regime to the optimal order of \(Ce^{-ca^3}\). Moment generating function identities of this form are now often referred to as the Rains-EJS identity (see Proposition \ref{prop:rains-ejs} of the present paper). In a series of works by Landon, Noack, and Sosoe, this technique was used to obtain matching upper and lower tail bounds in several settings: a family of interacting diffusions \cite{LNS23,LS23}, integrable polymers \cite{LS23}, the O'Connell-Yor polymer \cite{Landon-Sosoe-2024}, and the stochastic six-vertex model and ASEP \cite{LS25S6V}. Gu and Tao \cite{Gu-Tao} recently extended this coupling method to the half-space KPZ equation.

\subsection{Our approach and discussion of main results}
As discussed in Subsection~\ref{subsec:invariant-coupling}, the presence of a tractable product-form invariant measure allows for one to identify choices of weights for which we can obtain variance bounds on the KPZ scale. In the present paper, we approach this through the inverse problem: given \textit{any} two probability measures \(\mu\) and \(\nu\), we construct a discrete lattice recursion for a height function for which the product law of independent i.i.d.\ \(\mu\)-distributed bottom increments and i.i.d.\ \(\nu\)-distributed left increments is invariant. This height function \(H_{m,n}\) is defined in Definition \ref{def:field}. The recursion is determined by a certain function \(\theta_{U_{m,n}}(v)\), where \(U_{m,n}\) is a uniform random weight, independent of the model in the past. This construction recovers several classical exactly solvable lattice models, including geometric and exponential last-passage percolation and the four solvable directed polymer models classified in \cite{CNclass18}. In addition, this class contains many new examples; a table of examples is given in Appendix \ref{app:examples-curvature}.   

Not all of these new examples lie in the KPZ universality class. For a narrow class of examples that we completely classify in Proposition \ref{prop:decoupling-characterization}, the height function satisfies \(H_{m,n} = H_{m,0} + H_{0,n}\) and therefore has asymptotically Gaussian fluctuations. Beyond these trivial examples, there are others which do not have \(N^{1/3}\) fluctuation rates. Denoting by \(\kappa_i(\eta)\) the \(i\)th cumulant of a probability distribution \(\eta\), we set
\[
C_i(\mu,\nu) = \frac{\kappa_i(\mu)}{\kappa_2(\mu)}
 +(-1)^{i+1}\frac{\kappa_i(\nu)}{\kappa_2(\nu)},
\]
and define the characteristic imbalance
\[
\Delta_0(m,n)
  =
  m\,\kappa_2(\mu)-n\,\kappa_2(\nu).
\]
We say that \((m,n)\) lies along the characteristic direction when \(\Delta_0(m,n) = o(m+n)\), though some of our results require a stronger bound on \(\Delta_0(m,n)\).
Under the microscopic convexity assumption \assref{C}
on the local update maps \(\theta_u\) and a moment assumption, Proposition~\ref{prop:cumulant-dichotomy} shows that \(C_3(\mu,\nu) = 0\) holds if and only if \(v \mapsto \theta_u(v)\) is affine for every \(u \in (0,1)\). Without the convexity assumption, we consider the weaker condition that the average \(v \mapsto \int_0^1 \theta_u(v)\,\dd u\) is affine, which we call \textit{affine regression} \assref{AR}. Assuming finite moment generating functions near \(0\), Proposition~\ref{prop:EW-affine-regression} characterizes \assref{AR} by the vanishing of \(C_k(\mu,\nu)\) for all \(k \ge 3\). Moreover, under \assref{AR} and finite second moments, Corollary~\ref{cor:EW-characteristic} derives an \((m+n)^{1/2}\) leading-order term for \(\Var(H_{m,n})\) in the characteristic window, suggesting membership in the Edwards-Wilkinson (EW) universality class \cite{EdwardsWilkinson1982}.

When \(C_3(\mu,\nu) > 0\), the lattice height recursion is nonlinear and the shape function has positive curvature, suggesting KPZ behavior. However, \(C_3(\mu,\nu) > 0\) alone does not guarantee variance of order \(N^{2/3}\), as shown by Example~\ref{ex:nonmonotone}, which violates a natural monotonicity assumption \assref{M} (Section~\ref{sec:monotonicity}). 
 Monotonicity holds across many examples (Proposition~\ref{prop:conditional-monotonicity} and Appendix~\ref{app:examples-curvature}), and we expect KPZ-scale fluctuations well beyond the hypotheses used in our proofs. Determining sharp conditions alongside \assref{M} and \(C_3(\mu,\nu) > 0\) that place the model in the KPZ universality class remains an open problem.

To apply the coupling technique, one needs a notion of the boundary exit point, generalizing that of the geodesic in LPP or the quenched path in directed polymers. Under \assref{M}, we construct a quenched measure on paths as a backward Markov chain (Definition~\ref{def:Q}), extending the directed polymer construction of \cite{Janjigian-Rassoul-2020}. Under a stronger assumption \assref{C} (Section~\ref{subsec:convex-support}), \(H_{m,n}\) admits a variational formula in terms of \(H_{m,n-1}\), \(H_{m-1,n}\), and \(U_{m,n}\) (Proposition~\ref{prop:microscopic-variational}), which in turn relates \(\Var(H_{m,n})\) to the annealed expectation of the boundary exit point of this generalized polymer path (Proposition~\ref{prop:varbound}).

 Now, it remains to control the exit point. For this, we make two stronger curvature assumptions. The first is called polymer convexity \assref{PC} (defined in Section \ref{subsec:curvature}), and the second is called approximate polymer convexity \assref{APC} (defined in Section \ref{subsec:apc}). Lemmas \ref{lem:convexity-implies-monotonicity} and \ref{lem:convexity-hierarchy} yield
\[\assref{PC}\Longrightarrow\assref{APC}\Longrightarrow\assref{C}\Longrightarrow \assref{M}. \]
Under \assref{PC}, there exists $\gamma>0$ such that the exponentiated height $e^{\gamma H_{m,n}}$ also admits
a variational representation as a supremum of
nonnegative linear combinations of $e^{\gamma H_{m,n-1}}$ and $e^{\gamma H_{m-1,n}}$
(Proposition~\ref{prop:multiplicative-variational}).
Furthermore, under the assumption \assref{APC}, we have \(C_3(\mu,\nu) > 0\) (Proposition \ref{prop:cumulant-dichotomy} (ii)). This fact is implicitly used in the previous works involving the coupling technique and explicitly used for our fluctuation bounds. The assumption \assref{C} alone does not guarantee \(C_3(\mu,\nu) > 0\); we provide an exact characterization of the measures \(\mu\) and \(\nu\) with finite third absolute moments for which \assref{C} holds and \(C_3(\mu,\nu) = 0\); there are only two possibilities, up to shifting and reflection (Proposition \ref{prop:cumulant-dichotomy} (i)(c)).  

Under \assref{PC}, Theorem~\ref{thm:tails} establishes matching upper and lower moderate-deviation bounds of order \(e^{-ct^{3/2}}\) for the upper tail probability \(\P(H_{m,n} - \E[H_{m,n}] > tN^{1/3})\). Weakening the hypothesis to \assref{APC}, Theorem~\ref{thm:variance} still yields matching upper and lower variance bounds of order \((m+n)^{2/3}\) in the characteristic window.

The variational description of the model in Proposition \ref{prop:microscopic-variational} also allows us to define the evolving height function from a point source instead of the stationary initial condition. This is analogous to investigating the last-passage time \(G((1,1),(m,n))\) in LPP without a stationary boundary. By using couplings to the stationary fields, under \assref{PC} and an additional integrability condition \assref{BI}, we obtain an $O(N^{2/3})$ bound for the mean square of this point-source height function, recentered by its shape function in Theorem \ref{bf:thm:main}. As a corollary, we prove an almost sure and \(L^2\) law of large numbers for the point-source height function in Corollary \ref{bf:cor:lln}.

In the first three results below, the bounds hold along the characteristic direction; specifically, when \(|\Delta_0(m,n)|\) is bounded by an explicit \(o(N)\) term. Since these results require technical assumptions,  we summarize them here in the following table instead of stating them in the introduction.
\begin{center}
\small
\begin{tabular}{@{}p{.37\textwidth}p{.30\textwidth}p{.25\textwidth}@{}}
\toprule
Result & Hypotheses & Location\\
\midrule
Exact variance formula; characteristic variance of order \(N^{1/2}\)
  & Affine regression \assref{AR}; finite second moments
  & Section~\ref{sec:EW}\\[6pt]
Matching stationary variance bounds of order \(N^{2/3}\)
  & \assref{APC}; exponential moments
  & Theorem~\ref{thm:variance}\\[6pt]
Matching upper-tail bounds with exponent \(3/2\)
  & \assref{PC}; exponential moments
  & Theorem~\ref{thm:tails}\\[6pt]
Point-source mean-square bound of order \(N^{2/3}\) around the shape
  & \assref{PC}, \assref{BI}; exponential moments
  & Theorem~\ref{bf:thm:main}\\
\bottomrule
\end{tabular}
\end{center}

Although our proofs follow the general architecture of the coupling technique, the broader setting considered here requires several new ingredients, beginning with a quenched path measure defined directly from the recursion rather than from a polymer partition function. In doing so, this work isolates structural assumptions under which the coupling technique applies in a unified framework, while supplying a wide range of new examples.

The polymer convexity condition \assref{PC} allows us to bound the quenched probability that the exit point is large by the exponential of the difference of two coupled height fields (Lemma \ref{lem:exponential-boundary-comparison}). Combined with the relation between the variance and the annealed expectation of the exit point in Proposition \ref{prop:varbound} and the Rains-EJS identity in Proposition \ref{prop:rains-ejs}, this forms the starting point for the upper tail bounds of Theorem \ref{thm:tails}. Under the weaker assumption \assref{APC}, we obtain a similar bound on a high-probability event (Lemma~\ref{lem:variance-barrier}). In this case, our argument does not give the same moderate deviation tail bounds, but the analysis is sufficiently strong to prove the \(N^{2/3}\) variance bounds. For the point-source result in Theorem \ref{bf:thm:main}, we make two comparisons between the boundary-free model and the stationary models in Proposition \ref{bf:prop:domination} and Lemma \ref{bf:lem:cut}. We need the stronger assumption \assref{PC} to make sufficiently sharp comparisons. 

\subsection{Hierarchy of integrability} \label{sec:integrability}
We finish this introduction with a discussion of exact solvability and integrability. As mentioned earlier, the first proofs of \(N^{1/3}\) fluctuations and KPZ limiting statistics \cite{Baik-Deift-Johansson-1999,Johansson00} relied on asymptotic analysis of exact formulas obtained via the RSK correspondence. Another major tool for integrable models is the Bethe ansatz, which Sch\"utz \cite{Schutz-1997} used to derive exact transition probabilities for the asymmetric simple exclusion process (ASEP), later generalized by Tracy and Widom \cite{Tracy-Widom-2008-Integral,Tracy-Widom-2008-Fredholm,Tracy-Widom-2009}. Using ASEP as an intermediate model, Amir, Corwin, and Quastel \cite{Amir-Corwin-Quastel-2011} leveraged these formulas to obtain an exact distribution formula and Tracy-Widom fluctuations for the KPZ equation from narrow-wedge initial data. In the totally asymmetric case (TASEP), the Bethe ansatz also yielded exact formulas for arbitrary initial data, enabling the construction of the KPZ fixed point \cite{Matetski-Quastel-Remenik-2021}.

While an incredibly powerful tool, the Bethe ansatz has its limits. For example, in the case of ASEP, exact formulas for only special choices of initial data are currently available. Recently, Aggarwal, Corwin, and Hegde \cite{Aggarwal-Corwin-Hegde-2024} showed the full directed landscape convergence for ASEP. Their technique instead uses a tool deeply connected to representation theory known as the Yang-Baxter equation. Specifically, one starts with the stochastic six-vertex model, for which exact formulas via the Yang-Baxter equation were obtained in \cite{BCG16}, then specializes to ASEP via a limit transition proved in \cite{Aggarwal-2017}. \cite{Aggarwal-Corwin-Hegde-2024} further used the Yang-Baxter equation to construct a line ensemble for ASEP, whose asymptotics could be evaluated.

Using a process known as fusion, one can obtain a large number of other integrable models satisfying the Yang-Baxter equation, and then one can move from these models to directed polymers and LPP via limit transitions (see, for example, \cite{KRS-1981,CP16,Borodin-2017,Borodin-Petrov-2018,Borodin-Gorin-Wheeler-2022}). 

 In a related vein, \cite{Aggarwal-Nicoletti-Petrov-2025} uses the Yang-Baxter equation as the starting point for deriving the invariant measures for several colored interacting particle systems on the ring. The analogues of these colored invariant measures in the discrete lattice setting are sometimes referred to as \textit{jointly invariant measures}. These are measures on \(k\)-tuples of initial conditions which are jointly stationary under the evolution of the model with the same driving weights. These have been a recent active topic of study (see, for example, \cite{Ferrari-Martin-2007, Prolhac-Evans-Mallick-2009, Fan-Seppalainen-20, Busa-Sepp-Sore-22a,Ayyer-Mandelshtam-Martin-2023a, Bates-Fan-Seppalainen}). The methods in these works are not all the same, but they share the following common element: the jointly invariant measures are given as a random or deterministic mapping of independent random-walks or Brownian motions, and their invariance is proved via some type of queueing or matrix intertwining that is reminiscent of a Yang-Baxter-type intertwining of Markov kernels. The structure of the jointly invariant measures has recently been used as a key input in obtaining alternative characterizations of the directed landscape and KPZ fixed point in \cite{Dauvergne-Virag-2024,Dauvergne-Zhang-2024}. 

A different use of the Yang-Baxter equation arises in the study of deterministic maps. Certain quadrirational solutions of the set-theoretic Yang-Baxter equation \cite{PSTV-2010} preserve independence for suitable product laws
\cite{Sasada-Uozumi-2024,KLPW-2026}.
These independence properties can be used to construct stationary lattice models \cite{CS22}.

The lattice recursions studied in the present work do not directly have a general Yang-Baxter framework, although many examples do. The LPP and polymer models, along with the Matsumoto-Yor, Kummer-gamma, Kummer-beta, and perturbed-beta models discussed in Appendix \ref{app:examples-curvature} all can be obtained (through changes of variables and limiting
procedures) from the quadrirational Yang-Baxter framework of \cite{Sasada-Uozumi-2024,KLPW-2026}. For these last four examples, our paper gives the first rigorous evidence of membership in the KPZ universality class, and it would be interesting to investigate the integrable structure of these models further.   

However, other examples satisfying \assref{PC} do not fit into this Yang-Baxter framework. For example, a family of such examples is described in Proposition \ref{prop:family}.   Consequently, while our methods are sufficiently strong to derive the scale of the fluctuations under the appropriate curvature assumptions, we do not expect that exact formulas from RSK or Yang-Baxter structures will be present in general. Additionally, it appears that the explicit construction of jointly invariant measures is not available in general. Figure \ref{fig:integrable_hierarchy} demonstrates a hierarchy of models within the KPZ universality class. Specifically, the models we consider are more general than those satisfying a Yang-Baxter integrability condition, but less general than the full conjectured KPZ universality class, where the condition of product-form invariant measures is conjectured to be replaced with a more general decay of correlations. In this vein, we both provide new examples with strong integrability and other general examples that share a similar level of solvability as the non-integrable systems of interacting diffusions studied in \cite{LNS23}.

\begin{figure}[H]
\centering
\begin{tikzpicture}[
    x=1cm, y=1cm,
    line width=0.45pt,
    every node/.style={font=\footnotesize, align=left},
    panel text/.style={
        anchor=north west,
        inner sep=0pt,
        text width=4.34cm
    },
    algebra text/.style={
        anchor=north west,
        inner sep=0pt,
        text width=6.89cm
    }
]
  % Fluctuation results and conjectures.
  \node[anchor=west, inner sep=0pt, font=\small\bfseries]
    at (0,0.42) {Fluctuation behavior};

  \draw (0,0) rectangle (4.8,-7.15);
  \draw[dashed] (5.1,0) rectangle (9.9,-7.15);
  \filldraw[fill=gray!8] (10.2,0) rectangle (15,-3.9);
  \filldraw[fill=gray!8] (10.2,-4.2) rectangle (15,-7.15);

  % Established KPZ-scale bounds.
  \node[panel text] at (0.23,-0.23) {
    \textbf{Established KPZ-scale bounds}\\[3pt]
    \(\operatorname{Var}\asymp N^{2/3}\)\\[7pt]
    \emph{Classical examples:}\\
    exp./geom.\ LPP, log-gamma;\\
    TASEP/ASEP, asymmetric\\
    stochastic six-vertex.\\[5pt]
    Interacting diffusions \cite{LNS23}.\\[8pt]
    \emph{Further examples treated here:}\\
    \hyperref[tab:examples-curvature]
      {\underline{Matsumoto--Yor}},\\
    \hyperref[tab:examples-curvature]
      {\underline{Kummer-gamma}},\\
    \hyperref[tab:examples-curvature]
      {\underline{Kummer-beta}};\\
    \hyperref[tab:examples-curvature]
      {\underline{perturbed beta}}
      (\(0<\delta\le2\));\\
    \hyperref[prop:family]
      {\underline{family in Prop.~\ref*{prop:family}}},\\
    restricted to \assref{PC}.
  };

  % Conjectural KPZ behavior.
  \node[panel text] at (5.33,-0.23) {
    \textbf{Conjectural KPZ behavior}\\[7pt]
    \emph{Within our construction:}\\
  \emph{(beyond \assref{APC}):}\\[3pt] 
    \hyperref[subsec:perturbed-log-gamma]
      {\underline{perturbed log-gamma}};\\
    \hyperref[tab:examples-curvature]
      {\underline{truncated-gamma/exp.}}\\[10pt]
    \emph{Broader conjectural examples:}\\
    FPP, Eden model,\\
    ballistic deposition,\\
    LPP with general weights,\\[3pt]
    in the expected KPZ regimes.
  };

  % EW variance.
  \node[panel text] at (10.43,-0.23) {
    \textbf{EW variance under \assref{AR}}\\[3pt]
    \(\operatorname{Var}\asymp N^{1/2}\)\\[8pt]
    \hyperref[ex:gaussian]
      {\underline{linear-Gaussian}}
      (Ex.~\ref{ex:gaussian});\\[3pt]
    \hyperref[rem:affine-averaging-models]
      {\underline{gamma--beta}}
      (Rem.~\ref{rem:affine-averaging-models});\\[3pt]
    \hyperref[app:six-vertex]
      {\underline{fair six-vertex}},
      \(p+q=1\)\\
    (App.~\ref{app:six-vertex}).
  };

  % Linear variance.
  \node[panel text] at (10.43,-4.43) {
    \textbf{Linear variance}\\[3pt]
    \(\operatorname{Var}\asymp N\)\\[6pt]
    \hyperref[ex:nonmonotone]
      {\underline{Exp/Geom}}
      (Ex.~\ref{ex:nonmonotone}),\\
    which does not satisfy \assref{M}.
  };

  % Algebraic connections.
  \node[anchor=west, inner sep=0pt, font=\small\bfseries]
    at (0,-7.65) {Selected algebraic connections};

  \draw (0,-8) rectangle (7.35,-10.8);
  \draw (7.65,-8) rectangle (15,-10.8);

  \node[algebra text] at (0.23,-8.23) {
    \textbf{Stochastic Yang--Baxter relations}\\[6pt]
    Six-vertex and higher-spin vertex models,\\
    and related particle systems and limits.\\[5pt]
    Transfer matrices, Bethe ansatz,\\
    and exact formulas
    \cite{CP16,Borodin-Petrov-2018}.
  };

  \node[algebra text] at (7.88,-8.23) {
    \textbf{Set-theoretic Yang--Baxter maps}\\[6pt]
    Connections to local independence-preserving\\
    transformations for Matsumoto--Yor,\\
    Kummer-gamma, Kummer-beta, and perturbed beta
    \cite{Sasada-Uozumi-2024,KLPW-2026}.
  };
\end{tikzpicture}
\caption{\small
Fluctuation bounds and algebraic connections for selected models.
The displayed variance orders concern stationary models along
characteristic directions, with \(N\) denoting the macroscopic scale,
under the hypotheses of the corresponding results.
The dashed panel records conjectural cases, subject to the
nondegeneracy and moment assumptions stated in the text.
Underlining highlights selected examples of our conditional-quantile
construction, with product-form invariant measures and the
Rains--EJS identity.
The lower panels distinguish two kinds of Yang--Baxter connections;
they do not assert inclusions between classes of models.
}
\label{fig:integrable_hierarchy}
\end{figure}

\subsection{AI disclosure}
The formulation of the main ideas of this project started in 2022 and came without the use of AI. More recently, we used AI tools in developing parts of this work.
They provided the argument for the nonnegativity of
\(C_3(\mu,\nu)\) under microscopic convexity in
Proposition~\ref{prop:cumulant-dichotomy} (i) and proposed the
function-parametrized family in Appendix~\ref{sec:flexible}.
Proposition~\ref{prop:varbound} grew out of discussions with AI tools;
the standard approach is recalled in Remark~\ref{rem:Stein}.
These tools helped develop the technical arguments
on upper Dini derivatives in Appendix~\ref{app:upper-slopes} and to
generate first versions of the proofs of the point-source fluctuation
results in Section~\ref{sec:boundary}. These arguments were then digested by the authors and rewritten for clarity.
We take responsibility for all
the mathematical content of the paper.

\section{Construction and stationarity}
\label{sec:stationary-model}

We construct a random height field on \(\Z_{\geq 0}^2\) from two prescribed boundary laws. The construction is governed by a conditional-quantile map \(G\). Its first coordinate, denoted by \(\theta\), provides a scalar parametrization of the update. This local rule produces independent increments along every fixed down-right path. The construction and its stationarity require no moment or regularity assumptions.

\subsection{The conditional-quantile map}
\label{subsec:theta-map}

Let \(\mu\) and \(\nu\) be probability measures on \(\R\), and take independent random variables \(X\sim\mu\) and \(Y\sim\nu\). Set
\begin{gather*}
 V:=X-Y,\qquad \rho:=\Law(V),\\
 I_\mu:=\supp\mu,\qquad
  I_\nu:=\supp\nu,\qquad
  \mathcal S:=I_\mu-I_\nu.
\end{gather*}
Then \(\rho(\mathcal S)=1\) and
\(\overline{\mathcal S}=\supp \rho\).
Fix a Borel version \((\sigma_v)_{v\in\mathcal S}\) of
\(\Law((X,Y)\mid V=v)\) such that
\begin{equation} \label{eq:sigma-v}
  \sigma_v\bigl(\{(x,y)\in I_\mu\times I_\nu:x-y=v\}\bigr)=1,
  \qquad v\in\mathcal S.
\end{equation}

\begin{definition}[The local update map]
\label{def:theta}
The \textbf{conditional-quantile  map} associated with \((\mu,\nu)\) is
\[
 G(u,v)=
 \bigl(
 F_{X\mid V=v}^{\leftarrow}(u),
 F_{Y\mid V=v}^{\leftarrow}(u)
 \bigr),
 \qquad (u,v)\in(0,1)\times\mathcal S,
\]
where \(F_{X\mid V=v}\) and \(F_{Y\mid V=v}\) are the cumulative distribution functions (CDFs) of the two marginals of $\sigma_v$ and for any CDF \(F\) we define its quantile function by
\begin{equation}\label{eq:def-quantile}
 F^{\leftarrow}(u)=\inf\{x\in\R:F(x)\geq u\},
 \qquad u\in(0,1).
\end{equation}
\end{definition}
We parametrize \(G\) by its first coordinate,
\begin{equation}\label{eq:theta-def}
 \theta_u(v):=G_1(u,v)
 =F_{X\mid V=v}^{\leftarrow}(u),\qquad v\in\mathcal S.
\end{equation}
Since \(\Law\bigl((X,Y)\mid V=v\bigr)\) is supported on \(\{(x,y)\in\R^2:x-y=v\}\), its second marginal has
cumulative distribution function
\[
 F_{Y\mid V=v}(y)=F_{X\mid V=v}(y+v).
\]
Consequently,
\[
 \theta_u(v)-v=F_{Y\mid V=v}^{\leftarrow}(u),
\]
and hence
\begin{equation} \label{eq:G12_diff}
 G(u,v)=\bigl(\theta_u(v),\theta_u(v)-v\bigr).
\end{equation}
The maps \(\theta\) and \(G\) are jointly Borel measurable.

By the choice of \(\sigma_v\), the conditional marginals
are concentrated on the closed sets \(I_\mu\) and \(I_\nu\).
Their quantiles therefore satisfy
\begin{align}\label{eq:update-supports}
  \theta_u(v)\in I_\mu,\qquad
  \theta_u(v)-v\in I_\nu,
  \qquad u\in(0,1),\quad v\in\mathcal S.
\end{align}

The following result gives a generalized Burke property for preserving independence. It is then used in Propositions \ref{prop:down-right} and \ref{prop:stationarity} to show stationarity of the increments of a height field defined in Definition \ref{def:field} below.

\begin{proposition}\label{prop:resampling}
The map \(G\) has the following properties:
\begin{enumerate}[label=(\roman*), font=\normalfont]
 \item \label{it:indep_pres} Independence preservation:  If \((U,V)\sim\Unif(0,1)\otimes\rho\), then
\[
  G(U,V)\sim\mu\otimes\nu.
\]
 \item \label{it:rand_inv} Randomized inversion: 
 Although \(G\) need not be injective, it admits the following
 randomized inverse. 
 
 Let \((X,Y)\sim\mu\otimes\nu\), and let
 \(\xi\sim\Unif(0,1)\) be independent of \((X,Y)\). Set \(V=X-Y\) and
 \[
 U=F_{X\mid V}(X^-)+\xi\bigl(F_{X\mid V}(X)-F_{X\mid V}(X^-)\bigr),
\]
 where \(F(x^-)=\lim_{z\uparrow x}F(z)\).
 Then
 \[
  (U,V)\sim\Unif(0,1)\otimes\rho,
  \qquad
  G(U,V)=(X,Y)\quad\text{almost surely}.
 \]
\end{enumerate}
\end{proposition}
\begin{proof}
(i)
Since \(F^{\leftarrow}(u)\leq x \iff u\leq F(x)\) for any cumulative distribution function \(F\), we have, for \(\rho\)-almost every \(v\),
\[
  \theta_U(v) = F_{X\mid V=v}^{\leftarrow}(U) \sim \Law(X\mid V=v).
\]
Since
\(G(U,v)=(\theta_U(v),\theta_U(v)-v)\) and \(\sigma_v\) is
supported on \(\{(x,y):x-y=v\}\), it follows that
\[
  \Law(G(U,V)\mid V=v)=\sigma_v
\]
for \(\rho\)-almost every \(v\). Integrating with respect to
\(\rho(\dd v)\) yields \(G(U,V)\sim\mu\otimes\nu\).

\noindent(ii) Applying the randomized probability integral transform
\cite[Lemma~2]{Brockwell07} conditionally on $V$ yields
\[
 \Law(U\mid V)=\Unif(0,1)
 \qquad\text{almost surely}.
\]
Thus \(U\) is uniform and independent of \(V\).
Set \(Z=\theta_U(V)\). Since \(U\leq F_{X\mid V}(X)\), \eqref{eq:def-quantile} gives \(Z\leq X\) almost surely.
On the other hand, (i) implies that \(Z\) and \(X\) have the same law,
so they must be equal almost surely. Consequently,
\[
 G(U,V)=(Z,Z-V)=(X,X-V)=(X,Y),
 \qquad\text{almost surely}. \qedhere
\]
\end{proof}

\begin{remark}
\label{rem:closed-gap-support}
The set \(\mathcal S\) is closed if it is an interval or if \(\theta_u\) is Lipschitz on \(\mathcal S\) for some \(u\in(0,1)\). In either case, \(\mathcal S=\supp\rho\).

Indeed, if \(\mathcal S\) is an interval, it contains each finite endpoint: whenever \(\inf\mathcal S\) is finite,
\[
  \inf\mathcal S=\min I_\mu-\max I_\nu\in\mathcal S,
\]
and similarly for \(\sup\mathcal S\).
Thus \(\mathcal S\) is closed. In the
Lipschitz case, let \(v_k\in\mathcal S\) converge to
\(v\in\R\). Then \(\theta_u(v_k)\) converges to some
\(x\in\R\). By \eqref{eq:update-supports} and closedness
of the supports, \(x\in I_\mu\) and \(x-v\in I_\nu\).
Hence \(v=x-(x-v)\in\mathcal S\).
\qedex \end{remark}

\subsection{The height field}
\label{subsec:height-field}

\begin{definition}[The height field \(H\)]\label{def:field}
Let
\[
 \{X_{m,0}:m\geq1\},\qquad
 \{Y_{0,n}:n\geq1\},\qquad
 \{U_{m,n}:m,n\geq1\}
\]
be mutually independent random variables with laws \(\mu\), \(\nu\),
and \(\Unif(0,1)\), respectively. 

Set \(H_{0,0}=0\) and, for \(m,n\ge1\), define the boundary heights by
\[ 
H_{m,0}-H_{m-1,0}=X_{m,0}, 
\qquad 
H_{0,n}-H_{0,n-1}=Y_{0,n}.
\] 
For \(m,n\geq 1\), proceeding in increasing order of \(m+n\), set
\begin{equation} \label{Vmn_def}
 V_{m,n}=H_{m,n-1}-H_{m-1,n}
\end{equation}
and define \(H_{m,n}\) by
\begin{align}\label{eq:paired-height-update}
 \bigl(
 H_{m,n}-H_{m-1,n},\,
 H_{m,n}-H_{m,n-1}
 \bigr)
 =
 G(U_{m,n},V_{m,n}).
\end{align}
Since \(G_1(u,v)-G_2(u,v)=v\) by \eqref{eq:G12_diff}, each of the two coordinates of \eqref{eq:paired-height-update} determines the
same value of \(H_{m,n}\).
\end{definition}

 In terms of \(\theta\), the paired update
\eqref{eq:paired-height-update} reads
\begin{align}\label{eq:bulk_recursion}
 H_{m,n}
 =
 H_{m-1,n}
 +
 \theta_{U_{m,n}}
 \bigl(H_{m,n-1}-H_{m-1,n}\bigr).
\end{align}
Define the horizontal and vertical edge increments by
\[
 X_{m,n}=H_{m,n}-H_{m-1,n},\qquad 
 Y_{m,n}=H_{m,n}-H_{m,n-1}.
\]

\begin{remark}
The construction from Definition~\ref{def:field} is well defined for any \((X_{m,0})_{m\ge 1}\subset I_\mu\), \((Y_{0,n})_{n\ge 1}\subset I_\nu\), and \((U_{m,n})_{m,n\ge 1}\subset(0,1)\). Indeed, if \(X_{m,n-1}\in I_\mu\) and \(Y_{m-1,n}\in I_\nu\), then
\[
  V_{m,n}=X_{m,n-1}-Y_{m-1,n}\in\mathcal S,
\]
so~\eqref{eq:update-supports} and~\eqref{eq:paired-height-update} give \(X_{m,n}\in I_\mu\) and \(Y_{m,n}\in I_\nu\). Induction on \(m+n\) therefore yields a unique height field \(H\) with \(X_{m,n}\in I_\mu\), \(Y_{m,n}\in I_\nu\), and \(V_{m,n}\in\mathcal S\) for all \(m,n\ge 1\). \qedex
\end{remark}

\begin{remark}
We note that the construction in Definition~\ref{def:theta} reverses the usual stationary-measure problem: rather than fixing a local update and searching for its product invariant measures, we start from arbitrary boundary laws \(\mu\) and \(\nu\) and construct a local update that preserves them. \qedex
\end{remark}

\begin{figure}[H]
\centering
\begin{tikzpicture}[
  x=3.2cm, y=3.2cm,
  >={Stealth[length=5pt,width=4pt]},
  every node/.style={font=\small,inner sep=2pt},
  edge/.style={
    line width=0.85pt, ->,
    shorten <=2.5pt, shorten >=3pt
  },
  incoming/.style={
    edge, draw=black!55, dash pattern=on 4pt off 3pt
  },
  outgoing/.style={edge, draw=black}
]
  \coordinate (SW) at (0,0);
  \coordinate (SE) at (1,0);
  \coordinate (NW) at (0,1);
  \coordinate (NE) at (1,1);

  % Incoming increments.
  \draw[incoming]
    (SW) -- node[below=5pt,text=black] {\(X_{m,n-1}\)} (SE);
  \draw[incoming]
    (SW) -- node[left=5pt,text=black] {\(Y_{m-1,n}\)} (NW);

  % Outgoing increments.
  \draw[outgoing]
    (NW) -- node[above=5pt] {\(X_{m,n}\)} (NE);
  \draw[outgoing]
    (SE) -- node[right=5pt] {\(Y_{m,n}\)} (NE);

 % Vertices.
  \foreach \p in {SW,SE,NW,NE}
    \fill[black] (\p) circle[radius=1.6pt];

  % Random input for the local update.
  \node at (0.5,0.5) {\(U_{m,n}\)};

  \node[above right] at (NE) {\((m,n)\)};
  \node[below left] at (SW) {\((m-1,n-1)\)};
  \node[above left] at (NW) {\((m-1,n)\)};
  \node[below right] at (SE) {\((m,n-1)\)};
\end{tikzpicture}

\caption{One-cell update driven by \(U_{m,n}\).
Dashed edges carry the incoming increments, and solid edges carry the resampled increments. }
\label{fig:local-update}
\end{figure}
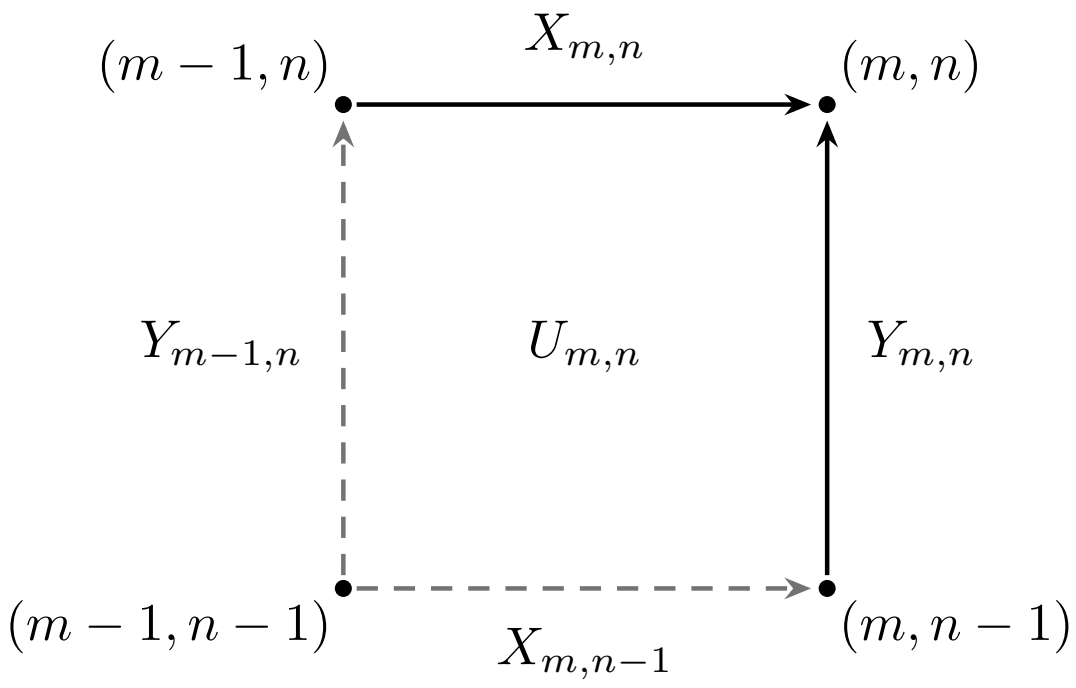

Figure~\ref{fig:local-update} illustrates the edge update
\[
  (X_{m,n},Y_{m,n})
  =
  G\bigl(U_{m,n},X_{m,n-1}-Y_{m-1,n}\bigr).
\]

Thus each cell replaces its incoming pair by a conditionally resampled outgoing pair, using an independent uniform random variable and
preserving the difference (using \eqref{eq:G12_diff}):
\[
 X_{m,n}-Y_{m,n}
 =
 V_{m,n}
 =
 X_{m,n-1}-Y_{m-1,n}.
\]
Equivalently, \(X_{m,n-1} + Y_{m,n} = Y_{m-1,n} + X_{m,n} = H_{m,n} - H_{m-1,n-1}\) so the two up-right routes around each cell have the same total increment. Therefore, for every up-right
path \(\pi\) from \((0,0)\) to \((m,n)\),
\[
  H_{m,n}
  =
  \sum_{\substack{(i-1,j)\to(i,j)\\ \text{is an edge of }\pi}}
       X_{i,j}
  +
  \sum_{\substack{(i,j-1)\to(i,j)\\ \text{is an edge of }\pi}}
       Y_{i,j}.
\]
Indeed, the increments telescope along the path. Thus the
sum is independent of the choice of \(\pi\).

\subsection{Examples}
\label{subsec:examples}

To our knowledge, the general framework defined in \eqref{eq:paired-height-update} includes almost all of the known exactly solvable lattice models, including the four solvable polymers classified in \cite{CNclass18}, exponential and geometric last-passage percolation (LPP), the Sepp\"al\"ainen-Johansson model (also known as strict-weak LPP) and the continuous strict-weak LPP studied in \cite{CS22}. Along with several others, these examples, their boundary laws \(\mu,\nu\), and their maps \(\theta_u\) are listed in Table~\ref{tab:examples-curvature} of Appendix \ref{app:examples-curvature}.

One exception comes from the Bernoulli strict-strict LPP model studied in \cite{Ciech-Georgiou-2019}. The recursion for this model is defined by
\(
H_{m,n} = \max\{H_{m-1,n},H_{m,n-1},H_{m-1,n-1} + \omega_{m,n}\},
\)
where \((\omega_{m,n})_{(m,n) \in \Z^2}\) are i.i.d. Bernoulli random variables. This model also preserves a product invariant measure (a Burke property analogous to Proposition~\ref{prop:resampling}\ref{it:indep_pres}), but because its recursion for \(H_{m,n}\) depends explicitly on \(H_{m-1,n-1}\) rather than solely on \(H_{m-1,n}\), \(H_{m,n-1}\), and \(U_{m,n}\) as in~\eqref{eq:bulk_recursion}, it does not fit into our framework.

In this section we compute \(\theta_u\) in \eqref{eq:theta-def} for three examples: exponential LPP (a \emph{tropical}, \(\max\)-type recursion), the log-gamma polymer (a \emph{positive-temperature}, non-tropical recursion), and a linear-Gaussian example that falls into neither class. 

\begin{example}[Exponential LPP]\label{ex:LPP}
    Let \(\mu=\operatorname{Exp}(a)\) and
\(\nu=\operatorname{Exp}(b)\), where \(a,b>0\).
A standard calculation shows that the random variables
\(V=X-Y\), \(W=\min\{X,Y\}\)
 are independent and that \(W\sim\operatorname{Exp}(a+b)\). Since $X=\max\{V,0\}+W$, we have
\[
  \Law(X\mid X-Y=v)=\Law(v_++W),\quad v_+=\max\{v,0\},
  \qquad v\in\R.
\]
Consequently,
\[
  \theta_u(v)
  =
  v_++F_W^{\leftarrow}(u).
\]
Thus, with \(W_{m,n}=F_W^{\leftarrow}(U_{m,n})\), the height recursion becomes
\[
 H_{m,n}
 =
\max\{H_{m-1,n},H_{m,n-1}\}+W_{m,n}.
\]
The bulk weights \((W_{m,n})_{m,n}\) are i.i.d.\ exponential random variables of rate \(a+b\), while the bottom and left boundary increments are exponential with rates \(a\) and \(b\), respectively. 
This is the stationary exponential last-passage model; \cite{BCS06}. In this setting, since the conditional law \(X|V = v\) has no atoms, the randomized inversion in Proposition \ref{prop:resampling}~\ref{it:rand_inv} becomes deterministic:
\[
U = F_{X\mid V}(X) = 1- \exp\bigl(-(a+b) \min(X,Y)\bigr).
\]
Noting that the increment variables satisfy the recursion
\[
X_{m,n} = W_{m,n}  + \max(X_{m,n-1} - Y_{m-1,n},0),\quad \text{and}\quad Y_{m,n} = W_{m,n}  + \max(Y_{m-1,n} - X_{m,n-1},0),
\]
we see that in this example Proposition \ref{prop:resampling}~\ref{it:indep_pres} is equivalent to the fact that the map \((X,Y,W) \mapsto (\wt X,\wt Y,\wt W)\) defined by
\[
\wt X = W + \max(X-Y,0),\quad \wt Y = W + \max(Y-X,0),\quad \text{and} \quad \wt W = \min(X,Y)
\]
is an involution \(\R_{\ge 0}^3 \to\R_{\ge 0}^3\) that preserves the measure \(\operatorname{Exp}(a) \otimes \operatorname{Exp}(b) \otimes \operatorname{Exp}(a+b)\) \cite[Lemma 4.1]{BCS06}. 

\end{example}

\begin{example}[Log-gamma polymer]\label{ex:polymer}
Fix \(\alpha,\beta,c>0\), and use the shape-rate convention for gamma distributions. Let \(\mu\) and \(\nu\) be the laws of the negative logarithms of \(\operatorname{Gamma}(\alpha,c)\) and
\(\operatorname{Gamma}(\beta,c)\) variables, respectively.
Their densities are
\[
\mu(\dd x)
=
\frac{c^\alpha}{\Gamma(\alpha)}
\exp\{-\alpha x-ce^{-x}\}\,\dd x,
\qquad
\nu(\dd y)
=
\frac{c^\beta}{\Gamma(\beta)}
\exp\{-\beta y-ce^{-y}\}\,\dd y .
\]
With \(W\sim\operatorname{Gamma}(\alpha+\beta,c)\),  the conditional law is
\[
  \Law(X\mid X-Y=v)
  =
  \Law\bigl(\log(1+e^v)-\log W\bigr).
\]
Consequently,
\[
    \theta_u(v)
    =
    \log(1+e^v)-\log F_W^{\leftarrow}(1-u).
\]
With \(W_{m,n}=1/F_W^{\leftarrow}(1-U_{m,n})\) and \(Z_{m,n}=e^{H_{m,n}}\),
the height recursion becomes 
\[
    Z_{m,n}
    =
    W_{m,n}
    \bigl(Z_{m-1,n}+Z_{m,n-1}\bigr).
\]
The variables \((W_{m,n})_{m,n}\) (\(m,n\ge 1\)) are i.i.d. inverse-gamma of shape \(\alpha+\beta\) and scale \(c\), while \(Z_{m,0}/Z_{m-1,0}=e^{X_{m,0}}\) for \(m\ge 1\) and \(Z_{0,n}/Z_{0,n-1}=e^{Y_{0,n}}\) for \(n\ge 1\) are independent inverse-gamma of shapes \(\alpha\) and \(\beta\), respectively, with the same scale \(c\). Thus \(Z=(Z_{m,n})_{m,n\ge 0}\) is the partition function of the stationary log-gamma polymer, and \(H=(H_{m,n})_{m,n\ge 0}\) is its free energy; \cite{Sepp12}.
\end{example}

\begin{example}[Gaussian model]\label{ex:gaussian}
Let \(\mu=\mathcal N(\tau_1,\sigma_1^2)\) and
\(\nu=\mathcal N(\tau_2,\sigma_2^2)\), where
\(\tau_i\in\R\) and \(\sigma_i>0\). Set
\[
 p=\frac{\sigma_1^2}{\sigma_1^2+\sigma_2^2},
 \qquad
 \tau=(1-p)\tau_1+p\,\tau_2,
 \qquad
 s=\frac{\sigma_1\sigma_2}{\sqrt{\sigma_1^2+\sigma_2^2}}.
\]
For independent \(X\sim\mu\) and \(Y\sim\nu\), Gaussian conditioning gives
\[
 \Law(X\mid X-Y=v)=\mathcal N(p\,v+\tau,s^2),
 \qquad v\in\R.
\]
Consequently, writing \(\Phi\) for the standard normal cumulative
distribution function, we obtain
\[
 \theta_u(v)=p\,v+\tau+s\,\Phi^{\leftarrow}(u).
\]
Thus, with \(W_{m,n}=\tau+s\,\Phi^{\leftarrow}(U_{m,n})\sim \mathcal N(\tau,s^2)\), the height
recursion becomes
\[
 H_{m,n}
 =(1-p)H_{m-1,n}+p\,H_{m,n-1}+W_{m,n}.
\]
The resulting height field is jointly Gaussian.

\end{example}

\subsection{Down-right property and stationarity}
\label{subsec:stationarity}

We first establish the independence of edge increments along down-right paths and then deduce stationarity by applying the same local recursion to a translated rectangle.

A down-right path is a nearest-neighbor lattice path in
\(\Z_{\geq0}^2\) with steps \((1,0)\) and \((0,-1)\).
The edge variables on such a path are always taken in their
positive coordinate orientations: a horizontal edge carries
its variable \(X_{m,n}\), and a vertical edge carries its variable \(Y_{m,n}\). 

\begin{proposition}[Down-right property]
\label{prop:down-right}
 Along every deterministic down-right path,
the edge variables are mutually independent, with law \(\mu\)
on horizontal edges and law \(\nu\) on vertical edges.
In particular, for \(m,n\geq1\),
\begin{align}\label{eq:local-stationarity}
  (X_{m,n},Y_{m,n})
  \stackrel{d}{=}
  (X_{m,n-1},Y_{m-1,n})
  \sim\mu\otimes\nu.
\end{align}
\end{proposition}

\begin{proof}
Fix \(M,N\geq1\). Start with the down-right path from \((0,N)\)
through \((0,0)\) to \((M,0)\). By Definition~\ref{def:field}, the edge variables \((X_{i,0})_{1\leq i\leq M}\) and \((Y_{0,j})_{1\leq j\leq N}\) are mutually independent with laws \(\mu\) and \(\nu\), respectively, and are independent of \((U_{i,j})_{1\leq i\leq M,\,1\leq j\leq N}\).

Move the path across one cell at a time. We argue by induction
on the number of corner replacements. The induction hypothesis is that the edge variables along the current path are mutually independent with law \(\mu\) on horizontal edges and \(\nu\) on vertical edges, and are independent of \((U_{i,j})\) for all cells \((i,j)\in\{1,\ldots,M\}\times\{1,\ldots,N\}\) lying above and to the right of the path.

Recalling Figure \ref{fig:local-update},  consider the corner replacement changes
\[
  (m-1,n)\longrightarrow(m-1,n-1)\longrightarrow(m,n-1)
\]
into
\[
  (m-1,n)\longrightarrow(m,n)\longrightarrow(m,n-1).
\]
The incoming pair \((X_{m,n-1},Y_{m-1,n})\) has law
\(\mu\otimes\nu\) and is independent of \(U_{m,n}\).
Proposition~\ref{prop:resampling}~(i) therefore gives \((X_{m,n},Y_{m,n})=G(U_{m,n},V_{m,n})\sim\mu\otimes\nu\). Moreover, \((X_{m,n-1},Y_{m-1,n})\) and \(U_{m,n}\) are jointly independent of the remaining edge variables on the path and of \((U_{i,j})\) for all remaining cells above and to the right of the new path. Thus, the new path again satisfies the induction hypothesis.

Every down-right path from \((0,N)\) to \((M,0)\) can be obtained
by such corner replacements, and every finite down-right
path can be extended to one of this form. Independence for
infinite paths follows by considering finite subcollections
of their edge variables. Finally,
\eqref{eq:local-stationarity} follows by considering the two
down-right paths around a single cell.
\end{proof}
\begin{proposition}[Stationarity of increments]
\label{prop:stationarity}
For every \(k,\ell\geq0\),
\begin{align}\label{eq:height-stationarity}
  \bigl(H_{k+i,\ell+j}-H_{k,\ell}\bigr)_{i,j\geq0}
  \stackrel{d}{=}
  \bigl(H_{i,j}\bigr)_{i,j\geq0}.
\end{align}
Equivalently, the edge field is translation invariant:
\begin{align}\label{eq:edge-stationarity}
  \bigl(X_{m+k+1,n+\ell},Y_{m+k,n+\ell+1}\bigr)_{m,n\geq0}
  \stackrel{d}{=}
  \bigl(X_{m+1,n},Y_{m,n+1}\bigr)_{m,n\geq0}.
\end{align}
\end{proposition}
\begin{proof}
Fix \(k,\ell\geq0\) and \(M,N\geq1\). The south and west boundaries
of the rectangle \(\{k,\ldots,k+M\}\times\{\ell,\ldots,\ell+N\}\)
form a down-right path. By Proposition~\ref{prop:down-right},
the boundary increments
\[
  \{X_{k+i,\ell}:1\leq i\leq M\},
  \qquad
  \{Y_{k,\ell+j}:1\leq j\leq N\}
\]
are mutually independent, with respective laws \(\mu\) and \(\nu\).

By~\eqref{eq:paired-height-update}, these increments depend only on \(\{X_{i,0}:i\ge 1\}\), \(\{Y_{0,j}:j\ge 1\}\), and \(\{U_{i,j}:i\le k\text{ or }j\le\ell\}\). They are therefore independent of
\[
  \{U_{k+i,\ell+j}:1\leq i\leq M,\ 1\leq j\leq N\}.
\]
Thus the translated boundary increments and interior uniforms
have the same joint law as the inputs in
\(\{0,\ldots,M\}\times\{0,\ldots,N\}\). 
Since the recursion \((X_{i,j},Y_{i,j})=G(U_{i,j},X_{i,j-1}-Y_{i-1,j})\) in~\eqref{eq:paired-height-update} acts identically for \((i,j)\) in \(\{1,\ldots,M\}\times\{1,\ldots,N\}\) and in \(\{k+1,\ldots,k+M\}\times\{\ell+1,\ldots,\ell+N\}\), the shifted and unshifted edge fields \((X_{k+i,\ell+j},Y_{k+i,\ell+j})\) and \((X_{i,j},Y_{i,j})\) on the edges of \(\{0,\ldots,M\}\times\{0,\ldots,N\}\) have the same joint law.
Since \(M,N\) are arbitrary, this gives
\eqref{eq:edge-stationarity}.

Finally, \(H_{k+i,\ell+j}-H_{k,\ell}\) is the sum of the edge increments \(X_{m,n}\) and \(Y_{m,n}\) along any up-right path from \((k,\ell)\) to \((k+i,\ell+j)\). Applying this deterministic summation to \eqref{eq:edge-stationarity} gives \eqref{eq:height-stationarity}.
\end{proof}

The corner-replacement argument in the proof of Proposition~\ref{prop:down-right} (pushing a down-right path across one cell, as in Figure~\ref{fig:local-update} while preserving the product law \(\mu\otimes\nu\)) is the mechanism
underlying several Burke-type results. For exponential and geometric last-passage percolation, see
\cite[Lemma~4.2]{BCS06} and \cite[Theorem~2.4]{SeppCGM09}, respectively; for the log-gamma
polymer, see \cite[Theorem~3.3]{Sepp12}.
An analogous local product-preservation criterion for the
down-right property appears in \cite[Lemma~2.2]{CN18},
with its application to the four beta-gamma polymer models in \cite[Proposition~2.3]{CN18}. In the stochastic formulation of \cite[Section~6]{CS20},
the translation-invariant edge field, together with its
independent product boundary laws, satisfies Burke's property.

\subsection{Exponential tilts and coupling}\label{subsec:exp-tilts}

As in the works \cite{Cator-Groeneboom-2006,BCS06,Seppalainen-Valko-2010,EJS23,LNS23,LS23}, one key tool in our analysis is to perturb the boundary laws \((\mu,\nu)\) while keeping \(\theta=\theta^{\mu,\nu}\) in~\eqref{eq:bulk_recursion} fixed. To make the dependence of the update map on the boundary laws explicit, write
\[
  \theta^{\alpha,\beta}_u(v)
  :=
  F_{X\mid X-Y=v}^{\leftarrow}(u),
  \qquad (X,Y)\sim\alpha\otimes\beta,
\]
for the map of Definition~\ref{def:theta} associated with a pair of probability measures \((\alpha,\beta)\).
Throughout this subsection, the bulk map is
\(\theta=\theta^{\mu,\nu}\). For a probability measure \(\eta\) on \(\R\), define
\begin{equation} \label{eq:tilts}
 M_\eta(s)=\int_{\R}e^{sx}\eta(\dd x),\qquad
 \mathcal{D}(\eta)=\{s\in\R:M_\eta(s)<\infty\},\qquad
 K_\eta=\log M_\eta.
\end{equation}
For \(s\in\mathcal{D}(\eta)\), the exponential tilt of \(\eta\) is
\begin{equation} \label{eq:exp_tilt}
 \eta^{(s)}(\dd x) =e^{sx-K_\eta(s)}\eta(\dd x).
\end{equation}

We realize all tilted fields on a common probability space. Let
\[
  (\xi_m^X)_{m\ge 1}, \qquad
  (\xi_n^Y)_{n\ge 1}, \qquad
  (U_{m,n})_{m,n\ge 1}
\]
be mutually independent \(\Unif(0,1)\) random variables. Writing \(F_{\eta}(x)=\eta\big((-\infty,x]\big)\), for \(s\in\mathcal{D}(\mu)\) and \(t\in\mathcal{D}(\nu)\), define
\begin{align} \label{eq:boundary-quantile-coupling}
  X^{(s)}_{m,0}
  =
  F_{\mu^{(s)}}^{\leftarrow}(\xi_m^X),
  \qquad
  Y^{(t)}_{0,n}
  =
  F_{\nu^{(t)}}^{\leftarrow}(\xi_n^Y),
  \qquad m,n\ge 1,
\end{align}
so that \((X^{(s)}_{m,0})_{m\ge 1}\), \((Y^{(t)}_{0,n})_{n\ge 1}\), and \((U_{m,n})_{m,n\ge 1}\) are mutually independent with marginal laws \(\mu^{(s)}\), \(\nu^{(t)}\), and \(\Unif(0,1)\), respectively.

Using \(\theta=\theta^{\mu,\nu}\), define the tilted height field \(H^{(s,t)}=(H^{(s,t)}_{m,n})_{m,n\ge 0}\) by setting \(H^{(s,t)}_{0,0}=0\),
\[
  H^{(s,t)}_{m,0}-H^{(s,t)}_{m-1,0}=X^{(s)}_{m,0},
  \qquad
  H^{(s,t)}_{0,n}-H^{(s,t)}_{0,n-1}=Y^{(t)}_{0,n}
  \qquad (m,n\ge 1),
\]
and, for \(m,n\ge 1\),
\[
  H^{(s,t)}_{m,n}
  =
  H^{(s,t)}_{m-1,n}
  +
  \theta_{U_{m,n}}\!\bigl(H^{(s,t)}_{m,n-1}-H^{(s,t)}_{m-1,n}\bigr).
\]
For \(m,n\ge 1\), we set
\[
  V^{(s,t)}_{m,n} = H^{(s,t)}_{m,n-1}-H^{(s,t)}_{m-1,n},
  \qquad
  X^{(s,t)}_{m,n} = H^{(s,t)}_{m,n}-H^{(s,t)}_{m-1,n},
  \qquad
  Y^{(s,t)}_{m,n} = H^{(s,t)}_{m,n}-H^{(s,t)}_{m,n-1}.
\]
In particular, \(H^{(0,0)}\) has the law of the original model in Definition~\ref{def:field}, and we identify \(H=H^{(0,0)}\). Exponential tilting preserves the supports \(I_\mu\) and \(I_\nu\),
so \eqref{eq:update-supports} ensures that all these fields are
well defined. All comparisons of tilted fields \(H^{(s,t)}\) use the coupling \eqref{eq:boundary-quantile-coupling}.

In the classical examples of lattice recursions, the models admit a family of stationary distributions. For example, in last-passage percolation with i.i.d. \(\operatorname{Exp}(1)\) bulk weights, the stationary measures are given by \(\operatorname{Exp}(a)\) weights on the bottom boundary, and \(\operatorname{Exp}(1-a)\) weights on the left boundary for any \(a \in (0,1)\). Varying \(a\) corresponds to applying exponential tilts~\eqref{eq:exp_tilt} with opposite parameters \(s\) and \(-s\) to the bottom and left boundary laws, and every pair in this family remains stationary for the same recursion. The following corollary is a generalized version of this phenomenon, assuming that the moment generating functions of the boundary laws are finite in a neighborhood of \(0\).

\begin{corollary}[Opposite tilts]
\label{cor:opposite-tilts}
Let \(s\in\mathcal{D}(\mu)\cap(-\mathcal{D}(\nu))\).
Then any conditional-quantile maps \(\theta^{\mu^{(s)},\nu^{(-s)}}\) and \(\theta^{\mu,\nu}\) associated with \((\mu^{(s)},\nu^{(-s)})\) and \((\mu,\nu)\) satisfy
\begin{align} \label{eq:theta-tilt-invariance}
 \theta^{\mu^{(s)},\nu^{(-s)}}_u(v)
 =
 \theta^{\mu,\nu}_u(v),
 \qquad
 \text{for \(\rho\)-almost every \(v\) and every \(u\in(0,1)\)}.
\end{align}
In particular, \(\theta^{\mu,\nu}\) is a version of the conditional-quantile map for \((\mu^{(s)},\nu^{(-s)})\). Consequently, \(H^{(s,-s)}\) has the down-right and stationary properties as in Propositions~\ref{prop:down-right} and~\ref{prop:stationarity}, with horizontal edge
law \(\mu^{(s)}\) and vertical edge law \(\nu^{(-s)}\).
\end{corollary}
\begin{proof}
Let \(\rho_s\) be the law of \(X-Y\) under
\((X,Y)\sim \mu^{(s)}\otimes\nu^{(-s)}\). Recalling the definition of \(K_\eta\) in \eqref{eq:tilts}, we have
\[
  \frac{\dd(\mu^{(s)}\otimes\nu^{(-s)})}
       {\dd(\mu\otimes\nu)}(x,y)
  =
  e^{s(x-y)-K_\mu(s)-K_\nu(-s)},
\]
and therefore
\[
  \rho_s(\dd v)
  =
  e^{sv-K_\mu(s)-K_\nu(-s)}\rho(\dd v).
\]
Thus \(\rho_s\) and \(\rho\) have the same null sets.

Let $\sigma_v$, $v\in\mathcal S$, be the conditional kernel in~\eqref{eq:sigma-v} associated with \((\mu,\nu)\). \color{black} For every Borel set
\(C\subseteq\R^2\), 
\begin{align*}
  (\mu^{(s)}\otimes\nu^{(-s)})(C)
  &= \int_C e^{s(x-y) - K_\mu(s) - K_\nu(-s)}(\mu \otimes \nu)(\dd x,\dd y) \\
  &= \int_{\mathcal S} \sigma_v(C) e^{sv - K_\mu(s) - K_\nu(-s)}\rho(\dd v) = 
  \int_{\mathcal S}\sigma_v(C)\rho_s(\dd v).
\end{align*}
Together with~\eqref{eq:sigma-v}, this shows that \(\sigma_v\)
is a conditional kernel for both product measures.
By uniqueness and the equivalence of \(\rho_s\) and \(\rho\),
any such kernels agree as probability measures for
\(\rho\)-almost every \(v\).
Taking lower quantiles of their first marginals gives
\eqref{eq:theta-tilt-invariance} for every \(u\in(0,1)\).

Consequently, \(\theta=\theta^{\mu,\nu}\) is a version of the conditional-quantile map for the tilted boundary pair \((\mu^{(s)},\nu^{(-s)})\). Since \(H^{(s,-s)}\) is constructed from boundary increments of laws \(\mu^{(s)}\) and \(\nu^{(-s)}\) using the bulk map \(\theta=\theta^{\mu,\nu}\), it has the down-right and stationary properties as in Propositions~\ref{prop:down-right} and~\ref{prop:stationarity}.
\end{proof}

\subsection{Elementary symmetries}
\label{subsec:symmetries}

\begin{proposition}[Interchange and reflection]
\label{prop:symmetries}
For any probability measures \(\alpha,\beta\) on \(\R\), let \(H^{\alpha,\beta}\) denote the height field constructed as in Definition~\ref{def:field} using the update map \(\theta^{\alpha,\beta}\) and mutually independent inputs consisting of i.i.d.\ \(\alpha\)-distributed bottom increments \((X^{\alpha,\beta}_{m,0})_{m\ge 1}\), i.i.d.\ \(\beta\)-distributed left increments \((Y^{\alpha,\beta}_{0,n})_{n\ge 1}\), and i.i.d.\ \(\Unif(0,1)\) variables \((U^{\alpha,\beta}_{m,n})_{m,n\ge 1}\). Then,
\begin{enumerate}[label=(\roman*), font=\normalfont]
\item
Interchanging the horizontal and vertical boundary laws \(\mu\) and \(\nu\) gives
\begin{equation}\label{eq:theta-interchange}
 \theta^{\nu,\mu}_u(-v)=\theta^{\mu,\nu}_u(v)-v
 \qquad\text{for \(\rho\)-almost every \(v\) and every \(u\in(0,1)\)}.
\end{equation}
Construct \(H^{\nu,\mu}\) on the same probability space as \(H^{\mu,\nu}\) by taking its boundary increments and bulk uniforms to be
\[
 X^{\nu,\mu}_{m,0}=Y^{\mu,\nu}_{0,m},\qquad
 Y^{\nu,\mu}_{0,n}=X^{\mu,\nu}_{n,0},\qquad
 U^{\nu,\mu}_{m,n}=U^{\mu,\nu}_{n,m}
 \qquad m,n\ge 1,
\]
which are mutually independent with laws \(\nu\), \(\mu\), and \(\Unif(0,1)\), respectively. Then
\[
 H^{\nu,\mu}_{m,n}=H^{\mu,\nu}_{n,m}
 \qquad\text{almost surely for all }m,n\in\Z_{\geq 0}.
\]
\item
Let \(\widehat\mu(B)=\mu(-B)\) and
\(\widehat\nu(B)=\nu(-B)\) for Borel sets \(B\subseteq\R\). If
\((U,V)\sim\Unif(0,1)\otimes\rho\), then
\begin{align}\label{eq:theta-reflection}
 \theta^{\widehat\mu,\widehat\nu}_{1-U}(-V)
 =-\theta^{\mu,\nu}_U(V)
 \qquad\text{almost surely}.
\end{align}
Construct \(H^{\widehat\mu,\widehat\nu}\) on the same probability space as \(H^{\mu,\nu}\) by taking its boundary increments and bulk uniforms to be
\[
 X^{\widehat\mu,\widehat\nu}_{m,0}=-X^{\mu,\nu}_{m,0},\qquad
 Y^{\widehat\mu,\widehat\nu}_{0,n}=-Y^{\mu,\nu}_{0,n},\qquad
 U^{\widehat\mu,\widehat\nu}_{m,n}=1-U^{\mu,\nu}_{m,n}
 \qquad m,n\ge 1,
\]
which are mutually independent with laws \(\widehat\mu\), \(\widehat\nu\), and \(\Unif(0,1)\), respectively. Then\color{black}
\[
 H^{\widehat\mu,\widehat\nu}_{m,n}=-H^{\mu,\nu}_{m,n}
 \qquad\text{almost surely for all }m,n\in\Z_{\geq 0}.
\]
\end{enumerate}
\end{proposition}
\begin{proof}

(i) Let \((X,Y)\sim\mu\otimes\nu\). For \(\rho\)-almost every \(v\),
\[
  \Law(Y\mid Y-X=-v) = \Law(X-v\mid X-Y=v).
\]
Applying~\eqref{eq:def-quantile} gives~\eqref{eq:theta-interchange} (since \(F_{Z-v}^{\leftarrow}(u)=F_Z^{\leftarrow}(u)-v\)). 
For the coupled fields, the identity holds on the axes by the
boundary coupling. It follows for \(m,n\ge1\) by induction on
\(m+n\), using~\eqref{eq:bulk_recursion} and
\eqref{eq:theta-interchange}. The latter applies almost surely
because
\(H^{\mu,\nu}_{n,m-1}-H^{\mu,\nu}_{n-1,m}\sim\rho\)
by Proposition~\ref{prop:down-right}.

(ii) Let \((X,Y)\sim\mu\otimes\nu\) and \(V=X-Y\). For \(\rho\)-almost every \(v\), \(F_{-X\mid -V=-v}(x)=1-F_{X\mid V=v}((-x)^-)\), so \(F^{\leftarrow}_{-X\mid -V=-v}(1-u)=-F^{\leftarrow}_{X\mid V=v}(u)\) at all continuity points \(u\in(0,1)\) of \(F^{\leftarrow}_{X\mid V=v}\) (all but countably many \(u\)). Conditioning on \(V\) with \(U\sim\Unif(0,1)\) independent of \(V\) gives~\eqref{eq:theta-reflection}. The identity \(H^{\widehat\mu,\widehat\nu}_{m,n}=-H^{\mu,\nu}_{m,n}\) then holds on the axes by the choice of the boundary increments and follows for \(m,n\ge 1\) by induction on \(m+n\) via~\eqref{eq:bulk_recursion} and~\eqref{eq:theta-reflection}, since \((U^{\mu,\nu}_{m,n},\, H^{\mu,\nu}_{m,n-1}-H^{\mu,\nu}_{m-1,n})\sim\Unif(0,1)\otimes\rho\) by construction and Proposition~\ref{prop:down-right}.
\end{proof}

\subsection{Boundary decoupling:  degenerate case}
\label{subsec:degenerate-model}

We characterize when the conditional resampling is trivial:
each bulk update returns its incoming pair almost surely.
In this case, the height is the sum of the two boundary heights.

\begin{proposition}[Boundary decoupling]
\label{prop:decoupling-characterization}
Let \(V=X-Y\), where \((X,Y)\sim\mu\otimes\nu\). The following are equivalent:
\begin{enumerate}[label=(\roman*), font=\normalfont]
 \item Almost surely,
 \[
  H_{m,n}=H_{m,0}+H_{0,n}
  \qquad\text{for all }m,n\in\Z_{\geq0}.
 \]

 \item There exists a Borel function \(g\colon \mathcal S\to\R\) such that
 \[
  X=g(V)\qquad\text{almost surely}.
 \]

 \item \(\Law(X\mid V=v)\) is a point
 mass for \(\rho\)-almost every \(v\).
\end{enumerate}
\end{proposition}
\begin{proof}
(ii) \(\Longleftrightarrow\) (iii).
If \(X=g(V)\) almost surely, then
\[
  \Law(X\mid V=v)=\delta_{g(v)}
\]
for \(\rho\)-almost every \(v\).
Conversely, if the conditional law is a point mass almost
everywhere, the Borel function
\[
  g(v)=\theta_{1/2}(v)
\]
selects that point and satisfies \(X=g(V)\) almost surely.

(ii) \(\Longrightarrow\) (i). Under (ii), for \(\rho\)-almost every \(v\), 
\[
 F_{X\mid V=v}(x)=\one_{\{x\geq g(v)\}},
\]
and therefore, for every \(u\in(0,1)\),
\[
 \theta_u(v)
 =
 \inf\{x:F_{X\mid V=v}(x)\geq u\}
 =
 \inf[g(v),\infty)
 =
 g(v).
\]
Since \((X_{m,0},Y_{0,n})\sim\mu\otimes\nu\), condition (ii) implies
\begin{equation} \label{eq:theta=X}
  \theta_u(X_{m,0}-Y_{0,n})=g(X_{m,0}-Y_{0,n})=X_{m,0}
  \qquad\text{for every }u\in(0,1)
\end{equation}
almost surely. 
There are countably many pairs \((m,n)\), so
\eqref{eq:theta=X} holds simultaneously for all \(m,n\geq1\)
on a probability-one event.

On this event, define
\begin{equation} \label{eq:tilde_def}
  \widetilde H_{m,n}=H_{m,0}+H_{0,n}.
\end{equation}
Its incoming difference at \((m,n)\) is
\[
  \widetilde H_{m,n-1}-\widetilde H_{m-1,n}=X_{m,0}-Y_{0,n},
\]
and therefore, using \eqref{eq:theta=X} followed by the definition of \(\wt H\) in \eqref{eq:tilde_def}, 
\[
  \widetilde H_{m-1,n}
  +\theta_{U_{m,n}}
     \bigl(\widetilde H_{m,n-1}-\widetilde H_{m-1,n}\bigr)
  = \wt H_{m-1,n} + X_{m,0} =
  \widetilde H_{m,n}.
\]
Thus \(\widetilde H\) satisfies~\eqref{eq:bulk_recursion} and agrees with \(H\) on the axes, so induction on \(m+n\) gives \(H_{m,n}=\widetilde H_{m,n}\) for all \(m,n\ge 0\).

(i) \(\Longrightarrow\) (iii). Recall that \(V_{1,1}=X_{1,0}-Y_{0,1}\).
Applying (i) and \eqref{eq:bulk_recursion} at \((1,1)\) gives
\[
X_{1,0}+Y_{0,1}=H_{1,1}=Y_{0,1}+\theta_{U_{1,1}}(V_{1,1}),
\]
and hence \(X_{1,0}=\theta_{U_{1,1}}(V_{1,1})\) almost surely.

For \(\rho\)-almost every \(v\), conditionally on \(V_{1,1}=v\),
the variable \(X_{1,0}\) has law \(\Law(X\mid V=v)\).
Since \(U_{1,1}\) is independent of \((X_{1,0},Y_{0,1})\),
it remains uniform and independent of \(X_{1,0}\) under this
conditioning. Consequently, by Definition~\ref{def:theta}, \(\theta_{U_{1,1}}(v)\) is an
independent sample from \(\Law(X\mid V=v)\). 

The almost-sure identity \(X_{1,0}=\theta_{U_{1,1}}(V_{1,1})\) therefore implies that,
conditionally on \(V_{1,1}\), the variable \(X_{1,0}\) is
independent of itself. Its conditional law must thus be
a point mass for \(\rho\)-almost every \(v\), proving (iii).
\end{proof}

\begin{remark}
If both boundary laws are purely atomic, let
\[
 A=\{x:\mu(\{x\})>0\},
 \qquad
 B=\{y:\nu(\{y\})>0\}.
\]
The conditions of Proposition~\ref{prop:decoupling-characterization}
are then equivalent to injectivity of the map
\[
 A\times B\ni(x,y)\longmapsto x-y,
\]
or, equivalently,
\[
  (A-A)\cap(B-B)=\{0\}.
\]
Indeed, every pair in \(A\times B\) has positive product mass,
so the difference must determine both coordinates uniquely.

If both boundary laws are absolutely continuous with respect to
Lebesgue measure, decoupling is impossible. Indeed, \((V,X)\) then
has a density on \(\R^2\), whereas (ii) would confine it to the
graph of \(g\), which has two-dimensional Lebesgue measure zero.

Concrete examples where decoupling occurs include a degenerate boundary, discrete laws on  lattices  whose spacings have an irrational ratio (such as \(\mu\) supported on \(\Z\) and \(\nu\) on \(\sqrt{2}\,\Z\)), and \(\mu=\Unif(0,1)\) paired with \(\nu\) supported on \(\Z\) (where \(g(v)=v-\lfloor v\rfloor\) ). In all such cases, \(\theta_u(v)=g(v)\) for
\(\rho\)-almost every \(v\) and every \(u\in(0,1)\) and \(H_{m,n}=H_{m,0}+H_{0,n}\) with fluctuations governed by the classical central limit theorem whenever \(\mu\) and \(\nu\) have finite variances.
\qedex \end{remark}

\section{Exact identities}
\label{sec:identities}

In this section, we first derive mean and covariance identities from the down-right property (Proposition~\ref{prop:down-right}), and then use a finite-volume change of measure to obtain an exponential-moment identity and formulas relating derivatives with respect to boundary tilts to covariances.

\subsection{Mean and covariance identities}
\label{subsec:stationary-moments}

For a probability measure \(\eta\) on \(\R\) with the relevant moments, write
\[
 \kappa_1(\eta)=\int_{\R}x\,\eta(\dd x),\qquad
 \kappa_2(\eta)=\int_{\R}
       \bigl(x-\kappa_1(\eta)\bigr)^2\eta(\dd x).
\]
When \(\mu\) and \(\nu\) have finite second moments, we abbreviate
\begin{align}\label{eq:Delta_0}
  \Delta_0(m,n)
  =
  m\,\kappa_2(\mu)-n\,\kappa_2(\nu).
\end{align}

\begin{proposition}[Mean and covariance identities]
\label{prop:moments}
If \(\mu\) and \(\nu\) have finite first absolute moments, then
\begin{align}
 \E[H_{m,n}]=m\,\kappa_1(\mu)+n\,\kappa_1(\nu),
 \qquad m,n\in\Z_{\geq 0}.
\label{eq:mean}
\end{align}
If both laws have finite second moments, then
\begin{align}\label{eq:covariance-identities}
\begin{split}
 \Var(H_{m,n}) =&\Cov(H_{m,n},H_{m,0})+\Cov(H_{m,n},H_{0,n}),\quad\text{and}\\
\Delta_0(m,n)= &   \Cov(H_{m,n},H_{m,0})-\Cov(H_{m,n},H_{0,n}).
\end{split}
\end{align}
\end{proposition}
\begin{proof}
Fix \(m,n\geq0\).
The variables \(H_{m,0}\) and \(H_{0,n}\) are independent sums of \(m\)
horizontal and \(n\) vertical boundary increments, respectively.
The north and east sides of the rectangle \(\{0,\ldots,m\}\times\{0,\ldots,n\}\) together form
a down-right path, whose horizontal and vertical sums are
\[
  H_{m,n}-H_{0,n}=\sum_{i=1}^{m}X_{i,n},
  \qquad\text{and}\qquad
  H_{m,n}-H_{m,0}=\sum_{j=1}^{n}Y_{m,j}.
\]
Hence Proposition~\ref{prop:down-right} gives the joint identity
\begin{align}\label{eq:rectangle-boundary-law}
  (H_{m,n}-H_{0,n},H_{m,n}-H_{m,0})\stackrel{d}{=}(H_{m,0},H_{0,n}).
\end{align}

If \(\mu\) and \(\nu\) have finite first absolute moments, then
\(H_{m,n}=H_{0,n}+(H_{m,n}-H_{0,n})\) is integrable, and
\[
  \E[H_{m,n}]
  =
  \E[H_{0,n}]+\E[H_{m,0}]
  =
  m\,\kappa_1(\mu)+n\,\kappa_1(\nu).
\]

Now assume finite second moments of $\mu$ and $\nu$. Then~\eqref{eq:rectangle-boundary-law} implies that
\(H_{m,n}\in L^2\) and gives 
\[
  \Var(H_{m,n}-H_{m,0})=\Var(H_{0,n})=n\,\kappa_2(\nu),
  \qquad
  \Var( H_{m,n}-H_{0,n})=\Var(H_{m,0})=m\,\kappa_2(\mu).
\]
Expanding these two variances and using \eqref{eq:Delta_0} yields
\begin{align*}
  2\Cov(H_{m,n},H_{m,0})&=\Var(H_{m,n})+\Delta_0(m,n),\\
  2\Cov(H_{m,n},H_{0,n})&=\Var(H_{m,n})-\Delta_0(m,n).
\end{align*}
Adding and subtracting proves
\eqref{eq:covariance-identities}.
\end{proof}

\subsection{The Rains-EJS identity}
\label{subsec:tilts}

For last-passage models, an exponential-moment identity of
this form appears in \cite[Corollary~3.4]{Rains00}.
Emrah, Janjigian, and Sepp\"al\"ainen
\cite[Proposition~2.1]{EJS} gave a short probabilistic proof
for exponential LPP, and Landon and
Sosoe \cite[Theorem~2.1]{LS23} adapted the argument to
stationary directed polymers. Following \cite{LS23}, we
call it the Rains-EJS identity.

\begin{proposition}[Rains-EJS identity]
\label{prop:rains-ejs}
Suppose that \(a,-b\in\mathcal{D}(\mu)\cap(-\mathcal{D}(\nu))\).
For all \(m,n\in\Z_{\geq0}\),
\begin{align}
 \E\!\left[e^{-(a+b)H^{(a,b)}_{m,n}}\right]
 =
 \exp\!\left\{
 m\bigl[K_\mu(-b)-K_\mu(a)\bigr]
 +
 n\bigl[K_\nu(-a)-K_\nu(b)\bigr]
 \right\}.
\label{eq:rains-ejs}
\end{align}
\end{proposition}
\begin{proof}
Fix \(m,n\geq0\) and set \(\lambda=a+b\). 
Since \(H^{(a,b)}_{m,n}\) and \(H_{m,n}\) are obtained by applying the same deterministic function to their respective
boundary increments and the independent uniforms
\((U_{i,j})_{1\le i\le m,\,1\le j\le n}\), changing the boundary measure from \((\mu^{(a)})^{\otimes m}\otimes(\nu^{(b)})^{\otimes n}\) to \(\mu^{\otimes m}\otimes\nu^{\otimes n}\) via~\eqref{eq:exp_tilt} gives
\[
  \E\!\left[e^{-\lambda H^{(a,b)}_{m,n}}\right]
  =
  \E\!\left[e^{-\lambda H_{m,n}}L_{a,b}\right],
\]
where 
\[
  L_{a,b}
  =
  \exp\{aH_{m,0}+bH_{0,n}-mK_\mu(a)-nK_\nu(b)\}.
\]
Consequently,
\begin{align*}
\E\!\left[e^{-\lambda H_{m,n}}L_{a,b}\right]&=
  e^{-mK_\mu(a)-nK_\nu(b)}
  \E\!\left[e^{-b(H_{m,n}-H_{0,n})-a(H_{m,n}-H_{m,0})}\right]\\
  &=
  e^{-mK_\mu(a)-nK_\nu(b)}
  \E\!\left[e^{-bH_{m,0}-aH_{0,n}}\right]=
  e^{\,m[K_\mu(-b)-K_\mu(a)]
       +n[K_\nu(-a)-K_\nu(b)]}.
\end{align*}
The second equality follows from
\eqref{eq:rectangle-boundary-law}, and the last uses the
independence of the boundary increments.
\end{proof}

\subsection{Variance identity}
In this subsection, we differentiate \(\E[H^{(s,0)}_{m,n}]\) and \(\E[H^{(0,s)}_{m,n}]\) at \(s=0\) to express these derivatives as the covariances of \(H_{m,n}\) with \(H_{m,0}\) and \(H_{0,n}\). Combined with Proposition~\ref{prop:moments}, this yields two formulas for \(\Var(H_{m,n})\). Versions of these identities have appeared for specific models in \cite{Cator-Groeneboom-2006,BCS06,Seppalainen-Valko-2010,Sepp12}.

\begin{proposition}
\label{prop:boundary-response}
Assume that
\(0\in\operatorname{int}\bigl(\mathcal{D}(\mu)\cap\mathcal{D}(\nu)\bigr)\).
For every \(m,n\in\Z_{\ge0}\),

\begin{align*}
 \left.\frac{\dd}{\dd s}
      \E[H^{(s,0)}_{m,n}]\right|_{s=0}
 =\Cov(H_{m,n},H_{m,0}),\quad\text{and}\quad 
 \left.\frac{\dd}{\dd s}
      \E[H^{(0,s)}_{m,n}]\right|_{s=0}
 =\Cov(H_{m,n},H_{0,n}).
\end{align*}
Consequently,
\begin{align} \label{eq:variance-response}
 \Var(H_{m,n})
 =\Delta_0(m,n)
   +2\left.\frac{\dd}{\dd s}
          \E[H^{(0,s)}_{m,n}]\right|_{s=0} =-\Delta_0(m,n)
   +2\left.\frac{\dd}{\dd s}
          \E[H^{(s,0)}_{m,n}]\right|_{s=0}.
\end{align}
\end{proposition}
\begin{proof}
Fix \(m,n\geq0\).
By~\eqref{eq:exp_tilt} and the construction of \(H^{(s,t)}\) in Subsection~\ref{subsec:exp-tilts}, we have, for \(s,t\) near zero,
\begin{equation} \label{eq:change_measure}
 \E[H^{(s,t)}_{m,n}]
 =
 \E\!\left[
 H_{m,n}\exp\{sH_{m,0}+tH_{0,n}-mK_\mu(s)-nK_\nu(t)\}
 \right].
\end{equation}

We first justify differentiation under the expectation.
By~\eqref{eq:rectangle-boundary-law} and \(0\in\operatorname{int}(\mathcal{D}(\mu)\cap\mathcal{D}(\nu))\), we have \(H_{m,n}\in L^2\), while \(H_{m,0}\) and \(H_{0,n}\) have exponential moments in a
neighborhood of zero. Hence, by Cauchy-Schwarz, for sufficiently small
\(\delta>0\),
\[
 \E\!\left[
 |H_{m,n}|(1+|H_{m,0}|+|H_{0,n}|)e^{\delta(|H_{m,0}|+|H_{0,n}|)}
 \right]<\infty.
\]
Since \(m\,K_\mu'(0)=\E[H_{m,0}]\) and \(n\,K_\nu'(0)=\E[H_{0,n}]\),
differentiating the change-of-measure formula \eqref{eq:change_measure} yields
\begin{align*}
 \left.\frac{\dd}{\dd s}
       \E[H^{(s,0)}_{m,n}]\right|_{s=0}
 &=\E[H_{m,n}(H_{m,0}-\E[H_{m,0}])]
 =\Cov(H_{m,n},H_{m,0}),\\
 \left.\frac{\dd}{\dd s}
       \E[H^{(0,s)}_{m,n}]\right|_{s=0}
 &=\E[H_{m,n}(H_{0,n}-\E[H_{0,n}])]
 =\Cov(H_{m,n},H_{0,n}).
\end{align*}
Substituting these two covariance identities into Proposition~\ref{prop:moments} gives \eqref{eq:variance-response}.
\end{proof}

\section{Monotonicity and quenched path measures}\label{sec:monotonicity}

In this section, we introduce the monotonicity assumption~\assref{M} on the update map \(\theta_u\). Under~\assref{M}, we first compare two height fields built from the same recursion and the same uniforms \((U_{m,n})_{m,n}\) with ordered boundary increments. We then extend \(\theta_u\) linearly across gaps of \(\mathcal S\) and use its one-sided upper Dini derivatives, which take values in \([0,1]\), as transition probabilities to define the quenched backward path measures \(\Q_{m,n}\) used throughout the paper.

\begin{assumption}[Monotonicity of the update]{M}
\label{M}
For every \(u\in(0,1)\) and \(v_1,v_2\in \mathcal S\) with \(v_1<v_2\),
\begin{align*}
 0\leq\theta_u(v_2)-\theta_u(v_1)\leq v_2-v_1.
\end{align*}
Equivalently, on \(\mathcal{S}\), the map \(v\mapsto G_1(u,v)=\theta_u(v)\) is
nondecreasing and \(v\mapsto G_2(u,v)=\theta_u(v)-v\) is nonincreasing.
\end{assumption}

In particular, Assumption \assref{M} implies that each \(\theta_u\) is nondecreasing and
\(1\)-Lipschitz on \(\mathcal S\):
\[
  |\theta_u(w)-\theta_u(v)|\leq |w-v|,
  \qquad v,w\in\mathcal S.
\]
In particular, Remark~\ref{rem:closed-gap-support} gives
\(\mathcal S=\supp\rho\). We note that by Proposition \ref{prop:symmetries}, interchanging \(\mu\) and \(\nu\) preserves the condition \assref{M}.

\subsection{Comparison of fields and boundary tilts}
\label{subsec:monotone-comparison}

The following lemma compares increments of two coupled height fields.

\begin{lemma}\label{lem:monotone}
Assume \assref{M}. Let \(H\) and \(H'\) be two fields constructed via \eqref{eq:paired-height-update} with the same update map \(G\) and the same \((U_{m,n})_{m,n\ge 1}\).  Set \(X_{m,n}=H_{m,n}-H_{m-1,n}\), \(Y_{m,n}=H_{m,n}-H_{m,n-1}\), and similarly \(X'_{m,n},Y'_{m,n}\) for \(H'\). Assume that \(X_{m,0},X'_{m,0}\in I_\mu\) and
\(Y_{0,n},Y'_{0,n}\in I_\nu\) for all \(m,n\ge1\). If
\[
    X'_{m,0}\ge X_{m,0}\quad \text{and}\quad Y'_{0,n}\le Y_{0,n}
\]
for all \(m,n\geq 1\), then 
\begin{align*} 
 X_{m,n}
 \le X'_{m,n}
 \mbox{ for } m\ge1,\ n\ge0,\quad \text{and}\quad
 Y_{m,n}
 \ge Y'_{m,n}
 \mbox{ for } m\ge0,\ n\ge1.
\end{align*}
In particular, for every \(m,n\geq1\),
\[
  V_{m,n}=X_{m,n}-Y_{m,n}
  \leq X'_{m,n}-Y'_{m,n}=V'_{m,n}.
\]
\end{lemma}
\begin{proof}
The claim holds on the boundaries by assumption. We prove the remaining
inequalities by induction on \(m+n\). Suppose \(m,n\ge1\) and that \(X'_{m,n-1}\ge X_{m,n-1}\) and \(Y'_{m-1,n}\le Y_{m-1,n}\). Then,
\[
X'_{m,n-1}-Y'_{m-1,n}
\ge
X_{m,n-1}-Y_{m-1,n}.
\]
Since the two fields use the same \(U_{m,n}\), \assref{M} gives
\[
X'_{m,n}
=
G_1\!\left(U_{m,n},X'_{m,n-1}-Y'_{m-1,n}\right)
\ge
G_1\!\left(U_{m,n},X_{m,n-1}-Y_{m-1,n}\right)
=
X_{m,n},
\]
and
\[
Y'_{m,n}
=
G_2\!\left(U_{m,n},X'_{m,n-1}-Y'_{m-1,n}\right)
\le
G_2\!\left(U_{m,n},X_{m,n-1}-Y_{m-1,n}\right)
=
Y_{m,n}.
\]
\end{proof}
\begin{corollary}[Monotonicity in the boundary tilts]
\label{cor:tilt-monotonicity}
Assume \assref{M}. Fix two admissible tilt pairs \((a,b),(a',b')\in\mathcal{D}(\mu)\times\mathcal{D}(\nu)\) with \(a\le a'\) and \(b\ge b'\). Then, almost surely,
\begin{align*} 
 X^{(a,b)}_{m,n}
 \le X^{(a',b')}_{m,n}
 \mbox{ for } m\ge1,\ n\ge0,\quad \text{and}\quad
 Y^{(a,b)}_{m,n}
 \ge Y^{(a',b')}_{m,n}
 \mbox{ for } m\ge0,\ n\ge1.
\end{align*}
Consequently, almost surely, simultaneously for all \(m,n\ge1\),
\begin{align*} 
 V^{(a,b)}_{m,n}
 \le V^{(a',b')}_{m,n}.
\end{align*}
\end{corollary}

\begin{proof}
The stochastic order \(\leq_{\mathrm{st}}\) and the likelihood-ratio order \(\leq_{\mathrm{lr}}\) are introduced in Appendix~\ref{app:stochastic-orders}. 
For any probability measure \(\eta\) and
\(r,r'\in\mathcal{D}(\eta)\) with \(r\le r'\), the likelihood ratio
\[
 \frac{\dd\eta^{(r')}}{\dd\eta^{(r)}}(x)
 =
 \exp\bigl\{(r'-r)x-K_\eta(r')+K_\eta(r)\bigr\}
\]
is nondecreasing in \(x\). Hence
\(\eta^{(r)}\leq_{\mathrm{lr}}\eta^{(r')}\). 
By Lemma~\ref{lem:lr-implies-st}, we obtain 
\(\eta^{(r)}\leq_{\mathrm{st}}\eta^{(r')}\).
Recalling~\eqref{eq:def-quantile}, we therefore have
\[
  F_{\eta^{(r)}}^{\leftarrow}(u)
  \leq F_{\eta^{(r')}}^{\leftarrow}(u),
  \qquad u\in(0,1).
\]
Taking \(\eta\in\{\mu,\nu\}\), the common quantile coupling  \eqref{eq:boundary-quantile-coupling} thus gives
\[
 X^{(a)}_{m,0}\le X^{(a')}_{m,0},
 \qquad
 Y^{(b)}_{0,n}\ge Y^{(b')}_{0,n},
 \qquad m,n\ge1.
\]
Since \(H^{(a,b)}\) and \(H^{(a',b')}\) use the same \(\theta=\theta^{\mu,\nu}\) and \((U_{m,n})_{m,n}\), Lemma~\ref{lem:monotone} yields the assertion.
\end{proof}

\begin{corollary}[Variance lower bound under monotonicity]
\label{cor:variance-lower-bound}
Assume \assref{M}. If \(\mu\) and \(\nu\) have
finite second moments, then
\begin{equation} \label{eq:Covge0}
 \Cov(H_{m,n},H_{m,0})\geq0\quad\text{and}\quad
 \Cov(H_{m,n},H_{0,n})\geq0.
\end{equation}
Consequently,
\[
 \Var(H_{m,n})\geq
 \abs{\Delta_0(m,n)},
\]
where \(\Delta_0\) is defined in \eqref{eq:Delta_0}. 
\end{corollary}
\begin{proof}
Fix \(1\le k\le m\). Let \(\widetilde H\) be the field obtained by replacing
\(X_{k,0}\) with an independent copy \(\widetilde X_{k,0}\sim\mu\), keeping \((X_{i,0})_{i\neq k}\), \((Y_{0,j})_{j\ge 1}\), and \((U_{i,j})_{i,j\ge 1}\) unchanged. Since \(\widetilde H_{0,n}=H_{0,n}\) and
\(H_{m,n}=H_{0,n}+\sum_{i = 1}^mX_{i,n}\), Lemma~\ref{lem:monotone} implies that \(H_{m,n}\) is a nondecreasing function of \(X_{k,0}\) (with all other inputs fixed), and hence 
\((H_{m,n}-\widetilde H_{m,n})(X_{k,0}-\widetilde X_{k,0})\ge0\) almost surely.
The pairs \((H_{m,n},X_{k,0})\) and
\((\widetilde H_{m,n},\widetilde X_{k,0})\) have the same distribution.
Since \(\widetilde H_{m,n}\) is independent of \(X_{k,0}\) and \(H_{m,n}\) is independent of \(\wt X_{k,0}\), we obtain
\[
\Cov(H_{m,n},X_{k,0}) = \frac12 \E\bigl[(H_{m,n}-\widetilde H_{m,n})(X_{k,0}-\widetilde X_{k,0})\bigr] \ge 0.
\]
Summing over \(k\) gives \(\Cov(H_{m,n},H_{m,0})\ge0\). Repeating the same resampling argument with \(Y_{0,\ell}\) in place of \(X_{k,0}\) and \(H_{m,n}=H_{m,0}+\sum_{j=1}^n Y_{m,j}\) yields \(\Cov(H_{m,n},H_{0,n})\ge 0\). Lastly, Proposition~\ref{prop:moments} gives
\begin{align*}
 \Var(H_{m,n})
 &=\Cov(H_{m,n},H_{m,0})+\Cov(H_{m,n},H_{0,n})\\
 &\geq
 \bigl|\Cov(H_{m,n},H_{m,0})-\Cov(H_{m,n},H_{0,n})\bigr|
 =|\Delta_0(m,n)|. \qedhere
\end{align*}
\end{proof}

\subsection{Upper Dini derivatives}
\label{subsec:upper-slopes}

Throughout this subsection, and whenever \(D^+\theta_u\) or the quenched path measures \(\Q_{m,n}\) are used below, we assume \assref{M} and that \(\mathcal S\) contains at least two points (i.e., \(\mu\) and \(\nu\) are not both point masses). Set 
\[
R:=\sup\mathcal S\in(-\infty,\infty].
\]

Heuristically, if \(\theta_u\) is differentiable, then the right-hand side of~\eqref{eq:bulk_recursion} has partial derivatives \(\theta'_{U_{m,n}}(V_{m,n})\) with respect to \(H_{m,n-1}\) and \(1-\theta'_{U_{m,n}}(V_{m,n})\) with respect to \(H_{m-1,n}\), both belonging to \([0,1]\) by \assref{M}. To define a substitute for \(\theta'_u\) when \(\theta_u\) is not differentiable or \(\mathcal{S}\) is not an interval, we first extend functions on \(\mathcal{S}\) to its convex hull \(\operatorname{conv}\mathcal{S}\).

For \(f\colon\mathcal S\to\R\), let \(\bar f\) be its affine
interpolation to \(\operatorname{conv}\mathcal S\).
Thus \(\bar f=f\) on \(\mathcal S\), and on each bounded
component \((a,b)\) of \(\R\setminus\mathcal S\),
\[
  \bar f(w)
  =
  \frac{b-w}{b-a}f(a)
  +
  \frac{w-a}{b-a}f(b),
  \qquad a<w<b.
\]
The map \(f\mapsto\bar f\) is linear and preserves monotonicity. Consequently, if both
\(f\) and \(v\mapsto v-f(v)\) are nondecreasing, then the
same is true for \(\bar f\) and \(v\mapsto v-\bar f(v)\). In particular, this interpolation preserves the class of nondecreasing,
\(1\)-Lipschitz functions. Under \assref{M}, every \(\bar\theta_u\) is therefore nondecreasing and \(1\)-Lipschitz on \(\operatorname{conv}\mathcal S\).

\begin{definition}\label{def:upper-differential}
For a nondecreasing \(1\)-Lipschitz function \(f\colon\mathcal S\to\R\), its \textbf{upper Dini derivative} (taken from the right on \(\mathcal S\setminus\{R\}\) and from the left at \(R\) when \(R<\infty\)) is defined by
\begin{align*}
 D^+f(v)&:=\limsup_{w\downarrow v}\frac{\bar f(w)-\bar f(v)}{w-v},
 &&v\in\mathcal S,\ v<R,\\
 D^+f(R)&:=\limsup_{w\uparrow R}\frac{\bar f(R)-\bar f(w)}{R-w},
 &&\text{if }R<\infty.
\end{align*}
For the conditional-quantile update \(\theta_u\), we set
\begin{align}\label{eq:def-p}
 p_u(v):=D^+\theta_u(v),
 \qquad u\in(0,1),\ v\in\mathcal S.
\end{align}
\end{definition}

Whenever the corresponding one-sided derivative of \(\bar f\)
exists (the right derivative on \(\mathcal S\setminus\{R\}\)
or the left derivative at \(R\) when \(R<\infty\)), it equals \(D^+f\). 
In particular, if \(\mathcal{S}\) is an interval and \(\theta_u\) is differentiable at \(v\), then \(p_u(v)=\theta'_u(v)\).

\begin{lemma}[Basic properties]
\label{lem:slope-regularity}
Let \(f\colon\mathcal S\to\R\) be nondecreasing and \(1\)-Lipschitz. Then
\(D^+f\) takes values in \([0,1]\). Moreover, for \(v\in\mathcal S\) with \(v<R\),
the following hold.
\begin{enumerate} [label=(\roman*), font=\normalfont]
\item If \(v\) has an immediate successor
 \(v^+:=\inf\bigl(\mathcal S\cap(v,\infty)\bigr)>v\), then
 \[
  D^+f(v)=\frac{f(v^+)-f(v)}{v^+-v}.
 \]
\item Otherwise, if \(v\) is a limit point of
 \(\mathcal S\cap(v,\infty)\),
 \[
  D^+f(v)=\limsup_{\substack{w\downarrow v\\w\in\mathcal S}}
  \frac{f(w)-f(v)}{w-v}.
 \]
\end{enumerate}
The analogous statements hold at \(R\), with left limits and the
immediate predecessor \(\sup(\mathcal S\setminus\{R\})\).

\end{lemma}
The proof of Lemma \ref{lem:slope-regularity} is given in Appendix~\ref{app:upper-slopes}. The following lemma identifies the average over $u$ of the upper Dini derivatives of $\theta_u$. 

\begin{lemma}[Averaging identity]
\label{lem:slope-averaging}
Assume \assref{M}. Suppose that \(\mu\) and \(\nu\) have finite first absolute moments and that \(\rho\) has no singular-continuous part. Define
\begin{align}\label{eq:averaged-update}
 \Theta(v):=\int_0^1\theta_u(v)\,\dd u=\E[X\mid V=v],
 \qquad v\in\mathcal S.
\end{align}
Then \(\Theta\) is finite, nondecreasing and \(1\)-Lipschitz on
\(\mathcal S\), and, for \(U\sim\Unif(0,1)\),
\begin{align}\label{eq:slope-averaging}
 \E[p_U(v)]=D^+\Theta(v)
 \qquad\text{for \(\rho\)-almost every }v.
\end{align}
\end{lemma}

The proof of Lemma \ref{lem:slope-averaging} is given in Appendix~\ref{app:upper-slopes}. This will be used in
Subsection~\ref{subsec:affine-exits}, under the additional assumption~\assref{AR} that \(D^+\Theta\) is constant.

\subsection{Quenched paths and boundary exit points}
\label{subsec:quenched-paths}

In this subsection, we use the \([0,1]\)-valued upper Dini derivatives \(p_u\) to construct quenched measures as laws of backward Markov chains, and introduce their boundary exit points. This construction generalizes the quenched polymer measure of directed polymers on \(\Z^2\), which can be realized as the law of a backward Markov chain with step probabilities given by ratios of partition functions (see \cite[Section~3.2]{Sepp12}, \cite[Lemma~3.11]{Janjigian-Rassoul-2020} and Remark~\ref{rem:slope-examples} below). 

\begin{definition}[Quenched path measure]
\label{def:Q}\ 
\begin{itemize}
   \item[(i)] 

Given a \([0,1]\)-valued field \(q=(q_{i,j})_{i,j\geq1}\),
start at \((m,n)\) and move backwards from an interior
vertex \((i,j)\) to
\[
  (i,j-1)\quad\text{with probability }q_{i,j},
  \qquad
  (i-1,j)\quad\text{with probability }1-q_{i,j}.
\]
Upon reaching an axis, continue deterministically to
\((0,0)\). Reversing the resulting path defines a probability
measure \(\Q^q_{m,n}\) on the set \(\Pi_{m,n}\) of up-right
nearest-neighbor paths from \((0,0)\) to \((m,n)\). Equivalently,
\[
  \Q^q_{m,n}(\pi)=\prod_{e\in\pi}q_e,
  \qquad
  q_e=
  \begin{cases}
    1-q_{i,j},&e:(i-1,j)\longrightarrow(i,j),\ i,j\geq1,\\
    q_{i,j},&e:(i,j-1)\longrightarrow(i,j),\ i,j\geq1,\\
    1,&e\text{ lies on an axis}.
  \end{cases}
\]
At \((0,0)\), the empty path has probability one.

\item[(ii)]

For \((a,b)\in\mathcal{D}(\mu)\times\mathcal{D}(\nu)\), define 
\[
  p^{(a,b)}_{i,j}
  :=p_{U_{i,j}}\bigl(V^{(a,b)}_{i,j}\bigr),
  \qquad i,j\geq1,
\]
where \(p_u\) is defined in Eq. \eqref{eq:def-p} of Definition \ref{def:upper-differential}. We write \(p_{i,j}:=p^{(0,0)}_{i,j}\). With \(q=p^{(a,b)}\) in~(i), set
\begin{align}\label{eq:quenched-path-measure}
  \Q^{(a,b)}_{m,n}:=\Q^{p^{(a,b)}}_{m,n}
  \quad \text{and}\quad
  \Q_{m,n}:=\Q^{(0,0)}_{m,n}.
\end{align} 
The expectation \(\E_{\Q^{(a,b)}_{m,n}}\) averages over paths
with the environment (the boundary increments and bulk
uniforms) held fixed.
\end{itemize}
\end{definition}

\begin{remark}
\label{rem:slope-examples}
In Examples~\ref{ex:LPP}-\ref{ex:gaussian}, \(\mathcal S=\R\) and \(p_u(v)\)
does not depend on \(u\). It equals \(\one_{\{v\geq0\}}\) for exponential
last-passage percolation, \(e^v/(1+e^v)\) for the log-gamma polymer, and the
constant \(p\) for the Gaussian model. At \(v=V_{m,n}\), the first two are
\(\one_{\{H_{m,n-1}\geq H_{m-1,n}\}}\) and
\(Z_{m,n-1}/(Z_{m-1,n}+Z_{m,n-1})\), so \(\Q_{m,n}\) recovers the backward geodesic in exponential LPP, the quenched polymer measure in the log-gamma model, and a backward random walk with downward step probability \(p\) in the Gaussian model.
\qedex \end{remark}

For \(\pi\in\Pi_{m,n}\), set
\begin{align}\label{eq:path-boundary-exits}
  \tau_X(\pi):=\max\{i:(i,0)\in\pi\}
  \quad \text{and}\quad 
  \tau_Y(\pi):=\max\{j:(0,j)\in\pi\}.
\end{align}
The point \((\tau_X,\tau_Y)\) is the last vertex of \(\pi\) on the coordinate axes, or equivalently the first axis vertex reached backwards; we call it the \textbf{exit point} from the boundary. Note that at least one of \(\tau_X,\tau_Y\) is zero. Write
\(\pi^\circ:=\{(i,j)\in\pi:i,j\geq1\}\).

Let \(g:\partial \mathbb{Z}_{\ge 0}^2 \to \mathbb{R} \) be a function on the boundary. The function 
\[
  h_{m,n}:=\E_{\Q^q_{m,n}}[g_{\tau_X,\tau_Y}]
\]
satisfies the recursion
\[
  h_{i,j}=(1-q_{i,j})h_{i-1,j}+q_{i,j}h_{i,j-1}.
\]
Consequently, if \(f_{i,j}\ge (1-q_{i,j})f_{i-1,j}+q_{i,j}f_{i,j-1}\) for all \(i,j\ge 1\) and \(f\ge g\) on \(\partial\Z_{\ge 0}^2\), then \(f_{m,n}\ge h_{m,n}\) for all \(m,n\ge 0\) (Lemma~\ref{lem:Q-recursion}). Further properties of \(\Q^q_{m,n}\) for general transition fields \(q\), including monotonicity in \(q\) and exit-point translation and duality identities, are collected in Appendix~\ref{app:path-measures}.

\begin{proposition}[Stationarity of the transition field]
\label{prop:path-transition-stationarity}
Assume \assref{M}. 
For \(s\in\mathcal{D}(\mu)\cap(-\mathcal{D}(\nu))\) and \(k,\ell\geq0\),
\[
  \bigl(p^{(s,-s)}_{i+k,j+\ell}\bigr)_{i,j\geq1}
  \stackrel{d}{=}
  \bigl(p^{(s,-s)}_{i,j}\bigr)_{i,j\geq1}.
\]
Consequently, for \(m,n,k,\ell\in\Z_{\geq0}\) and \(t\geq0\),
\begin{align}\label{eq:Qtranslation}
\begin{split}
  \Q^{(s,-s)}_{m+k,n}(\tau_X\leq k+t)
    &\stackrel{d}{=}
      \Q^{(s,-s)}_{m,n}(\tau_X\leq t),\\
  \Q^{(s,-s)}_{m,n+\ell}(\tau_Y\leq\ell+t)
    &\stackrel{d}{=}
      \Q^{(s,-s)}_{m,n}(\tau_Y\leq t).
\end{split}
\end{align}
Moreover, for integers \(m,n,k,\ell\geq1\),
\begin{align}\label{eq:exit-duality_}
  \Q^{(s,-s)}_{m+k,n}(\tau_X\leq k)
  \stackrel{d}{=}
  \Q^{(s,-s)}_{m,n+\ell}(\tau_Y>\ell).
\end{align}
\end{proposition}
\begin{proof}
By Corollary~\ref{cor:opposite-tilts}, \(H^{(s,-s)}\) satisfies Proposition~\ref{prop:down-right} with edge laws \(\mu^{(s)}\) and \(\nu^{(-s)}\). As in the proof of Proposition~\ref{prop:stationarity}, for any \(k,\ell\geq 0\) and \(M,N\geq 1\), the increments \(\{X^{(s,-s)}_{k+i,\ell}:1\leq i\leq M\}\) and \(\{Y^{(s,-s)}_{k,\ell+j}:1\leq j\leq N\}\) are mutually independent with laws \(\mu^{(s)}\) and \(\nu^{(-s)}\) and independent of \(\{U_{k+i,\ell+j}:1\leq i\leq M,\,1\leq j\leq N\}\). Since the recursion~\eqref{eq:paired-height-update} is unchanged by translation, the joint field \((U_{i,j},V^{(s,-s)}_{i,j})_{i,j\geq 1}\) is translation invariant in distribution. Its measurable image \((p^{(s,-s)}_{i,j})_{i,j\ge 1}\) under
\((u,v)\mapsto p_u(v)\) has the same invariance.

Applying Lemma~\ref{lem:basicId} and then translation invariance
of \((p^{(s,-s)}_{i,j})_{i,j\ge 1}\) gives \eqref{eq:Qtranslation}.
Lemma~\ref{lem:exit_duality} gives the exit duality \eqref{eq:exit-duality_}.
\end{proof}

\subsection{Sufficient conditions for monotonicity and a counterexample}
\label{subsec:check-monotonicity}

In this subsection, we give sufficient conditions on \(\mu\) and \(\nu\) for \assref{M} to hold, a condition satisfied by all examples in Table~\ref{tab:examples-curvature}. We then construct an example where \assref{M} fails and \(\Var(H_{m,n})\) is of order \(m+n\), showing that the sublinear variance bounds shown in Sections~\ref{sec:EW}-\ref{sec:variance} can fail without \assref{M}.

\begin{proposition}[Sufficient condition for monotonicity]
\label{prop:conditional-monotonicity}
Assume that \(\mu\) and \(\nu\) are non-Dirac. Let
\((X,Y)\sim\mu\otimes\nu\), and set \(V=X-Y\). For a suitable version of the regular conditional distribution of \((X,Y)\) given \(V=v\) in~\eqref{eq:sigma-v}, the following assertions hold.
\begin{enumerate} [label=(\roman*), font=\normalfont]
\item Suppose that either
\begin{enumerate} [label=(\alph*), font=\normalfont]
\item \(\nu\) is absolutely continuous with a log-concave density; or
\item There exist \(a,b \in \R\) and \(h > 0\) so that \(\nu\) is supported on \(a+h\mathbb Z\), with log-concave
probability mass function, and \(\mu\) is supported on \(b+h\mathbb Z\).
\end{enumerate}
Then,
\[
v\mapsto \Law(X\mid V=v)
\]
is stochastically increasing.

\item Suppose that either
\begin{enumerate} [label=(\alph*), font=\normalfont]
\item \(\mu\) is absolutely continuous with a log-concave density; or
\item There exist \(a,b \in \R\) and \(h > 0\) so that \(\mu\) is supported on \(b+h\mathbb Z\), with log-concave
probability mass function, and \(\nu\) is supported on \(a+h\mathbb Z\).
\end{enumerate}
Then
\[
v\mapsto \Law(Y\mid V=v)
\]
is stochastically decreasing.

\item If the hypotheses of both \rm{(i)} and \rm{(ii)} hold, then \assref{M} holds.
\end{enumerate}
\end{proposition}
The proof of Proposition \ref{prop:conditional-monotonicity} is given in Appendix~\ref{app:stochastic-orders}. In the lattice case, log-concavity includes the requirement that
the positive mass function has no internal zeros on its underlying
lattice.  For densities, part (iii) is a special case of Efron's theorem~\cite{Efron65}: if \(X_1,X_2\) are independent with log-concave
densities, then \(\E[\varphi(X_1,X_2)\mid X_1+X_2=s]\) is nondecreasing in
\(s\) for every coordinatewise nondecreasing \(\varphi\). Apply it with
\(X_1=X\), \(X_2=-Y\), and \(\varphi(x_1,x_2)=\one_{\{x_1>t\}}\) or
\(\varphi(x_1,x_2)=\one_{\{x_2>t\}}\). 

In Proposition~\ref{prop:conditional-monotonicity}~(i)(b) and~(ii)(b), the requirement that \(\mu\) and \(\nu\) be supported on translates \(b+h\mathbb Z\) and \(a+h\mathbb Z\) of the same lattice \(h\mathbb Z\) cannot be omitted; in particular, one cannot mix a log-concave density in~(ii)(a) with a log-concave lattice distribution in~(i)(b), as the following example illustrates.

\begin{example}[Failure of monotonicity and a linear variance component]
\label{ex:nonmonotone}
Fix \(\lambda>0\) and \(p\in(0,1)\). 
Take 
\[
\mu=\operatorname{Exp}(\lambda)\quad\mbox{and}\quad \nu=\operatorname{Geom}(p),
\]
where the geometric distribution is supported on \(\mathbb Z_{\geq 0}\), with
\[
\mathbb P(Y=k)=p(1-p)^k,\qquad k\in\mathbb Z_{\geq 0}.
\] 
Set
\[
a=e^{-\lambda},\qquad b=1-p,\quad\text{and}\quad \sigma=ab=(1-p)e^{-\lambda}.
\]
The corresponding conditional quantile map takes the form
\[
\theta_u(v)
=
v+\max\{0,\lceil -v\rceil\}
+
\left\lceil
\frac{\log(1-u)}{\log \sigma}
\right\rceil
-1 .
\]
Then, for \(0<\varepsilon<1/2\),
\[
  \theta_u(\varepsilon)-\theta_u(-\varepsilon)
  =
  2\varepsilon-1<0,
\]
and so \assref{M} fails.

We now show that the variance grows at least linearly in this example. Defining
\[
\omega_{m,n}
:=
\left\lceil
\frac{\log(1-U_{m,n})}{\log \sigma}
\right\rceil
-1,
\]
we see that \(\omega_{m,n}\sim \operatorname{Geom}(1-\sigma)\) 
and the recursion for \(H\) is
\[
H_{m,n}
=
H_{m,n-1}
+
\max\{0,\ceil{H_{m-1,n}-H_{m,n-1}}\}
+
\omega_{m,n}.
\]
Decomposing the exponential boundary weights into their integer and fractional
parts, we get
\[
X_{i,0}=\widetilde X_{i,0}+R_i,
\qquad 
\widetilde X_{i,0}=\floor{X_{i,0}},
\quad\text{and}\quad 
R_i=\{X_{i,0}\}\in[0,1).
\]
Then, \(\widetilde X_i\) and \(R_i\) are independent, with
\[
\widetilde X_{i,0}\sim\operatorname{Geom}(1-a)\quad\text{and}\quad
 \P(R_i\in \dd r)=\frac{\lambda e^{-\lambda r}}{1-e^{-\lambda}}\one_{[0,1)}(r)\,\dd r.
\]
Set 
\[
S_m=\sum_{i=1}^mR_i\quad\mbox{and}\quad L_{m,n}=H_{m,n}-S_m.
\]
Then, by induction, using
\(\ceil{k-R_i}=k\) for integers \(k\), almost surely, gives
\[
 L_{m,n}=\max\{L_{m-1,n},L_{m,n-1}\}+\omega_{m,n}.
\]
Thus \(L\) is the standard stationary geometric last-passage field:
its bulk weights are \(\operatorname{Geom}(1-ab)\), and its horizontal
and vertical boundary increments are \(\operatorname{Geom}(1-a)\)
and \(\operatorname{Geom}(1-b)\), respectively.

The boundary increments of \(L\) are \(\widetilde X_{i,0}\) and \(Y_{0,j}\), so the whole field \(L\) is independent of the fractional shifts \((S_m)_m\). Consequently, by this independence and Corollary \ref{cor:variance-lower-bound} applied to \(\Var(L_{m,n})\), we obtain
\begin{equation*}
 \Var(H_{m,n})
 =m \Var(R_1)
   +\Var(L_{m,n})\ge c_{\lambda,p}(m+n).
\end{equation*}
for a constant \(c_{\lambda,p} > 0\). 

Moreover, by an elementary inequality and  \eqref{eq:rectangle-boundary-law}, we have
\[
\Var(H_{m,n})\leq 2(\Var(H_{m,0})+\Var(H_{m,n}-H_{m,0})) \leq C_{\lambda,p}(m+n)
\]
so the variance is of order $m+n$.

Since \assref{M} fails, the fluctuation theorems of
Sections~\ref{sec:EW}-\ref{sec:variance} do not apply,  and we see that stationarity alone does not force sublinear variance.

\end{example}

\section{Microscopic convexity and boundary comparison}\label{sec:micro}

Definition~\ref{def:Q} of \(\Q_{m,n}\) requires only \assref{M}. We now impose \assref{C} below, which allows us to stochastically order exit points \(\tau_X\) and \(\tau_Y\) under boundary tilts (see Proposition~\ref{prop:path-tilt-monotonicity} below).

\subsection{Convexity and supporting slopes}
\label{subsec:convex-support}

\begin{assumption}[Microscopic convexity]{C}
\label{C}
For every \(u\in(0,1)\), the function
\(\theta_u\colon\mathcal S\to\R\) is convex and continuous. In particular, we assume
 \(\mathcal S\) is an interval.
\end{assumption}

\begin{remark}
\label{rem:micro-concavity}
The terminology of \assref{C} is conceptually related
to the microscopic concavity of \cite[Section~2.6]{BKS12a},
which orders coupled second-class particles consistently with
the ordering of characteristic speeds. Here, \assref{C} is imposed directly on \(\theta_u\).

As an additional note, the reflection in Proposition~\ref{prop:symmetries} exchanges the convex and concave
conventions: if \(\theta_u^{\mu,\nu}\) is concave on \(\mathcal S\),
then \(v\mapsto-\theta_u^{\mu,\nu}(-v)\)
is convex on \(-\mathcal S\).
\qedex \end{remark}

Our first observation is the following. 
\begin{lemma}\label{lem:convexity-implies-monotonicity}
Assumption \assref{C} implies \assref{M}.
\end{lemma}

\begin{proof}
We first prove that if \(\P(V>t)>0\), then 
\begin{equation}\label{eq:convexity-tail-domination}
  \P(Y\le y\mid V>t)\ge \P(Y\le y).
\end{equation}
By independence,  
\[
  \P(Y\le y,\,V>t\mid X=x)
  =\P(Y\le y,\,Y<x-t)
  \ge \P(Y\le y)\,\P(Y<x-t).
\]
Integrating with respect to \(\mu(\dd x)\)  and dividing by \(\P(V>t)\) gives
\eqref{eq:convexity-tail-domination}.

Fix \(u\in(0,1)\) and set
\[
  g(v):=\theta_u(v)-v
       =F^{\leftarrow}_{Y\mid V=v}(u),
  \qquad v\in\mathcal S.
\]
By \assref{C}, \(g\) is convex. We show that it is nonincreasing. Suppose, by contradiction, that \(g(a)<g(b)\) for some \(a<b\) in \(\mathcal S\), and put
\[
  s:=\frac{g(b)-g(a)}{b-a}>0.
\]
Convexity gives
\begin{align}\label{eq:convexity-increase}
  g(v)\ge g(b)+s(v-b),
  \qquad v\in\mathcal S,\quad v\ge b.
\end{align}
Let \(R=\sup\mathcal S\). If \(R<\infty\), the identity
\(\mathcal S=I_\mu-I_\nu\) implies that \(R=x_+-y_-\in\mathcal S\), where 
\[
  x_+:=\max I_\mu,\qquad y_-:=\min I_\nu.
\]
By
\eqref{eq:update-supports}, we have \(g(R)\in I_\nu\) and \(\theta_u(R)\in I_\mu\), which implies
\[
  y_-\le g(R)=\theta_u(R)-R\le x_+-R=y_-.
\]
Hence, \(g(R)=y_-\le g(a)\), since \(g(a)\in I_\nu\).
This contradicts \eqref{eq:convexity-increase},
which gives \(g(R)\ge g(b)>g(a)\). Consequently \(R=\infty\), and
\eqref{eq:convexity-increase} yields
\[
  g(v)\to\infty
  \qquad\text{as }v\to\infty,\quad v\in\mathcal S.
\]
In particular, \(\P(V>t)>0\) for any \(t\in\R\). 

We now derive a contradiction to \eqref{eq:convexity-tail-domination}.
Choose \(y\in\R\) such that \(\P(Y\le y)>u\), and then choose \(t\)
so large that \(g(v)>y\) for every \(v\in\mathcal S\) with \(v>t\).
Thus, by~\eqref{eq:def-quantile},
\[
  F_{Y\mid V=v}(y)<u,
  \qquad v\in\mathcal S\cap(t,\infty).
\]
Averaging gives
\[
  \P(Y\le y\mid V>t)
  =
  \frac{1}{\P(V>t)}
  \int_{\mathcal S\cap(t,\infty)}
    F_{Y\mid V=v}(y)\,\rho(\dd v)
  \le u.
\]
On the other hand, \eqref{eq:convexity-tail-domination} gives
\[
  \P(Y\le y\mid V>t)\ge \P(Y\le y)>u,
\]
a contradiction. Hence \(g\) is nonincreasing.

By Proposition~\ref{prop:symmetries}~(i),  we may choose a version of \(\theta^{\nu,\mu}\) such that, with \(\theta^{\mu,\nu}_u=\theta_u\),
\[
  \theta^{\nu,\mu}_u(-v)=\theta^{\mu,\nu}_u(v)-v,
  \qquad v\in\mathcal S.
\]
The update $\theta^{\nu,\mu}_u$ remains convex. Applying the preceding argument
to $(\nu,\mu)$ shows that
$w\mapsto\theta^{\nu,\mu}_u(w)-w$ is nonincreasing.
Hence \(v\mapsto\theta^{\mu,\nu}_u(v)
=\theta^{\nu,\mu}_u(-v)+v\) is nondecreasing.

Together with the monotonicity of \(g\), this yields
\[
  0\le\theta_u(v_2)-\theta_u(v_1)\le v_2-v_1,
  \qquad v_1<v_2,\quad v_1,v_2\in\mathcal S,
\]
which gives \assref{M}.
\end{proof}

\begin{remark}
    The converse of Lemma \ref{lem:convexity-implies-monotonicity} fails: the perturbed exponential LPP and
perturbed log-gamma examples in
Subsection~\ref{subsec:perturbed-log-gamma}
satisfy \assref{M} but not \assref{C}. \qedex
\end{remark}

In the following, we write \(\theta'_{u,+}\) and \(\theta'_{u,-}\) for the
ordinary right and left derivatives, respectively,
whenever they exist. Recall also the definition of \(p_u(v)\) in Definition \ref{def:upper-differential}. 
\begin{lemma}
\label{lem:convex-supporting-slopes}
Assume \assref{C}, and let \(R=\sup \mathcal S\). Then 
\[
  p_u(v)=\theta'_{u,+}(v),\qquad v\in\mathcal{S},\quad v<R,
\]
and, if \(R<\infty\), 
\[
  p_u(R)=\theta'_{u,-}(R).
\]
Moreover, the function \(p_u\) is nondecreasing on
\(\mathcal S\), and 
\begin{align}\label{eq:path-supporting-inequality}
  \theta_u(w)
  \geq\theta_u(v)+p_u(v)(w-v),
  \qquad v,w\in\mathcal S.
\end{align}
\end{lemma}

\begin{proof}
\assref{C} (which also implies \assref{M} by Lemma~\ref{lem:convexity-implies-monotonicity}) gives finite \(\theta'_{u,+}(v)\) for all \(v\in\mathcal S\) with \(v<R\), and finite \(\theta'_{u,-}(R)\) if \(R<\infty\).
By Definition~\ref{def:upper-differential}, these derivatives
are precisely \(p_u\). Monotonicity of \(p_u\) follows from the monotonicity of \(\theta'_{u,+}\) and \(\theta'_{u,+}(v)\leq\theta'_{u,-}(R)\) for \(v<R<\infty\).

For \(v<R\), convexity of \(\theta_u\) implies that \((\theta_u(w)-\theta_u(v))/(w-v)\) is at least \(\theta'_{u,+}(v)=p_u(v)\) for \(w>v\) and at most \(\theta'_{u,+}(v)=p_u(v)\) for \(w<v\), which gives~\eqref{eq:path-supporting-inequality}. At \(R<\infty\), convexity gives
\[
  \frac{\theta_u(R)-\theta_u(w)}{R-w}
  \leq\theta'_{u,-}(R)=p_u(R),\qquad w<R,
\]
which is \eqref{eq:path-supporting-inequality} at \(v=R\).
\end{proof}

\subsection{Additive variational representation}
\label{subsec:additive-variational}

In this subsection, we rewrite the recursion~\eqref{eq:bulk_recursion} under \assref{C} as a variational formula in terms of the convex conjugate of \(\theta_u\).

\begin{proposition}[Additive variational representation]
\label{prop:microscopic-variational}
Under \assref{C}, almost surely, for all
\(m,n\geq1\),
\begin{align}\label{eq:convex_repr}
 H_{m,n}
 =
 \sup_{p\in [0,1]}
 \left\{
 (1-p)H_{m-1,n}
 +
 p\,H_{m,n-1}
 -
 \theta^\ast_{U_{m,n}}(p)
 \right\},
\end{align}
where, for \(u\in(0,1)\), the convex conjugate of \(\theta_u\) is given by 
\[
 \theta_u^\ast(p)
 :=
 \sup_{v\in\mathcal S}\{p\,v-\theta_u(v)\},
 \qquad p\in\R.
\]
\end{proposition}

\begin{proof}
Since \(\mathcal S\) is closed and \(\theta_u\) is continuous and
convex on \(\mathcal S\), its extension by \(+\infty\) outside
\(\mathcal S\) is a closed convex function. The convex biconjugation
identity \cite[Theorem~12.2]{Rockafellar70} therefore gives
\[
 \theta_u(v)
 =
 \sup_{p\in\R}\{p\,v-\theta_u^\ast(p)\},
 \qquad v\in\mathcal S.
\]
Substituting this into \eqref{eq:bulk_recursion} gives that 
\[
H_{m,n}
 =
 \sup_{p\in \R}
 \left\{
 (1-p)H_{m-1,n}
 +
 p\,H_{m,n-1}
 -
 \theta^\ast_{U_{m,n}}(p)
 \right\}.
\]
It remains to show that this supremum can be restricted to \(p \in [0,1]\). By
Lemma~\ref{lem:convex-supporting-slopes}, for every
\(v_0\in\mathcal S\),
\[
p_u(v_0) v_0 -\theta_u(v_0) \geq p_u(v_0) v - \theta_u(v),
  \qquad v\in\mathcal S.
\]
Consequently,
\[
  \theta_u^*(p_u(v_0))
  =p_u(v_0)v_0-\theta_u(v_0).
\]
Since \(p_u(v_0)\in[0,1]\), the supremum can be restricted
to \([0,1]\) and is attained at \(p=p_u(v_0)\).
\end{proof}

\subsection{Path ordering and finite boundary perturbations}
\label{subsec:convex-path-comparison}

In this subsection, we derive two comparison results under \assref{C}: monotonicity of the quenched exit-point laws under boundary tilts, and two-sided bounds for boundary perturbations.

\begin{proposition}[Monotonicity under boundary tilts]
\label{prop:path-tilt-monotonicity}
Assume \assref{C}. Fix admissible tilt pairs
\((a,b)\) and \((a',b')\) with \(a\leq a'\) and \(b\geq b'\).
Then, almost surely,
\begin{equation} \label{pij_mont}
  p^{(a,b)}_{i,j}\leq p^{(a',b')}_{i,j},\qquad i,j\geq1.
\end{equation}
Consequently, for all \(m,n\in\Z_{\ge 0}\) and all \(t\geq0\),
\begin{equation} \label{eq:Q_ineq}
  \Q^{(a,b)}_{m,n}(\tau_X\geq t)
    \leq\Q^{(a',b')}_{m,n}(\tau_X\geq t),\qquad 
  \Q^{(a,b)}_{m,n}(\tau_Y\geq t)
    \geq\Q^{(a',b')}_{m,n}(\tau_Y\geq t).
\end{equation}
\end{proposition}
\begin{proof}
By Lemma \ref{lem:convexity-implies-monotonicity}, \assref{M} holds, soCorollary~\ref{cor:tilt-monotonicity} gives \(V^{(a,b)}_{i,j}\le V^{(a',b')}_{i,j}\) for all \(i,j\ge 1\). Under \assref{C}, each \(p_u\) is nondecreasing, which gives \eqref{pij_mont}.
Lemma~\ref{lem:monotone-tauY} then gives \eqref{eq:Q_ineq}.
\end{proof}

Under \assref{C}, we obtain a two-sided comparison of the height difference with the boundary difference evaluated
at the path exit points.

\begin{corollary}
\label{cor:path-boundary-comparison}
Assume \assref{C}. Let \(H\) and \(\widehat H\) be two fields
constructed via~\eqref{eq:bulk_recursion} from arbitrary
boundary data, with the same update map
\(\theta_u\) and the same array
\((U_{i,j})_{i,j\ge1}\) taking values in \((0,1)\).
Set \(X_{i,j}=H_{i,j}-H_{i-1,j}\),
\(Y_{i,j}=H_{i,j}-H_{i,j-1}\), and similarly
\(\widehat X_{i,j},\widehat Y_{i,j}\) for \(\widehat H\).
Assume that \(X_{i,0},\widehat X_{i,0}\in I_\mu\) and
\(Y_{0,j},\widehat Y_{0,j}\in I_\nu\) for all \(i,j\ge1\).

Let \(\Q_{m,n}=\Q^p_{m,n}\) and
\(\widehat\Q_{m,n}=\Q^{\widehat p}_{m,n}\) be the quenched
path measures of Definition~\ref{def:Q}~(i), with
\[
  p_{i,j}
  =p_{U_{i,j}}(V_{i,j}),
  \qquad
  \widehat p_{i,j}
  =p_{U_{i,j}}(\widehat V_{i,j}),
\]
where \(V_{i,j}=H_{i,j-1}-H_{i-1,j}\) and \(\widehat V_{i,j}=\widehat H_{i,j-1}-\widehat H_{i-1,j}\).
Set \(D=\widehat H-H\).
Then, for every \(m,n\in\Z_{\ge 0}\),\color{black}
\[
  \E_{\Q_{m,n}}[D_{\tau_X,\tau_Y}]
  \leq D_{m,n}
  \leq\E_{\widehat\Q_{m,n}}[D_{\tau_X,\tau_Y}].
\]
\end{corollary}
\begin{proof}
Fix \((i,j)\in\Z_{\ge 1}^2\) and write \(u=U_{i,j}\). Then,
\begin{equation} \label{eq:123}
  \widehat V_{i,j} -V_{i,j} =D_{i,j-1}-D_{i-1,j}
  \quad\text{and}\quad
  D_{i,j}=D_{i-1,j}+\theta_u(\widehat V_{i,j})-\theta_u(V_{i,j}).
\end{equation}
Next, apply \eqref{eq:path-supporting-inequality} once with \(w = \widehat V_{i,j}\) and \(v = V_{i,j}\) and again with the roles of \(w\) and \(v\) reversed to obtain
\begin{equation} \label{eq:124}
p_{i,j} (\widehat V_{i,j} - V_{i,j})  \le \theta_u(\widehat V_{i,j}) - \theta_u( V_{i,j}) \le \widehat p_{i,j} (\widehat V_{i,j} - V_{i,j}).
\end{equation}
Then, combine \eqref{eq:123} with \eqref{eq:124} to obtain
\[
  (1-p_{i,j})D_{i-1,j}+p_{i,j}D_{i,j-1}
  \leq D_{i,j}
  \leq
  (1-\widehat p_{i,j})D_{i-1,j}+\widehat p_{i,j}D_{i,j-1}.
\]
Applying Lemma~\ref{lem:Q-recursion} with \(c_{i,j}=0\) once to \(g=D\) under \(p\) (with \(b=D\) on the axes) and once to \(g=-D\) under \(\widehat p\) (with \(b=-D\) on the axes) proves the claim.
\end{proof}

\subsection{Variance and exit point lengths}
\label{subsec:variance-exits}

Proposition~\ref{prop:moments} expresses \(\Var(H_{m,n})\) through \(\Cov(H_{m,n},H_{m,0})\) and \(\Cov(H_{m,n},H_{0,n})\). We now relate these covariances to \(\E[\E_{\Q_{m,n}}[\tau_X]]\) and \(\E[\E_{\Q_{m,n}}[\tau_Y]]\); the resulting identities~\eqref{eq:variance-exit-lengths} have remainders \(R^X_{m,n}=O(\sqrt m)\) and \(R^Y_{m,n}=O(\sqrt n)\). Assuming that the variance is of larger order than \(\sqrt{m+n}\), one can think of Proposition \ref{prop:varbound} as a rigorous statement of the relation \(2\chi = \xi\) mentioned in the introduction. 

\begin{proposition}[Variance and exit point lengths]
\label{prop:varbound}
Assume \assref{C}, and suppose that
\(\mu\) and \(\nu\) have finite fourth moments.
Then, there exists a constant \(C=C(\mu,\nu)\) such that, for every \(m,n\geq0\),
\begin{align}\label{eq:variance-exit-lengths}
\begin{aligned}
  \Var(H_{m,n})
    &=\Delta_0(m,n)
      +2\kappa_2(\nu)\E[\E_{\Q_{m,n}}[\tau_Y]]
      +R^Y_{m,n}\\
    &=-\Delta_0(m,n)
      +2\kappa_2(\mu)\E[\E_{\Q_{m,n}}[\tau_X]]
      +R^X_{m,n},
\end{aligned}
\end{align}
where
\[
  |R^X_{m,n}|\leq C\sqrt m
  \quad\text{and}\quad
  |R^Y_{m,n}|\leq C\sqrt n.
\]
\end{proposition}
\begin{proof}
When \(m=0\) or \(n=0\), \eqref{eq:variance-exit-lengths} holds with \(R^X_{m,n}=R^Y_{m,n}=0\).
Fix \(m,n\geq1\).
By Proposition~\ref{prop:moments}, it is enough to estimate \(\Cov(H_{m,n},H_{m,0})\) and \(\Cov(H_{m,n},H_{0,n})\). We bound the first covariance, with the second following a symmetric proof. 
Write \(q_k=\Q_{m,n}(\tau_X\geq k)\), so that
\[
  1\geq q_1\geq\cdots\geq q_m\geq0,
  \qquad\sum_{k=1}^m q_k=\E_{\Q_{m,n}}[\tau_X].
\]
For a law \(\eta\) with finite fourth moment and \(Z\sim\eta\),
define
\[
  W_\eta^+(x)
  :=\E[(x-Z)^2\one_{\{Z<x\}}]\quad\mbox{and}\quad
  W_\eta^-(x)
  :=\E[(Z-x)^2\one_{\{Z>x\}}].
\]
For an independent copy \(Z'\sim\eta\), symmetry between \(Z\) and \(Z'\) gives 
\[
  \E[W_\eta^+(Z')]=\E[W_\eta^-(Z')]=\kappa_2(\eta),
\]
and Jensen's inequality gives
\[
  \E[W_\eta^\pm(Z')^2]
  \leq\E[|Z'-Z|^4]
  \leq16\,\E[|Z|^4]
  <\infty.
\]
Fix \(1\leq k\leq m\). Let \(\widehat H\) be the field obtained by replacing \(X_{k,0}\) with an independent copy \(\widehat X_{k,0}\sim\mu\), keeping \((X_{i,0})_{i\neq k}\), \((Y_{0,j})_{j\ge 1}\), and \((U_{i,j})_{i,j\ge 1}\) unchanged.  Write \(\widehat\Q\) for the corresponding quenched path
measure, and set
\[
  D_{i,j}:=\widehat H_{i,j}-H_{i,j}
  \quad\text{and}\quad
  \widehat q_k:=\widehat\Q_{m,n}(\tau_X\geq k).
\]
On the coordinate axes,
\[
  D_{i,0}=D_{k,0}\one_{\{i\geq k\}},
  \quad D_{0,j}=0,\quad\text{and}
  \quad D_{k,0}=\widehat X_{k,0}-X_{k,0}.
\]
Thus, \(D_{\tau_X,\tau_Y}
=D_{k,0}\one_{\{\tau_X\geq k\}}\), and
Corollary~\ref{cor:path-boundary-comparison} gives
\begin{align}\label{eq:resampling-height-sandwich}
  D_{k,0}q_k\leq D_{m,n}\leq D_{k,0}\widehat q_k.
\end{align}
By construction, swapping \(X_{k,0}\) and \(\widehat X_{k,0}\)
preserves the joint law of the inputs and changes \(D\) to \(-D\).
Consequently, $(D_{m,n},D_{k,0})
  \stackrel{d}{=}(-D_{m,n},-D_{k,0})$.

Equality in law between \((H_{m,n},X_{k,0})\) and \((\widehat H_{m,n},\widehat X_{k,0})\), the independence of \(\widehat H_{m,n}\)
from \(X_{k,0}\) and the independence of \(H_{m,n}\) from \(\widehat X_{k,0}\) give the first equality below; the preceding symmetry gives the second:
\[
  \Cov(H_{m,n},X_{k,0})
  =\frac12\E[D_{m,n}D_{k,0}]
  =\E[D_{m,n}D_{k,0}\one_{\{D_{k,0}>0\}}].
\]
Then, multiplying \eqref{eq:resampling-height-sandwich} by
\(D_{k,0}\one_{\{D_{k,0}>0\}}\) and taking expectations yields
\begin{equation} \label{eq:Cov_up_lbd}
  \E[q_k(D_{k,0})_+^2]
  \leq\Cov(H_{m,n},X_{k,0})
  \leq\E[\widehat q_k(D_{k,0})_+^2].
\end{equation}
In the lower bound in \eqref{eq:Cov_up_lbd}, \(\widehat X_{k,0}\) is independent of
\((X_{i,0},Y_{0,j},U_{i,j})_{i,j\ge 1}\), so
\begin{align*}
  \E[q_k(D_{k,0})_+^2]
  =
  \E\!\left[
    q_k \E[(\widehat{X}_{k,0}-X_{k,0})^2\one_{\hat{X}_{k,0}>X_{k,0}}\mid X_{k,0}] 
  \right]=\E[q_kW_\mu^-(X_{k,0})].
\end{align*}
In the upper bound of \eqref{eq:Cov_up_lbd}, \(X_{k,0}\) is independent of
\((\widehat X_{k,0},(X_{i,0})_{i\neq k},(Y_{0,j})_{j\ge 1},(U_{i,j})_{i,j\ge 1})\), and therefore,
\begin{align*}
  \E[\widehat q_k(D_{k,0})_+^2]
=
\E[\widehat q_kW_\mu^+(\widehat X_{k,0})]=\E[q_kW_\mu^+(X_{k,0})].
\end{align*}
Consequently, from \eqref{eq:Cov_up_lbd}, we have
\[
  \E[q_kW_\mu^-(X_{k,0})]
  \leq\Cov(H_{m,n},X_{k,0})
  \leq\E[q_kW_\mu^+(X_{k,0})].
\]
Define \(\xi_k^\pm:=W_\mu^\pm(X_{k,0})-\kappa_2(\mu)\). 
Since \(H_{m,0}=\sum_{k=1}^mX_{k,0}\), summing the
preceding display over \(k=1,\dots,m\) and subtracting
\(\kappa_2(\mu)\E[\sum_{k=1}^m q_k]\) gives
\begin{align*}
  \E\left[\sum_{k=1}^m q_k\xi_k^-\right]
  \leq
  \Cov(H_{m,n},H_{m,0})
  -\kappa_2(\mu)\E[\E_{\Q_{m,n}}[\tau_X]]\leq
  \E\left[\sum_{k=1}^m q_k\xi_k^+\right].
\end{align*}

By Lemma~\ref{lem:seppalainen-boundary-extraction} applied to \(\E\bigl[\sum_{k=1}^m q_k\xi_k^-\bigr]\) and \(\E\bigl[\sum_{k=1}^m q_k\xi_k^+\bigr]\), we obtain 
\[
  \left|
    \Cov(H_{m,n},H_{m,0})
    -\kappa_2(\mu)\E[\E_{\Q_{m,n}}[\tau_X]]
  \right|
  \leq C_\mu\sqrt m,
\]
where 
\[
  C_\mu
  :=2\max\Bigl\{
      \bigl(\E[(\xi_1^+)^2]\bigr)^{1/2},
      \bigl(\E[(\xi_1^-)^2]\bigr)^{1/2}
    \Bigr\}<\infty.
\]

Repeating the same argument for \(Y_{0,\ell}\) and \(\Q_{m,n}(\tau_Y\ge\ell)\) gives, for a finite constant
\(C_\nu\) depending only on \(\nu\),
\[
  \left|
    \Cov(H_{m,n},H_{0,n})
    -\kappa_2(\nu)\E[\E_{\Q_{m,n}}[\tau_Y]]
  \right|
  \leq C_\nu\sqrt n.
\]
Finally, by Proposition \ref{prop:moments}, we have
\[
  \Var(H_{m,n})
  =-\Delta_0(m,n)+2\Cov(H_{m,n},H_{m,0})
  =\Delta_0(m,n)+2\Cov(H_{m,n},H_{0,n}).
\]
This gives~\eqref{eq:variance-exit-lengths} and the bounds \(|R^X_{m,n}|\leq C\sqrt m\) and \(|R^Y_{m,n}|\leq C\sqrt n\)
with \(C=2\max\{C_\mu,C_\nu\}\).
\end{proof}

\begin{remark}[Relation to weighted variance-exit identities]\label{rem:Stein}
For an absolutely continuous probability law \(\eta\) with finite
second moment and density \(f_\eta\) positive on the interior of
its interval support, the function
\[
  L_\eta(x)
  :=
  \frac{1}{f_\eta(x)}
  \int_x^\infty
     \bigl(z-\kappa_1(\eta)\bigr)f_\eta(z)\,\dd z
\]
satisfies
\[
  \Cov(Z,F(Z))
  =\E[L_\eta(Z)F'(Z)],
  \qquad Z\sim\eta,
\]
for Lipschitz \(F\); thus \(L_\eta\) is the Stein kernel of
\(\eta\) \cite{LeyReinertSwan17}.
When the boundary weights have an absolutely continuous law, this identity underlies the exact variance-exit point
identities for stationary polymers; see, for example, \cite[Theorem~2.1]{Cator-Groeneboom-2006}, \cite[Lemma 4.6]{BCS06},
\cite[Theorem~3.7]{Sepp12} and
\cite[Proposition~1.1]{CN18}. 
The proof of Proposition \ref{prop:varbound} above instead uses convexity. 
\qedex \end{remark}

\section{Exact and approximate polymer convexity}\label{sec:PC}

In this section, we introduce two strengthenings of \assref{C} on the update map \(\theta_u\): polymer convexity \assref{PC} in Subsection~\ref{subsec:curvature} and approximate polymer convexity \assref{APC} in Subsection~\ref{subsec:apc}. Both include \assref{M}, and Lemma~\ref{lem:convexity-hierarchy} establishes the implications
\[
  \assref{PC}\Longrightarrow
  \assref{APC}\Longrightarrow
  \assref{C}.
\]
The purpose of these assumptions is to upgrade the linear boundary comparison of Corollary~\ref{cor:path-boundary-comparison} to an exponential bound on exit probabilities. Specifically, for two fields \(H\) and \(\widehat H\) built from the same update map and bulk uniforms \((U_{i,j})_{i,j}\) with \(H_{i,0}\geq\widehat H_{i,0}\) for \(1\le i\le m\), we seek a bound of the form
\begin{equation} \label{eq:Qhat_bdexp}
  \widehat\Q_{m,n}(\tau_X\geq1)
  \leq e^{r(H_{m,n}-\widehat H_{m,n})}.
\end{equation}
Under \assref{PC}, Lemma~\ref{lem:exponential-boundary-comparison} proves~\eqref{eq:Qhat_bdexp} directly; under \assref{APC}, Lemma~\ref{lem:variance-barrier} proves an analogous bound with an additional multiplicative factor \(e^{C_{\mathrm{APC}}r^3(m+n)}\) on an appropriate event. Further examples satisfying \assref{PC} or \assref{APC} are collected in Appendix~\ref{app:examples-curvature}.

The name ``polymer convexity'' reflects Proposition~\ref{prop:multiplicative-variational} below: under \assref{PC}, the exponentiated height field \(Z_{m,n}^{(\gamma)}=e^{\gamma H_{m,n}}\) can be written as a supremum of nonnegative linear combinations \(\alpha Z_{m-1,n}^{(\gamma)}+\beta Z_{m,n-1}^{(\gamma)}\), each of which has the form of a directed-polymer partition-function recursion.

\subsection{Polymer convexity and local exponential comparison}
\label{subsec:curvature}

\begin{assumption}[Polymer convexity]{PC}
\label{PC}
\assref{M} holds, and there exists \(\gamma>0\) such that, for every \(u\in(0,1)\), the function
\begin{equation} \label{eq:Phi_def}
 \Phi_u^{(\gamma)}(r)
 :=
 \exp\!\left\{
 \gamma\,\theta_u(\gamma^{-1}\log r)
 \right\},
 \qquad r\in \mathcal I^{(\gamma)}:=\exp(\gamma\mathcal S)
   =\{\exp(\gamma v):v\in\mathcal S\},
\end{equation}
is convex and continuous on \(\mathcal I^{(\gamma)}\). In particular,
the support  \(\mathcal S=\operatorname{supp}\rho\) is an interval.
\end{assumption}

\begin{remark}[Differential criterion] 
\label{rem:diff-crit}
Suppose that \(\mathcal S\) is an interval and, for every
\(u\in(0,1)\), \(\theta_u\) is continuous on \(\mathcal S\)
and twice continuously differentiable on
\(\operatorname{int}\mathcal S\).
For \(\gamma>0\) and \(r\in\operatorname{int}\mathcal I^{(\gamma)}\),
direct differentiation gives
\[
  \bigl(\Phi_u^{(\gamma)}\bigr)''(r)
  =
  \frac{\Phi_u^{(\gamma)}(r)}{\gamma r^2}
  \left[
    \theta_u''(v)
    -
    \gamma\theta_u'(v)\bigl(1-\theta_u'(v)\bigr)
  \right],
  \qquad v=\gamma^{-1}\log r.
\]
Consequently, polymer convexity for this \(\gamma\)
holds if and only if \assref{M} holds and
\[
  \theta_u''(v)
  \geq
  \gamma\theta_u'(v)\bigl(1-\theta_u'(v)\bigr),
  \qquad
  u\in(0,1),\quad v\in\operatorname{int}\mathcal S.\tag*{\(\triangle\)}
\]
\end{remark}

Under \assref{M}, for \(r>0\), \(u\in(0,1)\), and \(v,w\in\mathcal S\), define
\begin{align} \label{eq:defB}
 \mathcal B_{r,u}(v,w)
 &:=
 (1-p_u(v))
 e^{r(\theta_u(v)-\theta_u(w))}
 +p_u(v)
 e^{r(\theta_u(v)-v-\theta_u(w)+w)},
\end{align}
where \(p_u\) is defined in \eqref{eq:def-p}. 
Setting \(F_{i,j}=e^{r(H_{i,j}-\widehat H_{i,j})}\) gives (see \eqref{eq:exponential-comparison-factor} below)
\[
  (1-\widehat p_{i,j})F_{i-1,j}+\widehat p_{i,j}F_{i,j-1}=\mathcal B_{r,U_{i,j}}(\widehat V_{i,j},V_{i,j})F_{i,j}.
\]

\begin{lemma}[Local exponential comparison]
\label{lem:tails-local}
Assume \assref{PC} with parameter \(\gamma>0\).
Then,
\[
  \mathcal B_{r,u}(v,w)\leq1
\]
for every \(u\in(0,1)\), every \(v,w\in\mathcal S\), and every \(0< r\leq\gamma\). 
\end{lemma}
\begin{proof}
Fix \(u\in(0,1)\) and let \(R=\sup {\mathcal S}\). By {\assref{PC}}, \(\mathcal S\) is an interval
and {\assref{M}} holds. Convexity of \(\Phi_u^{(\gamma)}\) and the identity
\[
  \theta_u(v)=\gamma^{-1}\log\Phi_u^{(\gamma)}(e^{\gamma v})
\]
imply that the right derivative \(\theta'_{u,+}(v)\) exists for
every \(v\in \mathcal S\) with \(v<R\). If \(R<\infty\), they also imply that
the left derivative \(\theta'_{u,-}(R)\) exists. These derivatives
are finite by \assref{M}. Since the affine interpolation of \(\theta_u\)
agrees with \(\theta_u\) on \({\mathcal S}\), {Definition~\ref{def:upper-differential}} gives
\[
  p_u(v)=\theta'_{u,+}(v), \qquad v\in {\mathcal S},\ v<R,
\]
and, when \(R<\infty\), \(p_u(R)=\theta'_{u,-}(R)\). The chain rule
therefore gives
\[
  \bigl(\Phi_u^{(\gamma)}\bigr)'_+(e^{\gamma v})
  =e^{\gamma(\theta_u(v)-v)}p_u(v),
  \qquad v\in {\mathcal S},\ v<R.
\]
When \(R<\infty\), the same identity holds at \(v=R\) with {\(\bigl(\Phi_u^{(\gamma)}\bigr)'_-(e^{\gamma R})\) in place of \(\bigl(\Phi_u^{(\gamma)}\bigr)'_+(e^{\gamma v})\)}.
 Hence, by convexity of \(\Phi_u^{(\gamma)}\), for all \(v,w\in\mathcal S\),
\[
  e^{\gamma\theta_u(w)}
  \geq
  e^{\gamma\theta_u(v)}
  +e^{\gamma(\theta_u(v)-v)}p_u(v)
     \bigl(e^{\gamma w}-e^{\gamma v}\bigr).
\]
Rearranging gives \(\mathcal B_{\gamma,u}(v,w)\leq1\).
For \(0<r\leq\gamma\), concavity of \(x\mapsto x^{r/\gamma}\)
gives
\[
  \mathcal B_{r,u}(v,w)
  \leq
  \mathcal B_{\gamma,u}(v,w)^{r/\gamma}
  \leq1. \qedhere
\]
\end{proof}

\subsection{Multiplicative variational representations}
In this subsection, we derive the multiplicative counterpart of Proposition~\ref{prop:microscopic-variational} under \assref{PC}, expressing \(Z_{m,n}^{(\gamma)}=e^{\gamma H_{m,n}}\) as a supremum of nonnegative linear combinations of \(Z_{m-1,n}^{(\gamma)}\) and \(Z_{m,n-1}^{(\gamma)}\).\color{black}

\begin{proposition}[Multiplicative variational representation]
\label{prop:multiplicative-variational}
Under \assref{PC} with parameter \(\gamma > 0\), set
\[
 Z_{m,n}^{(\gamma)}:=e^{\gamma H_{m,n}}.
\]
Then, almost surely, for all \(m,n\geq1\),
\begin{align}\label{eq:Z_recursion}
 Z_{m,n}^{(\gamma)}
 =
 \sup_{(\alpha,\beta)\in\mathcal K_{U_{m,n}}^{(\gamma)}}
 \left\{
 \alpha Z_{m-1,n}^{(\gamma)}+\beta Z_{m,n-1}^{(\gamma)}
 \right\},
\end{align}
where
\[
 \mathcal K_u^{(\gamma)}
 :=
 \left\{
 (\alpha,\beta)\in\R_{\geq 0}^2:
 \alpha+\beta r\leq\Phi_u^{(\gamma)}(r)
 \text{ for every }r\in\mathcal I^{(\gamma)}
 \right\},\qquad u\in(0,1).
\]
\end{proposition}

\begin{proof}
To ease notation, we suppress the superscript \((\gamma)\).
The interval \(\mathcal I\) is closed in \((0,\infty)\).
If \(0\) is a limit point of \(\mathcal I\), extend \(\Phi_u\) to \(0\)
by its one-sided limit, allowing the value \(+\infty\);
set it equal to \(+\infty\) outside \(\overline{\mathcal I}\).
This gives a proper closed convex function agreeing with
\(\Phi_u\) on \(\mathcal I\).
It is therefore the pointwise supremum of its affine minorants;
see \cite[Theorem~12.1]{Rockafellar70}.
Thus, 
\[
 \Phi_u(r)
 =
 \sup_{(\alpha,\beta)\in\mathcal L_u}
 \{\alpha+\beta r\},
 \qquad r\in\mathcal I,
\]
where
\[
 \mathcal L_u
 :=
 \left\{
 (\alpha,\beta)\in\R^2:
 \alpha+\beta r\leq\Phi_u^{(\gamma)}(r)
 \text{ for every }r\in\mathcal I^{(\gamma)}
 \right\},\qquad u\in(0,1).
\]
Note that $\mathcal K_u = \mathcal L_u \cap [0,\infty)^2$. 

Since \(V_{m,n}\in\mathcal S\) almost surely, we have
\[
 \frac{Z_{m,n-1}}{Z_{m-1,n}}
 =
 e^{\gamma V_{m,n}}\in \mathcal I
 \qquad\text{almost surely}.
\]
Exponentiating \eqref{eq:bulk_recursion} and applying the above equality for \(\Phi_u\) therefore gives
\begin{align*}
 Z_{m,n}
 =
 Z_{m-1,n}\,
 \Phi_{U_{m,n}}\!\left(
 \frac{Z_{m,n-1}}{Z_{m-1,n}}
 \right)=
 \sup_{(\alpha,\beta)\in \mathcal L_{U_{m,n}}}
 \left\{
 \alpha Z_{m-1,n}+\beta Z_{m,n-1}
 \right\}.
\end{align*}

 Fix \(v_0\in\mathcal S\), put
\(r_0=e^{\gamma v_0}\), and define
\[
  \alpha=\Phi_u(r_0)(1-p_u(v_0)),
  \qquad
  \beta=\frac{\Phi_u(r_0)}{r_0}p_u(v_0).
\]
Recalling that we assume \assref{M} in \assref{PC}, Lemma \ref{lem:slope-regularity} implies that \(p_u(v_0)\in[0,1]\). Together with the fact that \(r_0>0\), and \(\Phi_u(r_0)>0\),
both \(\alpha\) and \(\beta\) are nonnegative.

For any \(r\in\mathcal I\), write \(v=\gamma^{-1}\log r\in\mathcal S\).
By Lemma~\ref{lem:tails-local} and the definition of
\(\mathcal B_{\gamma,u}\),
\begin{align*}
  1
  \geq \mathcal B_{\gamma,u}(v_0,v)=e^{\gamma(\theta_u(v_0)-\theta_u(v))}
    \left(1-p_u(v_0)+p_u(v_0)e^{\gamma(v-v_0)}\right)=\frac{\alpha+\beta r}{\Phi_u(r)}.
\end{align*}
Hence,
\[
  \alpha+\beta r\leq\Phi_u(r),
  \qquad r\in\mathcal I.
\]
Moreover, \(\alpha+\beta r_0=\Phi_u(r_0)\).
Thus \((\alpha,\beta)\in\mathcal  K_u\) and attains the
supremum at \(r_0\). Since \(r_0\) was arbitrary, the supremum
may be restricted to \(\mathcal K_u\).
\end{proof}

The following examples display the additive and
multiplicative representations \eqref{eq:convex_repr} and~\eqref{eq:Z_recursion} together.
The additive formulas recall
Proposition~\ref{prop:microscopic-variational}; the
multiplicative formulas identify \(\mathcal K_u^{(\gamma)}\) from Proposition~\ref{prop:multiplicative-variational}.

\begin{example}[Exponential last-passage percolation]
\label{ex:variational-lpp}
For \(\mu=\operatorname{Exp}(a)\) and \(\nu=\operatorname{Exp}(b)\),
write
\[
  w_u=-\frac{\log(1-u)}{a+b}
  \quad\text{and}\quad
  W_{m,n}=w_{U_{m,n}}.
\]
Then, \(\theta_u(v)=v_++w_u\), and
\[
  \theta_u^*(p)
  =
  \begin{cases}
    -w_u,&0\leq p\leq1,\\
    +\infty,&\text{otherwise}.
  \end{cases}
\]
The representation~\eqref{eq:convex_repr} becomes
\begin{align*}
 H_{m,n}
 &=
 \max\{H_{m-1,n},H_{m,n-1}\}+W_{m,n}\\
 &=
\max_{p\in[0,1]}
 \bigl\{(1-p)H_{m-1,n}+pH_{m,n-1} - (-W_{m,n})\bigr\}. 
\end{align*}

For every \(\gamma>0\),
\[
  \Phi_u^{(\gamma)}(z)
  =
  e^{\gamma w_u}\max\{1,z\},
\]
and
\begin{equation} \label{eq:Ku_ExpLPP}
  \mathcal K_u^{(\gamma)}
  =
  \{(\alpha,\beta)\in[0,\infty)^2:
       \alpha+\beta\leq e^{\gamma w_u}\}.
\end{equation}
Thus \assref{PC} holds, and the  representation~\eqref{eq:Z_recursion} is
\[
  Z_{m,n}^{(\gamma)}
  =
  e^{\gamma W_{m,n}}
  \max\{Z_{m-1,n}^{(\gamma)},Z_{m,n-1}^{(\gamma)}\}.
\]
The set \eqref{eq:Ku_ExpLPP} is a triangle with extreme points \((0,0)\), \((e^{\gamma w_u},0)\), and \((0,e^{\gamma w_u})\).
\end{example}

\begin{example}[The log-gamma polymer]
\label{ex:variational-polymer}
For the log-gamma model of Example~\ref{ex:polymer}, let
\[
 w_u=\frac{1}{F_W^{\leftarrow}(1-u)},
 \qquad
 W\sim\operatorname{Gamma}(\alpha+\beta,c).
\]
Then \(\mathcal S=\R\) and
\[
 \theta_u(v)=\log(1+e^v)+\log w_u,
 \qquad
 W_{m,n}=w_{U_{m,n}}.
\]
Its conjugate is
\[
  \theta_u^*(p)
  =
  \begin{cases}
    p\log p+(1-p)\log(1-p)-\log w_u,
       &0\leq p\leq1,\\
    +\infty,&\text{otherwise},
  \end{cases}
\]
with the convention \(0\log0=0\). Writing
\[
   h(p)=-p\log p-(1-p)\log(1-p),
\]
we obtain
\[
  H_{m,n}
  =
  \log W_{m,n}
  +\max_{0\leq p\leq1}
    \{(1-p)H_{m-1,n}+pH_{m,n-1}+ h(p)\}.
\]
The maximizing value of \(p\)in~\eqref{eq:convex_repr} is
\[
  p^*_{m,n}
  =
  \frac{e^{H_{m,n-1}}}
       {e^{H_{m-1,n}}+e^{H_{m,n-1}}}.
\]
This example satisfies \assref{PC} for \(\gamma\in(0,1]\). At \(\gamma=1\) (where \(\Phi_u^{(1)}\) is affine),
\[
  \Phi_u^{(1)}(z)=w_u(1+z),
  \qquad
  \mathcal K_u^{(1)}=[0,w_u]^2.
\]
The maximizing pair \((\alpha,\beta)\in\mathcal K_u^{(1)}\) in~\eqref{eq:Z_recursion} is $(W_{m,n},W_{m,n})$, so, with \(Z=e^H\),
\[
  Z_{m,n}=W_{m,n}(Z_{m-1,n}+Z_{m,n-1}).
\]

\end{example}

\subsection{Exponential boundary comparison}
\label{subsec:exponential-comparison}

In this subsection, we combine the bound \(\mathcal B_{r,u}(v,w)\leq 1\) of Lemma~\ref{lem:tails-local} with Lemma~\ref{lem:Q-recursion} to show the exponential exit-probability bound~\eqref{eq:Qhat_bdexp} under \assref{PC}.
Let \(H,\widehat H\) be two height fields 
as in
Corollary~\ref{cor:path-boundary-comparison}. For \(r>0\), set
\begin{align}\label{eq:exponential-comparison-field}
  F_{i,j}:=e^{r(H_{i,j}-\widehat H_{i,j})},
  \quad\text{and}\quad
  \widehat p_{i,j}:=
  p_{U_{i,j}}(\widehat V_{i,j}).
\end{align}
Put \(D=H-\widehat H\). Subtracting~\eqref{eq:bulk_recursion} for \(\widehat H\) from~\eqref{eq:bulk_recursion} for \(H\) gives
\[
  D_{i,j}-D_{i-1,j}
  =
  \theta_{U_{i,j}}(V_{i,j})
  -
  \theta_{U_{i,j}}(\widehat V_{i,j})
\quad\mbox{and}\quad
  D_{i,j-1}-D_{i-1,j}
  =
  V_{i,j}-\widehat V_{i,j}.
\]
Since \(F=e^{rD}\), the definition of \(\mathcal B\) yields
\begin{align}\label{eq:exponential-comparison-factor}
  \frac{
    (1-\widehat p_{i,j})F_{i-1,j}
    +\widehat p_{i,j}F_{i,j-1}
  }{F_{i,j}}
  =
  \mathcal B_{r,U_{i,j}}(\widehat V_{i,j},V_{i,j}).
\end{align}

\begin{lemma}[Exponential boundary comparison]
\label{lem:exponential-boundary-comparison}
Assume \assref{PC} with parameter \(\gamma>0\).
Fix \(m,n\geq1\) and \(0<r\leq\gamma\).
Let \(H,\widehat H\) and their associated path measures
\(\Q_{m,n},\widehat\Q_{m,n}\) be as in
Corollary~\ref{cor:path-boundary-comparison}. If
\begin{equation} \label{eq:Hi0_comparison}
  H_{i,0}\geq\widehat H_{i,0},
  \qquad 1\leq i\leq m,
\end{equation}
then
\begin{align}\label{eq:exponential-exit-comparison}
  \widehat\Q_{m,n}(\tau_X\geq1)
  \leq e^{r(H_{m,n}-\widehat H_{m,n})}.
\end{align}
Similarly, if instead \(H_{0,j}\geq\widehat H_{0,j}\) for \(1\leq j\leq n\), then
\[
  \widehat\Q_{m,n}(\tau_Y\geq1)
  \leq e^{r(H_{m,n}-\widehat H_{m,n})}.
\]
By exchanging the roles of \(H\) and \(\widehat H\), the same bounds hold with \(\Q_{m,n}\) in place of \(\widehat\Q_{m,n}\) and \(\widehat H_{m,n}-H_{m,n}\) in place of \(H_{m,n}-\widehat H_{m,n}\) when \(\widehat H_{i,0}\geq H_{i,0}\)  for \(1\leq i\leq m\) or \(\widehat H_{0,j}\geq H_{0,j}\) for \(1\leq j\leq n\), respectively.
\end{lemma}

\begin{proof}
By \eqref{eq:exponential-comparison-factor} and
Lemma~\ref{lem:tails-local},
\[
  (1-\widehat p_{i,j})F_{i-1,j}
  +\widehat p_{i,j}F_{i,j-1}
  \leq F_{i,j}.
\]
Applying Lemma~\ref{lem:Q-recursion} to \(g=F\) under \(\widehat p\) with \(c_{i,j}=0\) and \(b=F\) on the axes gives
\[
  \E_{\widehat\Q_{m,n}}[F_{\tau_X,\tau_Y}]
  \leq F_{m,n}.
\]
Under the boundary assumption \eqref{eq:Hi0_comparison},
\(F_{i,0}\geq1\) for \(1\leq i\leq m\), while \(F_{0,j}>0\) for \(0\leq j\leq n\). Therefore, \(\one_{\{\tau_X\geq1\}}\leq F_{\tau_X,\tau_Y}\),
and \eqref{eq:exponential-exit-comparison} follows. The bound for $\widehat\Q_{m,n}(\tau_Y\geq1)$ follows similarly, and exchanging
\(H\) and \(\widehat H\) gives the corresponding bounds for \(\Q_{m,n}\). 
\end{proof}

For polymer models, related exit point bounds obtained by comparing partition functions appear in
\cite[Eq. (20)]{LS23} and \cite[Eq. (4.10)]{Sepp12}.
Here~\eqref{eq:exponential-exit-comparison} follows from \(\mathcal B_{r,u}(v,w)\leq 1\) in Lemma~\ref{lem:tails-local}; in particular, \(e^{r H_{m,n}}\) need not be a polymer partition function.

\subsection{Approximate polymer convexity}
\label{subsec:apc}

Lemma~\ref{lem:exponential-boundary-comparison} rests on
\(\mathcal B_{r,u}(v,w)\leq1\).
The following is a weaker assumption than \assref{PC}, which allows  a multiplicative error of order \(e^{Cr^3}\)
at each vertex. For the following definition, recall the quantity \(\mathcal B_{r,u}(v,w)\) defined in \eqref{eq:defB}.

\begin{assumption}[Approximate polymer convexity]{APC}
\label{APC}
\assref{M} holds, the support \(\mathcal S\) is an interval, and there exist
\(r_0\in(0,e^{-1})\) and \(C_{\mathrm{APC}}\geq0\) such that
\[
  \mathcal B_{r,u}(v,w)
  \leq \exp\{C_{\mathrm{APC}}\,r^3\}
\]
for all \(u\in(0,1)\), all \(r\in(0,r_0]\), and all
\(v,w\in\mathcal S\) satisfying
\[
  -[\log(1/r)]^2\leq v\leq w.
\]
\end{assumption}

\begin{lemma}
\label{lem:convexity-hierarchy}
We have the following implications:
\[
 \assref{PC}
 \ \Longrightarrow\ 
 \assref{APC}
 \ \Longrightarrow\ 
 \assref{C}.
\]
\end{lemma}
\begin{proof}
The implication \(\assref{PC}\Longrightarrow\assref{APC}\) follows from Lemma~\ref{lem:tails-local}:
take \(r_0=\min\{\gamma,e^{-2}\}\) and \(C_{\mathrm{APC}}=0\).

For \(\assref{APC}\Longrightarrow\assref{C}\), assume \assref{APC}.
Fix \(u\in(0,1)\). For fixed
 \(v<w\), \assref{APC} applies for all sufficiently small \(r\).
Jensen's inequality followed by the assumption \assref{APC} gives
\[
  \theta_u(v)-\theta_u(w)+p_u(v)(w-v)
  \leq \frac1r\log\mathcal B_{r,u}(v,w)
  \leq C_{\mathrm{APC}}r^2.
\]
Letting \(r\downarrow0\) yields
\begin{align}\label{eq:supporting-ineq}
  \theta_u(w)\geq \theta_u(v)+p_u(v)(w-v),\qquad v<w,\quad v,w\in\mathcal S.
\end{align}
Fix any \(a<b<w\) in \(\mathcal S\), and define
\[
  g_w(t):=
  \frac{\theta_u(w)-\theta_u(t)}{w-t},
  \qquad t\in[a,b].
\]
Since \(\mathcal S\) is an interval, \([a,b]\subset\mathcal S\).
Since we assume \assref{M} in \assref{APC}, \(g_w\) is Lipschitz on \([a,b]\), hence absolutely
continuous. At almost every \(t\in(a,b)\),
\(\theta_u'(t)\) exists and equals \(p_u(t)\) by the definition \eqref{eq:def-p}, so 
\[
  g_w'(t)
  =\frac{\theta_u(w) - \theta_u(t) - (w-t)\theta_u'(t)}{(w-t)^2} =
  \frac{g_w(t)-p_u(t)}{w-t}
  \ge 0,
\]
where the inequality follows by \eqref{eq:supporting-ineq}. Therefore,
\[
  \frac{\theta_u(w)-\theta_u(a)}{w-a}
  =g_w(a)\leq g_w(b)
  =\frac{\theta_u(w)-\theta_u(b)}{w-b}.
\]
Rearranging gives
\[
  \theta_u(b)
  \leq
  \frac{w-b}{w-a}\theta_u(a)
  +
  \frac{b-a}{w-a}\theta_u(w).
\]
Since \(a<b<w\) were arbitrary points of \(\mathcal S\),
\(\theta_u\) is convex on \(\mathcal S\).
Its continuity follows from \assref{M}, proving
\assref{C}.
\end{proof}

Under \assref{APC}, Lemma~\ref{lem:variance-barrier} below replaces~\eqref{eq:exponential-exit-comparison} with a bound containing the multiplicative factor \(e^{C_{\mathrm{APC}}r^3(m+n)}\) and the complementary-event indicator \(\one_{\mathcal G_{m,n}(r)^c}\). 
Taking \(J=\{1,\ldots,m\}\times\{0\}\) below gives the comparison for \(\widehat\Q_{m,n}(\tau_X\geq1)\).

\begin{lemma}[Exponential comparison on boundary subsets]
\label{lem:variance-barrier}
Assume \assref{APC} with parameter \(r_0\).
Fix \(m,n\geq1\) and \(0<r\leq r_0\).
Let \(H\) and \(\widehat H\) be two fields constructed via~\eqref{eq:bulk_recursion} from arbitrary boundary data, with the same update map \(\theta_u\) and the same array
\((U_{i,j})_{i,j\ge1}\) taking values in \((0,1)\). Assume that $H_{i,0}-H_{i-1,0}, \widehat H_{i,0}-\widehat H_{i-1,0}\in I_\mu$ and $H_{0,j}-H_{0,j-1}, \widehat H_{0,j}-\widehat H_{0,j-1}\in I_\nu$ for all $i,j\geq 1$. 
Let \(\widehat\Q_{m,n}=\Q^{\widehat p}_{m,n}\) be the
quenched path measure of Definition~\ref{def:Q}~(i),
with \(\widehat p_{i,j}=p_{U_{i,j}}(\widehat V_{i,j})\), where
\[
  V_{i,j}=H_{i,j-1}-H_{i-1,j},
  \qquad
  \widehat V_{i,j}
  =\widehat H_{i,j-1}-\widehat H_{i-1,j}.
\]
Let
\[
  J\subseteq
  \bigl(\{0,\ldots,m\}\times\{0\}\bigr)
  \cup
  \bigl(\{0\}\times\{0,\ldots,n\}\bigr)
\]
satisfy 
\[
\widehat H_{i,j}\leq H_{i,j},\qquad (i,j)\in J,
\] 
and define 
\begin{equation} \label{eq:gap_ineq}
\mathcal{G}_{m,n}(r)  :=  \bigcap_{\substack{1\leq i\leq m\\1\leq j\leq n}} \Bigl\{-[\log(1/r)]^2 \leq \widehat V_{i,j}\leq  V_{i,j} \Bigr\}.
\end{equation}
Then,
\begin{align}\label{eq:variance-barrier}
  \widehat\Q_{m,n}\bigl((\tau_X,\tau_Y)\in J\bigr)
  \leq
  \exp\left\{
    r(H_{m,n}-\widehat H_{m,n})
    +C_{\mathrm{APC}}(m+n)r^3
  \right\} + \one_{\mathcal{G}_{m,n}(r)^c}.
\end{align}
\end{lemma}

\begin{proof}
Fix a realization in \(\mathcal G_{m,n}(r)\). Recall \(\mathcal{B}_{r,u}\) defined in \eqref{eq:defB}.
By \assref{APC},
\[
  \mathcal B_{r,U_{i,j}}(\widehat V_{i,j}, V_{i,j})
  \leq e^{C_{\mathrm{APC}}r^3}
\]
for all \(1 \le i \le m,1 \le j \le n\). Set 
\[
  K_{i,j}:=
  \exp\left\{
    r( H_{i,j}-\widehat H_{i,j})
    +C_{\mathrm{APC}}(i+j)r^3
  \right\}.
\]
On the axes, \(K_{i,j}\geq\one_{\{(i,j)\in J\}}\).
The identity \eqref{eq:exponential-comparison-factor}
gives
\begin{align*}
  (1-\widehat p_{i,j})K_{i-1,j}+\widehat p_{i,j}K_{i,j-1}
  &=
  K_{i,j}e^{-C_{\mathrm{APC}}r^3}
  \mathcal B_{r,U_{i,j}}(\widehat  V_{i,j},V_{i,j})\leq K_{i,j}.
\end{align*}
Lemma~\ref{lem:Q-recursion}, with boundary values
\(\one_J\), gives~\eqref{eq:variance-barrier}
on \(\mathcal G_{m,n}(r)\).

On \(\mathcal G_{m,n}(r)^c\), use $  \widehat\Q_{m,n}\bigl((\tau_X,\tau_Y)\in J\bigr)\leq1$, which completes the proof.
\end{proof}

For rectangles with \(m+n=O(N)\) and \(r\) of order
\(N^{-1/3}\), the accumulated factor
\(e^{C_{\mathrm{APC}}r^3(m+n)}\) remains bounded.
The remaining task in applications is to control
the exceptional event \(\mathcal G_{m,n}(r)^c\).

\section{Characteristic direction and nonlinearity coefficient}
\label{sec:nonlinearity}

In this section, we identify the characteristic direction along which \(\Var(H_{m,n})\) can grow sublinearly, introduce the nonlinearity coefficient \(C_3(\mu,\nu)\), and prove the nonlinearity dichotomy under \assref{C} (Proposition~\ref{prop:cumulant-dichotomy}). Along the coordinate axes, \(H_{m,0}\) and \(H_{0,n}\) are sums of i.i.d.\ increments; for nondegenerate boundary laws with finite second moments, their variances grow linearly and their fluctuations obey the central limit theorem. In the bulk, \(\E[H_{m,n}]\) remains linear by Proposition~\ref{prop:moments}, while Corollary~\ref{cor:variance-lower-bound} shows that under \assref{M}, sublinear variance is possible only along the direction where \(\Delta_0(m,n)=0\).

For nondegenerate boundary laws, recall the definition of \(M_\eta\), \(\mathcal D\), and \(K_\eta\) in \eqref{eq:tilts}, and set
\begin{equation}\label{eq:J_def}
  \mathcal J
  :=
  \operatorname{int}
    \bigl(\mathcal{D}(\mu)\cap(-\mathcal{D}(\nu))\bigr).
\end{equation}
For \(s\in\mathcal J\), the stationary boundary laws
\(\mu^{(s)}\) and \(\nu^{(-s)}\) have finite moments of every order.
Extending~\eqref{eq:Delta_0}, define
\begin{align}\label{eq:Delta_s}
  \Delta_s(m,n)
  :=
  m\,\kappa_2(\mu^{(s)})
  -n\,\kappa_2(\nu^{(-s)})
  =
  m\,K_\mu''(s)-nK_\nu''(-s).
\end{align}
Under \assref{M},
Corollaries~\ref{cor:opposite-tilts} and
\ref{cor:variance-lower-bound} give
\[
  \Var(H^{(s,-s)}_{m,n})\geq|\Delta_s(m,n)|.
\]
An elementary variance inequality and \eqref{eq:rectangle-boundary-law} also give
\[
\Var(H^{(s,-s)}_{m,n})\leq 2( \Var(H^{(s,-s)}_{m,0})+\Var(H^{(s,-s)}_{m,n}-H^{(s,-s)}_{m,0}) ) = 2(m\,\kappa_2(\mu^{(s)}) + n\, \kappa_2(\nu^{(-s)})).
\]
Thus, along every fixed direction other than \(\Delta_s(m,n)=0\), \(\Var(H^{(s,-s)}_{m,n})\) is of order \(m+n\). We call the direction \(\Delta_s(m,n)=0\) the \textbf{characteristic direction} at tilt \(s\).

\begin{definition}[Characteristic window] 
\label{def:window}
Fix \(s\in\mathcal J\), \(0<c_0\leq C_0\), and \(A\geq0\).
At scale \(N\geq1\), the characteristic window consists of
endpoints \((m,n)\in\Z_{\geq0}^2\) satisfying
\begin{align}\label{eq:window}
  c_0N\leq\max(m,n)\leq C_0N
  \quad\text{and}\quad
  |\Delta_s(m,n)|\leq AN^{2/3}.
\end{align}
\end{definition}
Now, define
\begin{align}\label{eq:characteristic-ratio}
  \chi(s)
  :=
  \frac{K_\nu''(-s)}{K_\mu''(s)}
  =
  \frac{\kappa_2(\nu^{(-s)})}
       {\kappa_2(\mu^{(s)})},
\end{align}
so that
\[
  \Delta_s(m,n)
  =K_\mu''(s)\bigl(m-n\chi(s)\bigr).
\]
For nondegenerate probability measures \(\mu\) and \(\nu\) with finite third absolute moments, define the \textbf{nonlinearity coefficient} as
\begin{align}
 C_3(\mu,\nu)
 :=
 \frac{\kappa_3(\mu)}{\kappa_2(\mu)}
 +
 \frac{\kappa_3(\nu)}{\kappa_2(\nu)},
 \label{eq:nonlinearity-coefficient}
\end{align}
where \(\kappa_3(\eta)\) denotes the third cumulant of \(\eta\). For \(s\in\mathcal J\), differentiating
\eqref{eq:characteristic-ratio} gives
\begin{align}\label{eq:characteristic-ratio-derivative}
  -\frac{\dd}{\dd s}\log\chi(s)
    =
    \frac{K_\mu'''(s)}{K_\mu''(s)}
    +
    \frac{K_\nu'''(-s)}{K_\nu''(-s)}=
    C_3\bigl(\mu^{(s)},\nu^{(-s)}\bigr).
\end{align}

The next proposition shows that under \assref{C} we always have \(C_3(\mu,\nu)\geq 0\), and characterizes the boundary laws for which \(C_3(\mu,\nu)=0\); under \assref{APC}, strict positivity \(C_3(\mu,\nu)>0\) holds. Without \assref{C}, many other pairs \((\mu,\nu)\) satisfy \(C_3(\mu,\nu)=0\); see Remarks~\ref{rem:AR} and~\ref{rem:EW-scope}.

\begin{proposition}[Nonlinearity dichotomy]
\label{prop:cumulant-dichotomy}
Suppose that \(\mu\) and \(\nu\) are nondegenerate probability measures
with finite third absolute moments.
\begin{enumerate} [label=(\roman*), font=\normalfont]
\item
Assume \assref{C}. Then \(C_3(\mu,\nu)\geq0\). 

Moreover, 
the following conditions are equivalent: 
\begin{enumerate} [label=(\alph*), font=\normalfont]
    \item \(C_3(\mu,\nu)=0\);
    \item \(\theta_u\) is affine on \(\mathcal S\) for every \(u\in(0,1)\);
\item  \(\mu\) and \(\nu\) are Gaussian or,
up to the reflection \((x,y)\mapsto(-x,-y)\),
\begin{align}
 \mu=\Law(\tau_1+\Gamma_1),
 \qquad
 \nu=\Law(\tau_2-\Gamma_2),
 \label{eq:affine-gamma-laws}
\end{align}
where \(\tau_1,\tau_2\in\R\) and \(\Gamma_1,\Gamma_2\) are independent gamma
variables with common scale.
\end{enumerate}
\item
Under
\assref{APC}, 
\[
 C_3(\mu,\nu)>0.
\]
\end{enumerate}
\end{proposition}
\begin{proof}
(i) Assume \assref{C}. Let
\((X,Y)\sim\mu\otimes\nu\), \(V=X-Y\), and \(\rho=\Law(V)\).
Then \(\mathcal S=\operatorname{supp}\rho\) is a nontrivial closed
interval. Let \(U\sim\Unif(0,1)\), and set 
\[
\Theta(v):=\E[\theta_U(v)]=\E[X\mid V=v].
\] 
We first show that \(\Theta\) is finite, continuous, and convex on \(\mathcal S\). Since \(X\) is integrable, \(\theta_U(v_0)\) is integrable for at least one \(v_0\in\mathcal S\). By Lemma~\ref{lem:convexity-implies-monotonicity}, \assref{M} holds, so \(|\theta_U(v)-\theta_U(v_0)|\leq |v-v_0|\) for all \(v\in\mathcal S\). Hence \(\theta_U(v)\) is integrable for every \(v\in\mathcal S\), and taking expectations shows that \(\Theta\) is finite, \(1\)-Lipschitz, and convex on \(\mathcal S\).

If \(\ell=\inf\mathcal S\) is finite, write
\(\tau_1=\inf\supp\mu\) and \(\tau_2=\sup\supp\nu\) so that
\(\ell=\tau_1-\tau_2\). Noting that \(\tau_1 \le X = v+Y \le v + \tau_2\) when \(v = X-Y\), the continuity of \(\theta_u\) gives
\begin{align}\label{eq:conditional-endpoint-bounds}
  \tau_1\leq\theta_u(v)\leq\tau_1+v-\ell,
  \qquad u\in(0,1),\quad v\in\mathcal S.
\end{align}
Taking expectations in~\eqref{eq:conditional-endpoint-bounds} over \(u=U\sim\Unif(0,1)\) at $v=\ell$ gives \(\Theta(\ell)=\tau_1\).

Next, define the convex function
\[
 h(v)
 :=
 \frac{\Theta(v)-\kappa_1(\mu)}{\kappa_2(\mu)}
 +
 \frac{\Theta(v)-v-\kappa_1(\nu)}{\kappa_2(\nu)}.
\]
Since
\[
 h(V)
 =
 \E\!\left[
 \frac{X-\kappa_1(\mu)}{\kappa_2(\mu)}
 +
 \frac{Y-\kappa_1(\nu)}{\kappa_2(\nu)}
 \,\middle|\,V\right],
\]
conditional Jensen's inequality, together with the assumption that \(X\) and \(Y\) have finite third absolute moments, gives \(h(V)\in L^3\).
Together with \(V\in L^3\), H\"older's inequality yields 
\begin{equation} \label{eq:1+V2bd}
\E[(1+V^2)|h(V)|]<\infty.
\end{equation}
Furthermore, since \(X\) and \(Y\) are independent, \(\Cov(V,X)=\kappa_2(\mu)\) and \(\Cov(V,Y)=-\kappa_2(\nu)\), so
\begin{equation} \label{eq:Eh=EVh=0}
 \E[h(V)]=0,
 \quad \text{and}\quad
 \E[Vh(V)]
 =
 \frac{\Cov(V,X)}{\kappa_2(\mu)}
 +
 \frac{\Cov(V,Y)}{\kappa_2(\nu)}
 =0.
\end{equation}
Using~\eqref{eq:Eh=EVh=0} to center \(V\), and then independence of \(X\) and \(Y\),
we obtain
\begin{align} \label{eq:cumulant-convex-moment}
 \E[V^2h(V)]
 =
 \E\!\left[
 (V-\E[V])^2
 \left(
 \frac{X-\kappa_1(\mu)}{\kappa_2(\mu)}
 +
 \frac{Y-\kappa_1(\nu)}{\kappa_2(\nu)}
 \right)
 \right]
 =C_3(\mu,\nu).
\end{align}
Then, by convexity of \(h\) and \eqref{eq:1+V2bd}-\eqref{eq:Eh=EVh=0}, we may apply Lemma~\ref{lem:convex-orthogonality} to get 
\(C_3(\mu,\nu)\geq0\), with equality if and only if \(h(V)=0\)
almost surely; that is, if and only if 
\begin{align}\label{eq:cumulant-affine-regression}
  \Theta(v)
  =\E[X\mid V=v]
  &=
  \kappa_1(\mu)
  +
  \frac{\kappa_2(\mu)}
       {\kappa_2(\mu)+\kappa_2(\nu)}
  \bigl(v-\kappa_1(\mu)+\kappa_1(\nu)\bigr)
\end{align}
for \(\rho\)-almost every \(v\in\mathcal S\).

We turn to the proof of equivalence between (a)-(c). 

(a) \(\Longrightarrow\) (b): Assume (a).  Continuity of \(\Theta\) and \(\supp\rho=\mathcal S\) extend
\eqref{eq:cumulant-affine-regression} to every \(v\in\mathcal S\). Hence, \(\Theta\) is affine on \(\mathcal S\). For \(v,w\in\mathcal S\),
\[
 D_u(v,w)
 :=
 \frac{\theta_u(v)+\theta_u(w)}2
 -\theta_u\!\left(\frac{v+w}2\right)
\]
is nonnegative by convexity and has integral zero over \(u\in(0,1)\), because
\(\Theta\) is affine. Thus \(D_u(v,w)=0\) for almost every \(u\).
Lower quantiles are left-continuous in \(u\), so \(D_u(v,w)\) is
left-continuous and must vanish for every \(u\in(0,1)\).
Since \(v,w\) were arbitrary, each continuous function \(\theta_u\)
is affine on \(\mathcal S\), implying (b).

(b) \(\Longrightarrow\) (a): 
 Assume (b). Integrating \(\theta_u(v)\) over \(u \in (0,1)\) gives \(\Theta(v) = a + \beta v\) for some \(a,\beta \in \R\). 
 The coefficients \(a\) and \(\beta\) are determined by
\[
\E[\Theta(V)]=\kappa_1(\mu),
 \quad
 \Cov(\Theta(V),V)=\kappa_2(\mu),
 \quad\text{and}\quad
 \Var(V)=\kappa_2(\mu)+\kappa_2(\nu).
\]
The unique solution under these constraints is given by \eqref{eq:cumulant-affine-regression}, and
hence, \(h(V)=0\) and \(C_3(\mu,\nu)=0\) by
\eqref{eq:cumulant-convex-moment}, proving (a). 

(b) \(\Longrightarrow\) (c):
Assume (b), and write
\[
 \theta_u(v)=a_u+\beta_u v,
 \qquad u\in(0,1),\quad v\in\mathcal S.
\]
First, suppose that \(\mathcal S=\R\). For each fixed \(v\), the map
\(u\mapsto\theta_u(v)\) is nondecreasing since it is a quantile
function. Thus, for any \(0<u_1<u_2<1\),
\[
 0\leq\theta_{u_2}(v)-\theta_{u_1}(v)
 =a_{u_2}-a_{u_1}+(\beta_{u_2}-\beta_{u_1})v,
 \qquad v\in\R.
\]
Letting \(v\to\pm\infty\) gives \(\beta_{u_1}=\beta_{u_2}\). Hence
\(\beta_u\equiv p\) for some \(p \in \R\), and since we already proved (b) \(\Longrightarrow\) (a), comparing with
\eqref{eq:cumulant-affine-regression} gives
\[
 p=\frac{\kappa_2(\mu)}{\kappa_2(\mu)+\kappa_2(\nu)}\in(0,1).
\]
Since \(\theta_u(v)=a_u+ p v\), the linear forms
\((1- p)X+ p Y\) and \(V=X-Y\) are independent.
Indeed, \((1- p)X+ p Y=X- p V\), and for \(U\sim\Unif(0,1)\) independent of \(V\),
\[
 \Law(X- p V\mid V=v)
 =
 \Law\bigl(\theta_U(v)- p v\bigr)
 =
 \Law(a_U)
 \qquad\text{for \(\rho\)-almost every }v,
\]
which does not depend on \(v\). Since \(p \in (0,1)\), the Darmois-Skitovich theorem \cite[Theorem 3.1.1]{KLR} implies that \(X\) and
\(Y\) are Gaussian.

Suppose that \(\mathcal S\ne\R\). Since \(\mathcal S\) is a nonempty
closed interval (by \assref{C} and nondegeneracy), it has at least one finite endpoint.
If its left endpoint is not finite, simultaneous reflection
\((X,Y)\mapsto(-X,-Y)\) replaces \(\mathcal S\) by \(-\mathcal S\),
whose left endpoint is \(-\sup\mathcal S>-\infty\).
Reflection preserves independence. For \(v\in-\mathcal S\), reflecting the
original conditional kernel at \(-v\) gives the first marginal
\(\Law(-a_U+\beta_U v)\), where \(U\sim\Unif(0,1)\).
Since \(t\mapsto -a_{1-t}+\beta_{1-t}v=-\theta_{1-t}(-v)\) is
nondecreasing, the lower quantile of this law at \(u\) is the left
limit of this expression as \(t\uparrow u\). For each \(u\), the
resulting quantile is affine in \(v\) as a pointwise limit of affine
functions.
Thus, reflecting if necessary, we may assume that
\(\ell:=\inf\mathcal S>-\infty\).

Set
\[
 \tau_1=\inf\operatorname{supp}\mu,
 \qquad
 \tau_2=\sup\operatorname{supp}\nu,
 \qquad
 \ell=\tau_1-\tau_2,
\]
and define
\[
 \Gamma_1=X-\tau_1\geq0,
 \quad
 \Gamma_2=\tau_2-Y\geq0,
 \quad\text{and}\quad
 W=\Gamma_1+\Gamma_2=V-\ell.
\]
The endpoint bounds \eqref{eq:conditional-endpoint-bounds} give
\(\theta_u(\ell)=\tau_1\) and \(0\leq\beta_u\leq1\). Hence, 
\[
\theta_u(v) = \tau_1+\beta_u(v-\ell). 
\]
Substituting \(\theta_u(v)=\tau_1+\beta_u(v-\ell)\) into Proposition~\ref{prop:resampling}~(i) yields
\[
 (\Gamma_1,\Gamma_2)
 \stackrel{\mathrm d}{=}
 \bigl(\beta_UW,(1-\beta_U)W\bigr),
 \quad\text{where}\quad 
 U\sim\Unif(0,1),\quad U\text{ independent of }W.
\]
We first check that \(\Gamma_1,\Gamma_2>0\) almost surely. Write \(B=\beta_U \in [0,1]\), and work with the realization
\[
  \Gamma_1=BW,\qquad \Gamma_2=(1-B)W,
  \qquad B\text{ independent of }W.
\]
By the nondegeneracy assumption, we have \(\E[\Gamma_i]>0\). Thus, independence of \(B\) and \(W\), followed by independence of \(\Gamma_1\) and \(\Gamma_2\) gives
\begin{equation} \label{eq:EB(1-B)>0}
  \E[B(1-B)]
  =
  \frac{\E[\Gamma_1\Gamma_2]}{\E[W^2]}
  =
  \frac{\E[\Gamma_1]\E[\Gamma_2]}{\E[W^2]}
  >0.
\end{equation}
Since \(\{\Gamma_1=0\}=\{B=0\}\cup \{W=0\}\), we have \(\Gamma_2^k\one_{\{\Gamma_1=0\}}
  =
  W^k\one_{\{B=0\}}\) for \(k=1,2\). Taking expectations,
  \[
  \P(B=0)\E[W^k]=
    \E[\Gamma_2^k\one_{\{\Gamma_1=0\}}]=
    \P(\Gamma_1=0)\E[\Gamma_2^k]=
    \P(\Gamma_1=0)\E[(1-B)^k]\E[W^k].
\]
Dividing by \(\E[W^k]>0\) and subtracting the identities for
\(k=1\) and \(k=2\) yields
\[
  \P(\Gamma_1=0)\E[B(1-B)]=0.
\]
Hence, by \eqref{eq:EB(1-B)>0}, \(\Gamma_1>0\) almost surely. Interchanging the two
coordinates gives \(\Gamma_2>0\) almost surely.

Consequently, \(W=\Gamma_1+\Gamma_2\) is independent of
\(\Gamma_1/\Gamma_2 =  B/(1-B)\). Lukacs' theorem \cite{Lukacs55} implies
that \(\Gamma_1\) and \(\Gamma_2\) have gamma distributions with a common scale.
Thus \((\mu,\nu)\) satisfies~\eqref{eq:affine-gamma-laws} up to the simultaneous reflection \((x,y)\mapsto(-x,-y)\), so (c) holds.

(c) \(\Longrightarrow\) (a):
For Gaussian laws, \(\kappa_3(\mu)=\kappa_3(\nu)=0\).
For the gamma pair \eqref{eq:affine-gamma-laws}, with
common scale \(q>0\),
\[
  \frac{\kappa_3(\mu)}{\kappa_2(\mu)}=2q,
  \qquad
  \frac{\kappa_3(\nu)}{\kappa_2(\nu)}=-2q.
\]
Hence \(C_3(\mu,\nu)=0\). Simultaneous reflection gives
\(C_3(\widehat\mu,\widehat\nu)=-C_3(\mu,\nu)=0\). This completes the equivalence of
(a), (b), and (c).

(ii)
By Lemma~\ref{lem:convexity-hierarchy},
\assref{APC} implies
\assref{C}, so (i) gives \(C_3(\mu,\nu)\ge0\).
Suppose that \(C_3(\mu,\nu)=0\). Then every \(\theta_u\) is affine.
In each of the two families identified in (i), the slope \(\beta_u\) of \(\theta_u(v)=a_u+\beta_u v\) lies in \((0,1)\): \(\beta_u\) is constant in the Gaussian case and equals \(F_B^{\leftarrow}(u)\) or \(F_B^{\leftarrow}(1-u)\) for a beta random variable \(B\) in the gamma case (see Remark~\ref{rem:affine-averaging-models} below).

Fix \(u\in (0,1)\) and write
\[
 \theta_u(v)=a+p\,v,\qquad 0<p<1.
\]
Since \(\mathcal S\) is a nontrivial interval, we may fix
\(v<w\) in \(\mathcal S\) and set \(h=w-v>0\). Then,
\[
 \mathcal B_{r,u}(v,w)
 =(1-p)e^{-rph}+pe^{r(1-p)h},
\]
and Taylor expansion at \(r=0\) gives
\[
 \lim_{r\downarrow0}
 \frac{\log\mathcal B_{r,u}(v,w)}{r^2}
 =\frac12p(1-p)h^2>0.
\]
Since \([\log(1/r)]^2\to\infty\) as \(r\downarrow0\), the fixed
pair \((v,w)\) satisfies\(-[\log(1/r)]^2\leq v\leq w\) in \assref{APC}
for all sufficiently small \(r\). Hence,
\[
  \frac{\log\mathcal B_{r,u}(v,w)}{r^2}
  \leq C_{\mathrm{APC}}\,r\longrightarrow0,
\]
a contradiction. Therefore \(C_3(\mu,\nu)>0\).
\end{proof}

\begin{remark}[Relation to the directed polymer literature]
The quantity that appears in the polymer literature is the
unnormalized coefficient
\[
 \kappa_2(\mu)\kappa_2(\nu)C_3(\mu,\nu)
 =
 \kappa_3(\mu)\kappa_2(\nu)
 +
 \kappa_2(\mu)\kappa_3(\nu).
\]
For the log-gamma polymer, the comparison of \(\chi(s)\) and \(\Delta_s(m,n)\) across nearby tilts appears in the proof of
\cite[Lemma~5.4]{Sepp12}.
Chaumont and Noack prove strict positivity of this coefficient
for the log-gamma, strict-weak, beta, and inverse-beta polymers
in \cite[Lemma~C.2]{CN18}, using the polygamma inequality in
\cite[Lemma~C.1]{CN18}.
Landon and Sosoe invoke this result in \cite[Lemma~4.2]{LS23},
including its uniform positivity on compact parameter sets.
\qedex \end{remark}

\begin{remark}[The affine averaging models]
\label{rem:affine-averaging-models} 
For the gamma pair \eqref{eq:affine-gamma-laws}, let
\[
 B_{m,n}=F_B^{\leftarrow}(U_{m,n}),\qquad B\sim \operatorname{Beta}(\alpha_1,\alpha_2),
\]
where \(\alpha_1,\alpha_2\) are the shape parameters of
\(\Gamma_1,\Gamma_2\), and \(\ell=\tau_1-\tau_2\). 
The bulk weights are i.i.d. and independent of the boundary data,
and the height recursion becomes
\[
 H_{m,n}
 =(1-B_{m,n})H_{m-1,n}+B_{m,n}H_{m,n-1}
   +\tau_1-B_{m,n}\ell.
\]
Subtracting the deterministic term
\(m\tau_1+n\tau_2\) gives a pure averaging recursion:
\[
 \widetilde H_{m,n}
 =(1-B_{m,n})\widetilde H_{m-1,n}
   +B_{m,n}\widetilde H_{m,n-1},
 \qquad
 \widetilde H_{m,n}:=H_{m,n}-m\tau_1-n\tau_2.
\]
With time coordinate \(m+n\) and space coordinate \(m\), the bulk rule is that of a nearest-neighbor random average process \cite{FF98}; the two axes provide the boundary values for the quadrant model.

The Gaussian model has deterministic averaging weights and
independent additive Gaussian noise, see Example \ref{ex:gaussian}.

In both families the characteristic ratio is constant:
\[
 \chi(s)=
 \begin{cases}
 \alpha_2/\alpha_1, & \text{for the gamma pair},\\
 \sigma_2^2/\sigma_1^2, & \text{for the Gaussian pair},
 \end{cases}
 \qquad s\in\mathcal J.
\]
These affine recursions connect the case \(C_3(\mu,\nu)=0\) to the Edwards-Wilkinson universality class. For the corresponding full-line random average process with stationary i.i.d. initial increments, Gaussian fluctuations of order \(N^{1/4}\) on spatial scale \(N^{1/2}\) around the characteristic direction are proved in~\cite{BRS06}; see also~\cite{FF98,SZ17}. Those results concern full-line initial-value dynamics rather than the quadrant model studied here.

In both models, the transition probabilities \(p_{i,j}\) depend only on \(U_{i,j}\), so \(\Q_{m,n}\) is independent of the boundary increments. Conditional on the bulk uniforms, \(H_{m,n}\) is affine in \((X_{k,0})_{k=1}^m\) and \((Y_{0,\ell})_{\ell=1}^n\), with coefficients \(\Q_{m,n}(\tau_X\geq k)\) and \(\Q_{m,n}(\tau_Y\geq \ell)\), respectively. Taking covariances with \(H_{m,0}\) and \(H_{0,n}\) gives
\[
  \Cov(H_{m,n},H_{m,0})
    =\kappa_2(\mu)\E[\E_{\Q_{m,n}}[\tau_X]]\quad\text{and}\quad 
  \Cov(H_{m,n},H_{0,n})
    =\kappa_2(\nu)\E[\E_{\Q_{m,n}}[\tau_Y]],
\]
so~\eqref{eq:variance-exit-lengths} holds with \(R^X_{m,n}=R^Y_{m,n}=0\).
\qedex \end{remark}

\begin{remark}
\label{rem:chi-dichotomy}
Suppose that \(\mu,\nu\) are nondegenerate, that \assref{C} holds, and
that \(\mathcal J\ne\emptyset\). Fix \(s_0\in\mathcal J\). At every
\(s\in\mathcal J\), the laws $\mu^{(s)}$ and $\nu^{(-s)}$  have finite moments of all orders.
By Corollary~\ref{cor:opposite-tilts}, they have the same update map
and difference support as the original pair. Hence
Proposition~\ref{prop:cumulant-dichotomy} (i) gives
\[
\begin{aligned}
 C_3\bigl(\mu^{(s)},\nu^{(-s)}\bigr)=0
 \iff \text{every \(\theta_u\) is affine on \(\mathcal S\)}\iff C_3\bigl(\mu^{(s_0)},\nu^{(-s_0)}\bigr)=0.
\end{aligned}
\]
By \eqref{eq:characteristic-ratio-derivative}, \(\chi\) is therefore
constant on \(\mathcal J\) when every \(\theta_u\) is affine on \(\mathcal S\)and satisfies
\(\chi'(s)<0\) throughout \(\mathcal J\) otherwise. 
\qedex \end{remark}

\section{Affine regression and Edwards-Wilkinson scaling}
\label{sec:EW}

In this section, we study the Edwards-Wilkinson regime under the affine-regression assumption that \(\E[X\mid X-Y]\) is an affine function of \(X-Y\), which is strictly weaker than requiring every local update \(\theta_u\) to be affine as in Proposition~\ref{prop:cumulant-dichotomy}. We first characterize this property in terms of the cumulants of \(\mu\) and \(\nu\) when exponential moments exist near zero. We then show that under \assref{AR} and finite second moments, without any monotonicity or convexity assumption, the variance \(\Var(H_{m,n})\) satisfies a closed linear recursion whose exact solution is of order $(m+n)^{1/2}$ along the characteristic direction.

Throughout this section, \(\mu\) and \(\nu\) are nondegenerate laws with
finite second moments, \((X,Y)\sim\mu\otimes\nu\), \(V=X-Y\), and
\(\rho=\Law(V)\) so that 
\[
\kappa_1(\rho) = \kappa_1(\mu)-\kappa_1(\nu)\quad\text{and}\quad \kappa_2(\rho)=\kappa_2(\mu)+\kappa_2(\nu).
\] We also write
\begin{align}
 p:= \frac{\kappa_2(\mu)}{\kappa_2(\rho)}\in(0,1).
 \label{eq:EW-p}
\end{align}

\begin{assumption}[Affine regression]{AR}
\label{AR}
The conditional mean of \(X\) given \(V\) is affine: 
\begin{align}
\E[X\mid V]
 =
 \kappa_1(\mu)
 +
 p
 \bigl(V-\kappa_1(\rho)\bigr)
 \quad\text{almost surely}.
 \label{eq:EW-affine-regression}
\end{align}
\end{assumption}
The coefficients in \eqref{eq:EW-affine-regression} are uniquely determined by the first and second moments. Indeed, if \(\E[X\mid V]=a+b\,V\), then 
\[
\kappa_1(\mu) = \mathbb E[X] = a + b\,\E[V] = a + b\,\kappa_1(\rho),
\]
and, by independence of \(X\) and \(Y\), 
\[
\kappa_2(\mu) = \Var(X) = \Cov(X,V) = \Cov(\E[X\mid V],V) = b\Var(V) = b\,\kappa_2(\rho).
\]
Solving these identities gives \eqref{eq:EW-affine-regression}.
Since \(\theta_U(v)\) has law
\(\Law(X\mid V=v)\) when \(U\sim\Unif(0,1)\), \assref{AR} is a
condition on the averaged update:
\begin{align}
 \E[\theta_U(v)]=\kappa_1(\mu)
 +
 p
 \bigl(v-\kappa_1(\rho)\bigr)
 \qquad\text{for \(\rho\)-almost every }v.
 \label{eq:EW-averaged-update}
\end{align}
In particular, \assref{AR} holds whenever every \(\theta_u\) is affine.

\begin{remark}\label{rem:AR}
Affinity of every local update \(\theta_u\), as in
Proposition~\ref{prop:cumulant-dichotomy} (i)(b),
implies \assref{AR}, but the converse fails in general.
For example, let \(\mu=\nu=\Unif(0,1)\). Then \(\mathcal S=[-1,1]\), and 
\[
  \theta_u(v)=
  \begin{cases}
    u(1+v),&v\in[-1,0],\\
    u(1-v)+v,&v\in(0,1].
  \end{cases}
\]
Thus, \(\theta_u\) is not affine unless \(u=1/2\). Observe also that \assref{C} fails for this example.
Nevertheless, \assref{AR} holds:
\[
  \E[X\mid V]
  =\int_0^1\theta_u(V)\,\dd u
  =\frac{1+V}{2}. \tag*{\(\triangle\)}
\]
\end{remark}

\subsection{A cumulant characterization}

For a law \(\eta\) with \(0\in\operatorname{int}\mathcal{D}(\eta)\) and \(Z\sim\eta\), recall from \eqref{eq:tilts} that its cumulant generating function \(K_\eta(t)=\log\E[e^{tZ}]\) is analytic near \(0\), with \(i\)th cumulant \(\kappa_i(\eta):=K_\eta^{(i)}(0)\). For the centered variable, we write
\[
  \overline K_\eta(t)
  :=\log\E\!\left[e^{t(Z-\E[Z])}\right]
  =K_\eta(t)-\kappa_1(\eta)t
  =\sum_{i\geq2}\frac{\kappa_i(\eta)}{i!}t^i.
\]

Recall from Proposition~\ref{prop:symmetries} the reflected law
\(\widehat\nu(B)=\nu(-B)\), which is the law of \(-Y\). Thus
\(K_{\widehat\nu}(t)=K_\nu(-t)\) and
\(\kappa_i(\widehat\nu)=(-1)^i\kappa_i(\nu)\). For \(i\ge3\), put
\begin{equation} \label{Ck_def}
 C_i(\mu,\nu):=
 \frac{\kappa_i(\mu)}{\kappa_2(\mu)}
 -\frac{\kappa_i(\widehat\nu)}{\kappa_2(\widehat\nu)}
 =\frac{\kappa_i(\mu)}{\kappa_2(\mu)}
 +(-1)^{i+1}\frac{\kappa_i(\nu)}{\kappa_2(\nu)}.
\end{equation}
For \(i=3\), this is the nonlinearity coefficient
\eqref{eq:nonlinearity-coefficient}.

\begin{proposition}[Cumulant characterization of affine regression]
\label{prop:EW-affine-regression}
Assume \(0\in\operatorname{int}(\mathcal{D}(\mu)\cap\mathcal{D}(\nu))\). The following are equivalent: 
\begin{enumerate} [label=(\roman*), font=\normalfont]
 \item \assref{AR} holds.

 \item There exists \(r>0\) such that
 \begin{align}
  \overline{K}_{\widehat\nu}(t)=r\,\overline{K}_\mu(t)
  \qquad\text{for all \(t\) in a neighborhood of zero.}
  \label{eq:EW-cgf-relation}
 \end{align}

 \item \(C_k(\mu,\nu)=0\) for every \(k\ge3\).
\end{enumerate}
\end{proposition}

\begin{proof}
Fix \(\delta>0\) such that \(M_\mu\) and \(M_\nu\) are finite on
\((-\delta,\delta)\). On this interval, \(K_\mu\) and \(K_\nu\) are analytic and \(K_\rho(t)=K_\mu(t)+K_\nu(-t)\) by
independence.

For Borel \(B\subset\R\), define
\[
 \lambda(B):=
 \E\Bigl[\bigl(X-\kappa_1(\mu)-p\bigl(V-\kappa_1(\rho)\bigr)\bigr)
 \one_{\{V\in B\}}\Bigr].
\]
This is a finite signed measure, and, by the definition of conditional expectation, \assref{AR} holds if
and only if \(\lambda\equiv0\). Independence gives, for \(|t|<\delta\),
\[
 \frac{\E[Xe^{tV}]}{M_\rho(t)}=K_\mu'(t),
 \qquad
 \frac{\E[Ve^{tV}]}{M_\rho(t)}=K_\mu'(t)-K_\nu'(-t).
\]
Since \(\overline{K}_{\widehat\nu}'(t)=\kappa_1(\nu)-K_\nu'(-t)\) and
\(\kappa_1(\rho)=\kappa_1(\mu)-\kappa_1(\nu)\), it follows that
\begin{align}
 \frac{1}{M_\rho(t)}\int_{\R}e^{tv}\,\lambda(\dd v)
 =(1-p)\,\overline{K}_\mu'(t)-p\,\overline{K}_{\widehat\nu}'(t),
 \qquad |t|<\delta.
 \label{eq:EW-regression-transform}
\end{align}

The bilateral Laplace transform of \(\lambda\) is analytic in the strip
\(\{z\in\mathbb C:|\operatorname{Re}z|<\delta\}\). If it vanishes on
\((-\delta,\delta)\), it vanishes on the imaginary axis, so the Fourier
transform of \(\lambda\) vanishes and \(\lambda=0\). Hence (i)
holds if and only if the right side of
\eqref{eq:EW-regression-transform} vanishes near zero. Since
\(\overline{K}_\mu(0)=\overline{K}_{\widehat\nu}(0)=0\), this is equivalent to
\((1-p)\overline{K}_\mu=p\overline{K}_{\widehat\nu}\) near zero, which is
(ii) with \(r=(1-p)/p\). 

Both sides of \eqref{eq:EW-cgf-relation} are analytic near
zero, vanish together with their first derivatives at zero, and have
Taylor coefficients \(\kappa_i(\widehat\nu)/i!\) and \(r\,\kappa_i(\mu)/i!\)
for \(i\ge2\). Thus (ii) is equivalent to
\(\kappa_i(\widehat\nu)=r\,\kappa_i(\mu)\) for all \(i\ge2\). The case \(i=2\)
fixes \(r=(1-p)/p\). For \(i\ge3\), dividing by
\(\kappa_2(\widehat\nu)=r\kappa_2(\mu)\) gives \(C_i(\mu,\nu)=0\).
Conversely, (iii) with \(r=\kappa_2(\nu)/\kappa_2(\mu)\) yields
\(\kappa_i(\widehat\nu)=r\,\kappa_i(\mu)\) for all \(i\ge 2\), and hence~\eqref{eq:EW-cgf-relation}.
\end{proof}

\begin{remark}[Scope of affine regression]
\label{rem:EW-scope}
Condition (ii) states that, near \(t=0\), the Laplace transform
of the centered reflected law \(\widehat\nu\) is the \(r\)th power of that
of the centered law \(\mu\):
\[
 M_\nu(-t)\,e^{\kappa_1(\nu)t}
 =\bigl(M_\mu(t)\,e^{-\kappa_1(\mu)t}\bigr)^{r}.
\]
Without convexity, the affine-regression class is much larger than the two families in Proposition \ref{prop:cumulant-dichotomy}~(i)(c). For example, if \(X\) and \(-Y\) have the same law, symmetry gives \(\E[X\mid X-Y]=(X-Y)/2\), so \assref{AR} holds with \(p=1/2\). The identity \(\E[X\mid X-Y]=(X-Y)/2\) itself requires only \(\E[|X|]<\infty\) (whereas \eqref{eq:EW-affine-regression} uses \(p=\kappa_2(\mu)/\kappa_2(\rho)\)).
\qedex \end{remark}

\subsection{An exact variance formula}

In this subsection, we assume only \assref{AR}
and finite second moments of \(\mu\) and \(\nu\).

\begin{proposition}[Exact variance formula]
\label{prop:EW-variance}
Assume \assref{AR}, and set \(v_{m,n}:=\Var(H_{m,n})\). Then
\[
 v_{m,n}=(1-p)\,v_{m-1,n}+p\,v_{m,n-1},
 \qquad m,n\ge1,
\]
with boundary values
\[
 v_{m,0}=m\,\kappa_2(\mu),
 \qquad
 v_{0,n}=n\,\kappa_2(\nu).
\]
Consequently, for all \(m,n\ge0\),
\begin{align}
 v_{m,n}=\kappa_2(\rho)\,\E\bigl[\,|B_{m+n}-n|\,\bigr],
 \label{eq:EW-binomial-variance}
\end{align}
where \(B_k\sim\operatorname{Bin}(k,p)\) for \(k\geq0\),
with \(B_0=0\).
\end{proposition}

\begin{proof}
Fix \(m,n\ge1\). By construction,
\[
 H_{m,n}=H_{m-1,n}+X_{m,n},
 \qquad
 H_{m,n-1}=H_{m-1,n}+V_{m,n},
 \qquad
 X_{m,n}=\theta_{U_{m,n}}(V_{m,n}).
\]
The uniform variable \(U_{m,n}\) is independent of
\((H_{m-1,n},H_{m,n-1})\), and \(V_{m,n}\sim\rho\) by
Proposition~\ref{prop:stationarity}. Hence
\eqref{eq:EW-averaged-update} gives
\[
 \E\bigl[X_{m,n}\mid H_{m-1,n},H_{m,n-1}\bigr]
 =\kappa_1(\mu)+p\bigl(V_{m,n}-\kappa_1(\rho)\bigr)
 \qquad\text{almost surely},
\]
and hence,
\[
 \Cov(H_{m-1,n},X_{m,n})=p\,\Cov(H_{m-1,n},V_{m,n}).
\]
Comparing the variance of both sides of
\(H_{m,n-1}=H_{m-1,n}+V_{m,n}\) gives
\[
v_{m,n-1} = v_{m-1,n}+2\Cov(H_{m-1,n},V_{m,n})+\kappa_2(\rho). 
\]
Using \(H_{m,n}=H_{m-1,n}+X_{m,n}\) and the two preceding displays, we obtain
\begin{align*}
  v_{m,n}
  &=v_{m-1,n}+\kappa_2(\mu)
    +2\Cov(H_{m-1,n},X_{m,n})\\
  &=v_{m-1,n}+\kappa_2(\mu)
    +2\,p\,\Cov(H_{m-1,n},V_{m,n})\\
  &=v_{m-1,n}+\kappa_2(\mu)
    +p\bigl(v_{m,n-1}-v_{m-1,n}-\kappa_2(\rho)\bigr)\\
  &=(1-p)v_{m-1,n}+p\,v_{m,n-1},
\end{align*}
where the last equality uses
\(p\,\kappa_2(\rho)=\kappa_2(\mu)\).
The boundary values follow from independence of the boundary increments.

To solve the recursion, set
\(h_{m,n}:=\kappa_2(\rho)\E[|B_{m+n}-n|]\). Write \(B_{m+n}=B_{m+n-1}+\zeta\), where \(B_{m+n-1}\) and \(\zeta\) are independent 
with \(\P(\zeta=1)=p=1-\P(\zeta=0)\). Conditioning on
\(\zeta\) gives
\begin{align*}
 h_{m,n}
& =(1-p)\,\kappa_2(\rho)\E\bigl[|B_{m+n-1}-n|\bigr]
 +p\,\kappa_2(\rho)\E\bigl[|B_{m+n-1}-(n-1)|\bigr]
 \\
 &=(1-p)\,h_{m-1,n}+p\,h_{m,n-1}.
\end{align*}
On the axes, \(0\le B_m\) and \(B_n\le n\), so
\[
 h_{m,0}=\kappa_2(\rho)\,m\,p=m\,\kappa_2(\mu),
 \qquad
 h_{0,n}=\kappa_2(\rho)\,n(1-p)=n\,\kappa_2(\nu).
\]
Induction on \(m+n\) gives \(h_{m,n}=v_{m,n}\), which gives
\eqref{eq:EW-binomial-variance}. 
\end{proof}

Recall that \(\Delta_0(m,n)
  =
  m\,\kappa_2(\mu)-n\,\kappa_2(\nu)\).

\begin{corollary}[Variance along the characteristic direction]
\label{cor:EW-characteristic}
Let \(\mu,\nu\) be nondegenerate laws with finite second moments
satisfying \assref{AR}. There is a constant \(C<\infty\) such that, for \(m,n\geq1\),
\begin{align}\label{eq:EW-sharp}
  \left|\Var(H_{m,n})
    -\sqrt{\frac{2\kappa_2(\mu)\kappa_2(\nu)(m+n)}{\pi}}\right|
  \leq C\frac{1+\Delta_0(m,n)^2}{\sqrt{m+n}}.
\end{align}
\end{corollary}
\begin{proof}
Write \(L=m+n\), \(q=1-p\), and denote
\[
  g(c):=\E[|B_L-c|],
  \qquad B_L\sim\operatorname{Bin}(L,p).
\]
By \eqref{eq:EW-binomial-variance},
\(\Var(H_{m,n})=\kappa_2(\rho)g(n)\).

We first use De Moivre's identity
\cite[(1.1)]{DiaconisZabell91}, in the form
\[
  g(Lp)=2\,L\,p\,q\,\P(B_{L-1}=\lfloor Lp\rfloor).
\]
Since \(\lfloor Lp\rfloor=(L-1)p+O(1)\), Stirling's formula
yields 
\[
  \P(B_{L-1}=\lfloor Lp\rfloor) 
  = \binom{L-1}{\lfloor Lp\rfloor} p^{\lfloor Lp\rfloor} q^{L-1-\lfloor Lp\rfloor}
  =\frac{1+O(L^{-1})}{\sqrt{2\pi Lpq}}.
\]
Consequently,
\begin{align}\label{eq:gLp}
  g(Lp)=\sqrt{\frac{2Lpq}{\pi}}+O(L^{-1/2}).
\end{align}

It remains to compare \(g(n)\) with \(g(Lp)\).
The function \(g\) is absolutely continuous, and
\[
  g'(c)=2\P(B_L<c)-1,\qquad c\notin\Z.
\]
By the Berry-Esseen bound, we have 
\[
  \left|
    \P(B_L<c)-\Phi\!\left(\frac{c-Lp}{\sqrt{Lpq}}\right)
  \right|
  \leq \frac{C}{\sqrt{L}},
\]
where \(\Phi\) is the standard normal CDF.
Since \(\Phi(0)=1/2\) and its density is bounded by
\((2\pi)^{-1/2}\),
\[
  \left|\Phi(x)-\frac12\right|
  =
  \left|\int_0^x\frac{e^{-t^2/2}}{\sqrt{2\pi}}\,\dd t\right|
  \leq\frac{|x|}{\sqrt{2\pi}}.
\]
Consequently, for \(c\notin\Z\), 
\begin{align*}
  |g'(c)|
  =2\left|\P(B_L<c)-\frac12\right|
  \leq\frac{C(1+|c-Lp|)}{\sqrt L},
\end{align*}
where \(C\) depends only on \(p\in(0,1)\).
Integrating
\[
  |g(n)-g(Lp)|
  \leq
  \int_{\min\{n,Lp\}}^{\max\{n,Lp\}}|g'(c)|\,\dd c
  \leq
  \frac{C_p}{\sqrt L}
  \left(|n-Lp|+\frac{(n-Lp)^2}{2}\right).
\]
Combining with \eqref{eq:gLp} and using
\[
  \kappa_2(\rho)\sqrt{Lpq}
    =\sqrt{\kappa_2(\mu)\kappa_2(\nu)L},
  \qquad
  \kappa_2(\rho)(Lp-n)=\Delta_0(m,n),
\]
gives \eqref{eq:EW-sharp}.
\end{proof}

\subsection{Path exit points}
\label{subsec:affine-exits}

We now impose \assref{M} and assume that \(\rho\) has no
singular-continuous part. These additional hypotheses
allow us to apply Lemma~\ref{lem:slope-averaging} to \(p_{i,j}\) in Definition~\ref{def:Q}.

\assref{AR} then gives \(\E[p_U(v)]=p\) for $\rho$-almost every $v$, as shown in~\eqref{eq:AR-mean-slope} below.
Let \(\P_{m,n}:=\E[\Q_{m,n}]\) denote the annealed
path measure.

\begin{lemma}[Annealed path law]
\label{lem:AR-annealed-path}
Let \(\mu,\nu\) be nondegenerate laws with finite second
moments satisfying \assref{M} and \assref{AR}.
Suppose that \(\rho\) has no singular-continuous part.
Then, for every \(m,n\geq0\) and \(\pi\in\Pi_{m,n}\),
\begin{align}\label{eq:AR-annealed-path}
  \P_{m,n}(\pi)
  =(1-p)^{m-\tau_X(\pi)}p^{n-\tau_Y(\pi)},
\end{align}
where \(p=\kappa_2(\mu)/\kappa_2(\rho)\).
\end{lemma}

\begin{proof}
Let \(\Theta\) be the averaged update in
\eqref{eq:averaged-update}. By \assref{AR},
\[
  \Theta(v)
  =\kappa_1(\mu)+p\bigl(v-\kappa_1(\rho)\bigr)
\]
for \(\rho\)-almost every \(v\).
Lemma~\ref{lem:slope-averaging} gives continuity of
\(\Theta\) on \(\mathcal S\). Since a set of full
\(\rho\)-measure is dense in \(\mathcal S=\supp\rho\),
the equality extends to every \(v\in\mathcal S\).
Affine interpolation preserves this affine function,
so
\[
  \bar\Theta(v)
  =\kappa_1(\mu)+p\bigl(v-\kappa_1(\rho)\bigr),
  \qquad v\in\operatorname{conv}\mathcal S.
\]
Consequently, \(D^+\Theta(v)=p\) at every support point.
Applying \eqref{eq:slope-averaging}, we obtain for \(U\sim\Unif(0,1)\),
\begin{align}\label{eq:AR-mean-slope}
\E[p_U(v)]
  =D^+\Theta(v)=p
  \qquad\text{for \(\rho\)-almost every }v.
\end{align}

Let \(\mathcal F_k\) be the sigma algebra generated by all boundary
increments and the bulk uniforms \(U_{i,j}\) with
\(i+j\leq k\). For every \(i,j\geq1\), \(V_{i,j}\)
is \(\mathcal F_{i+j-1}\)-measurable, whereas \(U_{i,j}\)
is independent of \(\mathcal F_{i+j-1}\). Since
\(V_{i,j}\sim\rho\) and \(p_{i,j}=p_{U_{i,j}}(V_{i,j})\),  \eqref{eq:AR-mean-slope} gives
\[
  \E[p_{i,j}\mid\mathcal F_{i+j-1}]
  =p
  \qquad\text{almost surely}.
\]

We argue by induction on \(m+n\).
When \(\min\{m,n\}=0\), the path is unique and both
sides of \eqref{eq:AR-annealed-path} equal one.
For \(m,n\geq1\), fix \(\pi\in\Pi_{m,n}\) and let \(\pi'\)
be obtained by deleting its last edge.
If that edge is \((m,n-1)\to(m,n)\), then
\(\Q_{m,n-1}(\pi')\) is
\(\mathcal F_{m+n-1}\)-measurable, and
\begin{align*}
  \P_{m,n}(\pi)
  =\E[\Q_{m,n-1}(\pi')p_{m,n}]
  =\E\!\left[
      \Q_{m,n-1}(\pi')
      \E[p_{m,n}\mid\mathcal F_{m+n-1}]
    \right]  =p\,\P_{m,n-1}(\pi').
\end{align*}
If the last edge is \((m-1,n)\to(m,n)\), the same
argument gives
\[
  \P_{m,n}(\pi)
  =(1-p)\P_{m-1,n}(\pi').
\]
The induction hypothesis
therefore gives \eqref{eq:AR-annealed-path}.
\end{proof}

\begin{corollary}
\label{cor:affine-exits}
Let \(\mu,\nu\) satisfy the hypotheses of
Lemma~\ref{lem:AR-annealed-path}.
As \(L=m+n\to\infty\) through endpoints satisfying
\(\Delta_0(m,n)=o(\sqrt L)\), we have, under \(\P_{m,n}\),
\[
  \frac{(\tau_X,\tau_Y)}{\sqrt L}
  \Longrightarrow
  \left(
    \sqrt{\frac{\kappa_2(\nu)}{\kappa_2(\mu)}}\,Z_+,
    \sqrt{\frac{\kappa_2(\mu)}{\kappa_2(\nu)}}\,Z_-
  \right),
  \qquad Z\sim\mathcal N(0,1),
\]
where \(z_+=\max\{z,0\}\) and \(z_-=\max\{-z,0\}\).
\end{corollary}

\begin{proof}
Write \(q=1-p\).

By Lemma~\ref{lem:AR-annealed-path}, a random path with law \(\P_{m,n}\) can be constructed using an i.i.d.\ sequence \((\zeta_i)_{i\geq1}\) of \(\operatorname{Bernoulli}(p)\)
variables. Starting at \((m,n)\), move south when
\(\zeta_i=1\) and west otherwise until the path reaches
an axis, then follow that axis to \((0,0)\).
Continue the Bernoulli sequence after the path reaches
an axis, and set
\(B_j:=\sum_{i=1}^j\zeta_i\sim\operatorname{Bin}(j,p)\).
The boundary exit probabilities can therefore be written as
\begin{align*}
  \P_{m,n}(\tau_X\geq k)
    &=\P(B_{L-k}\geq n),
    \qquad 1\leq k\leq m,\\
  \P_{m,n}(\tau_Y\geq\ell)
    &=\P(B_{L-\ell}\leq n-\ell),
    \qquad 1\leq\ell\leq n.
\end{align*}
Since
\[
  Lp-n=\frac{\Delta_0(m,n)}{\kappa_2(\rho)}=o(\sqrt L),
\]
we have \(m/L\to q\) and \(n/L\to p\).
For \(x,y>0\), put
\(k_L=\lceil x\sqrt L\rceil\) and
\(\ell_L=\lceil y\sqrt L\rceil\). Since \(n-Lp=o(\sqrt L)\), the central limit theorem therefore gives
\begin{align*}
  \P_{m,n}(\tau_X\geq k_L)
  &=
  \P\left(
    \frac{B_{L-k_L}-(L-k_L)p}
         {\sqrt{(L-k_L)pq}}
    \geq
    \frac{n-(L-k_L)p}
         {\sqrt{(L-k_L)pq}}
  \right)\to
  1-\Phi\!\left(\sqrt{p/q}\,x\right),\\[4pt]
  \P_{m,n}(\tau_Y\geq\ell_L)
  &=
  \P\left(
    \frac{B_{L-\ell_L}-(L-\ell_L)p}
         {\sqrt{(L-\ell_L)pq}}
    \leq
    \frac{n-\ell_L-(L-\ell_L)p}
         {\sqrt{(L-\ell_L)pq}}
  \right)\to
  \Phi\!\left(-\sqrt{q/p}\,y\right),
\end{align*}
where \(\Phi\) is the standard normal CDF. Since \(\tau_X\tau_Y=0\), the events \(\{\tau_X \ge x\sqrt L\}\) and \(\{\tau_Y \ge y\sqrt L\}\) are disjoint for \(x,y>0\). Hence, for every \(x,y>0\), asd $L\to\infty$,
\begin{multline*}
  \P_{m,n}\bigl(\tau_X < x\sqrt L,\,\tau_Y < y\sqrt L\bigr)
  = 1 - \P_{m,n}\bigl(\tau_X \ge k_L\bigr) - \P_{m,n}\bigl(\tau_Y \ge \ell_L\bigr) \\
  \to \Phi\!\left(\sqrt{p/q}\,x\right) - \Phi\!\left(-\sqrt{q/p}\,y\right)
  = \P\left(\sqrt{q/p}\,Z_+ < x,\,\sqrt{p/q}\,Z_- < y\right).
\end{multline*}
Since \(q/p=\kappa_2(\nu)/\kappa_2(\mu)\), this gives the claimed joint convergence.
\end{proof}

\section{Moderate deviations under polymer convexity}
\label{sec:moderate-deviations}

In this section, we prove matching upper and lower bounds for the upper tail of the centered stationary height  \(\overline{H}_{m,n}:=H_{m,n}-\E[H_{m,n}]\) in the characteristic window under \assref{PC}. Adapting the boundary-tilt method of \cite[Sections~4 and 5]{LS23}, we combine the exit-point and boundary comparisons from \assref{PC} with Proposition~\ref{prop:rains-ejs} to bound the exponential moments of \(\overline{H}_{m,n}\) from both sides, which yields the upper-tail estimate~\eqref{eq:upper-tail} via \cite[Proposition~A.1]{LS23}.

As shown in Appendix~\ref{app:examples-curvature}, these hypotheses apply beyond the four classical beta-gamma polymers, including the Kummer-beta model, perturbed-beta models in their polymer-convex regime, and suitable members of the function-parametrized family.

\begin{theorem}[Upper-tail moderate deviations]
\label{thm:tails}
Let \(\mu\) and \(\nu\) be nondegenerate probability laws satisfying
\assref{PC}, and suppose that
\begin{equation} \label{eq:0in_interior}
  0\in\operatorname{int}
    \bigl(\mathcal{D}(\mu)\cap\mathcal{D}(\nu)\bigr).
\end{equation}
Fix constants \(0<c_0\leq C_0\) and \(A\geq0\).
Then, there are constants \(c,C>0\) (depending on \(\mu,\nu, c_0, C_0, A\), and the \assref{PC} parameter \(\gamma\)) such that, for every \(N\geq1\)
and every \((m,n)\) in the characteristic window
\eqref{eq:window} at tilt \(s=0\),
\begin{align}\label{eq:upper-tail}
  c e^{-Ct^{3/2}}
  \leq
  \P\bigl(\overline H_{m,n}\geq tN^{1/3}\bigr)
  \leq
  C e^{-ct^{3/2}},
  \qquad 1\leq t\leq cN^{2/3},
\end{align}
where
\[
  \overline H_{m,n}:=H_{m,n}-\E[H_{m,n}].
\]
\end{theorem}

To prove Theorem \ref{thm:tails}, we first establish the following lemmas. In the sequel, all tilted fields \(H^{(a,b)}\) use the coupling
\eqref{eq:boundary-quantile-coupling}.
Let \(\gamma>0\) be as in
Assumption~\ref{PC}.
Choose \(0<s_*<s_1\) such that 
\[
 [-s_1,s_1]
 \subset
 \operatorname{int}\bigl(\mathcal{D}(\mu)\cap\mathcal{D}(\nu)\bigr).
\]
The interval \([-s_*,s_*]\) will contain the base tilt parameters \(s\). The perturbations of the tilt parameter below will be chosen so that all shifted tilts remain in \([-s_1,s_1]\).

On \([-s_1,s_1]\), \(K_\mu'''\), \(K_\nu'''\), \(K_\mu^{(4)}\), \(K_\nu^{(4)}\)  are uniformly bounded, and \(K_\mu''\) and \(K_\nu''\) are bounded away from zero.

Next, define
\begin{equation}\label{eq:ds_def}
 d_s(m,n):=\frac{\Delta_s(m,n)}{K_\mu''(s)} =
 m-n\frac{K_\nu''(-s)}{K_\mu''(s)},
\end{equation}
where \(\Delta_s\) is defined in \eqref{eq:Delta_s}.

\begin{lemma}
\label{lem:tails-exit}
Assume \(\mu\) and \(\nu\) are nondegenerate probability distributions satisfying \assref{PC} and \eqref{eq:0in_interior}. Then,
there exists \(C<\infty\) such that, for \(|s|\le s_*\),
\(N\ge1\), integers \(m,n\ge0\) with \(\max(m,n)\le C_0N\),
and \(0\le t\le1\),
\begin{align} \label{eq:tails-exit-mgf}
 \E\!\left[
 \E_{\Q^{(s,-s)}_{m,n}}[e^{t\,\tau_X}]
 \right]
 \le
 C\exp\{CNt^{3/2}+t(d_s(m,n))_+\}.
\end{align}
\end{lemma}

\begin{proof}
Note that \(\E_{\Q^{(s,-s)}_{m,0}}[e^{t\,\tau_X}] = e^{tm}\) and \(\E_{\Q^{(s,-s)}_{0,n}}[e^{t\,\tau_X}] = 1\), so  \eqref{eq:tails-exit-mgf} is immediate if \(\min\{m,n\}=0\). Thus, we
assume \(m,n\geq1\).

Choose \(0 < \eps_0 < \min\{(s_1 - s_*)/2,2\gamma\}\).
For \(|s|\leq s_\ast\) and \(0<\eps\leq\eps_0\), set 
\[
  \widehat H:=H^{(s+\eps,-s)},
  \qquad
  \widetilde H:=H^{(s+\eps,-s-2\eps)},
\]
and write \(\widehat\Q:=\Q^{(s+\eps,-s)}\).
Note that the two fields \(\widehat H\) and \(\widetilde H\) have the same horizontal boundary.
For \(1\leq k\leq m\), the exit-point ordering of Proposition \ref{prop:path-tilt-monotonicity} followed by Lemma~\ref{lem:exponential-boundary-comparison}
with \((H,\widehat H)=(\widetilde H,\widehat H)\)
and \(r=\eps/2\)  gives
\[
  \Q^{(s,-s)}_{k,n}(\tau_X\geq1)
  \leq
  \widehat\Q_{k,n}(\tau_X\geq1)
  \leq
  \exp\!\left\{
    \frac{\eps}{2}
    (\widetilde H_{k,n}-\widehat H_{k,n})
  \right\}.
\]

Cauchy-Schwarz and the Rains-EJS identity in Proposition \ref{prop:rains-ejs} now give
\begin{align} \label{eq:tails-one-point}
 \E[\Q^{(s,-s)}_{k,n}(\tau_X\ge1)]
 \le
 \left(
 \E[e^{\eps\widetilde H_{k,n}}]\,
 \E[e^{-\eps\widehat H_{k,n}}]
 \right)^{1/2}
 =e^{\Lambda_{k,n,s}(\eps)},
\end{align}
where
\begin{align}\label{eq:defLambda}
\begin{split}
 \Lambda_{k,n,s}(\eps)
 &=
 \frac k2
 \bigl[K_\mu(s+2\eps)-2K_\mu(s+\eps)+K_\mu(s)\bigr]\\
 &\quad+
 \frac n2
 \bigl[2K_\nu(-s-\eps)-K_\nu(-s-2\eps)-K_\nu(-s)\bigr].
 \end{split}
\end{align}
 Since the third
derivatives of the cumulant functions are bounded on
\([-s_1,s_1]\), we have that, uniformly in \(|s|\le s_*\),
\begin{align*}
 K_\mu(s+2\eps)-2K_\mu(s+\eps)+K_\mu(s)
 &=K_\mu''(s)\eps^2+O(\eps^3),\quad\text{and}\\
 2K_\nu(-s-\eps)-K_\nu(-s-2\eps)-K_\nu(-s)
 &=-K_\nu''(-s)\eps^2+O(\eps^3).
\end{align*}
Consequently, for \(k,n\le C_0N\), recalling \eqref{eq:Delta_s},
\begin{align} \label{eq:tails-exit-expansion}
 \Lambda_{k,n,s}(\eps)
 \le \frac12\Delta_s(k,n)\eps^2+CN\eps^3.
\end{align}
For \(x\ge0\), define 
\[
 h_x:=\left\lfloor(d_s(m,n))_++1+x\right\rfloor.
\]
With \(w_x:=h_x-d_s(m,n)>0\), we have 
\[
 \Delta_s(m-h_x,n)=-K_\mu''(s)w_x.
\]

Since \(\mu\) is nondegenerate, each tilted law \(\mu^{(s)}\) has positive variance \(K_\mu''(s)\).
By continuity, there exists a constant \(c_1>0\) such that \(K_\mu''(s)\geq c_1\) on \([-s_*,s_*]\).
Therefore, by first applying Proposition~\ref{prop:path-transition-stationarity}, then \eqref{eq:tails-one-point}-\eqref{eq:tails-exit-expansion} 
we have that, whenever \(h_x < m\),
\begin{equation} \label{eq:EQbd123}
 \E[\Q^{(s,-s)}_{m,n}(\tau_X\ge h_x+1)] =  \E[\Q^{(s,-s)}_{m-h_x,n}(\tau_X\ge 1)]
\le \exp\{-\tfrac12c_1w_x\eps^2+CN\eps^3\}.
\end{equation}
When \(h_x < m\), we have that
\[
w_x  = h_x - m + n\f{K_\nu''(-s)}{K_\mu''(s)} < n \sup_{|s| \le s_*}\f{K_\nu''(-s)}{K_\mu''(s)} \le C_1 N.
\]
Choosing \(\eps=\eta w_x/N\) with a sufficiently
small fixed \(\eta>0\) keeps \(\eps\le\eps_0\) and makes \(CN\eps^3\) in \eqref{eq:EQbd123} at most \(\tfrac14 c_1 w_x \eps^2\). Therefore,
\begin{align} \label{eq:tails-cubic-exit}
 \E[\Q^{(s,-s)}_{m,n}(\tau_X\ge h_x+1)]
 \le e^{-cw_x^3/N^2},
 \qquad
 \text{whenever \(h_x < m\)}.
\end{align}
Since \(\tau_X\) is integer-valued,
\[
 \{\tau_X>(d_s(m,n))_++1+x\}
 =
 \{\tau_X\ge h_x+1\}.
\]
Moreover, \(h_x-d_s(m,n)\ge x\). Thus,
\eqref{eq:tails-cubic-exit} gives
\begin{align}\label{eq:xbound}
 \E\!\left[
 \Q^{(s,-s)}_{m,n}
 \bigl(\tau_X>(d_s(m,n))_++1+x\bigr)
 \right]
 \le e^{-cx^3/N^2},
 \qquad x\ge0,
\end{align}
noting that if \(h_x\ge m\), the event is empty and the same bound holds.

We now deduce~\eqref{eq:tails-exit-mgf} from~\eqref{eq:xbound}. The case \(t=0\) is immediate, so assume \(0<t\le1\). Tonelli's theorem gives
\[
 \E\!\left[
 \E_{\Q^{(s,-s)}_{m,n}}[e^{t\,\tau_X}]
 \right]
 =
 1+t\int_0^\infty e^{ty}
 \E\!\left[
 \Q^{(s,-s)}_{m,n}(\tau_X>y)
 \right]\,\dd y.
\]

Bound \(\E[\Q^{(s,-s)}_{m,n}(\tau_X>y)]\) by \(1\)
for \(y\in[0,(d_s(m,n))_++1]\). In the remaining integral over \(((d_s(m,n))_++1,\infty)\),
set \(y=(d_s(m,n))_++1+x\) and apply~\eqref{eq:xbound}
to obtain
\begin{align*}
 \E\!\left[
 \E_{\Q^{(s,-s)}_{m,n}}[e^{t\,\tau_X}]
 \right]
 &\le
 1+t\int_0^{(d_s(m,n))_++1}e^{ty}\,\dd y+
 t e^{t((d_s(m,n))_++1)}
 \int_0^\infty e^{tx-cx^3/N^2}\,\dd x\\
 &\leq
 e^{t((d_s(m,n))_++1)}
 \left(
 1+t\int_0^\infty e^{tx-cx^3/N^2}\,\dd x
 \right). 
\end{align*}
By Young's inequality,
\[
  tx\leq\frac{cx^3}{2N^2}+CNt^{3/2}.
\]
Changing variables \(x=N^{2/3}z\) therefore gives
\[
\begin{aligned}
  t\int_0^\infty e^{tx-cx^3/N^2}\,\dd x
  &\leq
  t e^{CNt^{3/2}}
  \int_0^\infty e^{-cx^3/(2N^2)}\,\dd x=
  tN^{2/3}e^{CNt^{3/2}}
  \int_0^\infty e^{-cz^3/2}\,\dd z\\
  &\leq
  C tN^{2/3}e^{CNt^{3/2}}.
\end{aligned}
\]
Since \(Nt^{3/2}=(tN^{2/3})^{3/2}\),
the prefactor \(1+CtN^{2/3}\) can be absorbed into \(Ce^{CNt^{3/2}}\) by increasing \(C\).
Since \(t\leq1\), we have \(e^{t((d_s(m,n))_++1)}
  \leq e\,e^{t(d_s(m,n))_+}\), completing the proof of \eqref{eq:tails-exit-mgf}.
\end{proof}

\begin{lemma}
\label{lem:tails-boundary}
Assume \(\mu\) and \(\nu\) are nondegenerate probability distributions satisfying \assref{PC} and \eqref{eq:0in_interior}. Then, there are constants
\(C_b,\delta_b>0\) such that, for all \(m,n\geq0\) and
\(0\leq\delta\leq\delta_b\),
\[
  \E\!\left[
    e^{\delta(H_{m,n}-H^{(-\delta,0)}_{m,n})}
  \right]
  \leq
  \sqrt2
  \left(
    \E\!\left[
      \E_{\Q_{m,n}}
      [e^{2C_b\delta^2\tau_X}]
    \right]
  \right)^{1/2}.
\]
\end{lemma}

\begin{proof}
Define
\[
  D_i:=X^{(0)}_{i,0}-X^{(-\delta)}_{i,0}\geq0,
  \qquad
  S_k:=\sum_{i=1}^kD_i, \quad\text{and}
  \qquad S_0=0.
\]
Note that \((D_i)_i\) are i.i.d. Since the two fields \(H\) and \(H^{(-\delta,0)}\) have the same
vertical boundary,
Corollary~\ref{cor:path-boundary-comparison} gives
\begin{align}\label{eq:tails-finite-response}
  H_{m,n}-H^{(-\delta,0)}_{m,n}
  \leq \E_{\Q_{m,n}}[S_{\tau_X}].
\end{align}
Choose \(t_0>0\) such that \(2t_0<s_1-s_*\). For \(x\leq y\), comparing geometric and arithmetic means in the second inequality below gives
\begin{equation} \label{AMGM}
  e^{t_0(y-x)}-1 \le \sqrt{(e^{2t_0y}-e^{2t_0x})(e^{-2t_0x}-e^{-2t_0y})} 
  \leq
  e^{2t_0y}-e^{2t_0x}
  +e^{-2t_0x}-e^{-2t_0y}.
\end{equation}
The functions
\[
  s\mapsto
  \E[e^{\pm2t_0X^{(s)}_{1,0}}]
  =
  \exp\{K_\mu(s\pm2t_0)-K_\mu(s)\}
\]
have bounded derivatives on \([-s_*,s_*]\). Applying \eqref{AMGM} with
\(x=X^{(-\delta)}_{1,0}\) and \(y=X^{(0)}_{1,0}\) and taking expectations gives
\begin{align*}
  \E[e^{t_0D_1}]-1
  \leq
  \E[e^{2t_0X^{(0)}_{1,0}}]
  -\E[e^{2t_0X^{(-\delta)}_{1,0}}]+
  \E[e^{-2t_0X^{(-\delta)}_{1,0}}]
  -\E[e^{-2t_0X^{(0)}_{1,0}}]
  \leq C\delta,
\end{align*}
where the last inequality follows from the mean-value
theorem and the derivative bounds. Choosing
\(C_b\) such that \(C_bt_0\geq C\), we obtain
\begin{equation} \label{exp_moment_bd}
  \E[e^{t_0D_1}]
  \leq 1+C\delta
  \leq e^{C_bt_0\delta},
  \qquad 0\leq\delta\leq s_*.
\end{equation}
Define
\[
  M_k:=e^{t_0(S_k-C_b\delta k)},
  \qquad 0\leq k\leq m.
\]
and \(R_\delta:=t_0^{-1}
  \max_{0\leq k\leq m}\{ \log M_k\}\). 
Since \((D_i)_i\) are i.i.d., the exponential
moment bound in \eqref{exp_moment_bd} makes \((M_k)_k\) a nonnegative supermartingale
with \(M_0=1\). Doob's maximal inequality for \((M_k)_k\) gives
\[
  \P(R_\delta>x)
  =
  \P\left(\max_{0\leq k\leq m}M_k>e^{t_0x}\right)
  \leq e^{-t_0x}\E[M_0]
  =e^{-t_0x},
  \qquad x\geq0.
\]
Set \(\delta_b=\min\{s_*,t_0/4\}\). Since \(R_\delta\geq0\),
for \(0\leq\delta\leq\delta_b\) we have
\begin{align*}
  \E[e^{2\delta R_\delta}]
  =1+2\delta\int_0^\infty
       e^{2\delta x}\P(R_\delta>x)\,\dd x\leq
  1+\frac{2\delta}{t_0-2\delta}
  \leq2.
\end{align*}
Since \(S_k\leq R_\delta+C_b\delta k\),
\eqref{eq:tails-finite-response}, Jensen's inequality, and Cauchy-Schwarz yield
\begin{align*}
  \E\!\left[
    e^{\delta(H_{m,n}-H^{(-\delta,0)}_{m,n})}
  \right]
  &\leq
  \E\!\left[
    e^{\delta R_\delta}
    \E_{\Q_{m,n}}[e^{C_b\delta^2\tau_X}]
  \right]\\
  &\leq
  \E[e^{2\delta R_\delta}]^{1/2}
  \left(
    \E\!\left[
      \E_{\Q_{m,n}}[e^{2C_b\delta^2\tau_X}]
    \right]
  \right)^{1/2}. \qedhere
\end{align*}
\end{proof}

\begin{proposition}
\label{prop:tails-mgf}
Under the hypotheses of Theorem~\ref{thm:tails}, there are constants
\(c,C,\lambda_0>0\) such that for every \(N\geq1\) and every \((m,n)\) in the characteristic window
\eqref{eq:window} at tilt \(s=0\),
\[
  c e^{cN\lambda^3}
  \leq
  \E[e^{\lambda\overline H_{m,n}}]
  \leq
  C e^{CN\lambda^3},
  \qquad 0\leq\lambda\leq\lambda_0.
\]

\end{proposition}

\begin{proof}
Define
\[
  \overline H:=H-\E[H],\quad \text{and}\quad
  \mathcal C_{m,n}:
  =m\,\kappa_3(\mu)+n\,\kappa_3(\nu).
\]
For sufficiently small \(\delta>0\), set
\[
  D_\delta:=H_{m,n}-H^{(-\delta,0)}_{m,n}\geq0.
\]
The inequality \(D_\delta\geq 0\) follows from \(H_{0,j}=H^{(-\delta,0)}_{0,j}\)
and Corollary~\ref{cor:tilt-monotonicity}.
The Rains-EJS identity in Proposition \ref{prop:rains-ejs} gives
\begin{align}\label{eq:tails-rains-minus}
\begin{aligned}
  R_-(\delta)
  &:=\log\E[e^{\delta(H^{(-\delta,0)}_{m,n}-\E[H_{m,n}])}]=-mK_\mu(-\delta)+nK_\nu(\delta)-\delta\E[H_{m,n}]\\
  &=-\frac12\Delta_0(m,n)\delta^2
    +\frac16\mathcal C_{m,n}\delta^3+O(N\delta^4).
\end{aligned}
\end{align}
The \(O(N\delta^4)\) remainder term is uniform, since \(m+n\leq CN\) and \(K_\mu^{(4)}\) and \(K_\nu^{(4)}\) are bounded on \([-s_1,s_1]\).

The characteristic-window condition \eqref{eq:window} bounds \(\frac12|\Delta_0(m,n)|\delta^2\)\ by a constant times \(\delta^2N^{2/3}\).
To compare this with \(\frac16\mathcal C_{m,n}\delta^3\), note that, for
\(A_1\geq0\), \(\eta>0\), \(N\geq1\), and \(\delta\geq0\), Young's inequality gives
\begin{align}\label{eq:tails-young-window}
  A_1\delta^2N^{2/3}
  \leq
  \eta N\delta^3+\frac{4A_1^3}{27\eta^2}.
\end{align}
Thus, \(\frac12|\Delta_0(m,n)|\delta^2\) can be bounded by an
arbitrarily small multiple of \(N\delta^3\), at the cost
of an additive constant independent of \(N\) and \(\delta\).

We first prove the lower bound.
Proposition~\ref{prop:cumulant-dichotomy} (ii) gives
\(C_3(\mu,\nu)>0\).
For all sufficiently large \(N\), \eqref{eq:window} and \(K_\mu''(0),K_\nu''(0)>0\) give \(m,n\geq cN\).
Consequently,
\[
  \mathcal C_{m,n}
  =
  n\kappa_2(\nu)C_3(\mu,\nu)
  +
  \frac{\kappa_3(\mu)}{\kappa_2(\mu)}\Delta_0(m,n)
  \geq c_1N,
\]
because \(|\Delta_0(m,n)|\leq AN^{2/3}\).
Choose \(C_\ast\geq1\) so that the absolute value of the
remainder in \eqref{eq:tails-rains-minus} is at most
\(C_\ast N\delta^4\) for \(0\leq\delta\leq s_*\). 
For \(0\leq\delta\leq \delta_0:=\min\left\{s_*,\frac{c_1}{12C_\ast}\right\}\),
\[
  \frac16\mathcal C_{m,n}\delta^3-C_\ast N\delta^4
  \geq
  \left(\frac{c_1}{6}-C_\ast\delta\right)N\delta^3
  \geq
  \frac{c_1}{12}N\delta^3.
\]
Consequently,
\[
  R_-(\delta)
  \geq
  -\frac A2\delta^2N^{2/3}
  +\frac{c_1}{12}N\delta^3.
\]
Set \(c_2=c_1/12\). Since \(H\geq H^{(-\delta,0)}\),
\[
  \E[e^{\delta\overline H_{m,n}}]
  \geq e^{R_-(\delta)}\geq
  \exp\{c_2N\delta^3-\tfrac A2\delta^2N^{2/3}\}\geq c e^{cN\delta^3},
\]
where the last step uses \eqref{eq:tails-young-window}
with \(A_1=A/2\) and \(\eta=c_2/2\).

Let \(N_1\) be a threshold above which the bound \(\E[e^{\delta\overline H_{m,n}}]\geq ce^{cN\delta^3}\) above holds.  For \(1\leq N\leq N_1\) and
\(0\leq\delta\leq\delta_0\), Jensen's inequality gives
\[
  \E[e^{\delta\overline H_{m,n}}]
  \geq1
  \geq
  e^{-cN_1\delta_0^3}e^{cN\delta^3}.
\]
Reducing the constant \(c\) in \(\E[e^{\delta\overline H_{m,n}}]\geq c e^{cN\delta^3}\) therefore
makes it valid for all \(N\geq1\).

We now turn to the upper bound. 
The expansion \eqref{eq:tails-rains-minus}, the estimate
\(|\mathcal C_{m,n}|\leq CN\), and
\eqref{eq:tails-young-window} give
\[
  R_-(\delta)\leq C+CN\delta^3.
\]
Applying Lemma~\ref{lem:tails-boundary} to \(D_\delta\)
and then Lemma~\ref{lem:tails-exit} with
\(t=2C_b\delta^2\leq1\) gives
\[
  \E[e^{\delta D_\delta}]
  \leq
  C\exp\{CN\delta^3+C\delta^2(d_0(m,n))_+\}.
\]
Since \(|d_0(m,n)|\leq CN^{2/3}\), another application of
\eqref{eq:tails-young-window} yields
\[
  \E[e^{\delta D_\delta}]
  \leq C e^{CN\delta^3}.
\]
Finally,
\(\overline H=(H^{(-\delta,0)}-\E[H])+D_\delta\), so Cauchy-Schwarz gives
\[
  \E[e^{\delta\overline H_{m,n}/2}]
  \leq
  \left(
    e^{R_-(\delta)}\E[e^{\delta D_\delta}]
  \right)^{1/2}
  \leq C e^{CN\delta^3}.
\]
Set \(\delta=2\lambda\) in \(\E[e^{\delta\overline H_{m,n}/2}]\leq Ce^{CN\delta^3}\) for the upper bound and
\(\delta=\lambda\) in \(\E[e^{\delta\overline H_{m,n}}]\geq ce^{cN\delta^3}\) for the lower bound.
The case \(\lambda=0\) follows by
adjusting the constants.
\end{proof}

\begin{proof}[Proof of Theorem~\ref{thm:tails}]
We use the argument of \cite[Proposition~A.1]{LS23},
with \(X=\overline H_{m,n}\) and the moment bounds of
Proposition~\ref{prop:tails-mgf}. For a deviation
\(tN^{1/3}\), the exponential parameters used in that
argument are bounded by
\(2K\sqrt t\,N^{-1/3}\), where \(K\) depends only on the constants \(c,C,\lambda_0\) in Proposition~\ref{prop:tails-mgf}. Hence Proposition~\ref{prop:tails-mgf} applies when
\[
  1\leq t\leq cN^{2/3},
  \qquad
  c\leq\left(\frac{\lambda_0}{2K}\right)^2.
\]
The resulting estimates are \eqref{eq:upper-tail}.
\end{proof}

\section{Variance bounds under approximate polymer convexity}
\label{sec:variance}

In this section, we replace \assref{PC} by the weaker assumption \assref{APC} and establish matching variance bounds of order \(N^{2/3}\) in the characteristic window, rather than the exponential upper-tail bounds of Theorem~\ref{thm:tails}. Our approach combines the variance and exit-point method of \cite{BCS06,Sepp12,CN18} with the Rains-EJS identity in Proposition~\ref{prop:rains-ejs} and the localized boundary comparisons from \assref{APC}. As in Lemma~\ref{lem:tails-exit}, the key step is the exit-point tail bound, which is proved in Proposition~\ref{prop:variance-master}. Its proof uses the boundary comparison of Lemma~\ref{lem:variance-barrier} on a high-probability event and a separate bound on the probability of its complement. 

\begin{theorem}[Characteristic variance bounds]
\label{thm:variance}
Let \(\mu\) and \(\nu\) be nondegenerate probability laws
satisfying \assref{APC}, and suppose that
\begin{equation} \label{eq:0_in_interior}
  0\in\operatorname{int}
  \bigl(\mathcal{D}(\mu)\cap\mathcal{D}(\nu)\bigr).
\end{equation}
Fix \(0<c_0\leq C_0\) and \(A\geq0\) as in Definition~\ref{def:window}.
There exist constants \(c,C>0\) and \(N_0<\infty\) such that,
for every \(N\geq N_0\) and every \((m,n)\) in the characteristic window \eqref{eq:window} at tilt \(s=0 \),
\begin{align}\label{eq:variance-matching}
  cN^{2/3}\leq\Var(H_{m,n})\leq CN^{2/3}.
\end{align}
\end{theorem}

To prove Theorem~\ref{thm:variance}, we fix the parameters \(r_0\) and \(C_{\mathrm{APC}}\) from \assref{APC}, and note that \assref{C} holds by Lemma~\ref{lem:convexity-hierarchy}.

Recall from \eqref{eq:J_def} that
\[
  \mathcal J
  =
  \operatorname{int}
  \bigl(\mathcal D(\mu)\cap(-\mathcal D(\nu))\bigr).
\]
Choose \(s_*>0\) such that \([-4s_*,4s_*]\subset\mathcal J\). On \([-4s_*,4s_*]\), \(K_\mu''\) and \(K_\nu''\) are bounded away from zero, while \(K_\mu''', K_\nu''', K_\mu^{(4)}, K_\nu^{(4)}\), and the fourth moments of \(X^{(s)}_{1,0}\) and \(Y^{(-s)}_{0,1}\) are uniformly bounded; in particular, the remainder constants in Proposition~\ref{prop:varbound} are uniform over \(|s|\leq 4s_*\).

Recall from \eqref{eq:ds_def} that
\begin{equation} \label{eq:ds_def2}
  d_s(m,n)=\frac{\Delta_s(m,n)}{K_\mu''(s)} = m-n\chi(s),
\end{equation}
Throughout the proofs below, positive constants \(c,C\) may
change from line to line and may depend on the boundary
laws.

\subsection{Boundary comparison and localization}
\label{subsec:variance-localization}

Recall the definition of \(V_{i,j}\) from \eqref{Vmn_def}. 
For a stationary tilt \(s\), define the event
\begin{align}\label{eq:def-G}
  \mathcal G^s_{m,n}(r)
  :=
  \bigcap_{\substack{1\leq i\leq m\\1\leq j\leq n}}
  \left\{
    V^{(s,-s)}_{i,j}\geq-[\log(1/r)]^2
  \right\}.
\end{align}
\begin{proposition}
\label{prop:variance-localization}
Under the assumptions of Theorem \ref{thm:variance}, there exists a constant \(C > 0\) so that, for all  \(|s|\leq2s_*\), \(0<r\leq r_0\), and \(m,n\geq0\),
\begin{align}\label{eq:variance-localization}
  \P\bigl((\mathcal G^s_{m,n}(r))^c\bigr)
  \leq C\,m\,n\exp\{-s_*[\log(1/r)]^2\}.
\end{align}
\end{proposition}
\begin{proof}
By Proposition~\ref{prop:stationarity}, each \(V_{i,j}^{(s,-s)}\) has the law of
\(X^{(s)}-Y^{(-s)}\) with independent coordinates.
Therefore, 
\[
  \E[e^{-s_*V^{(s,-s)}_{i,j}}]
  =
  \exp\left\{
    K_\mu(s-s_*)-K_\mu(s)
    +K_\nu(-s+s_*)-K_\nu(-s)
  \right\}
  \leq C,
\]
uniformly for \(|s|\leq2s_*\).
Markov inequality therefore gives
\[
  \P\left(
    V^{(s,-s)}_{i,j}<-[\log(1/r)]^2
  \right)
  \leq C\exp\{-s_*[\log(1/r)]^2\}.
\]
A union bound over the \(m\times n\) vertices gives the result.
\end{proof}

\subsection{Exit point estimates and the variance upper bound}

\begin{proposition}[Localized exit point estimate]
\label{prop:variance-master}
Fix \(C_0 > 0\). Under the assumptions of Theorem~\ref{thm:variance}, there exist \(\eps_0>0\) and constants \(C,c>0\), depending on \(r_0,C_{\mathrm{APC}},C_0,\mu,\nu\), such that for all \(N\ge 1\), all integers \(m,n\ge 1\) and \(0\le h<m\) with \(\max(m,n)\le C_0 N\), and all \(0<\eps\le \eps_0\) and \(|s|\le s_*\),
\begin{align}  \label{eq:variance-master}
\begin{split}
  \E\bigl[\Q^{(s,-s)}_{m,n}(\tau_X\geq h+1)\bigr]
  \leq{}&
  \exp\left\{
    -\frac12K_\mu''(s)
       \bigl(h-d_s(m,n)\bigr)\eps^2
    +CN\eps^3
  \right\}
  \\
  &\quad +CN^2
    \exp\left\{-c[\log(2/\eps)]^2\right\}.
\end{split}
\end{align}
\end{proposition}
\begin{proof}
Put \(k=m-h\). Choose \(\eps_0 \in (0, \min\{ s_*/2, 2r_0\}]\).
Then \(\pm(s+\eps), \pm(s+2\eps)\in [-2s_*,2s_*]\). For \(0<\eps\leq\eps_0\), set
\[
  \widehat H:=H^{(s+\eps,-s)},
  \quad
  \widetilde H:=H^{(s+\eps,-s-2\eps)},
  \quad\text{and}\quad
  \widehat\Q:=\Q^{(s+\eps,-s)}.
\]
Corollary~\ref{cor:tilt-monotonicity} and
Proposition~\ref{prop:path-tilt-monotonicity} give
\[
  V^{(s,-s)}\leq\widehat V\leq\widetilde V
  \quad \text{and}\quad
  \Q^{(s,-s)}_{k,n}(\tau_X\geq1)
  \leq\widehat\Q_{k,n}(\tau_X\geq1).
\]
Write \(\mathcal G:=\mathcal G^s_{k,n}(\eps/2)\).
On \(\mathcal G\), \(V^{(s,-s)}\leq\widehat V\leq\widetilde V\) and \eqref{eq:def-G} give
\[
  -[\log(2/\eps)]^2
  \leq\widehat V_{i,j}\leq\widetilde V_{i,j},
  \qquad 1\leq i\leq k,\quad 1\leq j\leq n.
\]
Moreover, \(\widehat H\) and \(\widetilde H\) have the
same horizontal boundary. Applying
Lemma~\ref{lem:variance-barrier} with
\((H,\widehat H)=(\widetilde H,\widehat H)\), \(J=\{1,\ldots,k\}\times\{0\}\)
and \(r=\eps/2\) therefore gives
\begin{align}\label{eq:hatQbound}
  \widehat\Q_{k,n}(\tau_X\geq1)
  \leq
  \exp\left\{
    \frac{\eps}{2}
      (\widetilde H_{k,n}-\widehat H_{k,n})
    +C_{\mathrm{APC}}(k+n)(\eps/2)^3
  \right\}+\one_{\mathcal{G}^c}.
\end{align}
Cauchy-Schwarz and the Rains-EJS identity in Proposition~\ref{prop:rains-ejs}
give
\begin{align}\label{eq:expHbound}
  \E\!\left[
    e^{\frac{\eps}{2}
       (\widetilde H_{k,n}-\widehat H_{k,n})}
  \right]
  \leq
  \left(
    \E[e^{\eps\widetilde H_{k,n}}]\,
    \E[e^{-\eps\widehat H_{k,n}}]
  \right)^{1/2}=e^{\Lambda_{k,n,s}(\eps)},
\end{align}
where \(\Lambda_{k,n,s}\) is defined in
\eqref{eq:defLambda}. Its expansion
\eqref{eq:tails-exit-expansion} uses only bounded third
cumulant derivatives and gives
\[
  \Lambda_{k,n,s}(\eps)
  \leq
  \frac12\Delta_s(k,n)\eps^2+CN\eps^3.
\]
By Proposition~\ref{prop:variance-localization},
\[
  \P(\mathcal G^c)
  \leq
  CN^2\exp\{-c[\log(2/\eps)]^2\}.
\]

Taking expectations in \eqref{eq:hatQbound} and using \eqref{eq:expHbound} yields
\begin{align*}
  \E[\Q^{(s,-s)}_{k,n}(\tau_X\geq1)]
  &\leq
  e^{C_{\mathrm{APC}}(k+n)(\eps/2)^3
      +\Lambda_{k,n,s}(\eps)}
  +\P(\mathcal G^c)\\
  &\leq
  \exp\left\{
    \frac12\Delta_s(k,n)\eps^2+CN\eps^3
  \right\}
  +CN^2\exp\{-c[\log(2/\eps)]^2\},
\end{align*}
where we used \(k+n\leq2C_0N\) to absorb \(C_{\mathrm{APC}}(k+n)(\eps/2)^3\) into \(CN\eps^3\).

Finally, \eqref{eq:Qtranslation} gives
\[
  \Q^{(s,-s)}_{m,n}(\tau_X\geq h+1)
  \stackrel{d}{=}
  \Q^{(s,-s)}_{m-h,n}(\tau_X\geq1),
\]
and
\[
  \Delta_s(m-h,n)
  =-K_\mu''(s)\bigl(h-d_s(m,n)\bigr).
\]
Substitution gives \eqref{eq:variance-master}.
\end{proof}

\begin{corollary}[Exit point means]
\label{cor:variance-exits}
Let \(C_0 > 0\). Under the assumptions of Theorem \ref{thm:variance}, there exists \(C > 0\) so that, for all \(N \ge 1\), \(|s| \le s_*\), and \(m,n\geq0\) with \(\max(m,n)\leq C_0N\),
\begin{align}
  \E\bigl[\E_{\Q^{(s,-s)}_{m,n}}[\tau_X]\bigr]
  &\leq
    \frac{(\Delta_s(m,n))_+}{K_\mu''(s)}
    +CN^{2/3},\quad\text{and}
  \label{eq:variance-exit-mean-X}\\
  \E\bigl[\E_{\Q^{(s,-s)}_{m,n}}[\tau_Y]\bigr]
  &\leq
    \frac{(-\Delta_s(m,n))_+}{K_\nu''(-s)}
    +CN^{2/3}.
  \label{eq:variance-exit-mean-Y}
\end{align}
Moreover, the constant \(C\) can be chosen so that for all \(N\geq1\), \(|s|\leq s_*\), and
\(m,n\in\Z_{\geq0}\) with \(\max(m,n)\leq C_0N\),
\begin{align}\label{eq:variance-upper}
  |\Delta_s(m,n)|
  \leq \Var(H^{(s,-s)}_{m,n})
  \leq |\Delta_s(m,n)|+CN^{2/3}.
\end{align}
\end{corollary}
\begin{proof}
On the axes the assertions are immediate, so assume \(m,n\geq1\).
Take \(\eps=\eta N^{-1/3}\) in
\eqref{eq:variance-master}, with
\(0<\eta\leq\min\{\eps_0,1\}\) fixed.
Since
\[
  \log(2/\eps)
  =\log(2/\eta)+\frac13\log N
  \geq\frac13\log N,
\]
for \(h\geq d_s(m,n)\), Proposition \ref{prop:variance-master} implies that
\[
  \E\bigl[\Q^{(s,-s)}_{m,n}(\tau_X\geq h+1)\bigr]
  \leq
  e^{C-c(h-d_s(m,n))N^{-2/3}}
  +CN^2e^{-c(\log N)^2}.
\]
Summing over \(0\leq h<m\), we obtain
\[
\E\bigl[\E_{\Q^{(s,-s)}_{m,n}}[\tau_X]\bigr] \le \lceil d_s(m,n)_+ \rceil + \sum_{h = \lceil d_s(m,n)_+ \rceil}^\infty  e^{C-c(h-d_s(m,n))N^{-2/3}} + CmN^2 e^{-c(\log N)^2}.
\]
Recalling the definition of \(d_s(m,n)\) in \eqref{eq:ds_def2}, noting that the middle sum is geometric and $O(N^{2/3})$, and using the fact that 
\[
  \sup_{N\geq1}N^3e^{-c(\log N)^2}<\infty,
\]
this gives \eqref{eq:variance-exit-mean-X}.

Since \(K_\mu''(s)>0\) (by non-degeneracy of \(\mu\)) and
\(d_s=\Delta_s/K_\mu''(s)\),
\[
  -\Delta_s+2K_\mu''(s)(d_s)_+
  =-\Delta_s+2(\Delta_s)_+
  =|\Delta_s|.
\]
Combining the second line of~\eqref{eq:variance-exit-lengths} for the stationary laws \(\mu^{(s)},\nu^{(-s)}\) (Proposition~\ref{prop:varbound}) with \eqref{eq:variance-exit-mean-X} and \(|R^X_{m,n}|\leq C\sqrt m\leq CN^{2/3}\) therefore gives
\begin{align*}
  \Var(H^{(s,-s)}_{m,n})
  &\leq
    -\Delta_s(m,n)
    +2K_\mu''(s)(d_s(m,n))_++CN^{2/3}\\
  &=|\Delta_s(m,n)|+CN^{2/3},
\end{align*}
which gives the upper bound in \eqref{eq:variance-upper}.
The lower bound by \(|\Delta_s|\) follows from
Corollaries~\ref{cor:opposite-tilts} and
\ref{cor:variance-lower-bound}. Substituting the upper bound of \eqref{eq:variance-upper}
into the first line of \eqref{eq:variance-exit-lengths} (with \(|R^Y_{m,n}|\leq C\sqrt n\leq CN^{2/3}\))
gives \eqref{eq:variance-exit-mean-Y}. 
\end{proof}
We note that the \(s = 0\) case of Corollary \ref{cor:variance-exits} gives the upper bound in Theorem \ref{thm:variance}. We handle the lower bound in the following subsection.

\subsection{The variance lower bound}

In this subsection, we prove the lower bound in Theorem~\ref{thm:variance}, following the method of \cite[Section~6]{Cator-Groeneboom-2006}. Perturbing the boundary tilt from \(0\) to \(-\eps\) with \(\eps\asymp N^{-1/3}\), the condition \(C_3(\mu,\nu)>0\) increases \(\E[H^{(-\eps,\eps)}_{m,n}]\) over \(\E[H_{m,n}]\) by order \(N^{1/3}\), while \eqref{eq:variance-upper} controls \(\Var(H^{(-\eps,\eps)}_{m,n})\). We then compare \(H^{(-\eps,\eps)}_{m,n}\) with an intermediate field that has the same boundary increments as \(H\), except for the first \(O(N^{2/3})\) vertical increments, using Corollary~\ref{cor:variance-exits} and Lemma~\ref{lem:variance-barrier} to show that the height drops by at most \(O(N^{1/3})\) with high probability. A change of measure on those \(O(N^{2/3})\) vertical increments transfers the order-\(N^{1/3}\) deviation back to \(H_{m,n}\).

\begin{proof}[Proof of the lower bound in Theorem~\ref{thm:variance}]
Fix an endpoint \((m,n)\) in the characteristic window \eqref{eq:window} at \(s=0\).
For all sufficiently large \(N\), \eqref{eq:window} and \(K_\mu''(0),K_\nu''(0)>0\) imply \(m,n\asymp N\), uniformly over the characteristic window.

By Proposition~\ref{prop:moments} and
Corollary~\ref{cor:opposite-tilts},
\[
  \varphi(s):=\E[H^{(s,-s)}_{m,n}]
  =mK_\mu'(s)+nK_\nu'(-s), \quad \text{and}
  \quad \varphi'(s)=\Delta_s(m,n).
\]
At \(s=0\), the definition \eqref{eq:nonlinearity-coefficient}
gives
\begin{align*}
  \varphi''(0)
  =m\kappa_3(\mu)+n\kappa_3(\nu)=n\kappa_2(\nu)C_3(\mu,\nu)
    +\frac{\kappa_3(\mu)}{\kappa_2(\mu)}\Delta_0(m,n).
\end{align*}
By Proposition~\ref{prop:cumulant-dichotomy}, \(C_3(\mu,\nu)>0\).
Since \(n\asymp N\) and \(|\Delta_0(m,n)|\leq AN^{2/3}\),
we obtain \(cN\leq\varphi''(0)\leq CN\) for all sufficiently
large \(N\). Since \(K_\mu\) and \(K_\nu\) are both finite in a neighborhood of \(0\), they have continuous derivatives of all orders, so
\[
  |\varphi''(s)-\varphi''(0)|\leq CN|s|,
  \qquad |s|\leq s_*.
\]
Choosing \(s_0\in(0,s_*]\) sufficiently small together with the bounds on \(\varphi''(0)\) therefore yields
\begin{equation} \label{eq:phi''_bd}
  c_2N\leq\varphi''(s)\leq C_2N,
  \qquad |s|\leq s_0,
\end{equation}
with constants uniform over the characteristic window.

Let \(\vartheta\geq1\) be a fixed constant, to be chosen below,
and set
\[
  \eps=\vartheta N^{-1/3},\quad
  \widehat H=H^{(-\eps,\eps)},\quad\text{and}\quad
  \widehat\Q=\Q^{(-\eps,\eps)}.
\]
For sufficiently large \(N\), \(\eps\leq s_0\). Taylor's formula
with integral remainder, together with \eqref{eq:phi''_bd} yields
\begin{align*}
  \E[\widehat H_{m,n}]-\E[H_{m,n}]
  =-\eps\Delta_0(m,n)
    +\int_{-\eps}^0(s+\eps)\varphi''(s)\,\dd s\geq
    \left(\frac{c_2}{2}\vartheta^2-A\vartheta\right)N^{1/3}.
\end{align*}
Consequently, there are \(a>0\) and \(\vartheta_0\geq1\) such that,
for \(\vartheta\geq\vartheta_0\),
\begin{align}\label{eq:variance-tilt-separation}
  \E[\widehat H_{m,n}]-\E[H_{m,n}]
  \geq a\vartheta^2N^{1/3}.
\end{align}
Also by \eqref{eq:window} at \(s=0\) and boundedness of \(\Delta_s'(m,n)=mK_\mu'''(s)+nK_\nu'''(-s)=O(N)\) on \([-2s_*,2s_*]\),  the mean value theorem gives
\[
  |\Delta_{-\eps}(m,n)|
  \leq |\Delta_0(m,n)|+CN\eps
  \leq (A+C\vartheta)N^{2/3}
  \leq C'\vartheta N^{2/3},
\]
where we used \(\eps=\vartheta N^{-1/3}\) and
\(\vartheta\geq1\). 
Then, 
\eqref{eq:variance-exit-mean-Y} and \eqref{eq:variance-upper} of Corollary \ref{cor:variance-exits} therefore give
\begin{align}\label{eq:variance-tilted-controls}
  \Var(\widehat H_{m,n})\leq C\vartheta N^{2/3}
  \quad\text{and}\quad
  \E\bigl[\E_{\widehat\Q_{m,n}}[\tau_Y]\bigr]
  \leq C\vartheta N^{2/3}.
\end{align}
Choose \(R>0\) large and put
\[
  L_N=\ceil{R\vartheta N^{2/3}}.
\]
For sufficiently large \(N\), \(L_N\leq n\). By
\eqref{eq:variance-tilted-controls},
\[
  \E\bigl[\widehat\Q_{m,n}(\tau_Y>L_N)\bigr]
  \leq\frac{C\vartheta N^{2/3}}{L_N+1}
  \leq\frac CR.
\]
Set
\(Z=\widehat\Q_{m,n}(\tau_Y>L_N)\).
Since \(\E[Z]\leq C/R\),
Markov's inequality yields
\[
  \P\left(
    \widehat\Q_{m,n}(\tau_Y\leq L_N)<\frac12
  \right)
  =
  \P(Z>1/2)
  \leq 2\E[Z]
  \leq \frac{2C}{R}.
\]
Fixing \(R\geq\max\{1,16C\}\) therefore gives
\begin{align}\label{eq:variance-window-mass}
  \P\bigl(\widehat\Q_{m,n}(\tau_Y\leq L_N)\geq\tfrac12\bigr)
  \geq\tfrac78.
\end{align}

Construct the height field \(H^{\mathrm{mix}}\) with horizontal boundary increments \(X_{i,0}\) and vertical boundary increments
\[
  Y^{\mathrm{mix}}_{0,j}=
  \begin{cases}
    Y^{(\eps)}_{0,j},&1\leq j\leq L_N,\\
    Y_{0,j},&j>L_N,
  \end{cases}
\]
using \eqref{eq:boundary-quantile-coupling} and \((U_{i,j})_{i,j\geq 1}\).
Since \(X_{i,0}\geq X^{(-\eps)}_{i,0}\) and \(Y^{\mathrm{mix}}_{0,j}\leq Y^{(\eps)}_{0,j}\) by \eqref{eq:boundary-quantile-coupling}, 
Lemma~\ref{lem:monotone} gives
\(\widehat V\leq V^{\mathrm{mix}}\).
Moreover, \(H^{\mathrm{mix}}\geq\widehat H\) on the south
boundary, and the two fields agree at \((0,j)\) for
\(0\leq j\leq L_N\). Next, set
\[
  J:=
  \bigl(\{0,\ldots,m\}\times\{0\}\bigr)
  \cup
  \bigl(\{0\}\times\{0,\ldots,L_N\}\bigr).
\]
Thus, 
\(H^{\mathrm{mix}}\geq\widehat H\) on \(J\), and
\[
  \{(\tau_X,\tau_Y)\in J\}
  =
  \{\tau_Y\leq L_N\}.
\]
On \(\mathcal G^{-\eps}_{m,n}(r)\), defined in \eqref{eq:def-G}, the inequality
\(\widehat V\leq V^{\mathrm{mix}}\) gives
\[
  -[\log(1/r)]^2
  \leq\widehat V_{i,j}\leq V^{\mathrm{mix}}_{i,j}.
\]
Thus, applying Lemma~\ref{lem:variance-barrier}  with \(H=H^{\mathrm{mix}}\) and the given \(\widehat H\),
we obtain
\[
  \widehat\Q_{m,n}(\tau_Y\leq L_N)
  \leq
  \exp\left\{
    r(H^{\mathrm{mix}}_{m,n}-\widehat H_{m,n})
    +C_{\mathrm{APC}}(m+n)r^3
  \right\}.
\]
Then, by taking \(r=N^{-1/3}\), since \((m+n) \le 2 \max\{m,n\} \le 2C_0N\) by the assumption \eqref{eq:window} at $s=0$, on the intersection of \(\mathcal G^{-\eps}_{m,n}(N^{-1/3})\) and the event in
\eqref{eq:variance-window-mass}, 
\begin{align}\label{eq:variance-mixed-loss}
  H^{\mathrm{mix}}_{m,n}
  \geq\widehat H_{m,n}-C_{\mathrm{loss}}N^{1/3},
\end{align}
where \(C_{\mathrm{loss}}=\log2+2C_0C_{\mathrm{APC}}\) is independent of
\(\vartheta\). By \eqref{eq:variance-localization}, the probability
of \((\mathcal G^{-\eps}_{m,n}(N^{-1/3}))^c\) is at most
\( CN^2e^{-c(\log N)^2}\). Chebyshev's inequality and \eqref{eq:variance-tilted-controls}
give
\[
  \P\left(
    \widehat H_{m,n}<\E[\widehat H_{m,n}]
       -\frac a4\vartheta^2N^{1/3}\right)
  \leq C\vartheta^{-3}.
\]
Fix \(\vartheta\geq\vartheta_0\) large enough that this probability
is at most \(1/8\) and \(C_{\mathrm{loss}}\leq a\vartheta^2/4\).
Then choose \(N_0\) large enough that \(N^{-1/3}\leq r_0\), \(\eps=\vartheta N^{-1/3}\leq s_0\),  \(L_N\leq n\), and \(\P((\mathcal G^{-\eps}_{m,n}(N^{-1/3}))^c) \le 1/8\) for all \(N \ge N_0\). Define
\begin{gather*}
  E_1=
  \left\{
    \widehat\Q_{m,n}(\tau_Y\leq L_N)\geq\frac12
  \right\},\qquad 
  E_2=
  \mathcal G^{-\eps}_{m,n}(N^{-1/3}),\qquad\text{and}\\
  E_3=
  \left\{
    \widehat H_{m,n}\geq
    \E[\widehat H_{m,n}]
    -\frac a4\vartheta^2N^{1/3}
  \right\}.
\end{gather*}
By \eqref{eq:variance-window-mass} and the choices of \(\vartheta\) and \(N_0\) above, each complement \(E_i^c\) has probability at most \(1/8\). Hence, 
\[
  \P(E_1\cap E_2\cap E_3)\geq1-\frac38=\frac58.
\]
On this intersection,
\eqref{eq:variance-mixed-loss} and
\eqref{eq:variance-tilt-separation} give
\begin{align*}
  H^{\mathrm{mix}}_{m,n}-\E[H_{m,n}]
  &\geq
  \E[\widehat H_{m,n}]-\E[H_{m,n}]
  -\frac a4\vartheta^2N^{1/3}
  -C_{\mathrm{loss}}N^{1/3}\\
  &\geq
  \left(
    a\vartheta^2-\frac a4\vartheta^2-C_{\mathrm{loss}}
  \right)N^{1/3}\geq
  \frac a2\vartheta^2N^{1/3},
\end{align*}
where the last inequality uses
\(C_{\mathrm{loss}}\leq a\vartheta^2/4\).
Consequently,
\begin{align}\label{eq:variance-mixed-high}
  \P\left(
    H^{\mathrm{mix}}_{m,n}-\E[H_{m,n}]
    \geq\frac a2\vartheta^2N^{1/3}
  \right)
  \geq\frac12.
\end{align}
Only the first \(L_N\) vertical boundary increments \((Y_{0,j})_{1\le j\le L_N}\) are tilted by \(\eps\)
in passing from \(H\) to \(H^{\mathrm{mix}}\).  By \eqref{eq:exp_tilt}, the law of \(H^{\mathrm{mix}}\) has density
\[
  G_N:=\exp\left\{
    \eps\sum_{j=1}^{L_N}Y_{0,j}-L_NK_\nu(\eps)\right\}
\]
relative to the law of \(H\).
Since \(K_\nu(0)=0\) and \(K_\nu''\) is locally bounded,
\[
  \E[G_N^2]
  =\exp\bigl\{L_N[K_\nu(2\eps)-2K_\nu(\eps)]\bigr\}
  \leq e^{CL_N\eps^2}
  \leq e^{C\vartheta^3}.
\]
Let
\[
  E_4:=\left\{
    H_{m,n}-\E[H_{m,n}]
       \geq\frac a2\vartheta^2N^{1/3}\right\}.
\]
By change of measure,
\eqref{eq:variance-mixed-high} says
\(\E[G_N\one_{E_4}]\geq1/2\). Cauchy-Schwarz gives \(\E[G_N\one_{E_4}] \le \sqrt{\E[G_N^2] \P(E_4)}\), and rearranging gives
\[
  \P(E_4)\geq\frac{1}{4\E[G_N^2]}
  \geq\frac14e^{-C\vartheta^3}.
\]
On the event \(E_4\),
\[
  (H_{m,n}-\E[H_{m,n}])^2
  \geq \frac{a^2}{4}\vartheta^4N^{2/3}.
\]
Consequently,
\begin{align*}
  \Var(H_{m,n})
  &=\E\bigl[(H_{m,n}-\E[H_{m,n}])^2\bigr]\geq
    \E\bigl[(H_{m,n}-\E[H_{m,n}])^2\one_{E_4}\bigr]\\
  &\geq
    \frac{a^2}{4}\vartheta^4N^{2/3}\P(E_4)\geq
    \frac{a^2\vartheta^4}{16}
       e^{-C\vartheta^3}N^{2/3}. \qedhere
\end{align*}
\end{proof}

\section{Point-source growth}
\label{sec:boundary}

In this section, we study growth from a single source at \((1,1)\), with
height zero at \((1,1)\) and height \(-\infty\) along the coordinate axes.
For exponential last-passage percolation and the log-gamma polymer, this gives
the usual point-to-point models without stationary boundary weights and without
the weight at \((1,1)\). Under \assref{PC} and an additional integrability
condition on the single-step boundary increments, we construct this height
field, derive its law of large numbers along characteristic directions, and
prove a KPZ-scale upper bound on its mean squared deviation from the limiting
shape.

Throughout this section, assume \assref{C}, let \(\mu,\nu\) be nondegenerate
with \(\mathcal J\ne\emptyset\), and retain \(\mathcal J\), \(\Delta_s\), and
\(\chi\) from Section~\ref{sec:nonlinearity}. Write \(o=(1,1)\) and
\(|z|_1=|z_1|+|z_2|\) for \(z=(z_1,z_2)\in\R^2\), with vector inequalities
understood coordinatewise. Unless stated otherwise, all couplings below use the
same i.i.d.\ \(\Unif(0,1)\) variables \((U_{m,n})_{m,n\geq 1}\)
in~\eqref{eq:bulk_recursion}.

\subsection{Construction and stationary comparison}\label{sec:BI}

For \(u\in(0,1)\), set
\begin{equation} \label{eq:aubu_def}
  \mathfrak a_u:=\inf_{v\in\mathcal S}\theta_u(v),
  \quad \text{and}\quad
  \mathfrak b_u:=\inf_{v\in\mathcal S}\bigl(\theta_u(v)-v\bigr).
\end{equation}
These quantities serve as the horizontal and vertical increments along the first row and first column of the point-source field defined below. Equivalently,
\(\mathfrak a_u=-\theta_u^*(0)\) and
\(\mathfrak b_u=-\theta_u^*(1)\), with the convex conjugate defined in 
Proposition~\ref{prop:microscopic-variational}.

\begin{assumption}[Boundary integrability]{BI}
\label{BI}
For \(U\sim\Unif(0,1)\),
\begin{align}\label{bf:eq:rewards}
  \E[\mathfrak a_U^2+\mathfrak b_U^2]<\infty.
\end{align}
\end{assumption}

We assume \assref{BI} throughout the remainder of this section.
\begin{definition}[Point-source field]
\label{def:point-source}
Let \((U_{m,n})_{m,n\geq 1}\) be i.i.d.\ \(\Unif(0,1)\). Set
\(H^\square_{1,1}=0\), and
\[
  H^\square_{m,1}=\sum_{i=2}^m\mathfrak a_{U_{i,1}},
  \qquad
  H^\square_{1,n}=\sum_{j=2}^n\mathfrak b_{U_{1,j}},
  \qquad m,n\geq1,
\]
where empty sums are zero. For \(m,n\geq2\), use \eqref{eq:bulk_recursion}:
\begin{align}\label{eq:point-source-recursion}
  H^\square_{m,n}
  =H^\square_{m-1,n}
   +\theta_{U_{m,n}}
      \bigl(H^\square_{m,n-1}-H^\square_{m-1,n}\bigr).
\end{align}
Set \(H^\square_{m,0}=H^\square_{0,n}=-\infty\) for \(m,n\geq0\).
The variable \(U_{1,1}\) is unused.
\end{definition}

\begin{remark}
By \eqref{eq:update-supports}, the values of \(\theta_u(v)\)
and \(\theta_u(v)-v\) lie in the closed sets \(I_\mu\) and \(I_\nu\).
Since \(\mathfrak a_u\) and \(\mathfrak b_u\) are finite for almost every \(u\in(0,1)\) by \assref{BI}, we have
\begin{align}\label{eq:reward-supports}
  \mathfrak a_u\in I_\mu\quad\text{and}\quad \mathfrak b_u\in I_\nu.
\end{align}
Thus, 
\eqref{eq:point-source-recursion} is well defined almost surely.

With the convention \(0\cdot(-\infty)=0\), the variational update
\eqref{eq:convex_repr} holds almost
surely for \(H^\square\) at every
\((m,n)\in\Z_{>0}^2\setminus\{o\}\).
On the first row only \(p=0\) contributes, giving
\(\mathfrak a_u=-\theta_u^*(0)\); on the first column only \(p=1\)
contributes, giving \(\mathfrak b_u=-\theta_u^*(1)\).
\qedex \end{remark}

The variational formula \eqref{eq:convex_repr} together with \eqref{eq:aubu_def} gives
\begin{align}\label{eq:point-source-local-lower}
  H^\square_{m,n}\geq
  \max\bigl\{
    H^\square_{m-1,n}+\mathfrak a_{U_{m,n}},\,
    H^\square_{m,n-1}+\mathfrak b_{U_{m,n}}
  \bigr\},\qquad m,n\geq2.
\end{align}

\begin{proposition}[Stationary comparison and integrability]
\label{bf:prop:domination}
For every fixed \(s\in\mathcal J\), when \(H^\square\) and \(H^{(s,-s)}\) are constructed with the same bulk uniforms \((U_{m,n})_{m,n\geq 1}\),
\begin{align}\label{bf:eq:domination}
  H^\square_{o+z}
  \leq H^{(s,-s)}_{o+z}-H^{(s,-s)}_o,
  \qquad z\in\Z_{\geq0}^2.
\end{align}
The field \((H^{(s,-s)}_{o+z}-H^{(s,-s)}_o)_{z\in\Z_{\geq0}^2}\) has the same law as
\((H^{(s,-s)}_z)_{z\in\Z_{\geq0}^2}\).
Moreover, there is \(C<\infty\) such that
\begin{align}\label{bf:eq:coarse}
  \E\bigl[(H^\square_{o+z})^2\bigr]\leq C|z|_1^2,
  \qquad z\in\Z_{\geq0}^2.
\end{align}
\end{proposition}
\begin{proof}
By the definitions of \(\mathfrak a_u\) and \(\mathfrak b_u\), \eqref{eq:aubu_def}, for \(m,n\geq 1\), 
\begin{align}\label{eq:point-source-increment-comparison}
  \mathfrak a_{U_{m,n}}\leq \theta_{U_{m,n}}(V_{m,n}^{(s,-s)})=X^{(s,-s)}_{m,n},
  \qquad
  \mathfrak b_{U_{m,n}}\leq \theta_{U_{m,n}}(V_{m,n}^{(s,-s)})-V_{m,n}^{(s,-s)} = Y^{(s,-s)}_{m,n}.
\end{align}
Along the first row and column, summing these inequalities
from \(o\) implies that \eqref{bf:eq:domination} holds when \(z_1=0\) or \(z_2=0\).
Applying Corollary~\ref{cor:path-boundary-comparison} to the shifted fields
\((H^\square_{o+z})_{z\in\Z_{\ge 0}^2}\) and \((H^{(s,-s)}_{o+z}-H^{(s,-s)}_o)_{z\in\Z_{\ge 0}^2}\) gives \eqref{bf:eq:domination}.
The identity in law for \((H^{(s,-s)}_{o+z}-H^{(s,-s)}_o)_{z\in\Z_{\ge 0}^2}\) follows from
\eqref{eq:height-stationarity} and
Corollary~\ref{cor:opposite-tilts}.

To prove \eqref{bf:eq:coarse}, put \(L=|z|_1=z_1+z_2\). Using
Definition~\ref{def:point-source} at \((1+z_1,1)\) and iterating
\eqref{eq:point-source-local-lower} vertically to \(o+z\) gives
\[
  H^\square_{o+z}\geq
  \sum_{i=2}^{1+z_1}\mathfrak a_{U_{i,1}}
  +\sum_{j=2}^{1+z_2}\mathfrak b_{U_{1+z_1,j}}.
\]
The right-hand side is a sum of \(L\) random variables whose second moments are
finite by \assref{BI}, so Cauchy-Schwarz bounds its second moment by \(CL^2\).
Similarly, writing \(H^{(s,-s)}_{o+z}-H^{(s,-s)}_o\) as a sum of \(z_1\)
horizontal increments and \(z_2\) vertical increments, each with finite second
moment by Proposition~\ref{prop:moments} and Corollary~\ref{cor:opposite-tilts},
Cauchy-Schwarz gives \(\E[(H^{(s,-s)}_{o+z}-H^{(s,-s)}_o)^2]\leq CL^2\).
Combining this with \eqref{bf:eq:domination} and the lower bound above gives
\eqref{bf:eq:coarse}.
\end{proof}

\begin{remark}[Multiplicative form]
\label{rem:envelope}
Assume additionally \assref{PC} with parameter \(\gamma>0\)
and put \(Z^{\square,(\gamma)}=e^{\gamma H^\square}\),
with the convention \(e^{-\infty}=0\). Then
\[
  Z^{\square,(\gamma)}_o=1,\qquad
  Z^{\square,(\gamma)}_{m,0}
  =Z^{\square,(\gamma)}_{0,n}=0,
  \qquad m,n\geq0.
\]
Almost surely, for all \(m,n\geq1\) with \((m,n)\ne o\),
\begin{align}\label{eq:envelope}
  Z^{\square,(\gamma)}_{m,n}
  =\sup_{(\alpha,\beta)\in\mathcal K_{U_{m,n}}^{(\gamma)}}
     \left\{\alpha Z^{\square,(\gamma)}_{m-1,n}
            +\beta Z^{\square,(\gamma)}_{m,n-1}\right\}.
\end{align}
For \(m,n\geq2\), this follows from
Proposition~\ref{prop:multiplicative-variational}.
On the first row and column, it follows from
\[
  \max_{(\alpha,\beta)\in\mathcal K_u^{(\gamma)}}\alpha
  =e^{\gamma\mathfrak a_u}
  \quad \text{and}\quad
  \max_{(\alpha,\beta)\in\mathcal K_u^{(\gamma)}}\beta
  =e^{\gamma\mathfrak b_u},
\]
which hold by the definition of $\mathcal{K}_u^{(\gamma)}$ in Proposition~\ref{prop:multiplicative-variational}.
\qedex \end{remark}

\subsection{Variational shape and main result}
\label{sec:point-source}

Assume additionally \assref{PC} throughout the remainder of this
section. Recall \eqref{eq:characteristic-ratio}:
\[
  \chi(s)=\frac{K_\nu''(-s)}{K_\mu''(s)},\qquad s\in\mathcal J.
\]
For \(z\in[0,\infty)^2\), define
\begin{align}\label{bf:eq:shape}
  \ell_s(z):=z_1K_\mu'(s)+z_2K_\nu'(-s)
  \quad \text{and}\quad
  \mathfrak f(z):=\inf_{s\in\mathcal J}\ell_s(z).
\end{align}
For \(z\in\Z_{>0}^2\), \(\ell_s(z)=\E[H^{(s,-s)}_z]\) by
Proposition~\ref{prop:moments} and
Corollary~\ref{cor:opposite-tilts}. By Corollary~\ref{cor:opposite-tilts} and
Proposition~\ref{prop:stationarity},
\(X_{m,n}^{(s,-s)}\sim\mu^{(s)}\) and
\(Y_{m,n}^{(s,-s)}\sim\nu^{(-s)}\).
Taking expectations in
\eqref{eq:point-source-increment-comparison} therefore gives
\[
  \E[\mathfrak a_U]\leq K_\mu'(s),\quad \text{and}\quad
  \E[\mathfrak b_U]\leq K_\nu'(-s),\qquad s\in\mathcal J.
\]
Consequently, for any fixed \(s_0\in\mathcal J\),
\begin{align}\label{eq:point-source-shape-growth}
  z_1\E[\mathfrak a_U]+z_2\E[\mathfrak b_U]
  \leq\mathfrak f(z)\leq\ell_{s_0}(z),
  \qquad z\in[0,\infty)^2.
\end{align}
Thus \(\mathfrak f\) is finite and satisfies
\(|\mathfrak f(z)|\leq C|z|_1\) throughout the quadrant.
For \(z\in(0,\infty)^2\),
\begin{align}\label{eq:point-source-mean-derivative}
  \partial_s\ell_s(z)
  =\Delta_s(z_1,z_2)
  =K_\mu''(s)\bigl(z_1-z_2\chi(s)\bigr).
\end{align}
Here \(\Delta_s(z_1,z_2)\) denotes the extension of \eqref{eq:Delta_s} to \((z_1,z_2)\in(0,\infty)^2\).

By Lemma \ref{lem:convexity-hierarchy},\assref{PC} implies \assref{APC}, so Proposition~\ref{prop:cumulant-dichotomy} and Corollary~\ref{cor:opposite-tilts} give
\[
  C_3\bigl(\mu^{(s)},\nu^{(-s)}\bigr)>0,
  \qquad s\in\mathcal J.
\]
Thus \(\chi\) is strictly decreasing by
\eqref{eq:characteristic-ratio-derivative}. Whenever
\(z_1/z_2\in\chi(\mathcal J)\), let \(s(z)\) be the unique tilt with
\(\chi(s(z))=z_1/z_2\). Since \(\chi\) is strictly decreasing, by \eqref{eq:point-source-mean-derivative} we have  \(\partial_s\ell_s(z)<0\) for \(s<s(z)\)
and \(\partial_s\ell_s(z)>0\) for \(s>s(z)\). Consequently,
\begin{equation} \label{eq:fraks}
  \mathfrak f(z)=\ell_{s(z)}(z),
  \qquad \Delta_{s(z)}(z_1,z_2)=0.
\end{equation}

The following theorem is the main result of this section. 

\begin{theorem}\label{bf:thm:main}
Let \(\mu,\nu\) be nondegenerate laws satisfying
 \assref{PC} and \assref{BI}, with
\(\mathcal J\ne\emptyset\). Fix a nontrivial compact interval
\(J_0\subset\mathcal J\). There are \(C,L_0<\infty\) such that
\begin{align}\label{bf:eq:main}
  \E\bigl[(H^\square_{o+z}-\mathfrak f(z))^2\bigr]
  \leq C|z|_1^{2/3}
\end{align}
for \(z\in\Z_{>0}^2\) with \(|z|_1\geq L_0\) and
\(z_1/z_2\in\chi(J_0)\). In particular,
\(\Var(H^\square_{o+z})\leq C|z|_1^{2/3}\).
\end{theorem}

\subsection{Proof of Theorem \ref{bf:thm:main}}
To prove Theorem \ref{bf:thm:main}, we write 
\[
(H^\square_{o+z}-\mathfrak f(z))^2 = (H^\square_{o+z}-\mathfrak f(z))_+^2 + (H^\square_{o+z}-\mathfrak f(z))_-^2,
\]
and control the expectation of each term on the right-hand side.

\subsubsection{Controlling the positive part}

 Fix \(z\in\Z_{>0}^2\) with
\(z_1/z_2\in\chi(J_0)\) and put \(s=s(z)\).
Then \(\mathfrak f(z)=\ell_s(z)=\E[H^{(s,-s)}_z]\).
By \eqref{bf:eq:domination} of Proposition \ref{bf:prop:domination} and \eqref{eq:height-stationarity}, 
\begin{align}\label{bf:eq:upper}
  \E\bigl[(H^\square_{o+z}-\mathfrak f(z))_+^2\bigr]
  &\leq
  \E\bigl[(H^{(s,-s)}_{o+z}-H^{(s,-s)}_o
                -\mathfrak f(z))^2\bigr]=\Var(H^{(s,-s)}_z).
\end{align} 
Lemma~\ref{bf:lem:stationary-input} below provides the required
variance bound via Corollary~\ref{cor:variance-exits} and Lemma~\ref{lem:tails-exit}.

\begin{lemma}[Uniform stationary estimates]
\label{bf:lem:stationary-input}
Let \(\mu,\nu\) be nondegenerate probability laws satisfying
 \assref{PC}, with \(\mathcal J\ne\emptyset\). Fix a compact interval \(J_1\subset\mathcal J\) and a constant \(A > 0\).
There exists \(C<\infty\), depending only on \(\mu,\nu\), \(A\), and \(J_1\), such that,
for every \(s\in J_1\) and integers \(m,n\geq1\) with 
\(|\Delta_s(m,n)|\le A(m+n)^{2/3}\),
\[
  \Var(H^{(s,-s)}_{m,n})\leq C(m+n)^{2/3}
  \quad\text{and}\quad
  \E\left[\E_{\Q^{(s,-s)}_{m,n}}
     [(\tau_X+\tau_Y)^4]\right]\leq C(m+n)^{8/3}.
\]
\end{lemma}

\begin{proof}
Equation \eqref{eq:variance-upper} of Corollary \ref{cor:variance-exits} gives \(\Var(H^{(s,-s)}_{m,n})\leq C(m+n)^{2/3}\). There, the constant is uniform over \(|s| \le s_*\), where \(s_*\) is chosen so that \([-4s_*,4s_*] \subseteq \mathcal J\). By Corollary \ref{cor:opposite-tilts}, for each \(t\) in the interior of \(\mathcal J\), we can find an \(s_*\) so that the constant is uniform over \(s \in [t-s_*,t +s_*]\). By compactness, we may cover \(J_1\) with finitely many of these intervals and the constant \(C\) in \(\Var(H^{(s,-s)}_{m,n})\leq C(m+n)^{2/3}\) is uniform. For the bound on \(\tau_X\),  apply Lemma \ref{lem:tails-exit} with $N=m+n$ and \(t=(m+n)^{-2/3}\) to get
\[
  \E\left[\E_{\Q^{(s,-s)}_{m,n}}
    [e^{(m+n)^{-2/3}\tau_X}]\right]\leq C,
\]
with a similar argument for the uniformity of \(C\) over \(J_1\). Since \(x^4\leq4!e^x\) for \(x\geq0\), we have 
\begin{align}\label{eq:tauX4}
E\left[\E_{\Q^{(s,-s)}_{m,n}}
     [\tau_X^4]\right] \le C(m+n)^{8/3}.
\end{align}

To control \(\tau_Y\), interchange the boundary laws and the
coordinates. The swapped update is
\(\widetilde\theta_u(v)=\theta_u(-v)+v\), and its exponential
transform is \(\widetilde\Phi_u^{(\gamma)}(r)
=r\Phi_u^{(\gamma)}(1/r)\), which is convex.
At an interior support point, Lemma~\ref{lem:convex-supporting-slopes}
gives
\[
  \widetilde p_u(v)
  =1-\theta'_{u,-}(-v)
  \geq1-\theta'_{u,+}(-v)
  =1-p_u(-v).
\]
If \(R=\sup\mathcal S<\infty\), then
\[
  \widetilde p_u(-R)
  =\widetilde\theta'_{u,+}(-R)
  =1-\theta'_{u,-}(R)
  =1-p_u(R).
\]
The case of a finite left endpoint is analogous.
The original path with its coordinates interchanged
has south-transition probability \(1-p\) and horizontal exit coordinate \(\tau_Y\). Lemma~\ref{lem:monotone-tauY} therefore gives \(\Q^{(s,-s)}_{m,n}(\tau_Y\geq \ell)\leq \widetilde\Q^{(-s,s)}_{n,m}(\tau_X\geq \ell)\), where \(\widetilde\Q^{(-s,s)}_{n,m}\) is the quenched path measure associated with the interchanged boundary laws \((\nu^{(-s)},\mu^{(s)})\) and update map \(\widetilde\theta_u\).
Apply the bound \eqref{eq:tauX4} to the
interchanged boundary laws to obtain
\[
  \E\left[
    \E_{\Q^{(s,-s)}_{m,n}}[\tau_Y^4]
  \right]
  \leq
  \E\left[
    \E_{\widetilde\Q^{(-s,s)}_{n,m}}[\tau_X^4]
  \right]
  \leq C(m+n)^{8/3}.
\] 
Finally,
\((\tau_X+\tau_Y)^4=\tau_X^4+\tau_Y^4\) since \(\tau_X\tau_Y=0\).
\end{proof}

\subsubsection{Controlling the negative part}

To control \(\E[(H^\square_{o+z}-\mathfrak f(z))_-^2]\), we start by constructing the following coupling. Fix \(c=(c_1,c_2)\in o+\Z_{\geq0}^2\) and
\(s\in\mathcal J\). Let
\[
  \widehat X_{i,0}\sim\mu^{(s)},\qquad
  \widehat Y_{0,j}\sim\nu^{(-s)},\qquad i,j\geq1,
\]
be mutually independent variables, independent of all bulk
uniforms. Define \(\widehat H^{(s,-s)}\) by Definition~\ref{def:field},
using the boundary increments \(\widehat X\) and \(\widehat Y\) and the bulk inputs
\[
  \widehat U_{i,j}:=U_{c_1+i,c_2+j},\qquad i,j\geq1.
\]
Thus, \(\widehat H^{(s,-s)}\) has the law of
\(H^{(s,-s)}\).  Write \(\widehat\Q_d^{(s,-s)}\),  \(d\in\Z_{>0}^2\), for its path measure.

\begin{lemma}
\label{bf:lem:cut}
For any \(c \in  o+\Z_{\geq0}^2\), define the coupling described above. Then, for any \(d \in \Z_{>0}^2\),
\begin{align}\label{bf:eq:cut}
  H^\square_{c+d}\geq\widehat H_d^{(s,-s)}
  +\E_{\widehat\Q_d^{(s,-s)}}
     \left[H^\square_{c+(\tau_X,\tau_Y)}
            -\widehat H_{\tau_X,\tau_Y}^{(s,-s)}\right].
\end{align}
Moreover, \(\widehat\Q_d^{(s,-s)}\) is independent of the entire family
\begin{align}\label{eq:family}
  \{H^\square_z:z\in\Z_{>0}^2,\ 
      z_1=c_1\text{ or }z_2=c_2\}.
\end{align}
\end{lemma}

\begin{proof}
Apply the first inequality in
Corollary~\ref{cor:path-boundary-comparison}, taking the two fields there to be
\(\widehat H_{i,j}^{(s,-s)}\) and
\(H^\square_{c+(i,j)}-H^\square_c\).
The terms \(H^\square_c\) cancel, giving \eqref{bf:eq:cut}. \eqref{eq:family} follows because  the measure \(\widehat\Q_d^{(s,-s)}\) depends only on the  boundary
increments \((\widehat X_{i,0},\widehat Y_{0,i})_{i\geq1}\) and \(U_{i,j}\) with \(i>c_1\) and \(j>c_2\), whereas every
height field in~\eqref{eq:family} depends only on \(U_{i,j}\)
with \(i\leq c_1\) or \(j\leq c_2\).
\end{proof}

For \(z \in \Z_{> 0}^2\), define
\begin{equation} \label{eq:alpha_v_F_def}
  \alpha(z):=\frac{z_1}{|z|_1},\quad
  \upsilon(s):=\frac{\chi(s)}{1+\chi(s)},\quad \text{and}\quad F(z):=
    \E\bigl[(\mathfrak f(z)-H^\square_{o+z})_+^2\bigr]
  ^{1/2}.
\end{equation}
By \eqref{bf:eq:upper} and Lemma~\ref{bf:lem:stationary-input},
it remains to prove
\[
  F(z)\leq C|z|_1^{1/3}
\]
for \(\alpha(z)\in\upsilon(J_0)\) and \(|z|_1\) sufficiently large. By \eqref{bf:eq:coarse} and \eqref{eq:point-source-shape-growth}, we have the a priori bound
\begin{align}\label{bf:eq:coarse-deficit}
  F(z)
  \leq\left(
       2\mathfrak f(z)^2+2\E[(H^\square_{o+z})^2]
      \right)^{1/2}
  \leq C|z|_1,\qquad z\in\Z_{>0}^2.
\end{align}
To complete the proof, we condition on the exit point \((\tau_X,\tau_Y)\) under the path measure \(\widehat\Q_d^{(s,-s)}\) and perform an induction argument on \(|z|_1\). The key is Lemma \ref{bf:lem:recursion} below. Fix a compact interval \(J_1\subset\mathcal J\) with
\(J_0\subset\operatorname{int}J_1\). Choose a compact interval \(K\subset(0,1)\) such that
\begin{align}\label{bf:eq:direction-interval}
  \upsilon(J_0)\subset\operatorname{int}K\quad \text{and}\quad
  K\subset\upsilon(\operatorname{int}J_1).
\end{align}
For \(z \in \Z_{>0}^2\) such that \(\alpha(z)\in K\), set
\begin{equation} \label{cds_quantities}
  z^-:=\lfloor z/2\rfloor,\quad d:=z-z^-,
  \quad c:=o+z^-, \text{and}\quad s = s(d)
\end{equation}
where the floor is defined coordinatewise. Thus \(c+d=o+z\).
Since \(d_i=z_i/2+O(1)\),
\[
  \alpha(d)=\frac{z_1+O(1)}{|z|_1+O(1)}
           =\alpha(z)+O(|z|_1^{-1}).
\]
Consequently, the characteristic tilt \(s=s(d)\) belongs to
\(J_1\) for all sufficiently large \(|z|_1\), uniformly over
\(\alpha(z)\in K\).
Next, define
\[
  \mathsf P(z,w):=
  \E\left[
    \widehat\Q_d^{(s,-s)}\bigl(z^-+(\tau_X,\tau_Y)=w\bigr)
  \right].
\]
The following technical lemma allows us to complete the proof of Theorem \ref{bf:thm:main}. It relies on Lemmas~\ref{bf:lem:walk} and~\ref{bf:lem:shape} in Appendix~\ref{app:point-source-estimates}.
\begin{lemma}
\label{bf:lem:recursion}
There exist constants \(C,L_* \in (0,\infty)\) and \(q_0\in(0,1)\) such that the following hold for every \(z\in\Z_{>0}^2\) with \(\alpha(z)\in K\) and
\(|z|_1>L_*\). 
First, every \(w \in \Z_{\ge 0}^2\) with \(\mathsf P(z,w)>0\) has positive coordinates
and satisfies
\begin{align}\label{bf:eq:chain-size}
  |z|_1/3\leq|w|_1\leq q_0 |z|_1.
\end{align}
Furthermore,\begin{align}\label{bf:eq:recursion}
  F(z)\leq
  \left(\sum_w\mathsf P(z,w)F(w)^2\right)^{1/2}
  +C|z|_1^{1/3}.
\end{align}
 Moreover,
\begin{align}\label{bf:eq:angle-moment}
  \sum_w\mathsf P(z,w)|\alpha(w)-\alpha(z)|^4
  \leq C|z|_1^{-4/3}.
\end{align}

\end{lemma}
\begin{proof}
Write \(a=\min_{r\in K}\min\{r,1-r\}\in(0,1/2)\).
Recall the set of up-right paths \(\Pi_{d_1,d_2}\) from Definition \ref{def:Q}. For \(\pi\in\Pi_{d_1,d_2}\), define
\[
  W(\pi):=z^-+(\tau_X(\pi),\tau_Y(\pi)).
\]
Since
\(0\leq\tau_X\leq d_1\), \(0\leq\tau_Y\leq d_2\), and
\(\tau_X\tau_Y=0\), we have \(z^-\leq W\leq z\) coordinatewise,
with \(W_i=z_i^-\) for some 
\(i\in\{1,2\}\).
As \(z_i\geq a|z|_1\) for \(i=1,2\), both coordinates of \(W\) are
positive for all sufficiently large \(|z|_1\), and
\[
  |z|_1/3\leq |W|_1
  \leq |z|_1- d_i
  \leq(1-a/2)|z|_1,
\]
where we used \(d_i=\lceil z_i/2\rceil\geq z_i/2\geq a |z|_1/2\).
This gives \eqref{bf:eq:chain-size} with \(q_0=1-a/2\). 

Next, let \(\widehat H^{(s,-s)}\) be the stationary height field in Lemma~\ref{bf:lem:cut} with \(c=o+z^-\) and \(s=s(d)\), and set
\[
  S_{i,j}:=\widehat H_{i,j}^{(s,-s)}-\ell_s(i,j),
  \qquad i,j\geq0.
\]
Substituting \(\widehat H^{(s,-s)}=\ell_s+S\) into
\eqref{bf:eq:cut} (with \(c = o +z^-\)) and using
\(z=z^-+d\) and \(W=z^-+(\tau_X,\tau_Y)\) gives
\begin{align} \label{eq:ells-H}
  \ell_s(z)-H^\square_{o+z}
  \leq
  \E_{\widehat\Q_d^{(s,-s)}}
    [\ell_s(W)-H^\square_{o+W}]
  +\E_{\widehat\Q_d^{(s,-s)}}[S_{\tau_X,\tau_Y}]
  -S_d.
\end{align}
Since \(s = s(d)\), \eqref{eq:fraks} gives \(\Delta_s(d_1,d_2) = 0\). Then, since \(|d|_1\asymp |z|_1\),
Lemma~\ref{bf:lem:stationary-input} gives
\begin{equation} \label{eq:ESd2}
  \E[S_d^2]\leq C|z|_1^{2/3}
  \quad \text{and}\quad
  \E\left[
    \E_{\widehat\Q_d^{(s,-s)}}[(\tau_X+\tau_Y)^4]
  \right]\leq C|z|_1^{8/3}.
\end{equation}
\(S_{k,0}\) and \(S_{0,\ell}\) are centered sums of independent
increments with uniformly bounded fourth moments.
Apply Lemma~\ref{bf:lem:walk} to \(S_{k,0}\) with weights
\(\widehat\Q_d^{(s,-s)}(\tau_X=k)\), and to \(S_{0,k}\) with
weights \(\widehat\Q_d^{(s,-s)}(\tau_Y=k)\).
This gives
\begin{align} \label{eq:St_bd}
  \E\left[
    \left(
      \E_{\widehat\Q_d^{(s,-s)}}[|S_{\tau_X,0}|]
    \right)^2
  \right]\leq C|z|_1^{2/3}\quad \text{and}\quad 
  \E\left[
    \left(
      \E_{\widehat\Q_d^{(s,-s)}}[|S_{0,\tau_Y}|]
    \right)^2
  \right]\leq C|z|_1^{2/3}.
\end{align}
Since \(S_{0,0}=0\) and \(\tau_X\tau_Y=0\),  we have \(S_{\tau_X,\tau_Y}=S_{\tau_X,0}+S_{0,\tau_Y}\).
Then, using
\[
  \left(
    S_d-\E_{\widehat\Q_d^{(s,-s)}}[S_{\tau_X,\tau_Y}]
  \right)^2
  \leq 3 \left( S_d^2
  +\E_{\widehat\Q_d^{(s,-s)}}[|S_{\tau_X,0}|]^2
  +\E_{\widehat\Q_d^{(s,-s)}}[|S_{0,\tau_Y}|]^2\right),
\]
along with \eqref{eq:ESd2}-\eqref{eq:St_bd}, we obtain
\begin{equation} \label{eq:Sd_centered}
\E\left[
    \left(
      S_d-\E_{\widehat\Q_d^{(s,-s)}}[S_{\tau_X,\tau_Y}]
    \right)^2
  \right]
  \leq C|z|_1^{2/3}.
\end{equation}
Since \(\mathfrak f(z)\leq\ell_s(z)\), \eqref{eq:ells-H}
implies
\[
  (\mathfrak f(z)-H^\square_{o+z})_+
  \leq
  \E_{\widehat\Q_d^{(s,-s)}}
    [(\ell_s(W)-H^\square_{o+W})_+]
  +\left|
    S_d-\E_{\widehat\Q_d^{(s,-s)}}[S_{\tau_X,\tau_Y}]
   \right|.
\]
Recalling the definition of \(F\) in \eqref{eq:alpha_v_F_def}, Minkowski's inequality and \eqref{eq:Sd_centered} therefore give
\begin{equation} \label{eq:Fz_bound}
  F(z)\leq
  \E\left[
    \left(
      \E_{\widehat\Q_d^{(s,-s)}}
        [(\ell_s(W)-H^\square_{o+W})_+]
    \right)^2
  \right]^{1/2}
  +C|z|_1^{1/3}.
\end{equation}
By Jensen's inequality,
\begin{equation} \label{eq:1456}
\begin{aligned}
  \E\left[
    \left(
      \E_{\widehat\Q_d^{(s,-s)}}
        [(\ell_s(W)-H^\square_{o+W})_+]
    \right)^2
  \right]
  &\leq
  \E\left[
    \E_{\widehat\Q_d^{(s,-s)}}
      [(\ell_s(W)-H^\square_{o+W})_+^2]
  \right]\\
  &=
  \sum_w\E\left[
    \widehat\Q_d^{(s,-s)}(W=w)
    (\ell_s(w)-H^\square_{o+w})_+^2
  \right].
\end{aligned}
\end{equation}
For every possible \(w\), the vertex \(o+w\) lies on \(\{c_1\}\times\Z_{\ge c_2}\cup \Z_{\ge c_1}\times\{c_2\}\).
Lemma~\ref{bf:lem:cut} therefore makes
\(\widehat\Q_d^{(s,-s)}(W=w)\) independent of
\(H^\square_{o+w}\). Consequently,
\begin{align} \label{eq:190}
  \E\left[
    \widehat\Q_d^{(s,-s)}(W=w)
    (\ell_s(w)-H^\square_{o+w})_+^2
  \right]=
  \mathsf P(z,w)\,
  \E[(\ell_s(w)-H^\square_{o+w})_+^2].
\end{align}
Combining \eqref{eq:Fz_bound}-\eqref{eq:190} gives
\begin{equation} \label{eq:Fzle}
  F(z)\leq
  \left(
    \sum_w\mathsf P(z,w)
      \E[(\ell_s(w)-H^\square_{o+w})_+^2]
  \right)^{1/2}
  +C|z|_1^{1/3}.
\end{equation}
Now, \(\mathfrak f(w) \le \ell_s(w)\),
\[
  (\ell_s(w)-H^\square_{o+w})_+
  \leq
  (\mathfrak f(w)-H^\square_{o+w})_+
  +\ell_s(w)-\mathfrak f(w).
\]
From \eqref{eq:Fzle} and Minkowski's inequality, we have
\begin{align*}
  F(z)
  \leq
  \left(\sum_w\mathsf P(z,w)F(w)^2\right)^{1/2}
  +\left(
    \sum_w\mathsf P(z,w)
      [\ell_s(w)-\mathfrak f(w)]^2
   \right)^{1/2}
  +C|z|_1^{1/3}.
  \end{align*}
By \eqref{bf:eq:chain-size}, we may apply Lemma~\ref{bf:lem:shape} to obtain \(0 \le \ell_s(w) - \mathfrak f(w) \le C|w - d|_1^2 |z|_1^{-1}\) for all \(w\) such that \(\mathsf P(z,w)  > 0\). 
Since \(|z^--d|_1\leq2\), we have
\(|W-d|_1\leq\tau_X+\tau_Y+2\).
Then, since \(|d|_1\asymp |z|_1\), 
\eqref{eq:ESd2} gives
\begin{align}\label{eq:ell_bound}
  \sum_w\mathsf P(z,w)
    [\ell_s(w)-\mathfrak f(w)]^2
  \leq
  \frac{C}{|z|_1^2}
  \E\left[
    \E_{\widehat\Q_d^{(s,-s)}}
      [(\tau_X+\tau_Y+2)^4]
  \right]\leq C|z|_1^{2/3},
\end{align}
proving \eqref{bf:eq:recursion}. Finally,
\[
  |\alpha(W)-\alpha(z)|
  \leq C\frac{\tau_X+\tau_Y+2}{|z|_1},
\]
so the second bound in \eqref{eq:ESd2} gives
\eqref{bf:eq:angle-moment}.
\end{proof}

\subsubsection{Completing the proof}

\begin{proof}[Proof of Theorem~\ref{bf:thm:main}]
Let \(\alpha(z)\) and \(F(z)\) be as defined in \eqref{eq:alpha_v_F_def}. By \eqref{bf:eq:upper} and Lemma \ref{bf:lem:stationary-input}, it remains to bound \(F(z)\). Let \(K\) be as in \eqref{bf:eq:direction-interval}, and let
\(q_0,L_*\) be the constants from Lemma~\ref{bf:lem:recursion}.
Set
\[
  \delta(z):=\operatorname{dist}(\alpha(z),K^c).
\]
We prove the stronger estimate: there exists \(B>0\) such that 
\begin{equation} \label{eq:FBdelta_bd}
  F(z)\leq B\frac{|z|_1^{1/3}}{\delta(z)^2}
  \quad\text{for}\quad \alpha(z)\in\operatorname{int}K.
\end{equation}
We proceed by induction on \(|z|_1\).
Choose \(\varepsilon\in(0,1)\) so that \(q_0^{1/3}=(1-\varepsilon)^3\).
For \(|z|_1\leq L_*\), \eqref{eq:FBdelta_bd} follows from
\eqref{bf:eq:coarse-deficit} by taking \(B\) large enough.

Now let \(|z|_1>L_*\) with 
\(\alpha(z)\in\operatorname{int}K\).
If \(w \in \Z_{>0}^2\) satisfies \(\mathsf P(z,w) > 0\) and \(|\alpha(w)-\alpha(z)|\leq\varepsilon\delta(z)\), then
\(\alpha(w)\in\operatorname{int}K\) and
\begin{equation} \label{eq:deltabd}
  \delta(w)\geq(1-\varepsilon)\delta(z).
\end{equation}
By \eqref{bf:eq:chain-size}, \(|w|_1\leq q_0|z|_1<|z|_1\).
The induction hypothesis therefore gives
\[
F(w) \le B \f{|w|_1^{1/3}}{\delta(w)^2} \le Bq_0^{1/3} \f{|z|_1^{1/3}}{(1-\varepsilon)^2\delta(z)^2} = B(1-\varepsilon) \f{|z|_1^{1/3}}{\delta(z)^{2}}.
\]
 Thus,
\[
  \left(
    \sum_{|\alpha(w)-\alpha(z)|\leq\varepsilon\delta(z)}
      \mathsf P(z,w)F(w)^2
  \right)^{1/2}
  \leq
  B(1-\varepsilon)
  \frac{|z|_1^{1/3}}{\delta(z)^2}.
\]
For \(|\alpha(w)-\alpha(z)|>\varepsilon\delta(z)\),
\eqref{bf:eq:coarse-deficit} and \eqref{bf:eq:angle-moment} give
\begin{align*}
  \sum_{|\alpha(w)-\alpha(z)|>\varepsilon\delta(z)}
    \mathsf P(z,w)F(w)^2
  \leq
    \frac{C|z|_1^2}{\varepsilon^4\delta(z)^4}
    \sum_w\mathsf P(z,w)|\alpha(w)-\alpha(z)|^4\leq C\frac{|z|_1^{2/3}}{\delta(z)^4}.
\end{align*}
Using the two preceding displays in \eqref{bf:eq:recursion},
together with \(\sqrt{x+y}\leq\sqrt x+\sqrt y\) and
\(\delta(z)\leq1\), yields
\[
  F(z)
  \leq
  \left(B(1-\varepsilon)+C\right)
  \frac{|z|_1^{1/3}}{\delta(z)^2}
  \leq B\frac{|z|_1^{1/3}}{\delta(z)^2}
\]
once \(B\) is large enough that \(\varepsilon B\geq C\). This completes the induction.

To complete the proof, note that if \(z_1/z_2\in\chi(J_0)\), then
\(\alpha(z)\in\upsilon(J_0)\), and hence
\[
  \delta(z)\geq
  \operatorname{dist}(\upsilon(J_0),K^c)>0.
\]
\eqref{eq:FBdelta_bd}  therefore gives
\(F(z)\leq C|z|_1^{1/3}\) uniformly over these \(z\).
Combining this estimate with \eqref{bf:eq:upper} and
Lemma~\ref{bf:lem:stationary-input} gives \eqref{bf:eq:main}.
\end{proof}

\subsection{Consequences and examples}
\label{subsec:ps-consequences}

\begin{corollary}[Law of large numbers]
\label{bf:cor:lln}
Under the hypotheses of Theorem~\ref{bf:thm:main}, fix
\(\lambda\in\mathcal{J}\) and \(x,y>0\) with
\(x/y=\chi(\lambda)\). Then
\begin{align}\label{bf:eq:lln}
  \frac1N H^\square_{\lfloor Nx\rfloor,\lfloor Ny\rfloor}
  \longrightarrow
  \mathfrak f(x,y)=\ell_\lambda(x,y)
\end{align}
in \(L^2\) and almost surely as \(N\to\infty\).
\end{corollary}
\begin{proof}
Choose a compact interval \(J_0\subset\mathcal J\) with
\(\lambda\in\operatorname{int}J_0\), and apply
Theorem~\ref{bf:thm:main} with this choice.
Put \(z_N=(\lfloor Nx\rfloor,\lfloor Ny\rfloor)-o\).
For all sufficiently large \(N\), \((z_N)_1/(z_N)_2\in\chi(J_0)\).
Homogeneity and local Lipschitz continuity of \(\mathfrak f\),
from Lemma~\ref{bf:lem:shape}, give
\(\mathfrak f(z_N)=N\mathfrak f(x,y)+O(1)\). Thus Theorem~\ref{bf:thm:main} gives, for all sufficiently large \(N\),
\[
  \E\left[\left(
     N^{-1}H^\square_{\lfloor Nx\rfloor,\lfloor Ny\rfloor}
     -\mathfrak f(x,y)\right)^2\right]
  \leq CN^{-4/3}.
\]
This gives convergence in \(L^2\).
Since \(\sum_N N^{-4/3}<\infty\), Chebyshev's inequality and
Borel-Cantelli give almost-sure convergence.
\end{proof}

\begin{corollary}
\label{bf:cor:comparison}
Let \(z\in\Z_{>0}^2\) satisfy \(|z|_1\geq L_0\) and \(z_1/z_2\in\chi(J_0)\) as in Theorem~\ref{bf:thm:main},
and let \(s=s(z)\) be the unique tilt satisfying
\(\chi(s)=z_1/z_2\). When \(H^\square\) and \(H^{(s,-s)}\) are constructed with the same bulk uniforms \((U_{m,n})_{m,n\geq 1}\),
\[
  0\leq
  H^{(s,-s)}_{o+z}-H^{(s,-s)}_o-H^\square_{o+z},
\]
and
\[
  \E\bigl[
    (H^{(s,-s)}_{o+z}-H^{(s,-s)}_o-H^\square_{o+z})^2
  \bigr]
  \leq C|z|_1^{2/3}.
\]
\end{corollary}

\begin{proof}
The first inequality is~\eqref{bf:eq:domination}. By \eqref{eq:height-stationarity},
\(H^{(s,-s)}_{o+z}-H^{(s,-s)}_o\) has the same law as
\(H^{(s,-s)}_z\), whose mean is
\(\ell_s(z)=\mathfrak f(z)\). Hence, by Lemma~\ref{bf:lem:stationary-input} and
Theorem~\ref{bf:thm:main},
\[
  \E\bigl[
    (H^{(s,-s)}_{o+z}-H^{(s,-s)}_o-H^\square_{o+z})^2
  \bigr]
 \leq
  2\Var(H^{(s,-s)}_z)
  +2\E\bigl[(H^\square_{o+z}-\mathfrak f(z))^2\bigr]
  \leq C|z|_1^{2/3}. \qedhere
\]

\end{proof}

\begin{corollary}
\label{bf:cor:pf}
Let the boundary laws be nondegenerate and satisfy
\assref{PC} and \assref{BI}, with
\(0\in\operatorname{int}(\mathcal D(\mu)\cap\mathcal D(\nu))\).
Fix \(0<c_0\leq C_0\) and \(A\geq0\).
For endpoints in the characteristic window \eqref{eq:window}
at \(s=0\), and all sufficiently large \(N\),
\begin{align}\label{bf:eq:pf-centered}
  \E\bigl[(H^\square_{m,n}-\E[H_{m,n}])^2\bigr]\leq CN^{2/3}.
\end{align}
Consequently, for any coupling of the two fields,
\begin{align}\label{bf:eq:pf-comparison}
  \E\bigl[(H^\square_{m,n}-H_{m,n})^2\bigr]\leq CN^{2/3}.
\end{align}
\end{corollary}
\begin{proof}
Choose \(0\in\operatorname{int}J_0\) and
\(J_0\subset\operatorname{int}J_1\subset\mathcal J\) with both intervals
compact. Put \(z=(m,n)-o\). For large \(N\), \(z_1/z_2\in\chi(J_0)\), with \(|z|_1\asymp N\) and
\(|\Delta_0(z_1,z_2)|=O(N^{2/3})\).
Theorem~\ref{bf:thm:main} and \eqref{bf:eq:window-plane} give
\[
  \E\bigl[(H^\square_{m,n}-\mathfrak f(z))^2\bigr]
  \leq CN^{2/3},
  \qquad
  |\mathfrak f(z)-\E[H_{m,n}]|\leq CN^{1/3}.
\]
For the second bound above, use
\(\E[H_{m,n}]=\ell_0(z)+\ell_0(o)\). This gives
\eqref{bf:eq:pf-centered}.
By \eqref{eq:variance-upper} and \eqref{eq:window},
\[
  \Var(H_{m,n})
  \leq |\Delta_0(m,n)|+CN^{2/3}
  \leq CN^{2/3}.
\]
Consequently, for any coupling,
\begin{align*}
  \E\bigl[(H^\square_{m,n}-H_{m,n})^2\bigr]
  \leq
  2\E\bigl[(H^\square_{m,n}-\E[H_{m,n}])^2\bigr]
  +2\Var(H_{m,n})\leq CN^{2/3},
\end{align*}
which gives \eqref{bf:eq:pf-comparison}.
\end{proof}

Corollary~\ref{bf:cor:pf} shows that \(H^\square_{m,n}-H_{m,n}\) is
$O(N^{1/3})$ in \(L^2\). Analogous order-\(N^{1/3}\) comparisons between the
stationary and point-to-point models appear in \cite[Lemma~7.1]{BCS06} for
exponential last-passage percolation and in \cite[Lemma~7.1]{Sepp12} for the
log-gamma polymer.

\begin{remark}[Two polymer-convex examples]
\label{bf:rem:nonlinear-examples}
Theorem~\ref{bf:thm:main} and
Corollaries~\ref{bf:cor:lln}-\ref{bf:cor:pf} apply to the
Kummer-beta model with \(a,b,c>0\) and the perturbed-beta model
with \(a,b,\lambda>0\) and \(0<\delta<2\), as specified in
Table~\ref{tab:examples-curvature}, in their stated ranges.
Indeed, \(0\in\operatorname{int}(\mathcal D(\mu)\cap\mathcal D(\nu))\),
Subsection~\ref{subsec:examples-curvature-proof} verifies
\assref{M} and \assref{PC}, and
Lemma~\ref{lem:point-source-example-increments} gives \assref{BI}.
\qedex \end{remark}

\appendix

\section{Examples}
\label{app:examples-curvature}

In this appendix, we collect explicit pairs of boundary laws \((\mu,\nu)\),
compute their conditional-quantile maps \(\theta_u\) from
Section~\ref{sec:stationary-model}, and verify which convexity assumptions they
satisfy; Table~\ref{tab:examples-curvature} summarizes these examples. All
examples in Table~\ref{tab:examples-curvature} satisfy \assref{M}. The last three columns of
Table~\ref{tab:examples-curvature} record whether \assref{PC}, \assref{APC},
and \assref{C} hold (green check) or fail (red cross). A cross marked
\(\dagger\) indicates only that the support \(\mathcal S\) of \(X-Y\) is
discrete rather than an interval, not that the listed formula for \(\theta_u\)
lacks a convex extension to an interval.

Each row of Table~\ref{tab:examples-curvature} uses its own parameters and
auxiliary random variable \(W\), with \(q_u=F_W^{\leftarrow}(u)\),
\(v_+=\max\{v,0\}\), and \(Z\) denoting the positive normalizing constant for
the corresponding density or mass function. All shape and rate parameters are
positive, \(p,q\in(0,1)\), \(M\in\Z_{> 0}\), and \(B>0\) in every row except
the continuous strict-weak model, where \(B\in\R\). We use the shape-rate
parametrization for Gamma laws, the convention \(\P(W=k)=p(1-p)^k\) for
\(k\geq 0\) when \(W\sim\operatorname{Geom}(p)\),
\(\operatorname{Beta}_{\mathrm{II}}(a,b)\) for the beta-prime law with
density \(w^{a-1}(1+w)^{-a-b}/\mathrm B(a,b)\) on \((0,\infty)\), and
\(W\sim\operatorname{InvGamma}(b,c)\) to mean
\(W^{-1}\sim\operatorname{Gamma}(b,c)\).

\begin{landscape}
\begingroup
\footnotesize
\setlength{\tabcolsep}{1.2mm}
\renewcommand{\arraystretch}{1.3}
\setlength{\LTcapwidth}{\linewidth}
\setlength{\LTpre}{0pt}
\setlength{\LTpost}{5pt}

\begin{longtable}{@{}
 >{\raggedright\arraybackslash}m{27mm}
 >{\centering\arraybackslash}m{47mm}
 >{\centering\arraybackslash}m{47mm}
 >{\centering\arraybackslash}m{69mm}
 >{\centering\arraybackslash}m{11mm}
 >{\centering\arraybackslash}m{11mm}
 >{\centering\arraybackslash}m{11mm}@{}}

\caption{Boundary laws, conditional-quantile maps, and curvature
assumptions. 
The marker \(\dagger\) indicates failure of the interval-support
requirement.}
\label{tab:examples-curvature}\\

\toprule
\textbf{Model / reference}
& \(\boldsymbol{\mu(\dd x)}\)
& \(\boldsymbol{\nu(\dd y)}\)
& \(\boldsymbol{\theta_u(v)}\) \textbf{and auxiliary law}
& \assref{PC}
& \assref{APC}
& \assref{C}\\
\midrule
\endfirsthead

\multicolumn{7}{@{}l}{\small\itshape
Table~\thetable\ (continued): boundary laws and curvature
classification}\\[4pt]
\toprule
\textbf{Model / reference}
& \(\boldsymbol{\mu(\dd x)}\)
& \(\boldsymbol{\nu(\dd y)}\)
& \(\boldsymbol{\theta_u(v)}\) \textbf{and auxiliary law}
& \textbf{PC}
& \textbf{APC}
& \textbf{C}\\
\midrule
\endhead

\midrule
\multicolumn{7}{r@{}}{\scriptsize Continued on the next page}\\
\endfoot

\bottomrule
\endlastfoot

\multicolumn{7}{@{}l}{%
\textbf{Classical polymers and continuous max-plus models}}\\[3pt]

Log-gamma polymer\newline\cite{Sepp12}
& \(\begin{gathered}
 \dfrac{c^\alpha}{\Gamma(\alpha)}
 e^{-\alpha x-ce^{-x}}\,\dd x
 \end{gathered}\)
& \(\begin{gathered}
 \dfrac{c^\beta}{\Gamma(\beta)}
 e^{-\beta y-ce^{-y}}\,\dd y
 \end{gathered}\)
& \(\begin{gathered}
 \log(1+e^v)-\log q_{1-u},\quad v\in\R,\\
 W\sim\operatorname{Gamma}(\alpha+\beta,c)
 \end{gathered}\)
& \exYes & \exYes & \exYes\\[5pt]

Strict-weak polymer\newline\cite{CSS15,OO15,CN18}
& \(\begin{gathered}
 \dfrac{c^{a+b}}{\Gamma(a+b)}
 e^{(a+b)x-ce^x}\,\dd x
 \end{gathered}\)
 & \(
 \dfrac{e^{-ay}(1-e^{-y})^{b-1}}{\mathrm B(a,b)}\one_{\{y>0\}}\,\dd y
\)
& \(\begin{gathered}
 \log(q_u+e^v),\quad v\in\R,\\
 W\sim\operatorname{Gamma}(b,c)
 \end{gathered}\)
& \exYes & \exYes & \exYes\\[5pt]

Beta polymer\newline\cite{BC17,BC22,CN18}
& \(\begin{gathered}
 \dfrac{e^{(a+b)x}(1-e^x)^{c-1}}{\mathrm B(a+b,c)}\one_{\{x<0\}}\,\dd x
 \end{gathered}\)
& \(\begin{gathered}
 \dfrac{e^{-ay}(1-e^{-y})^{b-1}}{\mathrm B(a,b)}\one_{\{y>0\}}\,\dd y
 \end{gathered}\)
& \(\begin{gathered}
 \log\bigl(q_u+(1-q_u)e^v\bigr),\quad v\leq0,\\
 W\sim\operatorname{Beta}(b,c)
 \end{gathered}\)
& \exYes & \exYes & \exYes\\[5pt]

Inverse-beta polymer\newline\cite{TLD15,CN18}
& \(\begin{gathered}
 \dfrac{e^{-bx}(1-e^{-x})^{c-1}}{\mathrm B(b,c)}\one_{\{x>0\}}\,\dd x
 \end{gathered}\)
& \(\begin{gathered}
 \dfrac{e^{(b+c)y}(1+e^y)^{-a-b-c}}
       {\mathrm B(a,b+c)}\,\dd y
 \end{gathered}\)
& \(\begin{gathered}
 \log\bigl(q_u+(q_u-1)e^v\bigr),\quad v\in\R,\\
 W^{-1}\sim\operatorname{Beta}(a+b,c)
 \end{gathered}\)
& \exYes & \exYes & \exYes\\[5pt]

Exponential LPP\newline\cite{BCS06}
& \(a e^{-ax}\one_{\{x>0\}}\,\dd x\)
& \(b e^{-by}\one_{\{y>0\}}\,\dd y\)
& \(\begin{gathered}
 v_++q_u,\quad v\in\R,\\
 W\sim\operatorname{Exp}(a+b)
 \end{gathered}\)
& \exYes & \exYes & \exYes\\[5pt]

Continuous strict-weak LPP\newline\cite{CS22}
& \(\begin{gathered}
 (a+b)e^{(a+b)(x-B)}\one_{\{x<B\}}\,\dd x
 \end{gathered}\)
& \(\begin{gathered}
 \dfrac{a}{a+b}\delta_0(\dd y)+\dfrac{ab}{a+b}e^{-ay}\one_{\{y>0\}}\,\dd y
 \end{gathered}\)
& \(\begin{gathered}
 \max\{q_u,v\},\quad v\leq B,\\
 W=B-E,\quad E\sim\operatorname{Exp}(b)
 \end{gathered}\)
& \exYes & \exYes & \exYes\\[5pt]

\pagebreak
\multicolumn{7}{@{}l}{%
\textbf{Nonlinear continuous examples}}\\[3pt]

Matsumoto-Yor\newline\cite{MY01,KV12}\newline
{\scriptsize Independence property}
& \(\begin{gathered}
 \dfrac{(-x)^{-\lambda-1}}
       {Z} e^{\frac12(a x+b/x)}
 \one_{\{x<0\}}\,\dd x
 \end{gathered}\)
& \(\begin{gathered}
 \dfrac{(a/2)^\lambda}{\Gamma(\lambda)}y^{\lambda-1}e^{-ay/2}\one_{\{y>0\}}\,\dd y
 \end{gathered}\)
& \(\begin{gathered}
 \dfrac{v}{1-q_uv},\quad v\leq0,\\
 W\sim\operatorname{Gamma}(\lambda,b/2)
 \end{gathered}\)
& \exNo & \exYes & \exYes\\[5pt]

Kummer-gamma\newline\cite{KV12}\newline
{\scriptsize Independence property}
& \(\begin{gathered}
 \frac{(-x)^{\alpha-1}
 (1-x)^{-\alpha-\beta}}{Z}e^{cx}\one_{\{x<0\}}\,\dd x
 \end{gathered}\)
& \(\begin{gathered}
 \dfrac{c^\beta}{\Gamma(\beta)}y^{\beta-1}e^{-cy}\one_{\{y>0\}}\,\dd y
 \end{gathered}\)
& \(\begin{gathered}
 \dfrac{v q_{1-u}}{1-v+q_{1-u}},\quad v\leq0,\\
 W\sim\operatorname{Beta}_{\mathrm{II}}(\alpha,\beta)
 \end{gathered}\)
& \exNo & \exYes & \exYes\\[5pt]

Kummer-beta
& \(\begin{gathered}
 \dfrac{e^{(a+b)x}}{Z (1-e^x)^{b+1}}\\
 {}\times e^{-ce^x/(1-e^x)}\one_{\{x<0\}}\,\dd x
 \end{gathered}\)
& \(\begin{gathered}
 \dfrac{e^{-ay}(1-e^{-y})^{b-1}}{\mathrm B(a,b)}\one_{\{y>0\}}\,\dd y
 \end{gathered}\)
& \(\begin{gathered}
 \log\!\left(\dfrac{e^v+q_u(1-e^v)}
                       {1+q_u(1-e^v)}\right),\quad v\leq0,\\
 W\sim\operatorname{Gamma}(b,c)
 \end{gathered}\)
& \exYes & \exYes & \exYes\\[5pt]

Perturbed beta\newline\((\delta>0)\)
& \(\begin{gathered}
 \dfrac{e^{(a+b)x}(1-e^x)^{\lambda-1}}
 {Z [1+(\delta-1)e^x]^{\lambda+b}}\one_{\{x<0\}}\,\dd x
 \end{gathered}\)
& \(\begin{gathered}
 \dfrac{e^{-ay}(1-e^{-y})^{b-1}}{\mathrm B(a,b)}\one_{\{y>0\}}\,\dd y
 \end{gathered}\)
& \(\begin{gathered}
 \log\!\left(\dfrac{q_u+(\delta-q_u)e^v}
 {\delta-(\delta-1)q_u(1-e^v)}\right),\quad v\leq0,\\
 W\sim\operatorname{Beta}(b,\lambda)
 \end{gathered}\)
& \exRegime{\delta<2}{\delta\geq2}
& \exRegime{\delta\leq2}{\delta>2}
& \exRegime{\delta\leq2}{\delta>2}\\[5pt]

Truncated-gamma / exponential
& \(\begin{gathered}
 \dfrac{c^r(B-x)^{r-1}}{Z}e^{-c(B-x)}\one_{\{0<x<B\}}\,\dd x
 \end{gathered}\)
& \(c e^{-cy}\one_{\{y>0\}}\,\dd y\)
& \(\begin{gathered}
 B-(B-v_+)q_{1-u},\quad v\leq B,\\
 W\sim\operatorname{Beta}(r,1),\quad q_u=u^{1/r}
 \end{gathered}\)
& \exNo & \exNo & \exYes\\[5pt]

\pagebreak
\multicolumn{7}{@{}l}{%
\textbf{Continuous perturbations without microscopic convexity}}\\[3pt]

Perturbed exponential LPP
& \(a e^{-ax}\one_{\{x>0\}}\,\dd x\)
& \(\begin{gathered}
 Z^{-1}\bigl[b e^{(a-b)y}
 \one_{\{0<y<B\}}\,\dd y\\
 {}+e^{(a-b)B}\delta_B(\dd y)\bigr]
 \end{gathered}\)
& \(\begin{gathered}
 v+\min\{q_u+(-v)_+,B\},\quad v\geq-B,\\
 W\sim\operatorname{Exp}(b)
 \end{gathered}\)
& \exNo & \exNo & \exNo\\[5pt]

Perturbed log-gamma
& \(\begin{gathered}
 \dfrac{c^a}{\Gamma(a)}e^{-ax-ce^{-x}}\,\dd x
 \end{gathered}\)
& \(\begin{gathered}
 \dfrac{(\beta-e^y)^{b-1}e^{(a-b)y}}{Z} e^{-ce^{-y}}\one_{\{y<\log\beta\}}\,\dd y
 \end{gathered}\)
& \(\begin{gathered}
 \log\!\left(\dfrac{\beta q_u e^v(1+e^v)}
 {\beta e^v+q_u(1+e^v)}\right),\quad v\in\R,\\
 W\sim\operatorname{InvGamma}(b,c)
 \end{gathered}\)
& \exNo & \exNo & \exNo\\[5pt]

\midrule
\multicolumn{7}{@{}l}{%
\textbf{Discrete lattice examples}}\\[3pt]

Geometric LPP\newline\cite{SeppCGM09}
& \(\displaystyle\sum_{k=0}^\infty p(1-p)^k\delta_k(\dd x)\)
& \(\displaystyle\sum_{k=0}^\infty q(1-q)^k\delta_k(\dd y)\)
& \(\begin{gathered}
 v_++q_u,\quad v\in\Z,\\
 W\sim\operatorname{Geom}(p+q-pq)
 \end{gathered}\)
& \exNoSupport & \exNoSupport & \exNoSupport\\[5pt]

Bernoulli-geometric strict-weak LPP\newline
{\scriptsize (Sepp\"al\"ainen-Johansson)}\newline\cite{Seppalainen-1998,Johansson-2001,CS22}
& \(\begin{gathered}
 (1-p)\delta_0(\dd x)+p\delta_1(\dd x)
 \end{gathered}\)
& \(\displaystyle\sum_{k=0}^\infty q(1-q)^k\delta_k(\dd y)\)
& \(\begin{gathered}
 \max\{q_u,v\},\quad v\in\Z,\ v\leq1,\\
 W\sim\operatorname{Bernoulli}\!\left(
 \dfrac{p(1-q)}{1-pq}\right)
 \end{gathered}\)
& \exNoSupport & \exNoSupport & \exNoSupport\\[5pt]

Bernoulli / six-vertex model\newline\cite{LS25S6V}
& \((1-p)\delta_0(\dd x)+p\delta_1(\dd x)\)
& \((1-q)\delta_0(\dd y)+q\delta_1(\dd y)\)
& \(\begin{gathered}
 \one_{\{v=1\}}+q_u\one_{\{v=0\}},\quad v\in\{-1,0,1\},\\
 W\sim\operatorname{Bernoulli}\!\left(
 \dfrac{pq}{pq+(1-p)(1-q)}\right)
 \end{gathered}\)
& \exNoSupport & \exNoSupport & \exNoSupport\\[5pt]

Perturbed geometric LPP
& \(\displaystyle\sum_{k=0}^\infty(1-e^{-a})e^{-ak}\delta_k(\dd x)\)
& \(\begin{gathered}
 \dfrac{1-e^{-b}}{Z}\displaystyle\sum_{j=0}^{M-1}
 e^{(a-b)j}\delta_j(\dd y)\\
 {}+\dfrac{e^{(a-b)M}}{Z}\delta_M(\dd y)
 \end{gathered}\)
& \(\begin{gathered}
 v+\min\{q_u+(-v)_+,M\},\quad v\in\Z,\ v\geq-M,\\
 W\sim\operatorname{Geom}(1-e^{-b})
 \end{gathered}\)
& \exNoSupport & \exNoSupport & \exNoSupport\\

\end{longtable}
\endgroup
\end{landscape}

\subsection{Identification of the conditional laws}
\label{subsec:examples-identification}

The four classical polymer rows are the stationary beta-gamma
models of \cite{Sepp12,CN18}. The continuous strict-weak row is,
after the transformation \(H_{m,n}\mapsto Bm-H_{m,n}\), the
exponential directed first-passage model in
\cite[Theorem~4.7(b)]{CS22}. Its Bernoulli-geometric counterpart
is discussed in \cite[Section~6, item (3)]{CS22}.
For the Bernoulli row, the arrow encoding and the correspondence
with the six-vertex model for \(\delta_1+\delta_2=1\) are given in
Appendix~\ref{app:six-vertex}.

The Matsumoto-Yor row rests on the independence property
of~\cite{MY01}: if \(G\) has density proportional to
\(g^{-\lambda-1}e^{-(ag+b/g)/2}\) on \((0,\infty)\), \(Y\sim\operatorname{Gamma}(\lambda,a/2)\),
and \(G\) and \(Y\) are independent, then \(1/(G+Y)\) and \(1/G-1/(G+Y)\) are
independent, and the latter has law \(\operatorname{Gamma}(\lambda,b/2)\). With
\(G=-X\) and \(G+Y=-V\), this gives the conditional law of \(X\) given \(V=v\) in~\eqref{eq:MY-KG-cond} below. The Kummer-gamma row uses the analogous independence property
of~\cite{KV12}. Related Kummer-beta and deformed
beta distributional identities occur in
\cite[Theorems~2.4, 2.6, and 2.11]{KV12}; these are not assertions
that the corresponding height recursions were studied there.
The uncited rows are specified directly by their displayed boundary
laws and updates.

For the nonstandard rows of Table~\ref{tab:examples-curvature}, the following conditional transformations verify the \(\theta_u\) formulas. In the Matsumoto-Yor and Kummer-gamma cases,
put \(s=-v>0\). Then, respectively,
\begin{equation}\label{eq:MY-KG-cond}
 \left.\left(\frac1{-X}-\frac1s\right)\,\right|V=v
 \sim\operatorname{Gamma}(\lambda,b/2),
 \qquad
 \left.\frac{(1+s)(-X)}{s+X}\,\right|V=v
 \sim\operatorname{Beta}_{\mathrm{II}}(\alpha,\beta).
\end{equation}
The second transformation is decreasing in \(X\), which explains
\(q_{1-u}\), rather than \(q_u\), in the Kummer-gamma update.
For the Kummer-beta and perturbed-beta rows, write \(t=e^v\in(0,1)\).
Direct multiplication of the boundary densities gives, respectively,
\[
\begin{aligned}
 \left.\frac{e^X-t}{(1-t)(1-e^X)}\,\right|V=v
 &\sim\operatorname{Gamma}(b,c),\\[3pt]
 \left.\frac{\delta(e^X-t)}
 {(1-t)(1+(\delta-1)e^X)}
       \,\right|V=v
 &\sim\operatorname{Beta}(b,\lambda).
\end{aligned}
\]
The latter form also shows directly that \(\delta=1\) gives the beta
polymer, with \(c=\lambda\).
In the truncated-gamma example,
\[
 \left.\frac{B-X}{B-v_+}\,\right|V=v
 \sim\operatorname{Beta}(r,1),\qquad v<B.
\]
In the perturbed log-gamma example,
\[
 \left.\left(e^{-Y}-\beta^{-1}\right)\,\right|V=v
 \sim\operatorname{Gamma}\bigl(b,c(1+e^{-v})\bigr).
\]
Finally, the perturbed exponential and geometric vertical laws are
exponential tilts of an exponential or geometric variable capped at \(B\) or \(M\).
Their conditional laws follow from the respective memoryless
properties. For continuous rows, values at finite endpoints of \(\mathcal S\) are the continuous
extensions of \(\theta_u\).

\subsection{Verification of the curvature columns}
\label{subsec:examples-curvature-proof}

For a twice differentiable update with \(0<p_u(v)<1\), set
\[
 \mathcal R_u(v):=
 \frac{\theta_u''(v)}{p_u(v)(1-p_u(v))},
 \qquad p_u(v)=\theta_u'(v).
\]
By Remark~\ref{rem:diff-crit}, a positive lower bound on
\(\mathcal R_u(v)\), uniform in \(u\) and \(v\), gives \assref{PC}.
The formulas in Table~\ref{tab:examples-curvature} also show \assref{M} directly, since each \(\theta_u\)
is nondecreasing and \(1\)-Lipschitz on \(\mathcal S\).

\textbf{Classical models and Kummer-beta.}
For the four classical polymers, \(e^{\theta_u(v)}\) is affine in
\(e^v\) with nonnegative coefficients, so \(\gamma=1\) is admissible
in \assref{PC}. For exponential LPP and continuous
strict-weak LPP, \(\Phi_u^{(\gamma)}(z)=\exp(\gamma\theta_u(\gamma^{-1}\log z))\) is a
positive multiple of \(\max\{1,z\}\) and \(\max\{e^{\gamma q_u},z\}\),
respectively; every \(\gamma>0\) is admissible.
For Kummer-beta, with \(t=q_u>0\),
\[
 F(z):=\frac{z+t(1-z)}{1+t(1-z)},\qquad
 F''(z)=\frac{2t}{[1+t(1-z)]^3}>0,\quad 0<z<1.
\]
Thus this row also satisfies polymer convexity with \(\gamma=1\).

\textbf{Matsumoto-Yor and Kummer-gamma.}
For a fixed auxiliary quantile \(t>0\), differentiation gives
\[
 \mathcal R(v)=
 \begin{cases}
 \displaystyle\frac{2(1-tv)}{(-v)(2-tv)},
       &\text{Matsumoto-Yor},\\[6pt]
 \displaystyle\frac{2(1+t-v)}
 {(1+t-v)^2-t(1+t)},
       &\text{Kummer-gamma}.
 \end{cases}
\]
Both expressions are positive and at least \((1-v)^{-1}\) for \(v<0\).
They tend to zero as \(v\to-\infty\) with \(t\) fixed, so neither model
satisfies polymer convexity. On the other hand, if \(0<r\leq1/2\) and
\(v\geq-1/(2r)\), then
\[
 \mathcal R(v)\geq\frac1{1-v}\geq r.
\]
Hence \(\Phi_u^{(r)}(z)=\exp(r\theta_u(r^{-1}\log z))\) is convex on \([e^{-1/2},1]\), corresponding to \(v=r^{-1}\log z\in[-1/(2r),0]\). The proof of Lemma~\ref{lem:tails-local}, restricted to this interval, gives
\[
 \mathcal B_{r,u}(v,w)\leq1,
 \qquad -\frac1{2r}\leq v\leq w<0.
\]
For all sufficiently small \(r>0\),
\[
  [\log(1/r)]^2\leq\frac1{2r}.
\]
Thus \(\mathcal B_{r,u}(v,w)\leq 1\) holds throughout \(-[\log(1/r)]^2\leq v\leq w\), proving \assref{APC} with \(C_{\mathrm{APC}}=0\). Since \(\mathcal R_u(v)>0\), Remark~\ref{rem:diff-crit} also gives \assref{C}.

\textbf{Perturbed beta: the parameter thresholds.}
Fix \(u\) and put \(\varpi=(1-q_u)^{-1}>1\), where \(q_u\) is the
beta quantile in the table. With \(z=e^v\in(0,1)\), write
\begin{gather*}
 F(z):=e^{\theta_u(\log z)}
      =\frac{A+Bz}{C+Dz},\\[3pt]
 A=\varpi-1,\qquad B=\varpi(\delta-1)+1,\qquad 
 C=\varpi+\delta-1,\qquad D=(\delta-1)(\varpi-1).
\end{gather*}
The denominator is positive, and \(BC-AD=\delta^2\varpi>0\).

For \(0<\delta\leq1\), \(F''\geq0\), so \(\gamma=1\) is admissible.
For \(1<\delta\leq2\), differentiation gives
\[
 \mathcal R_u(v)
 =\frac{AC-BD z^2}{AC+2ADz+BD z^2}
 \geq\frac{2-\delta}{\delta}.
\]
Indeed, the numerator \(AC-BDz^2\) is nonnegative and decreasing in \(z\), while
the denominator \(AC+2ADz+BDz^2\) is increasing, and their ratio at \(z=1\) is
\((2-\delta)/\delta\). Hence \assref{PC} holds for \(0<\delta<2\),
with the admissible choice
\[
 \gamma=\min\left\{1,\frac{2-\delta}{\delta}\right\}.
\]
At \(\delta=2\), \(\mathcal R_u(v)>0\) for \(v<0\), but \(\lim_{v\uparrow 0}\mathcal R_u(v)=0\); hence \assref{C} holds and \assref{PC} fails. For \(\delta>2\), \(\lim_{v\uparrow 0}\mathcal R_u(v)<0\), so \assref{C}, and by Lemma~\ref{lem:convexity-hierarchy} also \assref{APC} and \assref{PC}, fail.

It remains to verify approximate polymer convexity at \(\delta=2\).
Writing \(k=(\varpi-1)/(\varpi+1)\in(0,1)\), we have
\[
 \theta(v)=\log\frac{k+e^v}{1+ke^v},
 \qquad
 \mathcal R(v)=\frac{1-e^{2v}}{1+e^{2v}+2ke^v}
 \geq\tanh(-v/2).
\]
Fix \(v<w<0\), let \(p(z)=\theta'(z)\), and define
\[
 b_r(z):=
 \frac{p(v)e^{r(z-v)}}{1-p(v)+p(v)e^{r(z-v)}}.
\]
Then \(b_r(v)=p(v)\), \(b_r'=rb_r(1-b_r)\leq r/4\), and
\begin{align}\label{eq:examples-critical-beta-bracket}
 \log\mathcal B_{r,u}(v,w)
 =r\int_v^w\bigl(b_r(z)-p(z)\bigr)\,\dd z.
\end{align}
For \(0<r\leq1/4\) and \(z\leq-4r\), we have
\(\mathcal R(z)\geq\tanh(2r)\geq r\).
Comparing \(b_r'=rb_r(1-b_r)\) and \(p'=\mathcal R p(1-p)\geq r p(1-p)\) gives \(b_r\leq p\) on
\([v,-4r]\) whenever \(v\leq-4r\). If \(w\leq-4r\), the integral in
\eqref{eq:examples-critical-beta-bracket} is nonpositive.
Otherwise put \(s=\max\{v,-4r\}\). Since \(p\) is nondecreasing and
\(b_r(s)\leq p(s)\),
\[
 b_r(z)-p(z)\leq\frac r4(z-s),
 \qquad s\leq z\leq w.
\]
Consequently,
\[
 \log\mathcal B_{r,u}(v,w)
 \leq\frac{r^2}{8}(w-s)^2
 \leq2r^4
 \leq2r^3.
\]
This bound is uniform in \(u,v,w\) and does not require the lower bound \(-[\log(1/r)]^2\leq v\), so \assref{APC} holds at \(\delta=2\).

\textbf{The remaining negative entries.}
In the truncated-gamma row, each update is convex but has an affine
piece of slope \(p\in(0,1)\) on \((0,B)\). Taking two fixed points
\(v<w\) in this piece, with \(h=w-v\), gives
\[
 \log\mathcal B_{r,u}(v,w)
 =\log\bigl((1-p)e^{-rph}+pe^{r(1-p)h}\bigr)
 =\tfrac12p(1-p)h^2r^2+O(r^3).
\]
For sufficiently small \(r\), both \(v\) and \(w\) satisfy \(-[\log(1/r)]^2\leq v\leq w\), so the \(\frac12 p(1-p)h^2 r^2\) term rules out \assref{APC} and hence \assref{PC}.

For perturbed exponential LPP, choose a quantile \(q_u\in(0,B)\).
At \(v=q_u-B\), the slope of \(\theta_u\) drops from \(1\) to \(0\),
so \assref{C} fails.
For perturbed log-gamma, fix \(t=q_u>0\) and put \(z=e^v\).
Direct differentiation gives
\[
 \theta_u''(v)
 =\frac{z}{(1+z)^2}
  -\frac{t(\beta+t)z}{[t+(\beta+t)z]^2}
 =-\frac{\beta}{t}e^v+O(e^{2v}),
 \qquad v\to-\infty.
\]
Thus \(\theta_u\) is not convex. Lemma~\ref{lem:convexity-hierarchy}
rules out \assref{PC} and \assref{APC} in both cases.
Finally, the four lattice supports \(\mathcal S\) are not intervals, which
explains all entries marked \(\dagger\) under Assumptions~\ref{C}, \ref{APC}, and~\ref{PC}.

All continuous rows satisfy \(0\in\operatorname{int}(\mathcal D(\mu)\cap\mathcal D(\nu))\). Thus Theorem~\ref{thm:tails} applies to the rows marked \assref{PC},
and Theorem~\ref{thm:variance} applies to those marked \assref{APC}.
In particular, the latter theorem covers the Matsumoto-Yor and
Kummer-gamma models and the critical perturbed-beta model,
although polymer convexity fails in these cases.

\subsection{Verification of \assref{BI}}

Assumption \assref{BI} holds for all continuous models in
Table~\ref{tab:examples-curvature} satisfying \assref{PC}:
the log-gamma, strict-weak, beta, and inverse-beta polymers;
exponential and continuous strict-weak LPP; Kummer-beta;
and perturbed beta with \(0<\delta<2\).

\begin{lemma}
\label{lem:point-source-example-increments}
The Kummer-beta and perturbed-beta models in
Table~\ref{tab:examples-curvature} satisfy \assref{BI}
for all positive parameters.
\end{lemma}
\begin{proof}
In both models, \(\mathcal S=(-\infty,0]\) and \(\theta_u(0)=0\).
\assref{M} therefore gives
\[
  \mathfrak a_u=\lim_{v\to-\infty}\theta_u(v),\qquad
  \mathfrak b_u=0.
\]
The update formulas in Table~\ref{tab:examples-curvature} yield,
for Kummer-beta,
\[
  \mathfrak a_U\stackrel{d}{=}\log\frac{W}{1+W},
  \qquad W\sim\operatorname{Gamma}(b,c),
\]
and, for perturbed beta,
\[
  \mathfrak a_U\stackrel{d}{=}
    \log\frac{W}{\delta-(\delta-1)W},
  \qquad W\sim\operatorname{Beta}(b,\lambda).
\]
For Kummer-beta, \(|\mathfrak a_U|\) is bounded for \(W\geq1\)
and grows at most like \(|\log W|\) as \(W\downarrow0\).
For perturbed beta it is bounded by \(|\log W|+C_\delta\).
Since
\[
  \int_0^1 w^{b-1}|\log w|^2\,\dd w<\infty,\qquad b>0,
\]
we obtain \(\E[\mathfrak a_U^2+\mathfrak b_U^2]<\infty\),
as required.
\end{proof}

\subsection{A flexible family with explicit curvature criteria}
\label{sec:flexible}

The preceding examples have explicit auxiliary distributions.
We now give a function-parametrized family for which the
conditional quantile and the curvature criteria are still
explicit. As before, \(Z\) denotes
a normalizing constant and we set \(q_u=-\log(1-u)\).

Let \(g\in C^1(\R;[1,2])\), meaning
that \(g\) is continuously differentiable and
\(1\leq g(x)\leq2\) for every \(x\). 
Its bounds control the tails of the boundary laws, while its
derivative determines the curvature of the local update.
\begin{proposition}
\label{prop:family}
Fix \(c,d>0\) and \(g\in C^1(\R;[1,2])\). Define
\[
  \eta(x)=d+\int_x^\infty e^{-ct}g(t)\,\dd t,
  \qquad
  \Lambda(x)=\int_{-\infty}^x\frac{\dd t}{\eta(t)}.
\]
Then \(\Lambda\) is a strictly increasing bijection from \(\R\) onto \((0,\infty)\).
For \(0<\lambda<1/d\), define the boundary laws by
\[
  \mu(\dd x) = 
  \frac{e^{\lambda x-\Lambda(x)}}
       {Z\, \eta(x)}\,\dd x,
  \qquad
 \nu=\operatorname{Exp}(\lambda).
\]
The boundary moment domains are
\[
  \mathcal{D}(\mu)=(-c-\lambda,1/d-\lambda),
  \qquad
  \mathcal{D}(\nu)=(-\infty,\lambda).
\]
The support of \(X-Y\) is \(\mathcal S=\R\), and the conditional-quantile map is
\[
  \theta_u(v)
  =
  \Lambda^{-1}\bigl(\Lambda(v)+q_u\bigr),
  \qquad 0<u<1,\quad v\in\R.
\]
Then \assref{M} holds and moreover:
\begin{enumerate} [label=(\roman*), font=\normalfont]
\item \assref{C} holds if and only if 
\[
  g'(x)\leq c g(x)\qquad\text{for every }x.
\]

\item \assref{PC} at a fixed parameter \(\gamma>0\)
holds if and only if
\[
  g'(x)\leq(c-\gamma)g(x)\qquad\text{for every }x.
\]
\end{enumerate}

\end{proposition}

\begin{proof}
Put \(w(x)=e^{-cx}g(x)\), so that \(\eta'(x)=-w(x)<0\).
The bounds on \(g\) give
\[
  d+\frac{e^{-cx}}c
  \leq\eta(x)
  \leq d+\frac{2e^{-cx}}c.
\]
Hence \(\Lambda\) is finite and strictly increasing,
with limits \(0\) and \(\infty\) at \(-\infty\) and \(+\infty\),
respectively. The function
\[
  f(x):=\frac{e^{-\Lambda(x)}}{\eta(x)}
       =-\frac{\dd}{\dd x}e^{-\Lambda(x)}
\]
is therefore a probability density with survival function
\(e^{-\Lambda(x)}\).

As \(x\to-\infty\), \(f(x)\) is bounded above and below by
positive multiples of \(e^{cx}\). As \(x\to+\infty\),
\[
  \eta(x)^{-1}=d^{-1}+O(e^{-cx}),
  \qquad
  \Lambda(x)=x/d+O(1),
\]
so \(f(x)\) is bounded above and below by positive multiples
of \(e^{-x/d}\). Consequently,
\[
  \int_\R e^{sx}f(x)\,\dd x<\infty
  \quad\Longleftrightarrow\quad -c<s<1/d.
\]
This gives finiteness of \(Z\) and \(\mathcal D(\mu)=(-c-\lambda,1/d-\lambda)\), while \(\nu=\operatorname{Exp}(\lambda)\) gives \(\mathcal D(\nu)=(-\infty,\lambda)\).

For independent \(X\sim\mu\) and \(Y\sim\nu\), set \(V=X-Y\).
The joint density of \((X,V)\) is
\[
  f_{(X,V)}(x,v)
  =
  \frac{\lambda}{Z}e^{\lambda v}f(x)
       \one_{\{x\geq v\}}.
\]
Thus
\[
  f_V(v)=\frac{\lambda}{Z}e^{\lambda v-\Lambda(v)}>0,
\]
and, for \(x\geq v\),
\[
  \P(X>x\mid V=v)
  =
  e^{-\Lambda(x)+\Lambda(v)}.
\]
This identifies \(\mathcal S=\R\) and gives \(\theta_u(v)=\Lambda^{-1}(\Lambda(v)+q_u)\).

Differentiating
\(\Lambda(\theta_u(v))=\Lambda(v)+q_u\) yields
\[
  p_u(v)=\theta_u'(v)
        =\frac{\eta(\theta_u(v))}{\eta(v)}.
\]
Since \(\theta_u(v)>v\) and \(\eta\) is strictly decreasing,
\(0<p_u(v)<1\), proving \assref{M}.
A second differentiation gives
\[
  \theta_u''(v)
  =
  \frac{p_u(v)}{\eta(v)}
  \bigl[w(v)-w(\theta_u(v))\bigr].
\]
For each fixed \(v\), the value \(\theta_u(v)\) ranges over
\((v,\infty)\) as \(u\) ranges over \((0,1)\).
Thus \assref{C} is equivalent to \(w\) being
nonincreasing, or equivalently to \(g'\leq cg\).

Using \(\mathcal R_u(v)\) from
Subsection~\ref{subsec:examples-curvature-proof}, we obtain
\[
  \mathcal R_u(v)
  =
  \frac{\theta_u''(v)}{p_u(v)(1-p_u(v))}
  =
  \frac{w(v)-w(\theta_u(v))}
       {\int_v^{\theta_u(v)}w(t)\,\dd t}.
\]
By Remark~\ref{rem:diff-crit}, \assref{PC} with parameter \(\gamma\) is equivalent to
\[
  w(v)-w(z)\geq\gamma\int_v^z w(t)\,\dd t,
  \qquad v<z.
\]
Dividing by \(z-v\) and letting \(z\downarrow v\) gives
necessity of \(-w'\geq\gamma w\); integration gives
sufficiency. Since
\[
  w'(x)=e^{-cx}\bigl(g'(x)-cg(x)\bigr),
\]
this is precisely \(g'\leq(c-\gamma)g\).
\end{proof}

The increments \(\mathfrak a_u,\mathfrak b_u\) from \eqref{eq:aubu_def} are
\[
  \mathfrak a_u=\Lambda^{-1}(q_u),
  \qquad
  \mathfrak b_u=dq_u.
\]
Indeed, these follow by taking \(v\to-\infty\) and
\(v\to+\infty\), respectively, in \(\theta_u(v)=\Lambda^{-1}(\Lambda(v)+q_u)\) and \(\theta_u(v)-v\).
For uniform \(U\), the variable \(\mathfrak a_U\) has density
\(f\), whose two tails are exponentially bounded, while
\(\mathfrak b_U=dq_U\) with \(q_U\sim\operatorname{Exp}(1)\).
Thus both increments have finite second moments, proving
\assref{BI}.

In particular, whenever \(g'\leq(c-\gamma)g\) for some
\(\gamma>0\), this family satisfies the hypotheses of
Theorems~\ref{thm:tails} and~\ref{thm:variance}, as well as
the point-source conclusions of Corollary~\ref{bf:cor:pf}.

\subsection{Perturbed log-gamma and perturbed LPP models}
\label{subsec:perturbed-log-gamma}

We describe the recursions and quenched transition probabilities
for the perturbed log-gamma and perturbed exponential LPP models,
together with the geometric analogue of the latter.
These models satisfy \assref{M}, so their quenched path measures
are well defined and have simple explicit transition probabilities.
However, \assref{C} fails, and our fluctuation theorems therefore
do not apply. Whenever \(C_3(\mu,\nu)>0\), we conjecture fluctuations
of order \(N^{1/3}\) for the stationary height along the
characteristic direction. Numerical simulations appear to
support this conjecture.

\textbf{Perturbed log-gamma}
Fix \(a,b,c,\beta>0\). We write \(\nu_\beta\) and
\(\theta^{(\beta)}\) to indicate their dependence on \(\beta\);
the horizontal boundary law \(\mu\) is independent of \(\beta\).
Let
\[
  \mu(\dd x)
  =\frac{c^a}{\Gamma(a)}e^{-ax-ce^{-x}}\,\dd x
\quad\mbox{and}\quad
  \nu_\beta(\dd y)
  \propto e^{(a-b)y}(\beta-e^y)^{b-1}e^{-ce^{-y}}
  \one_{\{y<\log\beta\}}\,\dd y.
\]
Let \(W^{-1}\sim\operatorname{Gamma}(b,c)\) and write
\(Q_W=F_W^{\leftarrow}\). A direct calculation gives
\begin{align}\label{eq:perturbed-lg-update}
  \theta_u^{(\beta)}(v)
  =\log(1+e^v)+\log Q_W(u)
   -\log\left(
     1+\frac{Q_W(u)(1+e^v)}{\beta e^v}
   \right),
  \qquad v\in\R.
\end{align}

Put \(W_{m,n}=Q_W(U_{m,n})\) and \(Z_{m,n}=e^{H_{m,n}}\).
The multiplicative recursion is
\[
  Z_{m,n}
  =W_{m,n}(Z_{m-1,n}+Z_{m,n-1}) \left(
  1+\dfrac{W_{m,n}(Z_{m-1,n}+Z_{m,n-1})}
            {\beta Z_{m,n-1}}\right)^{-1}.
\]
Differentiating \eqref{eq:perturbed-lg-update} gives
\[
  p_{m,n}
  =\frac{Z_{m,n-1}}{Z_{m,n-1}+Z_{m-1,n}}
    +\frac{W_{m,n} Z_{m-1,n}}
      {\beta Z_{m,n-1}+W_{m,n}(Z_{m,n-1}+Z_{m-1,n})}
    \in(0,1).
\]
Since \(\mathcal S=\R\) and \((\theta_u^{(\beta)})'(v)\in(0,1)\) for all \(v\in\R\),
\assref{M} holds and Definition~\ref{def:Q} gives a quenched path measure.
For fixed \(u\in(0,1)\), however,
\[
  (\theta_u^{(\beta)})''(v)
  =-\frac{\beta}{Q_W(u)}e^v+O(e^{2v}),
  \qquad v\to-\infty.
\]
Hence \assref{C} fails for every finite \(\beta\).
By Lemma~\ref{lem:convexity-hierarchy}, neither \assref{PC}
nor \assref{APC} holds.

As \(\beta\to\infty\), \(\theta_u^{(\beta)}\) converges to
\[
  \theta_u^{(\infty)}(v)
  =\log(1+e^v)+\log Q_W(u),
\]
and the limiting recursion is
\[
  Z_{m,n}=W_{m,n}(Z_{m-1,n}+Z_{m,n-1}),
\]
the standard log-gamma polymer recursion of Example~\ref{ex:polymer}. If \(b>a\), the stationary fields converge jointly in law on every finite rectangle to the log-gamma model with \(e^{-X}\sim\operatorname{Gamma}(a,c)\), \(e^{-Y}\sim\operatorname{Gamma}(b-a,c)\), and bulk weights \(\operatorname{InvGamma}(b,c)\). If \(b\leq a\), \(\nu_\beta\big((-\infty,M]\big)\to 0\) for every \(M\in\R\).

\textbf{Perturbed exponential LPP.}
The perturbed exponential LPP can be obtained by a tropicalization of the perturbed log-gamma model. 
Fix \(a,b,B>0\) and let \(\mu=\operatorname{Exp}(a)\).
For \(a\ne b\), take
\[
  \nu_B(\dd y)
  =\frac{b-a}{be^{bB}-ae^{aB}}
  \left(
    be^{bB}e^{-(b-a)y}\one_{\{0<y<B\}}\,\dd y
    +e^{aB}\delta_B(\dd y)
  \right).
\]
At \(a=b\), 
\[
  \nu_B
  =\frac{aB}{1+aB}\operatorname{Unif}(0,B)
   +\frac{1}{1+aB}\delta_B.
\]
We have \(\mathcal S=[-B,\infty)\) and, putting  \(w_u=-b^{-1}\log(1-u)\), 
\[
  \theta_u^{(B)}(v)
  =v+\min\{w_u+(-v)_+,B\},\qquad v\in\mathcal{S}.
\]
With \(W_{m,n}=w_{U_{m,n}}\), the bulk weights are i.i.d.
\(\operatorname{Exp}(b)\) variables and
\begin{align}\label{eq:perturbed-lpp-recursion}
  H_{m,n}
  =\min\left\{
    W_{m,n}+\max\{H_{m-1,n},H_{m,n-1}\},
    H_{m,n-1}+B
  \right\}.
\end{align}
Writing \(V_{m,n}=H_{m,n-1}-H_{m-1,n}\), we obtain
\[
  p_{m,n}
  =\begin{cases}
     0,& W_{m,n}-B\leq V_{m,n}<0,\\
     1,&\text{otherwise}.
   \end{cases}
\]
Thus the value at \(V_{m,n}=W_{m,n}-B<0\) is \(0\), while the
value at \(V_{m,n}=0\) is \(1\).
\(\theta_u^{(B)}\) is continuous with derivative in \(\{0,1\}\) away from \(w_u-B\) and \(0\),
so \assref{M} holds. The quenched measure of
Definition~\ref{def:Q} is concentrated on a single path.

\textbf{Perturbed geometric LPP}
For an integer \(M\geq1\), take
\(\mu=\operatorname{Geom}(1-e^{-a})\) and define
\[
  \nu_M(\{j\})
  =\frac{1}{Z}
  \begin{cases}
    (1-e^{-b})e^{(a-b)j},&j=0,\ldots,M-1,\\
    e^{(a-b)M},&j=M,\\
    0,&\mbox{otherwise}.
  \end{cases}
\]
The recursion remains \eqref{eq:perturbed-lpp-recursion}, with
\(B\) replaced by \(M\) and
\(W_{m,n}\sim\operatorname{Geom}(1-e^{-b})\).
The support of \(X-Y\) is \(\mathcal S=\Z\cap[-M,\infty)\).

Assume \(b>a\). As \(B\to\infty\) and \(M\to\infty\), respectively,
\[
  \nu_B\stackrel{w}{\longrightarrow}\operatorname{Exp}(b-a),\qquad
  \nu_M\stackrel{w}{\longrightarrow}\operatorname{Geom}(1-e^{-(b-a)}).
\]
The stationary exponential and geometric fields therefore
converge jointly in law on every finite rectangle to their
classical LPP counterparts. For \(b\leq a\), \(\nu_B\big([0,K]\big)\to 0\) and \(\nu_M\big([0,K]\big)\to 0\) for every \(K>0\).

\subsection{The Bernoulli / stochastic six-vertex model}
\label{app:six-vertex}
Let
\[
  \mu=\operatorname{Bernoulli}(p),\qquad
  \nu=\operatorname{Bernoulli}(q),\qquad p,q\in(0,1).
\]
Then \(\mathcal S=\{-1,0,1\}\). The conditional laws at \(v=-1\)
and \(v=1\) are deterministic, while
\begin{align}\label{eq:sv-alpha}
  \Law(X\mid X-Y=0)=\operatorname{Bernoulli}(\alpha),
  \qquad
  \alpha:=\frac{pq}{pq+(1-p)(1-q)}.
\end{align}
Writing \(w_u=\one_{\{u>1-\alpha\}}\), we have
\begin{align}\label{eq:sv-theta}
  \theta_u(-1)=0,\qquad \theta_u(0)=w_u,\qquad \theta_u(1)=1.
\end{align}
Consequently, with i.i.d. bulk variables
\(W_{m,n}=w_{U_{m,n}}\sim\operatorname{Bernoulli}(\alpha)\),
\[
  H_{m,n}
  =\max\{H_{m-1,n},H_{m,n-1}\}
   +W_{m,n}\one_{\{H_{m-1,n}=H_{m,n-1}\}}.
\]

For the stochastic six-vertex model and its stationary formulation,
see \cite{GS92,BCG16,Agg18S6V}.
Represent each height-lattice cell by a dual vertex.
A vertical dual arrow crosses an \(X\)-edge, and a horizontal dual
arrow crosses a \(Y\)-edge. At the vertex corresponding to \((m,n)\),
write \((i_1,j_1)\) for the incoming vertical and horizontal arrow
counts and \((i_2,j_2)\) for the outgoing counts. Set
\begin{align}\label{eq:sv-arrow-encoding}
  i_1=X_{m,n-1},\quad  j_1=1-Y_{m-1,n},\quad 
  i_2=X_{m,n}, \quad j_2=1-Y_{m,n}.
\end{align}
Then, \(X_{m,n-1}+Y_{m,n}=X_{m,n}+Y_{m-1,n}\) becomes \(i_1+j_1=i_2+j_2\).
The sectors with zero or two arrows are deterministic. On the
one-arrow sector, ordered as \(((1,0),(0,1))\), the standard
stochastic six-vertex transition matrix is
\[
  \begin{pmatrix}
    \delta_1&1-\delta_1\\
    1-\delta_2&\delta_2
  \end{pmatrix},
\]
where \(\delta_1\) and \(\delta_2\) are the vertical and horizontal
straight-through probabilities, respectively. In our construction,
\begin{align}\label{eq:sv-weights}
  \delta_1=\alpha,\qquad
  \delta_2=1-\alpha.
\end{align}
Thus the Bernoulli model corresponds to the line
\(\delta_1+\delta_2=1\).
The two rows then coincide: the outgoing law depends on \((i_1,j_1)\) only through \(i_1+j_1\), i.e., the vertex update is a local Gibbs (heat-bath) resampling.

In the notation of \cite[Section~2.2]{LS25S6V}, the boundary
arrow densities are \(b_1=1-q\) on the left and \(b_2=p\) on the bottom.
They obey
\begin{align}\label{eq:sv-boundary-balance}
  \frac{b_1}{1-b_1}
  =\kappa\frac{b_2}{1-b_2},
  \qquad
  \kappa:=\frac{1-\delta_1}{1-\delta_2}.
\end{align}
Substituting \eqref{eq:sv-alpha} and \eqref{eq:sv-weights}
verifies \eqref{eq:sv-boundary-balance}.
To distinguish the usual signed vertex height from our \(H\), write
\[
  \mathfrak h(m,n)
  :=\sum_{j=1}^{n}(1-Y_{0,j})-\sum_{i=1}^{m}X_{i,n}
  =n-H_{m,n}.
\]
This agrees with the flux identity in \cite[Eq.~(3.4)]{LS25S6V}.
In particular,
\[
  \mathfrak h(m,n)-\E[\mathfrak h(m,n)]
  =-\bigl(H_{m,n}-\E[H_{m,n}]\bigr),
\]
so an upper-tail estimate for one height is a lower-tail
estimate for the other.

For general six-vertex parameters \(\delta_1,\delta_2\in(0,1)\) satisfying
\eqref{eq:sv-boundary-balance}, the product Bernoulli law is still
preserved, but the kernel is not a conditional resampling unless
\(\delta_1+\delta_2=1\).
Indeed, suppose \(H_{m-1,n}=H_{m,n-1}=t\).
If \(H_{m-1,n-1}=t-1\), the probability of \(H_{m,n}=t+1\) is
\(\delta_1\); if \(H_{m-1,n-1}=t\), it is \(1-\delta_2\).
When \(\delta_1+\delta_2\neq 1\), the transition probability for \(H_{m,n}\) therefore depends on \(H_{m-1,n-1}\) in addition to \(H_{m-1,n}\) and \(H_{m,n-1}\).

\(\theta_u(0)-\theta_u(-1)=w_u\) and \(\theta_u(1)-\theta_u(0)=1-w_u\) in \eqref{eq:sv-theta}, so \assref{M} holds on \(\mathcal S\).
Assumption \assref{C}, however, fails for more than the formal
reason that \(\mathcal S\) is not an interval. Indeed,
\[
  \theta_u(1)-2\theta_u(0)+\theta_u(-1)=1-2w_u.
\]
When \(w_u=1\), these three values have no convex extension to
\([-1,1]\). This occurs on a set of quantile levels of measure
\(\alpha>0\). Since every point of \(\mathcal S\) has positive
\(\rho\)-mass, changing versions of the conditional laws cannot
remove this obstruction. Convexity of \(\Theta\)
would not give~\eqref{eq:path-supporting-inequality}.

Nevertheless, the upper Dini derivatives \(p_u\) in \eqref{eq:def-p} are defined on \(\mathcal S\)
through the affine interpolation \(\bar\theta_u\).
They are
\begin{align}\label{eq:sv-forward-slopes}
  p_u(-1)=w_u,\qquad
  p_u(0)=1-w_u,\qquad
  p_u(1)=1-w_u.
\end{align}
The last value is the left slope at the right endpoint \(R=\sup\mathcal S = 1\).
These coefficients define the quenched path measure
\(\Q_{m,n}\) of Definition~\ref{def:Q}. Since they take values
in \(\{0,1\}\), this measure is concentrated on a single path
for each fixed environment. What fails is not the construction
of the path measure, but the convexity of \(\theta_u\) needed for
\eqref{eq:path-supporting-inequality} and Corollary~\ref{cor:path-boundary-comparison}. In particular,
when \(w_u=1\) the slopes are \((1,0,0)\), so
\(v\mapsto p_u(v)\) is not nondecreasing.

\textbf{Second-class paths and microscopic concavity.}
For the stochastic six-vertex model, an alternative to the backward path
measure \(\Q_{m,n}\) is to track how a single added boundary arrow propagates
through the lattice. Using a common array of independent \(\Unif(0,1)\) random variables, one at each
vertex, couples two arrow configurations monotonically: if every occupied
boundary edge of the first configuration is also occupied in the second, the
same inclusion holds at every bulk edge. In particular, if two boundary
configurations differ by adding one arrow, then arrow conservation
\(i_1+j_1=i_2+j_2\) at each vertex implies that the two coupled bulk
configurations differ along a single up-right path on the dual lattice, called
a \emph{second-class path}. However, ordering two second-class paths produced
in two ordered boundary configurations is not automatic from monotonicity alone
and requires a dedicated coupling; see \cite[Section~2.6]{BKS12a}.

To state the relevant ordering, fix the same vertex parameters
\(\delta_1,\delta_2\) for both models and suppose that
\begin{align}\label{eq:sv-micro-concavity-regime}
  1>\delta_1>\delta_2\geq0,\qquad \delta_2\leq\tfrac12.
\end{align}
Let \(\eta_0^{\mathrm s}\leq\eta_0^{\mathrm d}\) be two boundary
arrow configurations, where the inequality means inclusion
of occupied edges. Suppose that neither configuration has
an arrow entering the bulk from a distinguished boundary
vertex \(v_0=(i_0,j_0)\ne(0,0)\). For each background, add that
arrow and consider the resulting second-class path. Denote
these paths by \(\pi^{\mathrm s}\) and \(\pi^{\mathrm d}\).

Landon and Sosoe \cite[Proposition~4.1]{LS25S6V} construct
a coupling in which \(\pi^{\mathrm d}\) stays weakly southeast
of \(\pi^{\mathrm s}\). More precisely, parametrizing the paths
by anti-diagonals, write
\[
  \pi^{r}(k)=(x_k^{r},y_k^{r}),\qquad
  x_k^{r}+y_k^{r}=k,\qquad r\in\{\mathrm s,\mathrm d\}.
\]
Then, almost surely, for every integer \(k\geq i_0+j_0\),
\begin{align}\label{eq:sv-second-class-order}
  x_k^{\mathrm d}\geq x_k^{\mathrm s},\qquad
  y_k^{\mathrm d}\leq y_k^{\mathrm s}.
\end{align}
The order of the boundary arrow configurations corresponds,
under \eqref{eq:sv-arrow-encoding}, to increasing \(X\)-increments
and decreasing \(Y\)-increments, not to a pointwise order of the
height fields. The ordering \eqref{eq:sv-second-class-order}
concerns these coupled forward discrepancy paths; it is not
an ordering statement for the backward paths under \(\Q_{m,n}\).

The restriction \(\delta_2\leq1/2\) appears explicitly in the
local coupling of \cite[Section~4.4, Figure~7]{LS25S6V}.
When \(\pi^{\mathrm d}\) arrives from the south and \(\pi^{\mathrm s}\) from the west at a vertex with two
incoming discrepancy arrows, the pair of outgoing directions
has distribution
\[
\begin{array}{c|ccc}
  (\pi^{\mathrm d},\pi^{\mathrm s})
    &(\mathrm N,\mathrm N)&(\mathrm E,\mathrm N)&(\mathrm E,\mathrm E)\\
  \hline
  \text{probability}&\delta_2&1-2\delta_2&\delta_2.
\end{array}
\]
Here \(\mathrm N\) and \(\mathrm E\) denote north and east steps.
The outcome \((\mathrm N,\mathrm E)\) is excluded because it
would reverse the required order after the meeting.
Nonnegativity requires \(1-2\delta_2\geq0\); the other collision
cases involve \(\delta_1-\delta_2\geq0\).
These are restrictions on this local ordered coupling,
not a nonexistence statement for all possible couplings.
The tail estimates in \cite{LS25S6V} use the strict inequality
\(\delta_2<1/2\) and the quantitative conditions specified in
Assumption~2.2 there.

When \(\delta_1+\delta_2=1\), \eqref{eq:sv-micro-concavity-regime}
reduces to \(\alpha>1/2\), equivalently \(p+q>1\).
When \(\alpha<1/2\), complementing the boundary increments
and bulk Bernoulli variables gives another model of the
same form, with
\[
  H^\dagger_{m,n}=m+n-H_{m,n},\qquad
  W^\dagger_{m,n}=1-W_{m,n}.
\]
Its parameters are \((1-p,1-q,1-\alpha)\), so the ordering
result applies to the transformed model. This transformation
complements the arrow occupations and therefore reverses
the order of the backgrounds.

At \(\alpha=1/2\), equivalently \(p+q=1\), the strict inequality
\(\delta_1>\delta_2\) is absent. Instead,
\[
  \E[X\mid X-Y=v]=\frac{v+1}{2},
  \qquad v\in\{-1,0,1\},
\]
so \assref{AR} holds with regression coefficient \(1/2\),
and Proposition~\ref{prop:EW-variance} and Corollary~\ref{cor:EW-characteristic} apply, giving \(\Var(H_{m,n})\asymp N^{1/2}\) (fluctuations of order \(N^{1/4}\)) along the characteristic direction \(m=n=N\).
Since \assref{M} holds and \(\rho\) is purely atomic,
Lemma~\ref{lem:AR-annealed-path} applies as well. Directly, at
\(\alpha=1/2\) the variable \(w_U\) is a fair Bernoulli variable, so
\eqref{eq:sv-forward-slopes} gives
\[
  \E[p_U(v)]=\frac12,\qquad v\in\{-1,0,1\},
\]
in agreement with \eqref{eq:AR-mean-slope}. Hence the annealed
backward path takes independent fair steps until it reaches an
axis; thereafter its boundary segment is deterministic.
Corollary~\ref{cor:affine-exits} describes its characteristic exits.
Each quenched path measure is nevertheless a point mass, since
\(p_{i,j}\in\{0,1\}\). 

Thus the six-vertex comparison suggests using ordered
second-class paths in a lattice extension of the theory \cite{LS25S6V}.

\begin{remark}\label{rem:sv-higher-spin}
Let \(I,K\geq1\) be integers, and let \(A,B\) be independent with
strictly positive mass functions \(\pi_i\) on \(\{0,\ldots,I\}\)
and \(\varpi_j\) on \(\{0,\ldots,K\}\).
Take \(\mu=\Law(A)\) and \(\nu=\Law(K-B)\).
As before, use \(X\) for vertical arrow counts and \(K-Y\) for
horizontal arrow counts.

Given incoming counts \((i_1,j_1)\), keep their total
\(s=i_1+j_1\) fixed and sample the outgoing pair \((i_2,j_2)\)
from
\[
  \Law((A,B)\mid A+B=s).
\]
Since \(X-Y=A+B-K\), this is precisely the conditional
resampling defining our model. Its transition kernel is
\begin{align}\label{eq:sv-general-heat-bath}
  \mathsf P(i_1,j_1;i_2,j_2)
  =\one_{\{i_1+j_1=i_2+j_2\}}
    \frac{\pi_{i_2}\varpi_{j_2}}
         {\sum_\ell\pi_\ell\varpi_{i_1+j_1-\ell}},
\end{align}
where masses outside the supports are zero.
The denominator is \(\P(A+B=s)>0\), so each row sums to one.
Resampling conditionally on the total preserves the product
law \(\Law(A)\otimes\Law(B)\). The rows coincide for incoming
pairs with the same total \(i_1+j_1\), so the vertex update depends only on \(i_1+j_1\) (a local Gibbs/heat-bath resampling).
The signed vertex height is \(Kn-H_{m,n}\).
Monotonicity must be checked separately for the chosen mass functions.

For \(A\sim\operatorname{Bin}(I,t)\) and
\(B\sim\operatorname{Bin}(K,t)\), with \(t\in(0,1)\),
Vandermonde's identity gives
\[
  \mathsf P(i_1,j_1;i_2,j_2)
  =\one_{\{i_1+j_1=i_2+j_2\}}
    \frac{\binom I{i_2}\binom K{j_2}}
         {\binom{I+K}{i_1+j_1}}.
\]
Thus the outgoing vertical count has a hypergeometric law
conditional on the incoming total.
The finite capacities justify the term higher-spin, but no
Yang-Baxter integrability is asserted here.
The integrable families of \cite{CP16} include kernels that
retain the incoming allocation. Preserving \(\Law(A)\otimes\Law(B)\) alone
therefore does not identify such a kernel with
\eqref{eq:sv-general-heat-bath}.
\qedex \end{remark}

\section{Stochastic and likelihood-ratio orders}
\label{app:stochastic-orders}

We recall two standard stochastic orders on probability measures on
\(\mathbb R\). Let \(\mu\) and \(\nu\) be probability measures on \(\R\).

\begin{definition}[Usual stochastic order]
We say that \(\mu\) is smaller than \(\nu\) in the usual stochastic order, and write
\[
\mu\le_{\mathrm{st}} \nu,
\]
if
\[
\mu\big((x,\infty)\big)\le \nu\big((x,\infty)\big)
\qquad\text{for all }x\in\mathbb R.
\]
\end{definition}
We shall use the following immediate consequence for quantiles. If
\(\mu\le_{\mathrm{st}} \nu\), then for every \(u\in(0,1)\),
\[
F_\mu^{\leftarrow}(u)\le F_\nu^{\leftarrow}(u).
\]

\begin{definition}[Likelihood-ratio order]\label{def:lro}
Suppose that \(\mu\) and \(\nu\) are dominated by a common \(\sigma\)-finite
measure \(\rho\), and write
\[
\mu(\dd x)=f_\mu(x)\rho(\dd x),
\qquad
\nu(\dd x)=f_\nu(x)\rho(\dd x).
\]
We say that \(\mu\) is smaller than \(\nu\) in likelihood-ratio order, and write
\[
\mu\le_{\mathrm{lr}} \nu,
\]
if 
\[
f_\mu(x)f_\nu(y)\geq f_\nu(x)f_\mu(y)\quad\mbox{for \(\rho\otimes\rho\)-almost every \(x<y\).}
\]
The definition is independent of the choice of the common dominating measure
\(\rho\).
\end{definition}

It is a standard fact that the likelihood-ratio order is stronger than the usual stochastic order.

\begin{lemma}[{\cite[Theorem 1.C.1]{Orders}}]
\label{lem:lr-implies-st}
\[
\mu\le_{\mathrm{lr}} \nu\implies 
\mu\le_{\mathrm{st}} \nu.
\]
\end{lemma}

\begin{proof}[Proof of Proposition \ref{prop:conditional-monotonicity}]

First prove \emph{(i)}. Assume  that
\[
\nu(\dd y)=f_\nu(y)\dd y,
\]
where \(f_\nu\) is log-concave. For every \(v\) such that
\[
Z(v):=\int f_\nu(x-v)\,\mu(\dd x)>0,
\]
we choose the conditional law by
\[
\Law(X\mid V=v)(\dd x)
=
\frac{f_\nu(x-v)}{Z(v)}\,\mu(\dd x).
\]
Since \(\rho(\dd v)=Z(v)\,\dd v\), the set
\[
  D:=\{v\in\mathcal S:Z(v)>0\}
\]
has full \(\rho\)-measure and is dense in \(\mathcal S\).
We first establish \(\Law(X\mid V=v_1)\le_{\mathrm{st}}\Law(X\mid V=v_2)\) for \(v_1<v_2\) in \(D\).

Let \(v_1<v_2\) belong to \(D\).
Log-concavity of \(f_\nu\) gives
\[
 f_\nu(x_1-v_1)f_\nu(x_2-v_2)
 \ge
 f_\nu(x_1-v_2)f_\nu(x_2-v_1),
 \qquad x_1<x_2.
\]
This inequality also holds when some factors vanish.
Dividing by \(Z(v_1)Z(v_2)\) and using the common dominating
measure \(\mu\), we obtain
\[
 \Law(X\mid V=v_1)
 \le_{\mathrm{lr}}
 \Law(X\mid V=v_2).
\]
Since likelihood-ratio order implies stochastic order by Lemma~\ref{lem:lr-implies-st}, we obtain
\[
\Law(X\mid V=v_1)
\le_{\mathrm{st}}
\Law(X\mid V=v_2).
\]
Extend the conditional laws to \(\mathcal S\setminus D\) by
one-sided weak limits along \(D\), preserving stochastic order.

Now consider the lattice case. Write
\[
Y=a+hJ,\qquad X=b+hI,
\]
where \(J\) has log-concave probability mass function
\[
q_j:=\mathbb P(J=j),
\]
and \(I\) is arbitrary. We use the convention that a log-concave probability mass function
\((q_j)_{j\in\Z}\) has no internal zeros: if \(i<j<k\) and
\(q_i,q_k>0\), then \(q_j>0\). If
\[
V=b-a+hn,
\]
then \(I-J=n\), and
\[
\mathbb P(I=i\mid I-J=n)
=
\frac{\mathbb P(I=i)q_{i-n}}
     {\sum_k \mathbb P(I=k)q_{k-n}}.
\]
Let \(n_1<n_2\) satisfy
\(\P(I-J=n_1),\P(I-J=n_2)>0\).
Log-concavity and the absence of internal zeros give
\[
 q_{i_1-n_1}q_{i_2-n_2}
 \ge
 q_{i_1-n_2}q_{i_2-n_1},
 \qquad i_1<i_2.
\]
Multiplying by \(\P(I=i_1)\P(I=i_2)\) and dividing by \(\P(I-J=n_1)\P(I-J=n_2)>0\) yields
\[
 \Law(I\mid I-J=n_1)
 \le_{\mathrm{lr}}
 \Law(I\mid I-J=n_2)
\]
and therefore
\[
\Law(X\mid V=v_1)
\le_{\mathrm{st}}
\Law(X\mid V=v_2).
\]
This gives (i).

The proof of (ii) is analogous.

Finally assume that the hypotheses of both (i) and (ii) hold.
By (i),
\[
v\mapsto \Law(X\mid V=v)
\]
is stochastically increasing. Therefore, for every \(u\in(0,1)\),
\[
v\mapsto F_{X\mid V=v}^{\leftarrow}(u)
=
\theta_u(v)
\]
is nondecreasing.

On the other hand, conditionally on \(V=v\),
\[
Y=X-v.
\]
Hence
\[
F_{Y\mid V=v}^{\leftarrow}(u)
=
F_{X\mid V=v}^{\leftarrow}(u)-v
=
\theta_u(v)-v.
\]
By (ii), the conditional law of \(Y\) given \(V=v\) is
stochastically decreasing in \(v\). Hence
\[
v\mapsto \theta_u(v)-v
\]
is nonincreasing. 
\end{proof}

\section{Upper Dini derivatives}
\label{app:upper-slopes}

In this appendix, we prove Lemmas~\ref{lem:slope-regularity} and~\ref{lem:slope-averaging} under the notation and assumptions of Subsection~\ref{subsec:upper-slopes}; proving \eqref{eq:slope-averaging} requires a separate argument at atoms of \(\rho\).

\begin{proof}[Proof of Lemma~\ref{lem:slope-regularity}]
Since \(\bar f\) is nondecreasing and \(1\)-Lipschitz,
all its difference quotients lie in \([0,1]\).  (i) follows
because \(\bar f\) is affine on \([v,v^+]\). For (ii), let \(w\in(a,b)\), where \((a,b)\) is a connected component of \(\R\setminus\mathcal S\) with \(a,b\in\mathcal S\)  and \(v<a\). Since \(\bar f\) is affine on
\([a,b]\), the difference quotient
\[
  \frac{\bar f(w)-f(v)}{w-v}
\]
lies between
\[
  \frac{f(a)-f(v)}{a-v}
  \quad\text{and}\quad
  \frac{f(b)-f(v)}{b-v}.
\]
As \(w\downarrow v\) through points outside \(\mathcal S\),
the endpoints \(a,b\) of the component \((a,b)\subseteq\R\setminus\mathcal S\) containing \(w\) also tend
to \(v\), since \(v\) is a right-accumulation point of
\(\mathcal S\). Together with \(\bar f=f\) on \(\mathcal S\),
the comparison above gives (ii). It also shows that,
if the difference quotients along \(\mathcal S\) converge,
those of \(\bar f\) converge to the same limit.
The analogous argument applies from the left at \(R\).

\end{proof}

\begin{lemma}\label{lem:slopes-at-atoms}
Let \(v_0\) be an atom of \(\rho\) and a limit point of
\(\mathcal S\cap(v_0,\infty)\). Then, for almost every
\(u\in(0,1)\),
\[
  \lim_{\substack{w\downarrow v_0\\w\in\mathcal S}}
  \frac{\theta_u(w)-\theta_u(v_0)}{w-v_0}
\]
exists and belongs to \(\{0,1\}\). The analogous conclusion
holds for left-hand quotients at a finite \(R\) if \(R\) is an
atom of \(\rho\) and a limit point of \(\mathcal S\cap(-\infty,R)\).
\end{lemma}
\begin{proof}
Independence implies that \(\Law(X\mid V=v_0)\) is purely
atomic. Fix one of its atoms \(x\), put \(y=x-v_0\), and let
\(I=\{u\in(0,1):\theta_u(v_0)=x\}\).
Then \(\mu(\{x\})\nu(\{y\})>0\).
For \(w\in\mathcal S\), \(w>v_0\), set
\[
  E_w:=\{u\in(0,1):x<\theta_u(w)<x+w-v_0\}.
\]
Its Lebesgue measure is
\(q(w)=\P(X>x,\ Y<y\mid V=w)\).
By \assref{M}, the sets \(E_w\) increase with \(w\).
Indeed, if \(v_0<w_1<w_2\) and \(u\in E_{w_1}\), then
\[
  \theta_u(w_2)\geq\theta_u(w_1)>x,
  \qquad
  \theta_u(w_2)-w_2
  \leq\theta_u(w_1)-w_1<y,
\]
so \(u\in E_{w_2}\).
Write \(q_0=\lim_{w\downarrow v_0,\ w\in\mathcal S}q(w)\).

For \(J_\varepsilon=(v_0,v_0+\varepsilon)\),
disintegration and independence give
\begin{align*}
  q_0\,\rho(J_\varepsilon)
  \leq\P(X>x,\ Y<y,\ V\in J_\varepsilon)\leq\mu((x,x+\varepsilon))
         \nu((y-\varepsilon,y)).
\end{align*}
Moreover, \(\{X=x,\ y-\varepsilon<Y<y\}
  \subseteq\{V\in J_\varepsilon\}\) and  independence therefore gives
\[
  \mu(\{x\})\nu((y-\varepsilon,y))
  \leq\rho(J_\varepsilon)\leq 1.
\]
Since \(v_0\) is a right-accumulation point of
\(\mathcal S=\supp\rho\), we have \(\rho(J_\varepsilon)>0\).
Combining these bounds and dividing by
\(\rho(J_\varepsilon)>0\) gives
\[
  0\leq q_0
  \leq\frac{\mu((x,x+\varepsilon))}{\mu(\{x\})}
  \to 0
  \qquad\text{as }\varepsilon\downarrow0.
\]
Thus \(q_0=0\).

For \(u\in I\), we have \(\theta_u(v_0)=x\), so
\assref{M} gives
\[
  x\leq\theta_u(w)\leq x+w-v_0,
  \qquad w\in\mathcal S,\quad w>v_0.
\]
Choose \(w_j\in\mathcal S\cap(v_0,\infty)\) with
\(w_j\downarrow v_0\). Then \(E_{w_j}\) decreases and
\[
  \operatorname{Leb}\Bigl(\bigcap_jE_{w_j}\Bigr)
  =\lim_jq(w_j)=0.
\]
For almost every \(u\in I\), there is therefore some \(j_0\)
such that \(u\notin E_{w_{j_0}}\). Set \(w_*:=w_{j_0}\).
The bounds \(x\leq\theta_u(w_*)\leq x+w_*-v_0\) and \(u\notin E_{w_*}\)
then imply
\[
  \theta_u(w_*)=x
  \quad\text{or}\quad
  \theta_u(w_*)=x+w_*-v_0.
\]
If \(\theta_u(w_*)=x\), monotonicity gives
\[
  x=\theta_u(v_0)\leq\theta_u(w)
  \leq\theta_u(w_*)=x,
  \qquad v_0<w\leq w_*,\quad w\in\mathcal S.
\]
If \(\theta_u(w_*)=x+w_*-v_0\), we get
\[
  \theta_u(w)
  \geq\theta_u(w_*)-(w_*-w)
  =x+w-v_0.
\]
Together with the upper bound \(\theta_u(w)\leq x+w-v_0\), this gives
\(\theta_u(w)=x+w-v_0\) for \(w\in\mathcal S\cap(v_0,w_*]\).
Thus \(\frac{\theta_u(w)-\theta_u(v_0)}{w-v_0}\) equals \(0\) on \(\mathcal S\cap(v_0,w_*]\) when \(\theta_u(w_*)=x\) and equals \(1\) when \(\theta_u(w_*)=x+w_*-v_0\).

As \(x\) ranges over the atoms of
\(\Law(X\mid V=v_0)\),
the sets \(I\) cover \((0,1)\) up to a null set.
For the left-hand limit at \(R\), apply the same argument
with \((X,Y,V)\) replaced by \((Y,X,-V)\).
\end{proof}

\begin{proof}[Proof of Lemma~\ref{lem:slope-averaging}]
Take independent \(U\sim\Unif(0,1)\) and \(V\sim\rho\). Since \(\theta_U(V)\) has law \(\mu\), there is some
\(v_*\in\mathcal S\) with
\(\int_0^1|\theta_u(v_*)|\,\dd u<\infty\).
The bound
\[
  |\theta_u(v)|\leq|\theta_u(v_*)|+|v-v_*|
\]
gives integrability at every \(v\in\mathcal S\).
Integrating \assref{M} over \(u\in(0,1)\) shows that \(\Theta\) is nondecreasing
and \(1\)-Lipschitz, and linearity of interpolation gives
\[
  \bar\Theta(v)=\int_0^1\bar\theta_u(v)\,\dd u.
\]

By differentiability of Lipschitz functions and Fubini's
theorem, for almost every \(v\in\mathcal S\),
the function \(\bar\theta_u\) is differentiable at \(v\)
for almost every \(u\).

At an atom \(v<R\) with an immediate successor in
\(\mathcal S\), affine interpolation gives a right
derivative for every \(u\). At any other atom \(v<R\),
Lemma~\ref{lem:slopes-at-atoms} gives convergence of
the right-hand difference quotients along \(\mathcal S\)
for almost every \(u\). Lemma~\ref{lem:slope-regularity} gives the same limit for \(\bar\theta_u\).
The analogous two cases give a left derivative at \(R\)
when \(R<\infty\) is an atom.

Since \(\rho\) has no singular-continuous part, \((\bar\theta_u)'_+(v)\) (for \(v<R\)) and \((\bar\theta_u)'_-(R)\) (if \(R<\infty\) is an atom) exist for almost every \(u\) at \(\rho\)-almost every \(v\).
All difference quotients lie in \([0,1]\), so bounded
convergence gives, at each such \(v<R\),
  \begin{align*}
    \lim_{h\downarrow0}
    \frac{\bar\Theta(v+h)-\bar\Theta(v)}h
    &=
    \int_0^1
      \lim_{h\downarrow0}
      \frac{\bar\theta_u(v+h)-\bar\theta_u(v)}h
      \,\dd u\\
    &=\int_0^1D^+\theta_u(v)\,\dd u
      =\int_0^1p_u(v)\,\dd u.
  \end{align*}
In particular, the limit on the left exists and equals
\(D^+\Theta(v)\). If \(R<\infty\) is an atom, the same
argument uses left-hand difference quotients.
This gives \eqref{eq:slope-averaging}.
\end{proof}

\section{Path measures from a transition field}
\label{app:path-measures}

In this appendix, we prove the path-measure identities and bounds used in
Subsection~\ref{subsec:quenched-paths} for an arbitrary (possibly random)
\([0,1]\)-valued array \(p=(p_{i,j})_{i,j\geq1}\), with \(\Q^p\) as in
Definition~\ref{def:Q}. Statements that do not refer to the law of \(p\) hold
deterministically for each fixed array \(p\).

For \(\pi\in\Pi_{m,n}\), define its last visits to rows and
columns by
\begin{align*}
 \tau_X^{(\ell)}(\pi)
 :=
 \max\{i:(i,\ell)\in\pi\},
 \qquad
 \tau_Y^{(k)}(\pi)
 :=
 \max\{j:(k,j)\in\pi\},
\end{align*}
where \(0\le\ell\le n\) and \(0\le k\le m\).
In particular,
\[
 \tau_X=\tau_X^{(0)},\qquad
 \tau_Y=\tau_Y^{(0)}.
\]
These are the boundary exit coordinates defined in
\eqref{eq:path-boundary-exits}. We use \(
 \pi^\circ:=\{(i,j)\in\pi:i,j\ge1\}\) for the set of
interior vertices of the path.

\begin{lemma}[Linear recursion and comparison]
\label{lem:Q-recursion}
Let \(b\) be real-valued boundary data on the axes and
\(c=(c_{i,j})_{i,j\ge1}\) real-valued interior data.
The unique solution of
\[
 f_{i,0}=b_{i,0},\qquad f_{0,j}=b_{0,j},
\]
and
\begin{align} \label{eq:Q-linear-recursion}
 f_{i,j}
 =
 (1-p_{i,j})f_{i-1,j}
 +p_{i,j}f_{i,j-1}
 +c_{i,j},
 \qquad i,j\ge1,
\end{align}
is
\begin{align}
 f_{m,n}
 =
 \E_{\Q^p_{m,n}}
 \left[
 b_{\tau_X,\tau_Y}
 +\sum_{(i,j)\in\pi^\circ}c_{i,j}
 \right].
 \label{eq:Q-linear-representation}
\end{align}
Moreover, if \(g_{i,0}\ge b_{i,0}\) for \(0\le i\le m\) and \(g_{0,j}\ge b_{0,j}\) for \(0\le j\le n\) and
\[
 g_{i,j}\ge
 (1-p_{i,j})g_{i-1,j}
 +p_{i,j}g_{i,j-1}
 +c_{i,j},\qquad 1\leq i\leq m,\quad 1\leq j\leq n,
\]
then \(g_{i,j}\ge f_{i,j}\) for
\(0\leq i\leq m\) and \(0\leq j\leq n\).
\end{lemma}

\begin{proof}
Conditioning on the first backward step shows that the
right-hand side of \eqref{eq:Q-linear-representation}
satisfies \eqref{eq:Q-linear-recursion} and the prescribed
boundary values. Uniqueness and the inequality \(g_{i,j}\ge f_{i,j}\)
follow by induction on \(i+j\).
\end{proof}

The next estimate follows from summation by parts and Doob's
\(L^2\) maximal inequality.
\begin{lemma}
\label{lem:seppalainen-boundary-extraction}
Let \(n\ge1\) and let \((\Delta_\ell)_{1\le\ell\le n}\) be i.i.d.
random variables with \(\E[\Delta_1^2]<\infty\).
Write
\[
 \overline\Delta_\ell
 :=
 \Delta_\ell-\E[\Delta_1].
\]
Let \((h_\ell)_{1\le\ell\le n}\) be random variables, possibly
depending on the entire sequence \((\Delta_\ell)\), such that
\[
 1\ge h_1\ge h_2\ge\cdots\ge h_n\ge0
 \qquad\text{almost surely}.
\]
Then
\begin{align}
 \E\left[
 \left|\sum_{\ell=1}^{n}
 h_\ell\overline\Delta_\ell\right|
 \right]
 \le
 2\sqrt{n\Var(\Delta_1)}.
 \label{eq:monotone-boundary-extraction}
\end{align}

In particular, for any possibly random field
\(p=(p_{i,j})_{i,j\ge1}\) with values in \([0,1]\), and any
\(m\ge0\),
\begin{align} \label{eq:boundary-sum-extraction}
 \E\left[
 \left|
 \E_{\Q^p_{m,n}}
 \left[
 \sum_{\ell=1}^{\tau_Y}\overline\Delta_\ell
 \right]
 \right|
 \right]
 \le
 2\sqrt{n\Var(\Delta_1)}.
\end{align}
The analogous horizontal bound holds with \(\tau_X\) and \(m\)
in place of \(\tau_Y\) and \(n\).
\end{lemma}

\begin{proof}
Set
\[
 S_k:=\sum_{\ell=1}^{k}\overline\Delta_\ell,
 \qquad 0\le k\le n,
 \qquad S_0=0,
\]
and put \(h_{n+1}=0\).
Summation by parts gives, pathwise,
\[
 \sum_{\ell=1}^{n}h_\ell\overline\Delta_\ell
 =
 \sum_{\ell=1}^{n}(h_\ell-h_{\ell+1})S_\ell.
\]
The coefficients on the right are nonnegative and sum to
\(h_1\le1\). Consequently,
\[
 \left|\sum_{\ell=1}^{n}
 h_\ell\overline\Delta_\ell\right|
 \le
 \max_{0\le k\le n}|S_k|.
\]

The partial sums \((S_k)\) form a centered square-integrable
martingale in their natural filtration.
Cauchy-Schwarz and Doob's \(L^2\) maximal inequality yield
\begin{align*}
 \E\left[
 \left|\sum_{\ell=1}^{n}
 h_\ell\overline\Delta_\ell\right|
 \right]
 \le
 \E\left[\max_{0\le k\le n}|S_k|\right]\le
 \left(
 \E\left[\max_{0\le k\le n}|S_k|^2\right]
 \right)^{1/2}\le
 2\bigl(\E[S_n^2]\bigr)^{1/2}
 =
 2\sqrt{n\Var(\Delta_1)}.
\end{align*}
This gives \eqref{eq:monotone-boundary-extraction}.
The weights \(h_\ell\) need not be adapted to that filtration.

To prove \eqref{eq:boundary-sum-extraction}, fix the environment and write
\[
 \E_{\Q^p_{m,n}}
 \left[
 \sum_{\ell=1}^{\tau_Y}\overline\Delta_\ell
 \right]
 =
 \sum_{\ell=1}^{n}
 \overline\Delta_\ell\,
 \Q^p_{m,n}(\tau_Y\ge\ell).
\]
The weights
\(h_\ell=\Q^p_{m,n}(\tau_Y\ge\ell)\) lie in \([0,1]\)
and are nonincreasing because \(\{\tau_Y\ge\ell+1\}\subseteq\{\tau_Y\ge\ell\}\).
Applying \eqref{eq:monotone-boundary-extraction} gives
\eqref{eq:boundary-sum-extraction}.
The horizontal proof is identical.
In particular, no stopping-time property of the exit
coordinate relative to the boundary variables is used.
\end{proof}

\begin{lemma}[Monotonicity in the transition field]
\label{lem:monotone-tauY}
Suppose \(0\le p_{i,j}\le\bar p_{i,j}\leq 1\) for all \(i,j\ge1\).
For every endpoint there is a coupling of
\(\Q^p_{m,n}\) and \(\Q^{\bar p}_{m,n}\) such that
\[
 \tau_X^p\le\tau_X^{\bar p},
 \qquad
 \tau_Y^p\ge\tau_Y^{\bar p}.
\]
Consequently, for every \(u\ge0\),
\begin{align*}
 \Q^p_{m,n}(\tau_X\ge u)
 \le\Q^{\bar p}_{m,n}(\tau_X\ge u),\qquad 
 \Q^p_{m,n}(\tau_Y\ge u)
\ge\Q^{\bar p}_{m,n}(\tau_Y\ge u).
\end{align*}
\end{lemma}
\begin{proof}
Construct the two paths from the common endpoint towards the
origin, using a common sequence of independent \(U_t\sim\Unif(0,1)\), one for each antidiagonal \(i+j=t\).
At an interior vertex \((i,j)\), choose predecessor \((i,j-1)\) when
\(U_t\leq p_{i,j}\) (respectively \(U_t\leq\bar p_{i,j}\)), and
\((i-1,j)\) otherwise. On the axes the predecessor is deterministic.
Definition~\ref{def:Q} gives the required marginal path laws.

Let \((I_t^p,J_t^p)\) and \((I_t^{\bar p},J_t^{\bar p})\) be the
vertices of the two paths on \(i+j=t\). Descending induction gives
\[
 I_t^p\le I_t^{\bar p},\qquad J_t^p\ge J_t^{\bar p}.
\]
Indeed, at a common vertex \(p_{i,j}\le\bar p_{i,j}\) and the common \(U_t\)
preserve this order. At distinct vertices the horizontal
coordinates differ by at least one, and each decreases by at most
one, so the order cannot reverse.

At \(t=\tau_X^p\), the first path lies on the horizontal axis, so the
second does too. Hence \(\tau_X^{\bar p}\ge\tau_X^p\).
Similarly, at \(t=\tau_Y^{\bar p}\) both paths lie on the vertical
axis, giving \(\tau_Y^p\ge\tau_Y^{\bar p}\).
\end{proof}

For \(k,\ell\ge0\), write
\[
 (\mathcal T_{k,\ell}p)_{i,j}:=p_{i+k,j+\ell},
 \qquad i,j\ge1.
\]
When \(p\) is random, translation invariance means
\begin{align} \label{eq:ti}
 \mathcal T_{k,\ell}p\stackrel{d}=p
 \qquad\text{for every }k,\ell\ge0,
\end{align}
as an equality in distribution of the entire coefficient
fields, not merely of their one-vertex marginals.

The following deterministic identity is a model-independent version
of the exit-translation identities in
\cite[Lemma~5.1, Eq.~(5.1)-(5.2)]{CN18}.

\begin{lemma}[Exit translation]
\label{lem:basicId}
For \(m,n,k,\ell\in\Z_{\ge0}\) and \(u\ge0\),
\begin{align}
 \Q^p_{m+k,n+\ell}
       \bigl(\tau_X^{(\ell)}\le k+u\bigr)
 &=
 \Q^{\mathcal T_{k,\ell}p}_{m,n}(\tau_X\le u),
 \notag\\
 \Q^p_{m+k,n+\ell}
       \bigl(\tau_Y^{(k)}\le\ell+u\bigr)
 &=
 \Q^{\mathcal T_{k,\ell}p}_{m,n}(\tau_Y\le u).
 \label{eq:quenched-exit-translation}
\end{align}
Under \eqref{eq:ti}, \(\mathcal T_{k,\ell}p\) on the right may
therefore be replaced by \(p\) in distribution.
\end{lemma}

\begin{proof}
Fix \(k,\ell,u\) and set
\[
 F_{m,n}
 :=
 \Q^p_{m+k,n+\ell}
       \bigl(\tau_X^{(\ell)}\le k+u\bigr).
\]
If \(n=0\), the last visit to row \(\ell\) is the endpoint,
so \(F_{m,0}=\one_{\{m\le u\}}\).
If \(m=0\), the path never goes to the right of column \(k\),
so \(F_{0,n}=1\).

For \(m,n\ge1\), the endpoint lies strictly above row
\(\ell\), and conditioning on the last step gives
\[
 F_{m,n}
 =
 (1-p_{m+k,n+\ell})F_{m-1,n}
 +p_{m+k,n+\ell}F_{m,n-1}.
\]
These are exactly the recursion and boundary values for
\(\Q^{\mathcal T_{k,\ell}p}_{m,n}(\tau_X\le u)\).
Uniqueness gives the first identity.
Interchanging rows and columns gives the second.
Under \eqref{eq:ti}, replacing \(\mathcal T_{k,\ell}p\) by \(p\) preserves the law of the right-hand side.
\end{proof}

In particular, under \eqref{eq:ti},
\begin{align*}
 \Q^p_{m,n}(\tau_X\ge h+1)
 &\stackrel{d}=
 \Q^p_{m-h,n}(\tau_X\ge1),
 &&0\le h<m,
 \\
 \Q^p_{m,n}(\tau_Y\ge r+1)
 &\stackrel{d}=
 \Q^p_{m,n-r}(\tau_Y\ge1),
 &&0\le r<n.
\end{align*}
Indeed, take \(u=0\) in
\eqref{eq:quenched-exit-translation} and pass to complements.

\begin{lemma}[Row-column crossing identity]
\label{lem:beta_equiv}
For \(\pi\in\Pi_{m,n}\) and
\(0\le k\le m\), \(0\le\ell\le n\), with
\((k,\ell)\ne(m,n)\),
\begin{align}
 \tau_X^{(\ell)}(\pi)\le k
 \quad\Longleftrightarrow\quad
 \tau_Y^{(k)}(\pi)>\ell.
 \label{eq:row-column-crossing}
\end{align}
\end{lemma}

\begin{proof}
Suppose first that \(\ell<n\).
If the last visit to row \(\ell\) occurs at a column at most
\(k\), the next step is north, and the path subsequently
visits column \(k\) strictly above row \(\ell\).
Conversely, once the path visits column \(k\) above row
\(\ell\), monotonicity of the path rules out any visit to
row \(\ell\) to the right of column \(k\).

If \(\ell=n\), \((k,\ell)\ne(m,n)\) gives \(k<m\).
Then \(\tau_X^{(n)}=m>k\) and
\(\tau_Y^{(k)}\le n\), so both sides of
\eqref{eq:row-column-crossing} are false.
\end{proof}

\begin{lemma}[Exit point duality]
\label{lem:exit_duality}
Assume that \(p\) is a random \([0,1]\)-valued field satisfying \eqref{eq:ti}. For integers \(m,n,u,u'\ge1\),
\[
 \Q^p_{m+u,n}(\tau_X\le u)
 \stackrel{d}=
 \Q^p_{m,n+u'}(\tau_Y>u').
\]
In particular, for positive integer endpoints with
\(m>\widetilde m\) and \(n<\widetilde n\),
\[
 \Q^p_{m,n}(\tau_X\le m-\widetilde m)
 \stackrel{d}=
 \Q^p_{\widetilde m,\widetilde n}
       (\tau_Y>\widetilde n-n).
\]
\end{lemma}

\begin{proof}
Lemma~\ref{lem:basicId}, followed by
Lemma~\ref{lem:beta_equiv}, gives
\begin{align*}
 \Q^p_{m+u,n}(\tau_X\le u)
 \stackrel{d}=
 \Q^p_{m+u,n+u'}
       \bigl(\tau_X^{(u')}\le u\bigr)=
 \Q^p_{m+u,n+u'}
       \bigl(\tau_Y^{(u)}>u'\bigr)\stackrel{d}=
 \Q^p_{m,n+u'}(\tau_Y>u').
\end{align*}
The middle equality is pathwise on \(\Pi_{m+u,n+u'}\); the other two follow from \eqref{eq:ti}.
 For the second identity, use the base endpoint
\((\widetilde m,n)\) and shifts
\(u=m-\widetilde m\), \(u'=\widetilde n-n\).
\end{proof}

\section{Convexity and moment orthogonality}

The following elementary consequence of convexity also follows from the classical sign-change criteria of Karlin and Novikoff \cite[Lemmas a and b; Lemma A and its extension to signed measures]{KarlinNovikoff63}.
We include an elementary proof for completeness.

\begin{lemma}
\label{lem:convex-orthogonality}
Assume a random variable \(W\) takes values in an interval \(J\), and let \(f:J\to\R\)
be convex. Suppose that
\[
 \E\bigl[(1+W^2)|f(W)|\bigr]<\infty,
 \quad \text{and}\quad
 \E[f(W)]=\E[Wf(W)]=0.
\]
Then,
\[
 \E[W^2f(W)]\geq0,
\]
with equality if and only if \(f(W)=0\) almost surely.
\end{lemma}

\begin{proof}
Suppose \(f(W)\) is not almost surely zero. Since \(\E[f(W)]=0\),
it takes both positive and negative values with positive
probability. By convexity, the set 
\[
 I:=\{x\in J:f(x)<0\}
\]
is a nontrivial interval. The endpoints of this interval must be finite. Indeed, if \(I\) were unbounded
to one side, \(f\) would have only one sign change, at some
\(c\in\R\). Then \((W-c)f(W)\) would have a constant sign and
would be nonzero with positive probability, contradicting
\[
 \E[(W-c)f(W)] =  \E[Wf(W)]-c\,\E[f(W)]=0.
\]
Write \(a=\inf I\) and \(b=\sup I\), so \(a<b\). By the sign
of \(f\) inside and outside \(I\),
\[
 (x-a)(x-b)f(x)\geq0
 \qquad(x\in J).
\]
Consequently,
\[
 \E[W^2f(W)]
 =
 \E[(W-a)(W-b)f(W)]
 \geq0.
\]
If equality holds, then \(f(W)=0\) almost surely on \(\{W\notin\{a,b\}\}\).
The identities \(\E[f(W)]=\E[Wf(W)]=0\), together with \(a\neq b\),
then force \(f(W)=0\) almost surely on each of \(\{W=a\}\) and \(\{W=b\}\) as well.
This gives \(\E[W^2f(W)]=0\iff f(W)=0\) almost surely.
\end{proof}

\section{Auxiliary estimates for point-source growth}
\label{app:point-source-estimates}

In this appendix, we prove two auxiliary estimates used in Section~\ref{sec:boundary}: an \(L^2\) bound for randomly weighted partial sums (Lemma~\ref{bf:lem:walk}) and regularity bounds for the variational shape \(\mathfrak f\) (Lemma~\ref{bf:lem:shape}).

\begin{lemma}
\label{bf:lem:walk}
Let \(S_k=\sum_{i=1}^k\xi_i\) and \(S_0=0\), where the \(\xi_i\) are
independent and satisfy \(\E[\xi_i] = 0\) and \(\sup_i\E[\xi_i^4]\leq M<\infty\).
Let \((q_k)_{k\geq0}\) be nonnegative random variables satisfying 
\(\sum_kq_k\leq1\) almost surely.
If, for some \(A,L > 0\),
\begin{equation} \label{eq:4th_moment}
  \E\left[\sum_kq_k k^4\right]\leq A L^{8/3},
\end{equation}
then, there exists \(C>0\), depending only on \(A\) and \(M\), such that
\begin{align}\label{bf:eq:walk}
  \E\left[\left( \sum_kq_k|S_k|\right)^2\right]\leq CL^{2/3}.
\end{align}
\end{lemma}

\begin{proof}
Cauchy-Schwarz gives 
\[
  \left(\sum_kq_k|S_k|\right)^2
  \leq\left(\sum_kq_k\right)\left(\sum_kq_kS_k^2\right)
  \leq\sum_kq_kS_k^2.
\]
Independence and \(\E[\xi_i]=0\) imply
\(\E[S_n^2]\leq Cn\) and \(\E[S_n^4]\leq Cn^2\).
Doob's maximal inequalities therefore give
\[
  \E\left[\max_{k\leq n}S_k^2\right]\leq Cn,
  \qquad
  \E\left[\max_{k\leq n}S_k^4\right]\leq Cn^2
\]
for a new constant \(C\).
Set \(R=\lceil L^{2/3}\rceil\). Since \(\sum_kq_k\leq1\),
\[
  \E\left[\sum_{k\leq R}q_kS_k^2\right]
  \leq \E\left[\max_{k\leq R}S_k^2\right]
  \leq CR.
\]
For \(j\geq0\), set
\(A_j=(2^jR,2^{j+1}R]\cap\Z\) and \(Q_j=\sum_{k\in A_j}q_k\).
The assumption \eqref{eq:4th_moment} gives
\[
  \E[Q_j]
  \leq(2^jR)^{-4}\E\left[\sum_{k\in A_j}q_k k^4\right]
  \leq A\,\frac{L^{8/3}}{2^{4j}R^4}
  \leq A2^{-4j}.
\]
Since \(Q_j^2\leq Q_j\), Cauchy-Schwarz yields
\begin{align*}
  \E\left[\sum_{k\in A_j}q_kS_k^2\right]
  \leq\E\left[Q_j\max_{k\leq2^{j+1}R}S_k^2\right]\leq\E[Q_j]^{1/2}
      \E\left[\max_{k\leq2^{j+1}R}|S_k|^4\right]^{1/2}
   \leq C2^{-j}R.
\end{align*}
Adding \(\E[\sum_{k\le R}q_k S_k^2]\) and summing over \(j\)
gives a bound of \(CR\leq C'L^{2/3}\), proving
\eqref{bf:eq:walk}.
\end{proof}

\begin{lemma}
\label{bf:lem:shape}
Assume that \(\mu\) and \(\nu\) satisfy the hypotheses of
Theorem~\ref{bf:thm:main}, let \(\mathfrak f(z)\) be as defined in
\eqref{bf:eq:shape}, let \(\chi\) be as defined in \eqref{eq:characteristic-ratio}, and fix a compact interval \(J_1 \subset \mathcal J\). Then, the following hold.
\begin{enumerate} [label=(\roman*), font=\normalfont]
    \item The function \(\mathfrak f\) is finite, concave, and positively
homogeneous on \([0,\infty)^2\). It is twice continuously
differentiable on the characteristic sector
\(\{z\in(0,\infty)^2:z_1/z_2\in\chi(\mathcal J)\}\). 
\item Let \(0 < a <b < \infty\). Then, there exists a constant \(C > 0\) \rm{(}depending on \(a,b\), and \(J_1\)\rm{)} so that for all \(L  \in (0,\infty)\),  \(s \in J_1\), and \(d,w \in (0,\infty)^2\) satisfying \(\Delta_s(d_1,d_2)=0\) and \(aL \le |d|_1,|w|_1 \le bL\),
\begin{align}\label{bf:eq:plane}
  0\leq\ell_s(w)-\mathfrak f(w)
  \leq C\frac{|w-d|_1^2}{L}.
\end{align}

\item In particular, there exists $C>0$ such that for \(s\in J_1\) and \(z\in(0,\infty)^2\),
\begin{align}\label{bf:eq:window-plane}
  0\leq\ell_s(z)-\mathfrak f(z)
  \leq C\frac{|\Delta_s(z_1,z_2)|^2}{|z|_1}.
\end{align}
\end{enumerate}
\end{lemma}

\begin{proof}
(i): Finiteness follows from \eqref{eq:point-source-shape-growth}.
Concavity and homogeneity follow because \(\mathfrak f\) is the
infimum of linear functions. By Proposition~\ref{prop:cumulant-dichotomy} (ii),
\eqref{eq:characteristic-ratio-derivative}, and the fact that \(\chi\) is a ratio of variances and therefore positive,
\[
  \chi'(r)
  =-\chi(r)C_3\bigl(\mu^{(r)},\nu^{(-r)}\bigr)<0,
  \qquad r\in\mathcal J.
\]
Thus \(s(z):=\chi^{-1}(z_1/z_2)\) is smooth on the
characteristic sector, and so is
\(\mathfrak f(z)=\ell_{s(z)}(z)\) (recalling \eqref{eq:fraks}).

(ii): First, note that if \(|w-d|_1>\varepsilon L\) for some \(\varepsilon > 0\), the linear growth bound
\eqref{eq:point-source-shape-growth} gives
\[
  0\leq\ell_s(w)-\mathfrak f(w)
  \leq CL
  \leq\frac{C}{\varepsilon^2}\frac{|w-d|_1^2}{L}.
\]
Thus, it suffices to choose \(\varepsilon > 0\) sufficiently small and prove \eqref{bf:eq:plane} for \(|w - d|_1 \le \varepsilon L\). Choose a compact interval \(J'\subset\mathcal J\) with
\(J_1\subset\operatorname{int}J'\).
Since \(d_1/d_2=\chi(s)\in\chi(J_1)\) and
\(aL \le |d|_1\le bL\), we have \(d_1\leq bL\) and \(d_2\geq cL\) for some \(c > 0\).
Thus, if \(|w-d|_1\leq\varepsilon L\) with \(\varepsilon\)
sufficiently small, then \(w_2\geq cL/2\), and
\[
  \left|\frac{w_1}{w_2}-\frac{d_1}{d_2}\right|
  =
  \frac{|d_2(w_1-d_1)-d_1(w_2-d_2)|}{w_2d_2}
  \leq C\frac{|w-d|_1}{L}.
\]
Since \(\chi(J_1)\) lies in the interior of \(\chi(J')\),
taking \(\varepsilon\) sufficiently small ensures that
\(w_1/w_2\in\chi(J')\), and hence \(s(w)\in J'\). By the mean value theorem, for some \(\xi\) between \(s\) and \(s(w)\),
\[
\frac{w_1}{w_2}-\frac{d_1}{d_2} = \chi(s(w)) - \chi(s) = \chi'(\xi) (s(w)-s).
\]
Since \(\xi\in J'\) and \(\min_{r\in J'}| \chi'(r)|>0\), we obtain 
\[
  |s(w)-s|
  \leq C|\chi(s(w))-\chi(s)|
  \leq C'\frac{|w-d|_1}{L}.
\]

Since \(J'\) is a compact subset of \(\mathcal J\), the derivatives of all orders of \(K_\mu(r)\) and \(K_\nu(-r)\) are continuous and bounded on \(J'\), so
\(|\partial_r\Delta_r(w_1,w_2)|\leq CL\) for \(r\in J'\).
Since \(\Delta_{s(w)}(w_1,w_2)=0\), the preceding derivative bound gives
\[
  |\Delta_r(w_1,w_2)|\leq CL|r-s(w)|,
  \qquad r\in J'.
\] 
Integrating, we obtain
\begin{align*}
  0\leq\ell_s(w)-\mathfrak f(w)
  =\int_{s(w)}^s\Delta_r(w_1,w_2)\,\dd r\leq CL|s-s(w)|^2
  \leq C\frac{|w-d|_1^2}{L}.
\end{align*}

 (iii): Put
\(\upsilon(s)=\chi(s)/(1+\chi(s))\) and take
\[
  d=|z|_1(\upsilon(s),1-\upsilon(s)).
\]
Then \(|d|_1=|z|_1\) and
\[
  |z-d|_1
  =\frac{2|\Delta_s(z_1,z_2)|}
          {K_\mu''(s)+K_\nu''(-s)}
  \leq C|\Delta_s(z_1,z_2)|.
\]
Then, we obtain \eqref{bf:eq:window-plane} from \eqref{bf:eq:plane}.
\end{proof}

\section*{Acknowledgements}
BK would like to thank Timo Sepp\"{a}l\"{a}inen for his helpful comments during the early stages of work on this project.

\bibliographystyle{amsplain}
\bibliography{Biblio}

\end{document}